\documentclass[11pt,a4paper,openany]{book}
\usepackage[T1]{fontenc}
\usepackage[utf8]{inputenc}
\usepackage[ngerman,english]{babel}
\usepackage{float}
\usepackage{caption,lmodern,microtype,amsmath,amssymb,amsthm,graphicx,tikz,enumitem}
\usepackage[a4paper,margin=29mm,marginparwidth=17mm,marginparsep=4mm]{geometry}
\usepackage[hidelinks]{hyperref}
\usepackage{needspace}
\usepackage{hyperxmp}
\hypersetup{
  keeppdfinfo,
  pdftitle={Polyominoes with maximum convex hull: a diploma thesis and beyond},
  pdfauthor={Sascha Kurz},
  pdfsubject={Digitised diploma thesis Polyominoes with maximum convex hull (Bayreuth, 2004; Part I), which determines the maximum area of the convex hull of an n-cell polyomino and, in dimension d, the maximum volume for polycubes, and a survey with new results (Part II): segments and curves, polycubes, polyhexes, polyiamonds, regular polygons, and minimum convex hulls.},
  pdfkeywords={polyominoes, polycubes, polyhexes, polyiamonds, convex hull, extremal combinatorics, lattice animals, minimum perimeter},
  pdfcopyright={Creative Commons Attribution 4.0 International (CC BY 4.0)},
  pdflicenseurl={https://creativecommons.org/licenses/by/4.0/},
  pdfsource={}
}
\newcommand{\op}[1]{\leavevmode\marginpar{\footnotesize\color{gray}[p.\,#1]}}
\newcommand{\toB}[2]{\footnote{$\rightarrow$ Section~\ref{#1}: #2}}
\newcommand{\probl}[1]{\footnote{\textit{Note:} #1}}
\newcommand{\cl}[2]{\bigl\lceil\tfrac{#1}{#2}\bigr\rceil}
\newcommand{\blk}[1]{\par\medskip\textbf{#1.}\ }
\newcommand{\prf}{\par\textbf{\textit{Proof.}}\ }
\newcommand{\done}{\par\hfill$\square$\par}

\newcommand{\fl}[1]{\left\lfloor #1\right\rfloor}
\newcommand{\sfl}[2]{\bigl\lfloor\tfrac{#1}{#2}\bigr\rfloor}
\newcommand{\ov}[1]{\overline{#1}}

\usetikzlibrary{decorations.pathreplacing}
\makeatletter\newcommand{\nlabel}[2]{{\def\@currentlabel{#2}\label{#1}}}\makeatother
\begin{document}
\frontmatter
\begin{titlepage}
\centering\vspace*{35mm}
{\LARGE\bfseries Polyominoes with maximum convex hull\par}\vspace{8mm}
{\large A diploma thesis and beyond\par}\vspace{18mm}
{\Large Sascha Kurz\par}\vspace{4mm}
University of Bayreuth\par\vspace{4mm}{\small Part~I: 2004 \quad Part~II: version of December 2026}\par\vfill
\end{titlepage}
\tableofcontents
\expandafter\def\csname tess1\endcsname{\includegraphics[page=1,trim=88bp 563bp 363bp 125bp,clip]{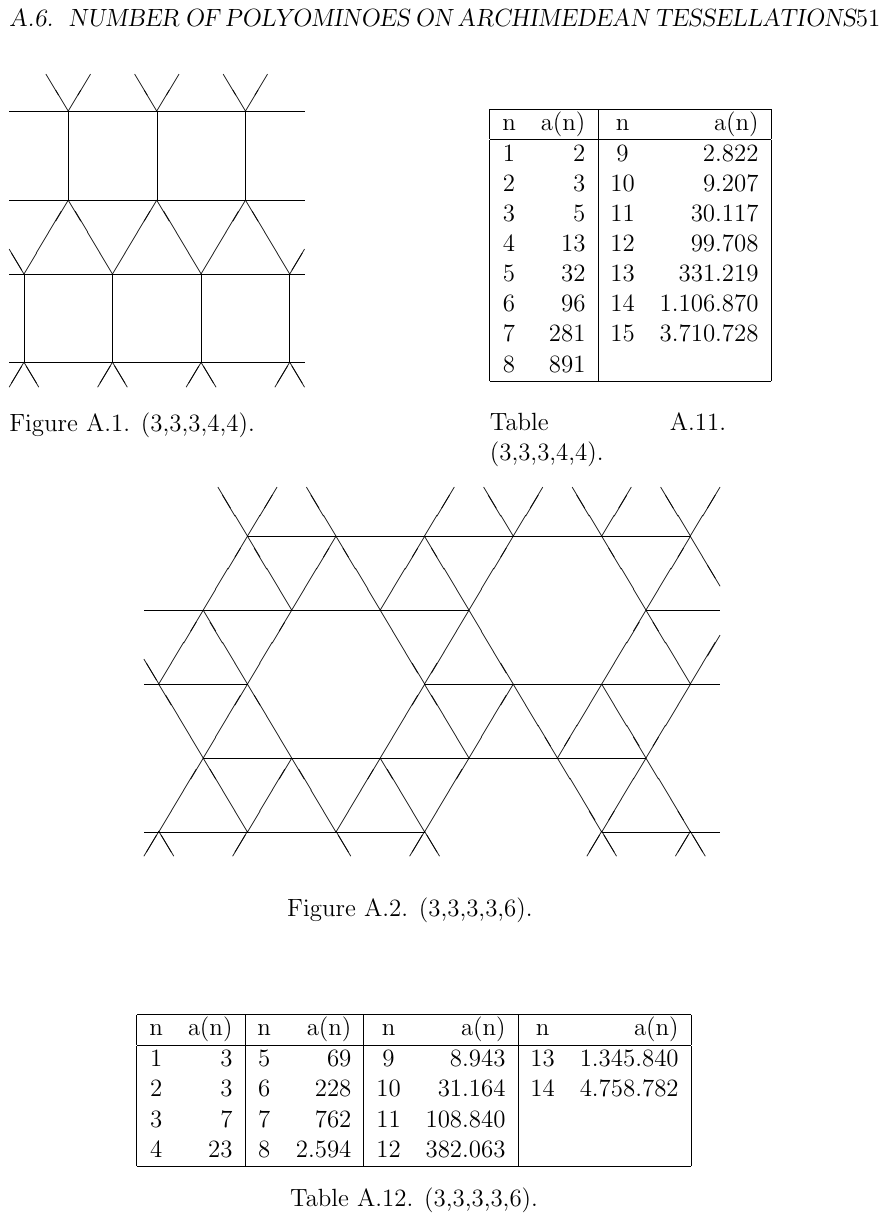}}
\expandafter\def\csname tess2\endcsname{\includegraphics[page=1,trim=152bp 338bp 163bp 323bp,clip]{da04fig.pdf}}
\expandafter\def\csname tess3\endcsname{\includegraphics[page=2,trim=132bp 561bp 302bp 119bp,clip]{da04fig.pdf}}
\expandafter\def\csname tess4\endcsname{\includegraphics[page=2,trim=132bp 260bp 240bp 348bp,clip]{da04fig.pdf}}
\expandafter\def\csname tess5\endcsname{\includegraphics[page=3,trim=85bp 518bp 290bp 149bp,clip]{da04fig.pdf}}
\expandafter\def\csname tess6\endcsname{\includegraphics[page=3,trim=95bp 243bp 303bp 404bp,clip]{da04fig.pdf}}
\expandafter\def\csname tess7\endcsname{\includegraphics[page=4,trim=191bp 496bp 130bp 121bp,clip]{da04fig.pdf}}
\expandafter\def\csname tess8\endcsname{\includegraphics[page=5,trim=116bp 486bp 135bp 124bp,clip]{da04fig.pdf}}

\chapter{About this document}
Take $n$ unit squares, glue them edge to edge into one connected figure --- a
\emph{polyomino} --- and stretch a rubber band around it. How large can the enclosed
area be? Bezdek, Bra\ss{} and Harborth showed in 1994 that the maximum is
$n+\frac12\sfl{n-1}{2}\sfl{n}{2}$ and conjectured a formula for $d$-dimensional unit
hypercubes. The diploma thesis reproduced here (Bayreuth, March 2004) proves this
conjecture, counts the extremal polyominoes in the plane and determines all areas
that the convex hull of a polyomino with $n$ cells can have. It closes
with open problems, among them questions about other cells.

\textbf{Part~I} is the thesis itself. \textbf{Part~II} describes what is known today
about these questions and their relatives: the publication that grew out of the
thesis, the continuous analogues for segments and curves, polycubes, polyhexes,
polyiamonds, general regular polygons, minimal convex hulls, and open problems.
Part~II also contains new results; its reading guide lists the main ones. It is work in progress. It was written with intensive AI support, and its statements are marked as proved there, taken from the literature, checked by computer (not proved), or conjectured; the computer checks are collected in its last section. Its sections are numbered II.1, II.2, \dots; this has nothing to do with Appendix~B of the thesis. Part~II has its own bibliography at its end.

\subsection*{Conventions for Part~I}
\begin{itemize}[leftmargin=*,itemsep=0pt]
\item The basis is the signed copy of the thesis dated 25 March 2004. Wording,
spelling, notation and numbering are kept as in that copy. The exception is a small
number of evident typing errors in formulas, figure and table references, table headings and
the text, which have been corrected without further notice. The bibliography is reproduced
as printed.
\item Where lines are cut off in the scan, they have been restored from the part of
the line that is visible on the opposite scan page.
\item Figures have been redrawn; the tessellations in Appendix~A are taken from the
electronic version of the thesis. The title page and the signed declaration are
reproduced as facsimiles. The lists of figures and tables of the original are not reproduced.
\item {\color{gray}[p.\,5]} in the margin marks where page~5 of the original begins; otherwise page and line breaks differ from the original.
\item All footnotes in Part~I are new. Footnotes marked by letters and starting with
$\rightarrow$ point to Part~II; footnotes starting with \emph{Note:} comment on a
problem in the original text.
\item Numbers in square brackets refer to the bibliography of the thesis (after Chapter~5).
The appendices of the thesis are called Appendix~A and Appendix~B; they should not be
confused with the two parts of this document, which are numbered I and~II.
\end{itemize}

\mainmatter
\part{The diploma thesis (2004)}
\renewcommand{\thefootnote}{\alph{footnote}}
\begingroup
\thispagestyle{empty}
\begin{center}
\fbox{\includegraphics[height=0.86\textheight]{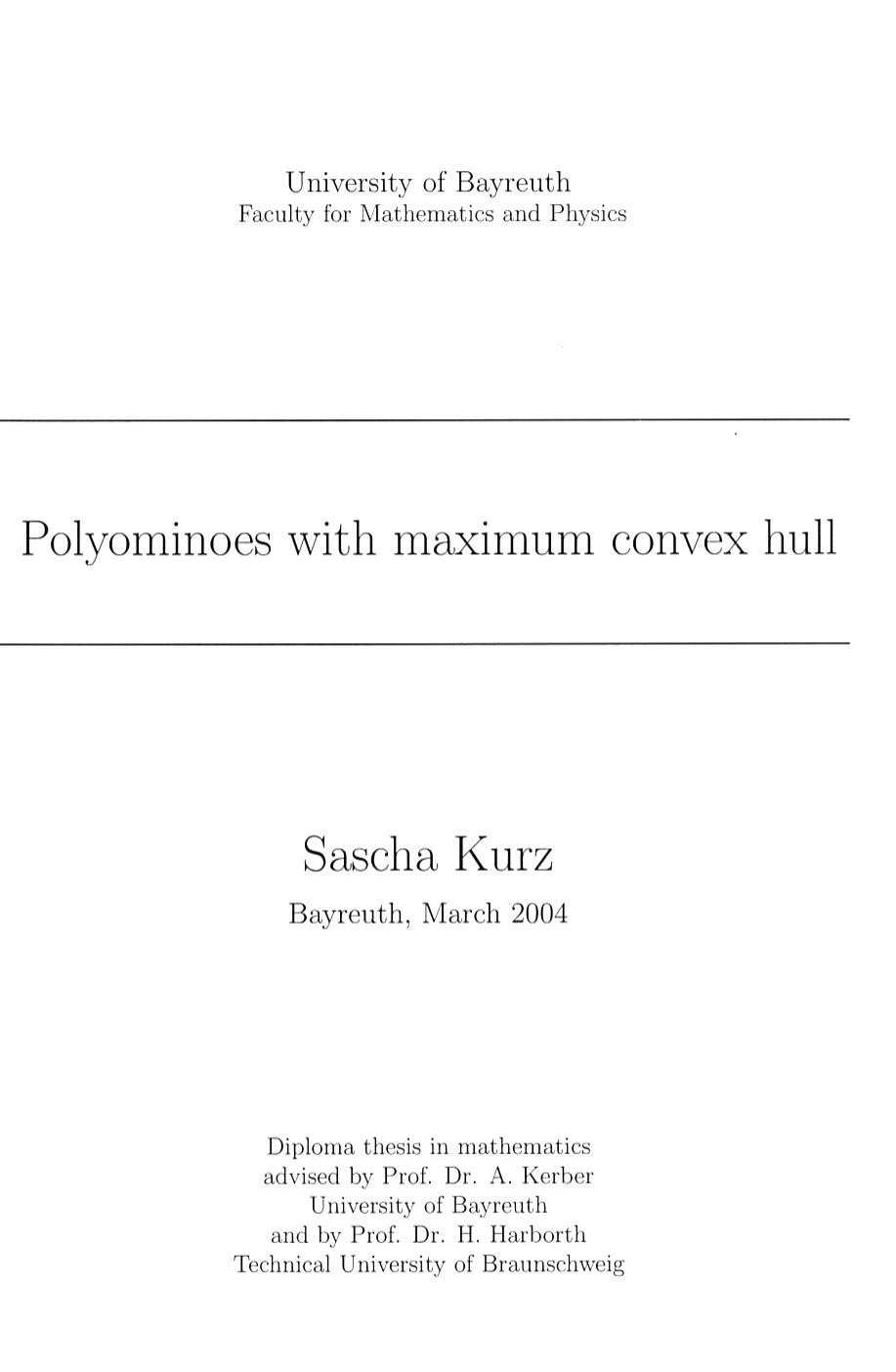}}\\[2mm]
{\footnotesize Title page of the original (facsimile).}
\end{center}
\clearpage
\endgroup
\setcounter{chapter}{0}
\chapter*{Preface}\addcontentsline{toc}{chapter}{Preface}\markboth{PREFACE}{PREFACE}
\op{vii}The first time I came along with \textbf{polyominoes} was in 1998 when I read a
do-it-yourself story about a little worm named Heiner Wormeling [110]. I am
going to tell a short version of this story in my own words:

Heiner Wormeling, his wife Amelia and baby Wermentrude just recovered
their procession into a new lair. But Amelia was not amused seeing the
bath room. ``Heiner! Come to me!'' Heiner reluctantly wormed one's way
towards the bath room leaving his comfortable armchair.``My dear, what's
wrong?'' ``Didn't the builder promised to tile the whole bath? NOTHING,
NOTHING is done yet and in the corner is standing a big box with tiles!''
``I'll phone him.'' The builder apologized ``Sorry chief, we had a little prob\-lem.
Have a look at the funny tiles your wife ordered, we can't match them
without leaving spaces.'' Heiner mashed ``That's ridiculous! Why didn't you
form a rectangle?'' ``That's exactly what we tried, but without success.''.
``Ridiculous! I'll do it by myself!''.

\begin{center}
Are you able to do it? Here is the tile \begin{tikzpicture}[x=0.0095cm,y=-0.0095cm,line width=0.7pt,line cap=round,baseline={(0,-0.0095*46cm)}]
\draw (0,23)--(0,46);
\draw (0,23)--(23,23);
\draw (0,46)--(23,46);
\draw (115,23)--(115,46);
\draw (23,0)--(23,23);
\draw (23,0)--(46,0);
\draw (23,46)--(46,46);
\draw (46,0)--(69,0);
\draw (46,46)--(69,46);
\draw (69,0)--(69,23);
\draw (69,23)--(92,23);
\draw (69,46)--(92,46);
\draw (92,23)--(115,23);
\draw (92,46)--(115,46);
\end{tikzpicture}\,.
\end{center}

Two days later Heiner gave up and called his friend Albert Wormstone who
works for the patent office. After hearing Heiner's story Albert said ``Your
\op{viii}tile is some kind of a polyomino, that's a plane figure of equally sized squares
neighboring edge-to-edge. In 1969 Klarner defined the order of a polyomino
as the minimum number of copies of a polyomino filling a rectangle.'' Albert
told Heiner that his polyomino has order 78 and gave him a solution to
fill a rectangle. Heiner ran into the kitchen and said proudly ``Amelia, I
have solved the tile problem. All I have to do is taking 78 tiles and build a
rectangle.'' ``Wish you a lot of fun'', Amelia replied. Heiner went into the
bathroom and had a look at the description of the box.

\begin{center}\bfseries
Combinatoric Ceramic Factory\\ Heptomino Tiles\\ Content: 77\probl{According to the literature the order of this heptomino is 76:
K.~A.~Dahlke, \emph{A heptomino of order 76}, J.~Combin.\ Theory Ser.~A (1989). The smallest
rectangle it tiles is $19\times28$, while a $21\times26$ rectangle takes 78 copies. So
Heiner could tile a rectangle with the tiles from this box after all --- with one to spare.}
\end{center}

During the winter semester 2002/2003 I took part in a course called ``Discrete
Geometry'' lectured by Prof.\ Dr.\ H. Harborth at the Technical University
of Braunschweig. A lot of unsolved problems concerning the field of Discrete
Geometry were discussed in this course. From these I selected two problems
about polyominoes which I was able to solve. The solution of the first problem
is recently submitted [85] and the second problem is the topic of this
master thesis.\toB{sec:paper}{the publication that grew out of this thesis.}

Beside proving a few theorems about maximum convex hulls of polyominoes
we are interested in giving the exact numbers of particular kinds of polyomi\-noes
in the appendix (for small parameters). And I would like to give an
overview of the literature about enumerating polyominoes in the bibliogra\-phy.

Before thanking all the people who helped me in writing this thesis I would
like to give the reader a very important hint. In my definitions and proofs I
preferred to take a very compact form. I would like to ask the reader to be
patient in reading this thesis to get the right impression.

\section*{Acknowledgments}
\op{ix}%
I would like to thank Prof.\ Dr.\ Adalbert Kerber and Prof.\ Dr.\ Heiko
Harborth for looking after this thesis. For reading the manuscript I am
thankful to Sonja Ertel, Christel Jantos, Nina Jantos, Heike Kurz, Frank
Liczba, Armin Rund, Tobias Schneider, Steffi Sutter, Stefan Tuffner, and
Nicole Willert. I am especially thankful to Matthias Koch who read the
manuscript very carefully, doubt almost all of my considerations, and con\-vinced
me with great perseverance of my errors.

\section*{Declaration}
This is to certify that I wrote this thesis on my own and that the references
include all the sources of information I have utilized. This thesis is freely
available for study purposes.

Bayreuth, 25. March 2004

\begin{center}
\fbox{\includegraphics[width=0.8\textwidth]{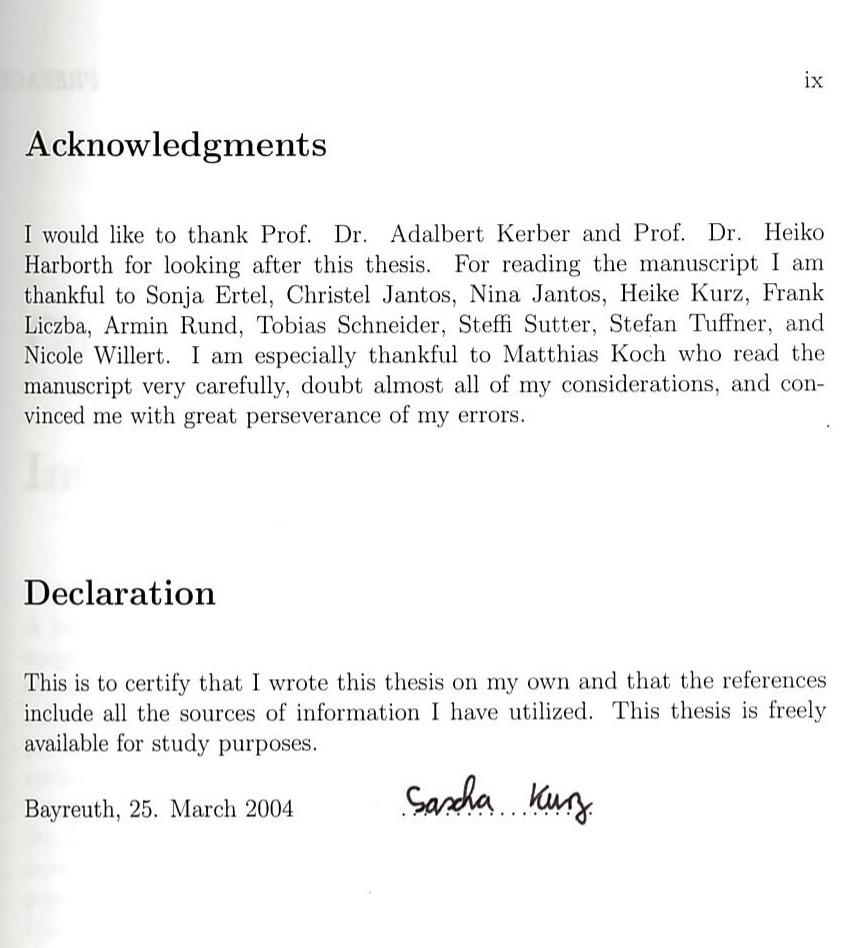}}\\[2mm]
{\footnotesize Acknowledgments and signed declaration in the original (facsimile).}
\end{center}

\chapter{Introduction}
\begin{figure}[htbp]\centering
\begin{tikzpicture}[x=0.0095cm,y=-0.0095cm,line width=0.7pt,line cap=round]
\draw (108,116)--(152,116);
\draw (108,72)--(108,116);
\draw (108,72)--(152,72);
\draw (152,72)--(152,116);
\draw (368,120)--(412,120);
\draw (368,76)--(368,120);
\draw (368,76)--(412,76);
\draw (412,120)--(456,120);
\draw (412,76)--(456,76);
\draw (456,76)--(456,120);
\draw (672,128)--(716,128);
\draw (672,84)--(672,128);
\draw (672,84)--(716,84);
\draw (716,128)--(760,128);
\draw (716,84)--(760,84);
\draw (760,128)--(804,128);
\draw (760,84)--(804,84);
\draw (804,84)--(804,128);
\draw (848,131)--(848,175);
\draw (848,175)--(892,175);
\draw (848,87)--(848,131);
\draw (848,87)--(892,87);
\draw (892,131)--(892,175);
\draw (892,131)--(936,131);
\draw (892,87)--(936,87);
\draw (936,87)--(936,131);
\draw (105,203)--(105,247);
\draw (105,203)--(149,203);
\draw (105,247)--(105,291);
\draw (105,291)--(149,291);
\draw (149,203)--(193,203);
\draw (149,291)--(193,291);
\draw (193,203)--(193,247);
\draw (193,247)--(193,291);
\draw (234,249)--(234,293);
\draw (234,249)--(278,249);
\draw (234,293)--(278,293);
\draw (278,205)--(278,249);
\draw (278,205)--(322,205);
\draw (278,293)--(322,293);
\draw (322,205)--(366,205);
\draw (322,249)--(322,293);
\draw (322,249)--(366,249);
\draw (366,205)--(366,249);
\draw (409,208)--(409,252);
\draw (409,208)--(453,208);
\draw (409,252)--(453,252);
\draw (453,208)--(497,208);
\draw (453,252)--(497,252);
\draw (497,208)--(541,208);
\draw (497,252)--(541,252);
\draw (541,208)--(585,208);
\draw (541,252)--(585,252);
\draw (585,208)--(585,252);
\draw (625,213)--(625,257);
\draw (625,213)--(669,213);
\draw (625,257)--(669,257);
\draw (669,213)--(713,213);
\draw (669,257)--(713,257);
\draw (713,213)--(757,213);
\draw (713,257)--(713,301);
\draw (713,301)--(757,301);
\draw (757,213)--(757,257);
\draw (757,257)--(757,301);
\draw (800,216)--(800,260);
\draw (800,216)--(844,216);
\draw (800,260)--(844,260);
\draw (844,216)--(888,216);
\draw (844,260)--(844,304);
\draw (844,304)--(888,304);
\draw (888,216)--(932,216);
\draw (888,260)--(888,304);
\draw (888,260)--(932,260);
\draw (932,216)--(932,260);
\draw (102,331)--(102,375);
\draw (102,331)--(146,331);
\draw (102,375)--(146,375);
\draw (146,331)--(190,331);
\draw (146,375)--(146,419);
\draw (146,419)--(146,463);
\draw (146,463)--(190,463);
\draw (190,331)--(234,331);
\draw (190,375)--(190,419);
\draw (190,375)--(234,375);
\draw (190,419)--(190,463);
\draw (234,331)--(234,375);
\draw (275,380)--(275,424);
\draw (275,380)--(319,380);
\draw (275,424)--(319,424);
\draw (319,336)--(319,380);
\draw (319,336)--(363,336);
\draw (319,424)--(319,468);
\draw (319,468)--(363,468);
\draw (363,336)--(407,336);
\draw (363,380)--(363,424);
\draw (363,380)--(407,380);
\draw (363,424)--(363,468);
\draw (407,336)--(407,380);
\draw (403,427)--(403,471);
\draw (403,427)--(447,427);
\draw (403,471)--(447,471);
\draw (447,427)--(491,427);
\draw (447,471)--(491,471);
\draw (491,339)--(491,383);
\draw (491,339)--(535,339);
\draw (491,383)--(491,427);
\draw (491,471)--(535,471);
\draw (535,339)--(535,383);
\draw (535,383)--(535,427);
\draw (535,427)--(535,471);
\draw (578,341)--(578,385);
\draw (578,341)--(622,341);
\draw (578,385)--(578,429);
\draw (578,429)--(578,473);
\draw (578,473)--(622,473);
\draw (622,341)--(666,341);
\draw (622,429)--(622,473);
\draw (622,429)--(666,429);
\draw (666,341)--(666,385);
\draw (666,385)--(666,429);
\draw (710,344)--(710,388);
\draw (710,344)--(754,344);
\draw (710,388)--(754,388);
\draw (754,344)--(798,344);
\draw (754,388)--(798,388);
\draw (798,344)--(842,344);
\draw (798,388)--(842,388);
\draw (842,344)--(886,344);
\draw (842,388)--(886,388);
\draw (886,344)--(930,344);
\draw (886,388)--(930,388);
\draw (930,344)--(930,388);
\draw (751,431)--(751,475);
\draw (751,431)--(795,431);
\draw (751,475)--(795,475);
\draw (795,431)--(839,431);
\draw (795,475)--(839,475);
\draw (839,431)--(883,431);
\draw (839,475)--(883,475);
\draw (883,431)--(927,431);
\draw (883,475)--(883,519);
\draw (883,519)--(927,519);
\draw (927,431)--(927,475);
\draw (927,475)--(927,519);
\draw (141,504)--(141,548);
\draw (141,548)--(185,548);
\draw (141,592)--(141,636);
\draw (141,636)--(185,636);
\draw (185,548)--(185,592);
\draw (185,592)--(229,592);
\draw (185,636)--(229,636);
\draw (229,592)--(229,636);
\draw (97,504)--(141,504);
\draw (97,504)--(97,548);
\draw (97,548)--(97,592);
\draw (97,592)--(141,592);
\draw (228,507)--(228,551);
\draw (228,507)--(272,507);
\draw (228,551)--(272,551);
\draw (272,507)--(316,507);
\draw (272,551)--(272,595);
\draw (272,595)--(272,639);
\draw (272,639)--(316,639);
\draw (316,507)--(316,551);
\draw (316,551)--(316,595);
\draw (316,595)--(360,595);
\draw (316,639)--(360,639);
\draw (360,595)--(360,639);
\draw (400,510)--(400,554);
\draw (400,510)--(444,510);
\draw (400,554)--(444,554);
\draw (400,598)--(400,642);
\draw (400,598)--(444,598);
\draw (400,642)--(444,642);
\draw (444,510)--(488,510);
\draw (444,554)--(444,598);
\draw (444,642)--(488,642);
\draw (488,510)--(488,554);
\draw (488,554)--(488,598);
\draw (488,598)--(488,642);
\draw (530,558)--(530,602);
\draw (530,558)--(574,558);
\draw (530,602)--(574,602);
\draw (574,514)--(574,558);
\draw (574,514)--(618,514);
\draw (574,602)--(574,646);
\draw (574,646)--(618,646);
\draw (618,514)--(618,558);
\draw (618,558)--(662,558);
\draw (618,602)--(618,646);
\draw (618,602)--(662,602);
\draw (662,558)--(662,602);
\draw (749,563)--(749,607);
\draw (749,563)--(793,563);
\draw (749,607)--(793,607);
\draw (793,519)--(793,563);
\draw (793,519)--(837,519);
\draw (793,607)--(837,607);
\draw (837,519)--(837,563);
\draw (837,563)--(881,563);
\draw (837,607)--(881,607);
\draw (881,563)--(925,563);
\draw (881,607)--(925,607);
\draw (925,563)--(925,607);
\draw (746,693)--(746,737);
\draw (746,693)--(790,693);
\draw (746,737)--(790,737);
\draw (790,649)--(790,693);
\draw (790,649)--(834,649);
\draw (790,737)--(834,737);
\draw (834,649)--(878,649);
\draw (834,693)--(834,737);
\draw (834,693)--(878,693);
\draw (878,649)--(922,649);
\draw (878,693)--(922,693);
\draw (922,649)--(922,693);
\end{tikzpicture}

\caption{Polyominoes with at most 5 squares.}\label{fig:small}
\end{figure}
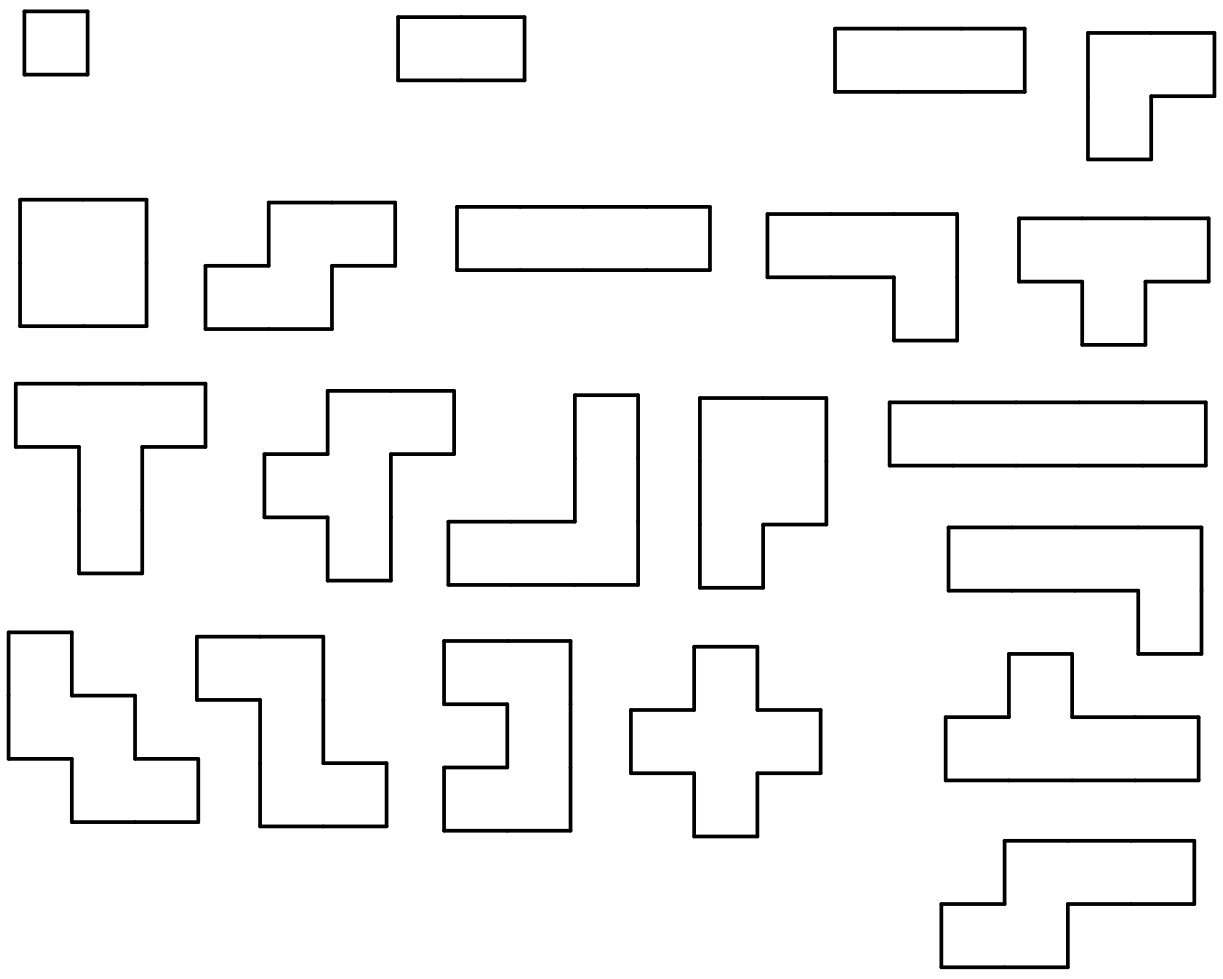

\op{1}A \textbf{polyomino} is a connected interior-disjoint union of axis-aligned unit
squares joined edge-to-edge. In other words, it is an edge-connected union
of cells in the planar square lattice. There are at least three ways to define
two polyominoes as equivalent, namely factoring out just translations (fixed
polyominoes), rotations and translations (chiral polyominoes), or reflections,
rotations and translations (free polyominoes). In the literature polyominoes
are sometimes named \textbf{animals} or one speaks of the \textbf{cell-growth problem}
[81, 104]. For the origin of polyominoes we quote Klarner [82]: ``Polyominoes
have a long history, going back to the start of the 20th century, but they were
popularized in the present era initially by Solomon Golomb [66-73]\probl{The printed bibliography does not contain the intended
eight works of Golomb; its entries [66]--[73] are by other authors. The electronic version of
2004 lists as [66]--[73]: \emph{Polyominoes}, Scribner's, 1965; \emph{Checker boards and
polyominoes}, Amer.\ Math.\ Monthly 61 (1954), 675--682; \emph{Tiling with polyominoes},
J.~Combin.\ Theory 1 (1966), 280--296; \emph{Tiling with sets of polyominoes},
J.~Combin.\ Theory 9 (1970), 60--71; \emph{Polyominoes which tile rectangles}, J.~Combin.\
Theory Ser.~A 51 (1989), 117--124; \emph{Puzzles, patterns, problems, and packings}, 2nd ed.,
Princeton Univ.\ Press, 1994; \emph{Tiling rectangles with polyominoes}, Math.\ Intelligencer
18 (1996), no.~2, 38--47; and (with L.~R.~Welch) \emph{Perfect codes in the Lee metric and the
packing of polyominoes}, SIAM J.~Appl.\ Math.\ 18 (1970), 302--317.}, then by
Martin Gardner in his \textit{Scientific American} columns.'' To give an illustration
of polyominoes Figure~\ref{fig:small} depicts the free polyominoes consisting of at most
5 unit squares.

\op{2}%

There are several generalizations of polyominoes i.e.\ polyiamonds (edge-to-edge
unions of unit equilateral triangles) [13, 64, 70, 96, 112], polyhexes
(edge-to-edge unions of unit regular hexagons) [11, 63, 64, 96], polyabolos
(edge-to-edge unions of unit right isosceles triangles) [63], polycubes (face-to-face
unions of unit cubes) [3, 97], etc.\toB{sec:hex}{polyhexes.}\textsuperscript{,}\toB{sec:iamond}{polyiamonds.}
One can also define polyominoes as
connected systems of cells on Archimedean tessellations [14]. In this thesis
we regard a $d$-dimensional polyomino as a facet-to-facet connected system of
$d$-dimensional unit hypercubes. If nothing else is mentioned the term poly\-omino
is used for free polyomino.

Before we introduce the theorems of this thesis we would like to mention
a few applications and problems for polyominoes. The term cell-growth
problem certainly suggests applications in medicine and biology. Polyomi\-noes
are useful for the \textit{Ising Model} [32] modelling neural networks, flock\-ing
birds, beating heart cells, atoms, protein folds, biological membrane,
social behavior, etc. Further applications of polyominoes are in the fields
of chemistry and physics. As problems concerning polyominoes one might
mention counting polyominoes [1,2,4,5,10,\allowbreak15-31,34-38,\allowbreak40-62,65,74,76,\allowbreak79,82-89,\allowbreak92,94,96-115,\allowbreak119,121-124,126]\probl{The numbers in this list follow the numbering of a bibliography that contains the
eight works of Golomb. For the printed bibliography, subtract 8 from every number above~73;
the exception is~79, which corresponds to [72].},
generating polyominoes [75, 77], achieve\op{3}ment games [11, 12, 13, 14, 70, 71] and extremal
animals [8, 69, 73, 85]. In
Appendix A we give tables for the exact number of some types of polyomi\-noes
for small numbers of cells.

This thesis is about polyominoes with maximum convex hull. At the end of
this introduction we would like to mention the proven theorems.

In [8] it is proven by Bezdek, Bra\ss, and Harborth that the area of the con\-vex
hull of any facet-to-facet connected system of $n$ unit squares is at most
$n+\frac12\sfl{n-1}{2}\sfl{n}{2}$. We will prove their conjecture for the $d$-dimensional case.\toB{sec:segments}{the continuous version for segments and curves.}

\blk{Theorem 1} The $d$-dimensional volume of the convex hull of any facet-to-facet
connected system of $n$ unit hypercubes is at most
\[\sum_{I\subseteq\{1,\dots,d\}}\frac1{|I|!}\prod_{i\in I}\fl{\frac{n-2+i}{d}}\,.\]

The authors of [8] also asked for the number of different polyominoes with
$n$ cells and maximum area of the convex hull. We enumerated them for the
$\mathbb R^2$.\toB{sec:cubes}{what is known about this question in higher dimensions.}

\blk{Theorem 2} The number $c_2(n)$ of polyominoes in $\mathbb R^2$ with maximum area
of the convex hull is given by
\begin{align*}
n\equiv0 \pmod 4:\ c_2(n)&=\frac{n^3-2n^2+4n}{16},\\
n\equiv1 \pmod 4:\ c_2(n)&=\frac{n^3-2n^2+13n+20}{32},\\
n\equiv2 \pmod 4:\ c_2(n)&=\frac{n^3-2n^2+4n+8}{16},\\
n\equiv3 \pmod 4:\ c_2(n)&=\frac{n^3-2n^2+5n+8}{32}.
\end{align*}

Knowing the maximum area of the convex hull, one can also ask for which
numbers $a$ there is a polyomino with $n$ cells and an area $a$ of the convex
\op{4}hull. For the 2-dimensional case the situation is described by the following
statement.

\blk{Theorem 3} There exists a 2-dimensional polyomino consisting of $n$ cells
with area $\alpha=n+\frac m2$ of the convex hull for $m\in\mathbb N_0$,
$0\le m\le\sfl{n-1}{2}\sfl n2$ excluded $m=1$ if $n+1$ is a prime number.

\chapter{Proof of Theorem 1}
\op{5}We will first prove the theorem for $d=2,3$ before we will prove it in any
dimension.

\blk{Definition 2.1}\toB{sec:cubes}{a closed form of $f_2$, $f_3$ and $f_d$.}
\begin{multline*}
f_2(l_1,l_2,v_1,v_2)=1+(l_1-1)+(l_2-1)+\tfrac{(l_1-1)(l_2-1)}{2}+\\
v_1+v_2+\tfrac{v_1(l_2-1)}{2}+\tfrac{v_2(l_1-1)}{2}+\tfrac{v_1v_2}{2}\,.
\end{multline*}

The standard coordinate axes of $\mathbb R^d$ are numbered $1,\dots,d$. Every $d$-dimensional
polyomino has the smallest surrounding box with side length $l_1,\dots,l_d$, where
$l_i$ is the length in direction $i$. If we build up a polyomino cell by cell then
after adding a cell one of the $l_i$ will increase by 1 or none of the $l_i$ will in\-crease.
In the second case we increase $v_i$ by one, where the new hypercube
has a facet-neighbor in direction of axis $i$. If $N$ is the set of axis-directions of
facet-neighbors of the new hypercube, then $v_i$ will increase by one for only
one $i\in N$. Since at this position there is the possibility to choose, we must
face the fact that there might be different tuples $(l_1,\dots,l_d,v_1,\dots,v_d)$ for one
polyomino. We define $v_1=\ldots=v_d=0$ for the polyomino consisting of a
single hypercube. This definition of $l_i$ and $v_i$ leads to the following equation\op{6}%
\begin{equation*}
n=1+\sum_{i=1}^d(l_i-1)+\sum_{i=1}^dv_i\,.\tag{$\dagger$}
\end{equation*}

\blk{Lemma 2.2} The area of the convex hull of a 2-dimensional polyomino is
at most $f_2(l_1,l_2,v_1,v_2)$.
\prf We prove the statement by induction on $n$, using equation ($\dagger$). For
$n=1$ only $l_1=l_2=1$, $v_1=v_2=0$ is possible. With $f_2(1,1,0,0)=1$ the
induction base is done. As induction hypothesis we assume that Lemma 2.2
is proven for all possible tuples $(l_1,l_2,v_1,v_2)$ with
$1+\sum_{i=1}^2(l_i-1)+\sum_{i=1}^2v_i=n-1$.\\
Due to symmetry we consider only the growth of $l_1$ or $v_1$, and the area $a$ of
the convex hull by adding the $n$-th square.

(i) $l_1$ is increased by 1:

\noindent\begin{minipage}[c]{0.34\textwidth}\centering
\begin{tikzpicture}[x=0.0105cm,y=-0.0105cm,line width=0.5pt]
\draw[line width=0.8pt] (400,813) rectangle (445,858) (445,813) rectangle (490,858);
\draw (445,836)--(468,813) (445,858)--(490,813) (468,858)--(490,836);
\draw (353,725)--(445,813) (445,858)--(448,992);
\draw[line width=1pt] (353,725)--(490,813) (490,858)--(448,992);
\draw (511,722)--(525,722)--(525,992)--(511,992);
\node[right] at (528,858) {$\le l_2$};
\end{tikzpicture}


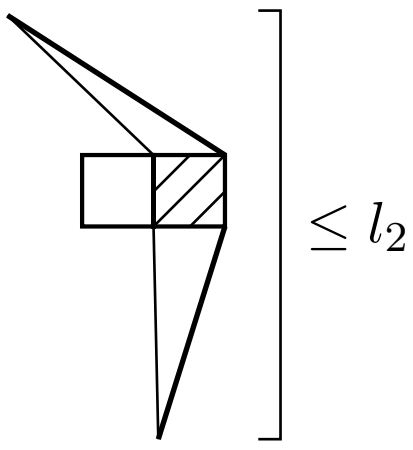
\captionof{figure}{Increasing $l_1$.}\label{fig:l1}
\end{minipage}\hfill
\begin{minipage}[c]{0.62\textwidth}\setlength{\parskip}{4pt}
We depict (see Figure~\ref{fig:l1}) the new square by
3 diagonal lines. Since $l_1$ is increased the new
square must have a left or a right neighbor.
Without loss of generality it has a left neigh\-bor.
The new square contributes at most 2
(thick) lines to the convex hull of the poly\-omino.
As we draw lines from the neighbor
square to the endpoints of the new lines we
see that the growth is at most $1+\frac{l_2-1}2$, a
growth of 1 for the new square and the rest
for the triangles. Since $f_2(l_1+1,l_2,v_1,v_2)-f_2(l_1,l_2,v_1,v_2)=1+\frac{l_2-1}2+\frac{v_2}2$ the induction
step follows.
\end{minipage}

\op{7}(ii) $v_1$ is increased by one:

\noindent\begin{minipage}[c]{0.40\textwidth}\centering
\begin{tikzpicture}[x=0.0055cm,y=-0.0055cm,line width=0.5pt]
\draw[line width=0.8pt] (188,225) rectangle (274,317) (274,225) rectangle (360,317);
\draw (274,268)--(317,225) (274,317)--(360,225) (317,317)--(360,271);
\draw (274,274)--(317,317) (317,225)--(360,271);
\draw (105,45)--(274,225) (360,317)--(542,499);
\draw[line width=1pt] (105,45)--(360,225)--(542,499);
\draw[line width=0.8pt] (278,502) rectangle (365,595) (455,499) rectangle (542,592);
\node at (410,548) {$\cdots$};
\draw (556,38)--(582,38)--(592,590)--(566,590);
\node[right] at (594,310) {$\le l_2$};
\end{tikzpicture}


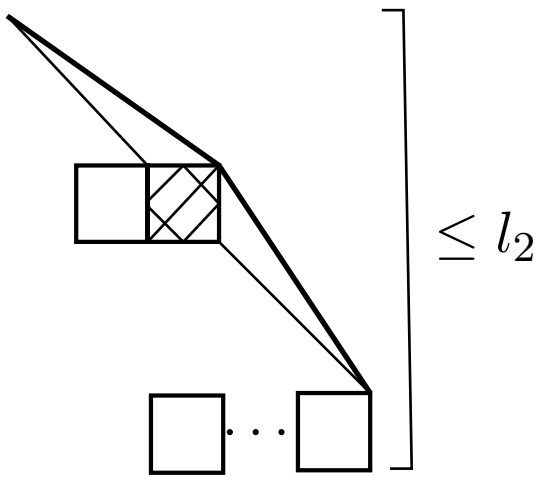
\captionof{figure}{Increasing $v_1$.}\label{fig:v1}
\end{minipage}\hfill
\begin{minipage}[c]{0.56\textwidth}\setlength{\parskip}{4pt}
Again we depict (Figure~\ref{fig:v1}) the new square
by 3 diagonal lines. Without loss of gen\-erality
the new square has a left neighbor,
and contributes at most 2 (thick) lines to
the convex hull of the polyomino. As $l_1$ is
not increased there must be a square in the
same column as the new square. Similar to
(i) we draw lines from the neighbor square
to the endpoints of the new lines and see
that the growth of the area of the convex
hull is less than $\frac{l_2-1}2$.\footnotemark{} With $f_2(l_1,l_2,v_1+1,v_2)-f_2(l_1,l_2,v_1,v_2)=1+\frac{l_2-1}2+\frac{v_2}2$ the
induction step follows.
\end{minipage}\footnotetext{\textit{Note:} ``less than'' should read ``at most'': completing the L-tromino to the $2\times2$ square attains $\frac{l_2-1}2$. The induction step is unaffected, see Section~\ref{sec:growth}.}
\done

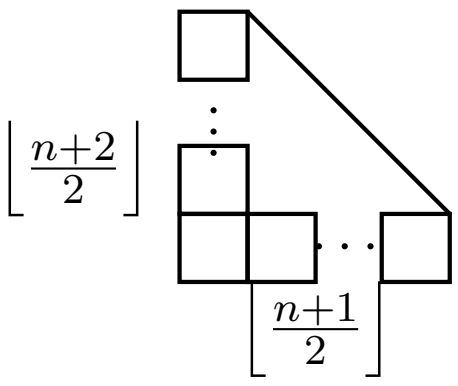
\begin{figure}[htbp]\centering
\begin{tikzpicture}[x=0.0125cm,y=-0.0125cm,line width=0.8pt]
\foreach \x/\y in {540/1097,540/1168,540/1204,576/1204,647/1204} \draw (\x,\y) rectangle ++(36,36);
\node at (558,1152) {$\vdots$}; \node at (630,1222) {$\cdots$};
\draw (576,1097)--(683,1204);
\node[left] at (536,1180) {$\left\lfloor\frac{n+2}{2}\right\rfloor$};
\node at (612,1265) {$\left\lfloor\frac{n+1}{2}\right\rfloor$};
\end{tikzpicture}

\caption{2-dimensional polyomino with maximum convex hull.}\label{fig:max2}
\end{figure}

\blk{Lemma 2.3} The area of the convex hull of a polyomino with $n$ unit squares
is at most $n+\frac12\sfl{n-1}2\sfl n2$.
\prf\\ For given $n$ we determine the maximum of $f_2(l_1,l_2,v_1,v_2)$. We may as\-sume
$v_1=0$ because $f_2(l_1+1,l_2,v_1-1,v_2)-f_2(l_1,l_2,v_1,v_2)=0$. We may
also assume $v_2=0$ and $l_1\le l_2$ due to the symmetry of $f_2(l_1,l_2,v_1,v_2)$.
The maximum of $f_2(l_1,l_2,0,0)$ cannot be attained for $l_2-l_1>1$ because
$f_2(l_1+1,l_2-1,0,0)-f_2(l_1,l_2,0,0)=\frac{l_2-l_1-1}2>0$. Thus we conclude $l_2-l_1\le1$
and by using equation ($\dagger$) we obtain $l_1=\sfl{n+1}2$, $l_2=\sfl{n+2}2$. Inserting in
Lemma 2.2 yields $f_2(l_1,l_2,v_1,v_2)\le n+\frac12\sfl{n-1}2\sfl n2$. This maximum is at\-tained
for example as in Figure~\ref{fig:max2}.

\done

\pagebreak[4]
\blk{Definition 2.4}\op{8}%
\begin{align*}
&f_3(l_1,l_2,l_3,v_1,v_2,v_3)=1+(l_1-1)+(l_2-1)+(l_3-1)+\\
&\tfrac{(l_1-1)(l_2-1)}{2}+\tfrac{(l_1-1)(l_3-1)}{2}+\tfrac{(l_2-1)(l_3-1)}{2}+\tfrac{(l_1-1)(l_2-1)(l_3-1)}{6}+\\
&\tfrac{v_1(l_2-1)}{2}+\tfrac{v_1(l_3-1)}{2}+\tfrac{v_2(l_1-1)}{2}+\tfrac{v_2(l_3-1)}{2}+\tfrac{v_3(l_1-1)}{2}+\tfrac{v_3(l_2-1)}{2}+\\
&\tfrac{v_1(l_2-1)(l_3-1)}{6}+\tfrac{v_2(l_1-1)(l_3-1)}{6}+\tfrac{v_3(l_1-1)(l_2-1)}{6}+\tfrac{v_1v_2(l_3-1)}{6}+\\
&\tfrac{v_1v_3(l_2-1)}{6}+\tfrac{v_2v_3(l_1-1)}{6}+v_1+v_2+v_3+\tfrac{v_1v_2}{2}+\tfrac{v_1v_3}{2}+\tfrac{v_2v_3}{2}+\\
&\tfrac{v_1v_2v_3}{6}\,.
\end{align*}

\blk{Lemma 2.5} The volume of the convex hull of a 3-dimensional polyomino
is at most $f_3(l_1,l_2,l_3,v_1,v_2,v_3)$.\toB{sec:cubes}{a detailed proof of this estimate.}
\prf We prove the statement by induction on $n$, using equation ($\dagger$).
For $n=1$ only $l_1=l_2=l_3=1$, $v_1=v_2=v_3=0$ is possible. With
$f_3(1,1,1,0,0,0)=1$ the induction base is done. As induction hypothesis we
assume that Lemma 2.5 is proven for all possible tuples $(l_1,l_2,l_3,v_1,v_2,v_3)$
with $1+\sum_{i=1}^3(l_i-1)+\sum_{i=1}^3v_i=n-1$.\\
Due to symmetry we consider only the growth of $l_1$ or $v_1$, and the volume $a$
of the convex hull by adding the $n$-th cube.

(i) $l_1$ is increased by 1:

\begin{figure}[htbp]\centering
\begin{tikzpicture}[x=0.0118cm,y=-0.0118cm,line width=0.4pt,dots/.style={line width=0.8pt,line cap=round,dash pattern=on 0pt off 3pt}]
\draw[line width=0.8pt] (155,193) rectangle (218,256) (155,193)--(187,162)--(250,162)--(218,193) (250,162)--(250,225)--(218,256) (187,36) rectangle (250,162) (250,162) rectangle (375,225);
\draw[line width=0.8pt] (155,225)--(187,193) (155,256)--(218,193) (187,256)--(218,225);
\draw (155,193)--(187,36) (218,193)--(250,36) (218,193)--(375,162) (218,256)--(375,225);
\draw[dots] (250,36) .. controls (320,36) and (375,92) .. (375,162) (222,168)--(335,74);
\node at (325,122) {$A$}; \node at (135,120) {$l_2\uparrow$}; \node at (288,285) {$l_3\rightarrow$};
\draw[line width=0.8pt] (593,131) rectangle (656,194) (593,131)--(624,100) (656,131)--(687,100) (656,194)--(687,163);
\draw[line width=0.8pt] (624,37) rectangle (687,100) (499,100) rectangle (750,163) (624,163) rectangle (687,287);
\draw[line width=0.8pt] (593,163)--(624,131) (593,194)--(656,131) (624,194)--(656,163);
\draw (593,131)--(624,37) (656,131)--(687,37) (593,131)--(499,100) (593,194)--(499,163) (656,131)--(750,100) (656,194)--(750,163) (593,194)--(624,287) (656,194)--(687,287);
\draw[dots] (499,100) .. controls (505,45) and (560,37) .. (624,37) (687,37) .. controls (725,37) and (750,62) .. (750,100) (499,163) .. controls (505,245) and (560,287) .. (624,287) (750,163) .. controls (750,240) and (725,287) .. (687,287);
\draw[line width=0.8pt] (875,195) rectangle (938,257) (875,195)--(907,163)--(970,163)--(938,195) (970,163)--(970,226)--(938,257);
\draw[line width=0.8pt] (907,100) rectangle (970,163) (1032,100) rectangle (1095,163);
\draw[line width=0.8pt] (875,226)--(907,195) (875,257)--(938,195) (906,257)--(938,226);
\draw (875,195)--(907,100) (938,195)--(970,100) (938,195)--(1095,100) (938,257)--(1095,163);
\draw[dots] (970,100)--(1032,100) (1095,170) .. controls (1090,220) and (1040,225) .. (990,226);
\node at (850,120) {$l_2\uparrow$}; \node at (1010,285) {$l_3\rightarrow$};
\end{tikzpicture}

\caption{Increasing $l_1$ in the 3-dimensional case.}\label{fig:3d}
\end{figure}
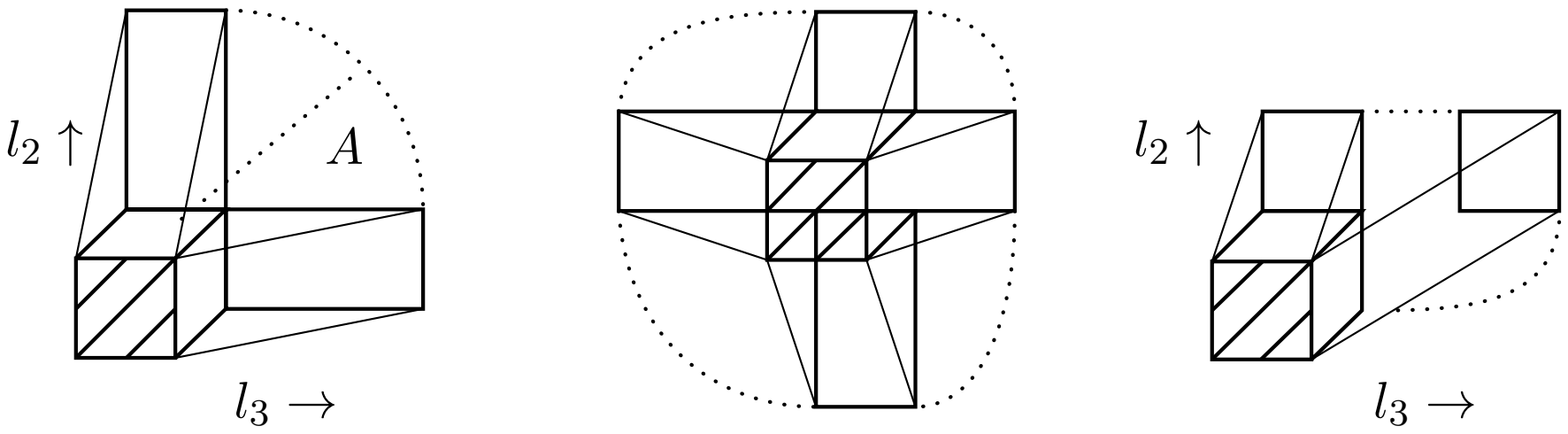

As in the proof of Lemma 2.2 we draw the lines of the convex hull of the $n$-th
cube and its neighbor cube $N$, depicted in Figure~\ref{fig:3d}. To be more precisely
each line of the new convex hull has a corner point $X$ of the upper face of
the $n$-th cube as an endpoint. We will denote the second endpoint of this
line by $Y$. In direction of axis 1 there is a corner point $\ov X$ of the bottom face
of the $n$-th cube. Because $\ov X$ is also a corner point of $N$ the line $\ov XY$ must
be part of the old convex hull if $Y$ is part of the old convex hull. In this case
\op{9}we draw the line $\ov XY$. We draw all such lines $XY$ and $X\ov X$. If $Y$ is part of
the old convex hull we also draw the line $\ov XY$. In the other case $Y$ is also
a corner point of the upper face of the new cube and we draw the line $\ov{XY}$
where $\ov Y$ is similar defined as $\ov X$.

Doing this we have constructed a geometrical body which contains the in\-crease
of the convex hull and which is subdivided into nice geometrical objects
$O_i$ with volume $\frac{base\times height}{k}$, $k\in\{1,2,3\}$ each. The cases $k=1$, $k=2$, or
$k=3$ correspond to a box, a prism, or a tetrahedron.

We project the convex hull of the whole polyomino into the plane spanned
by the vector of axis direction 2 and the vector of axis direction 3 and receive
an area $A$. From Lemma 2.2 we know that $A\le f_2(l_2,l_3,v_2,v_3)$ because $A$
is the convex hull of a 2-dimensional polyomino with parameters $\ov{l_2},\ov{l_3},\ov{v_2},\ov{v_3}$
where we can assume $\ov{l_2}\le l_2$, $\ov{l_3}\le l_3$, $\ov{v_2}\le v_2$, and $\ov{v_3}\le v_3$. If we apply the
same projection to an $O_i$ we get an area $A_i$. Due to the construction the
$A_i$ are non overlapping and we get $\sum A_i\le A$. We use Cavalieri's theorem
to determine the volume of $O_i$ to be $\frac{A_i\times1}{k_i}$, $k_i\in\{1,2,3\}$. More precisely, we
choose lines of the form $\ov XX$ as height and lift the old base up until it is
orthogonal to axis direction 1. Thus we may assign a factor $\frac1k$ to each piece
of the area $A$ to bound the growth of the volume of the convex hull.

Now we consider the upper face (depicted by 3 diagonal lines) of the new
cube. It consists of one area, 4 edges, and 4 corner points. This face is
parallel to the area $A$, so it contributes a volume of 1 to the convex hull.
(This is exactly the $n$-th cube.) Now consider the two edges orthogonal to
axis-direction 2. By a look at the middle picture of Figure~\ref{fig:3d} we notice that
we have a maximal contribution of $\frac{1\times1\times(l_2-1)}{2}$ to the volume of the convex hull
for these two edges. Analog in direction 3 we have a maximal contribution of
$\frac{1\times1\times(l_3-1)}{2}$. Now there are only the 4 corner points and the dotted part of the
area $A$ left. So we have a maximal contribution of $\frac{f_2(l_2,l_3,v_2,v_3)-(l_2-1)-(l_3-1)-1}{3}$
to the volume of the convex hull. Summing up all contributions including
the $n$-th cube we get $1+\frac{l_2-1}2+\frac{l_3-1}2+\frac{(l_2-1)(l_3-1)}6+\frac{v_2(l_3-1)}6+\frac{v_3(l_2-1)}6+\frac{v_2}3+\frac{v_3}3+\frac{v_2v_3}6$.
Now consider $f_3(l_1+1,l_2,l_3,v_1,v_2,v_3)-f_3(l_1,l_2,l_3,v_1,v_2,v_3)=
1+\frac{l_2-1}2+\frac{l_3-1}2+\frac{(l_2-1)(l_3-1)}6+\frac{v_2(l_3-1)}6+\frac{v_3(l_2-1)}6+\frac{v_2}2+\frac{v_3}2+\frac{v_2v_3}6$. Since this
difference is not less than the maximal contribution of the new cube we get
the induction step.

One should spend a little thought on the non-deterministic definition of the
\op{10}$v_i$. We need the $v_i$ for estimating the area $A$. If a cube, with neighbors in 2
or 3 directions is added then there is a choice of that $v_i$ being increased by
one. If the 2 directions are directions 2 and 3, then the estimation for $A$ is
valid as we have seen in the proof of Lemma 2.2. If there is a neighbor in
direction 1 then the projected area $A$ is not increased. Thus we have seen
that the estimations is valid for any choice of the $v_i$.

(ii) $v_1$ is increased by one:\\
Similar to case (i) we choose the same decomposition of the increase of the
convex hull and assign a factor $\frac1k$ to each piece of the area $A$. The factor
$\frac11$ can be assigned only to a piece of area at most 1. It does not harm our
estimations if the real factor is $\frac12$ or $\frac13$ since $\frac11>\frac12>\frac13$. Now we consider
the volume of the possible prisms. For a prism we need a complete face
of the new cube. So we can use at most $l_2+l_3-1$ of $A$ for the prisms.
As we already have assigned the factor $\frac11$ to a piece of area 1 there is only
$l_2-1+l_3-1$ left. Thus we get the same estimation as in (i). Since a part
of the new cube is already part of the old convex hull the volume of the
convex hull of a polyomino with parameters $l_1,l_2,l_3,v_1,v_2,v_3$ is strictly less
than $f_3(l_1,l_2,l_3,v_1,v_2,v_3)$.
\done

\blk{Lemma 2.6} The volume of the convex hull of a polyomino consisting of $n$
unit cubes is at most
\begin{multline*}
1+\fl{\frac{n-1}3}+\fl{\frac n3}+\fl{\frac{n+1}3}+\frac{\sfl{n-1}3\sfl n3}{2}+\\
\frac{\sfl{n-1}3\sfl{n+1}3}{2}+\frac{\sfl n3\sfl{n+1}3}{2}+\frac{\sfl{n-1}3\sfl n3\sfl{n+1}3}{6}.
\end{multline*}
\prf\\ For given $n$ we determine the maximum of $f_3(l_1,l_2,l_3,v_1,v_2,v_3)$. We may as\-sume
$v_1=0$ because $f_3(l_1+1,l_2,l_3,v_1-1,v_2,v_3)-f_3(l_1,l_2,l_3,v_1,v_2,v_3)=0$.
Due to the symmetry of $f_3(l_1,l_2,l_3,v_1,v_2,v_3)$ we may also assume $v_2=v_3=0$
and $l_1\le l_2\le l_3$. The maximum of $f_3(l_1,l_2,l_3,0,0,0)$ cannot be attained
for $l_3-l_1>1$ because $f_3(l_1+1,l_2,l_3-1,0,0,0)-f_3(l_1,l_2,l_3,0,0,0)=
\frac{(l_3-l_1-1)(l_2+2)}6>0$. Thus we conclude $l_3-l_1\le1$ and by using equation
($\dagger$) we receive $l_i=\sfl{n+1+i}3$. By inserting this term in Lemma 2.5 we get
\op{11}the desired estimation. An example of an extremal configuration consist of
3 pairwise orthogonal linear arms of $\sfl{n-2+i}3$ cubes ($i=1\ldots3$) joined at a
central cube.
\done

In the $d$-dimensional case we use the same structure of the lemmas in the 2-
and 3-dimensional case. At first we generalize Definition 2.1 and Definition
2.4.

\blk{Definition 2.7}
\[f_d(l_1,\dots,l_d,v_1,\dots,v_d)=\sum_{I\subseteq\{1,\dots,d\}}\frac1{|I|!\,2^{d-|I|}}\sum_{b=0}^{2^d-1}\prod_{i\in I}q_{b,i}\]
with $d\ge1$ and $b=\sum\limits_{j=1}^db_j2^{j-1}$, $b_j\in\{0,1\}$,
$q_{b,i}=\left\{\begin{array}{c@{\ \ }l}l_i-1&\mathrm{for}\ \ b_i=0\,,\\ v_i&\mathrm{for}\ \ b_i=1\,.\end{array}\right.$

\blk{Lemma 2.8} The $d$-dimensional volume of the convex hull of a polyomino
consisting of $n$ unit hypercubes is at most $f_d(l_1,\dots,l_d,v_1,\dots,v_d)$.\toB{sec:cubes}{a detailed proof of this estimate.}
\prf We prove the statement by double induction on $d$ and $n$, using equa\-tion
($\dagger$). The cases $d=2,3$ are already treated, so we may assume that
the lemma is proven for the $\ov d$-dimensional volume with $\ov d<d$. For $n=1$
only $l_i=1$, $v_i=0$ $i\in\{1,\dots,d\}$ is possible. With $f_d(1,\dots,1,0,\dots,0)=1$
the induction base for $n$ is done. As induction hypothesis we assume
that the lemma is proven for all possible tuples $(l_1,\dots,l_d,v_1,\dots,v_d)$ with
$1+\sum_{i=1}^d(l_i-1)+\sum_{i=1}^dv_i=n-1$.\\
Due to symmetry we consider only the growth of $l_1$ or $v_1$, and the volume $a$
of the convex hull by adding the $n$-th hypercube.

\op{12}(i) $l_1$ is increased by one:\\
We use the same construction as in the proof of Lemma 2.5 to obtain a
geometric objects $O_i$ as estimation for the increase of the convex hull. The
projection of the convex hull of the polyomino into the hyperplane orthogonal
to axis direction 1 yields a volume $A$ which is the convex hull of a $(d-1)$-dimensional
polyomino with parameters $\ov{l_2},\dots,\ov{l_d},\ov{v_2},\dots,\ov{v_d}$ where we can
assume $\ov{l_2}\le l_2,\dots,\ov{l_d}\le l_d$ and $\ov{v_2}\le v_2,\dots,\ov{v_d}\le v_d$. From the induction
hypothesis we know that $A\le f_{d-1}(l_2,\dots,l_d,v_2,\dots,v_d)$. As in the proof of
Lemma 2.5 we also project the $O_i$ yielding volumes $A_i$ and apply Cavalieri's
theorem to determine the volume of $O_i$ to be $\frac{A_i\times1}{k_i}$, $k_i\in\{1,\dots,d\}$. Because
the $A_i$ are non overlapping we may split $A$ into different parts multiplied
by $1,\frac12,\frac13,\dots,\frac1d$, respectively, to get the maximum growth of the volume by
adding the $n$-th cube. We choose the parts in a way that the parts with the
higher factors are as big as theoretical possible.

For every $0\le r\le d-1$ we can consider the sets $\{i_1,i_2,\dots,i_r\}$ with $1\ne i_a\ne i_b$
for $a\ne b$. Let $Y$ be such a set. Define $\ov Y=\{j_1,\dots,j_{d-r-1}\}$ by $Y\cap\ov Y=\{\}$
and $Y\cup\ov Y=\{2,\dots,d\}$. So the vector space spanned by the axis directions
of $Y$ and the vector space spanned by the axis directions of $\ov Y$ are orthogonal.
In the proof of Lemma 2.5 we started our consideration with the upper face of
the new cube. This would correspond to $Y=\{2,3\}$ since this face is parallel
to the vector space spanned by axis direction 2 and axis direction 3. The
two edges parallel to the axis direction 3 would be described by $Y=\{3\}$ and
$\ov Y=\{2\}$. If we project the convex hull in the vector space spanned by $\ov Y$ the
resulting volume is at most $f_{d-r-1}(l_{j_1},\dots,l_{j_{d-r-1}},v_{j_1},\dots,v_{j_{d-r-1}})$ since it is
the convex hull of a $(d-r-1)$-dimensional polyomino. For our last example
this would be $f_1(l_2,v_2)=1+(l_2-1)+v_2$. Since $\ov Y$ has cardinality $d-r-1$
the set $Y$ yields a contribution of $\frac1{d-r}f_{d-r-1}(l_{j_1},\dots,l_{j_{d-r-1}},v_{j_1},\dots,v_{j_{d-r-1}})$ to
the volume of the convex hull. In terms of Definition 2.7 this is
\[\frac1{d-r}\sum_{I\subseteq\{j_1,\dots,j_{d-r-1}\}}\frac1{|I|!\,2^{d-r-1-|I|}}\sum_{b=0}^{2^{d-r-1}-1}\prod_{i\in I}q_{b,i}\,.\]
Our aim was to assign the maximum possible factor to each part of $A$. For
that reason we count for $Y$ a maximum contribution of
\[\frac1{d-r}\,\frac1{|d-r-1|!}\sum_{b=0}^{2^{d-r-1}-1}\prod_{i\in\ov Y}q_{b,i}\]
\op{13}to the volume of the convex hull.

If we do so for all possible sets $Y$ we have assigned a factor between 1 and $\frac1d$ to
every summand of $f_{d-1}(l_2,\dots,l_d,v_2,\dots,v_d)$. To get the induction step now
we have to remark that the above described sum with its factors is exactly
the difference between $f_d(l_1+1,\dots,l_d,v_1,\dots,v_d)$ and $f_d(l_1,\dots,l_d,v_1,\dots,v_d)$.

(ii) $v_1$ is increased by one:\\
Due to the symmetry of $l_i$ and $v_i$ in Definition 2.7 this is analog to (i). Addi\-tionally
we remark that the maximum cannot be achieved in this case since
there is already a cube on this level. So we double count a part of the con\-tribution
of the new cube to the volume of the convex hull in our estimations.
\done

\blk{Theorem 1} The $d$-dimensional volume of the convex hull of any facet-to-facet
connected system of $n$ unit hypercubes is at most
\[\sum_{I\subseteq\{1,\dots,d\}}\frac1{|I|!}\prod_{i\in I}\fl{\frac{n-2+i}{d}}\,.\]
\prf\\ For given $n$ we determine the maximum of $f_d(l_1,\dots,l_d,v_1,\dots,v_d)$. Because
of $f_d(l_1+1,l_2,\dots,l_d,v_1-1,v_2,\dots,v_d)-f_d(l_1,l_2,\dots,l_d,v_1,v_2,\dots,v_d)=0$
we may assume $v_1=0$. The symmetry of $f_d(l_1,\dots,l_d,v_1,\dots,v_d)$ allows
us to assume $v_2=\ldots=v_d=0$ and $l_1\le l_2\le\ldots\le l_d$. The maxi\-mum
of $f_d(l_1,\dots,l_d,0,\dots,0)$ cannot be attained for $l_d-l_1>1$ because of
$f_d(l_1+1,l_2,\dots,l_{d-1},l_d-1,0,0,\dots,0)-f_d(l_1,l_2,\dots,l_d,0,0,\dots,0)>0$. We
obtain this inequality by the following consideration. If a summand of $f_d(\ldots)$
contains the term $l_1$ and does not contain $l_d$ then there will be a correspond\-ing
summand with $l_1$ replaced by $l_d$, so those terms equalize each other in the
above difference. Clearly the summands containing none of the terms $l_1$ or
$l_d$ equalize each other in the difference. So there are left only the summands
with both terms $l_1$ and $l_d$. Since $(l_1+1-1)(l_d-1-1)-(l_1-1)(l_d-1)=l_d-l_1-1>0$
the above inequality is fulfilled. Thus we conclude $l_d-l_1\le1$
and by using equation ($\dagger$) we get $l_i=\sfl{n-2+i+d}{d}$. Inserting this in Lemma
2.8 yields the desired estimation. An example of an extremal configuration
consists of d pairwise orthogonal linear arms of $\sfl{n-2+i}d$ cubes ($i=1\ldots d$)
joined to a central cube.\toB{sec:cubes}{the number of extremal configurations for $d\ge3$.}

\chapter{Proof of Theorem 2}
\op{15}Since we want to count all 2-dimensional polyominoes with maximum area
of the convex hull we describe a bigger class of extremal polyominoes.

\blk{Lemma 3.1} Every 2-dimensional polyomino with parameters $l_1,l_2,v_1,v_2$
and with the maximum area of the convex hull consists of a linear strip with
at most one orthogonal linear strip on each side. This polyomino fulfills
$v_1=v_2=0$ and the area of the convex hull is given by $f_2(l_1,l_2,0,0)$.

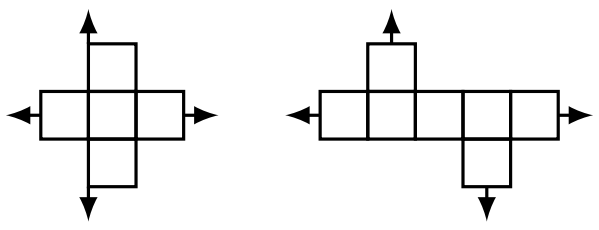
\begin{figure}[htbp]\centering\begin{tikzpicture}[x=0.0105cm,y=-0.0105cm,line width=0.6pt]
\draw (469,977) rectangle ++(30,30);
\draw (439,1007) rectangle ++(30,30);
\draw (469,1007) rectangle ++(30,30);
\draw (499,1007) rectangle ++(30,30);
\draw (469,1037) rectangle ++(30,30);
\draw[->,>=latex] (469,977)--(469,955); \draw[->,>=latex] (469,1067)--(469,1089); \draw[->,>=latex] (439,1022)--(417,1022); \draw[->,>=latex] (529,1022)--(551,1022);
\draw (645,977) rectangle ++(30,30);
\draw (615,1007) rectangle ++(30,30);
\draw (645,1007) rectangle ++(30,30);
\draw (675,1007) rectangle ++(30,30);
\draw (705,1007) rectangle ++(30,30);
\draw (735,1007) rectangle ++(30,30);
\draw (705,1037) rectangle ++(30,30);
\draw[->,>=latex] (660,977)--(660,955); \draw[->,>=latex] (720,1067)--(720,1089); \draw[->,>=latex] (615,1022)--(593,1022); \draw[->,>=latex] (765,1022)--(787,1022);
\end{tikzpicture}

\caption{The 2 shapes of polyominoes with maximum convex hull.}\label{fig:shapes}
\end{figure}

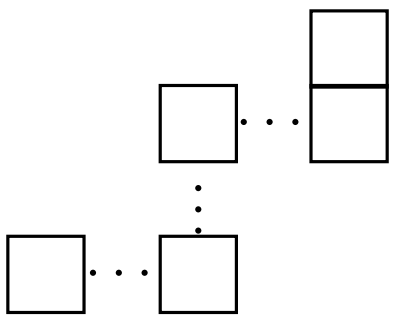
\begin{figure}[htbp]\centering\begin{tikzpicture}[x=0.0105cm,y=-0.0105cm,line width=0.6pt]
\draw (812,373) rectangle ++(48,48);
\draw (812,420) rectangle ++(48,48);
\draw (717,420) rectangle ++(48,48);
\draw (621,515) rectangle ++(48,48);
\draw (717,515) rectangle ++(48,48);
\node at (789,444) {$\cdots$}; \node at (694,539) {$\cdots$}; \node at (741,488) {$\vdots$};
\end{tikzpicture}

\caption{Forbidden sub-polyomino.}\label{fig:forb}
\end{figure}

\prf\\ From the proof of Lemma 2.2 (ii) we conclude that $v_1=v_2=0$ for a polyomino
with maximum area of the convex hull.\toB{sec:growth}{why this remains true with ``at most'' in Lemma 2.2 (ii).}
We can also conclude that
every polyomino which is a part of a bigger polyomino with maximum area
of the convex hull must also have the maximum possible area of the convex
hull. We determine the area of the convex hull of a polyomino in the
\op{16}shape of those in Figure~\ref{fig:forb} to be less than $f_2(l_1,l_2,0,0)$ thus it cannot be
contained in a polyomino with maximum area of the convex hull. The conditions
$v_1=v_2=0$ and the forbidden sub-polyominoes of Figure~\ref{fig:forb} restrict
the class of polyominoes to those described in Lemma 3.1. Additionally their
area of the convex hull is $f_2(l_1,l_2,0,0)$.
\done

Now we start to count all polyominoes described by Lemma 3.1 for fixed $l_1,l_2$.
We denote the linear strip by $R$ and the possible two orthogonal linear strips
by $T_1$ and $T_2$. Since the smallest surrounding rectangle of such a polyomino
consists of $l_2$ rows and $l_1$ columns we can label the rows from 1 to $l_2$ and
label the columns from 1 to $l_1$. Let $r$ denote the row number of $R$ if it is
horizontal or the column number if $R$ is vertical. Similar $t_1$ and $t_2$ denote
the column number or row number of $T_1$ and $T_2$.

There are two trivial cases for $l_1=1$ or $l_2=1$. In all other cases we can
assume that $T_1$ exists. We distinguish the following two cases.\\
shape 1: $T_2$ does not exist or $t_1=t_2$.\\
shape 2: $t_1\ne t_2$.\\
Thus a polyomino of shape 1 is described by a pair $(r,t_1)$ and a polyomino
of shape 2 by a triple $(r,t_1,t_2)$. Since we consider with free polyominoes
only we have to factor out rotations and reflections. For $l_1\ne l_2$ it suffices to
consider only the vertical and the horizontal symmetry axis of the smallest
surrounding rectangle of the polyomino. If $l_1=l_2$ we have to consider a
vertical, a horizontal, and a diagonal symmetry axis. Now we distinguish
whether $l_1=l_2$ or not and the two cases for the shapes.

\op{17}(i) $l_1=l_2$, shape 1.\\
Due to possible reflection at the horizontal and vertical symmetry axis we
can assume $1\le r\le\cl{l_1}{2}$, $1\le t_1\le\cl{l_1}{2}$. Due to the diagonal symmetry axis
we can assume $t_1\le r$. As there are no more symmetries we obtain for the
number of extremal polyominoes
\[c_{2,1}(l_1,l_1)=\sum_{r=1}^{\cl{l_1}2}\sum_{t_1=1}^r1=\sum_{r=1}^{\cl{l_1}2}r=\frac{\cl{l_1}2\cl{l_1+2}2}{2}\,.\]

(ii) $l_1\ne l_2$, shape 1.\\
Due to the reflections at the horizontal and vertical symmetry axis we can
assume $1\le r\le\cl{l_1}2$, $1\le t_1\le\cl{l_2}2$. Thus we get
\[c_{2,2}(l_1,l_2)=\cl{l_1}2\cl{l_2}2\,.\]

(iii) $l_1=l_2$, shape 2.\\
Due to the diagonal symmetry axis we can assume that $R$ is a vertical strip.
The existence of $T_2$ and the vertical symmetry axis let us assume $2\le r\le\cl{l_1}2$.
Now we consider the two cases $2\le r\le\sfl{l_1}2$ and $\sfl{l_1}2<r\le\cl{l_1}2$.

(a) $2\le r\le\sfl{l_1}2$.\\
In this case we must only consider the horizontal symmetry axis. Which
yields $1\le t_1\le\cl{l_1}2$. For $1\le t_1\le\sfl{l_1}2$ there are no more symmetry axes
to consider and we get $\sfl{l_1-2}2\sfl{l_1}2(l_1-1)$ possibilities. If $\sfl{l_1}2<t_1\le\cl{l_1}2$
the horizontal symmetry axis of the smallest surrounding rectangle forces
$t_2<\cl{l_1}2$. This results in $\sfl{l_1-2}2\sfl{l_1}2$ possibilities. Thus we get
\[c_{2,3,1}(l_1,l_1)=\fl{\frac{l_1-2}2}\frac{l_1(l_1-1)}2\,.\]

\op{18}(b) $\sfl{l_1}2<r\le\cl{l_1}2$.\\
Considering the vertical symmetry axis may us assume that $t_1$ lies nearer at
the border: $\min(t_1,l_1+1-t_1)\le\min(t_2,l_1+1-t_2)$. The horizontal symmetry
axis yields $1\le t_1\le\sfl{l_1}2$, so we get
\begin{align*}
c_{2,3,2}(l_1,l_1)&=\Bigl(\cl{l_1}2-\sfl{l_1}2\Bigr)\sum_{t_1=1}^{\sfl{l_1}2}\sum_{t_2=t_1+1}^{l_1+1-t_1}1
=\Bigl(\cl{l_1}2-\sfl{l_1}2\Bigr)\sum_{t_1=1}^{\sfl{l_1}2}l_1+1-2t_1\\
&=\Bigl(\cl{l_1}2-\sfl{l_1}2\Bigr)\bigl((l_1+1)\sfl{l_1}2-\sfl{l_1}2\sfl{l_1+2}2\bigr)
=\Bigl(\cl{l_1}2-\sfl{l_1}2\Bigr)\sfl{l_1}2\cl{l_1}2\,.
\end{align*}

(iv) $l_1\ne l_2$, shape 2, $R$ is a vertical strip.\\
The existence of $T_2$ and the vertical symmetry axis let us assume $2\le r\le\cl{l_1}2$.
Now we consider the two cases $2\le r\le\sfl{l_1}2$ and $\sfl{l_1}2<r\le\cl{l_1}2$.\\
(a) $2\le r\le\sfl{l_1}2$.\\
In this case we must only consider the horizontal symmetry axis. Which
yields $1\le t_1\le\cl{l_2}2$. For $1\le t_1\le\sfl{l_2}2$ there are no more symmetry axes
to consider and we get $\sfl{l_1-2}2\sfl{l_2}2(l_2-1)$ possibilities. If $\sfl{l_2}2<t_1\le\cl{l_2}2$
the horizontal symmetry axis of the smallest surrounding rectangle forces
$t_2<\cl{l_2}2$. This results in $\sfl{l_1-2}2\sfl{l_2}2$ possibilities. Thus we get
\[c_{2,4,1}(l_1,l_2)=\fl{\frac{l_1-2}2}\frac{l_2(l_2-1)}2\,.\]

(b) $\sfl{l_1}2<r\le\cl{l_1}2$.\\
Considering the vertical symmetry axis may us assume that $t_1$ lies nearer at
the border: $\min(t_1,l_2+1-t_1)\le\min(t_2,l_2+1-t_2)$. The horizontal symmetry
axis yields $1\le t_1\le\sfl{l_2}2$, so we receive similar to (iii)(b)
\[c_{2,4,2}(l_1,l_2)=\Bigl(\cl{l_1}2-\sfl{l_1}2\Bigr)\sfl{l_2}2\cl{l_2}2\,.\]

\op{19}(v) $l_1\ne l_2$, shape 2, $R$ is a horizontal strip.\\
If we interchange $l_1$ and $l_2$ we can conclude from (iv)
\[c_{2,5,1}(l_1,l_2)=\fl{\frac{l_2-2}2}\frac{l_1(l_1-1)}2\]
and
\[c_{2,5,2}(l_1,l_2)=\Bigl(\cl{l_2}2-\sfl{l_2}2\Bigr)\sfl{l_1}2\cl{l_1}2\,.\]

We summarize the results including the trivial cases.

$l_1=l_2:$\\
$l_1\equiv0\ (\mathrm{mod}\ 2)$: $c_2(l_1,l_1)=\frac{2l_1^3-5l_1^2+6l_1}{8}$ for $l_1\ge0$,\\
$l_1\equiv1\ (\mathrm{mod}\ 2)$: $c_2(l_1,l_1)=\frac{2l_1^3-5l_1^2+10l_1+1}{8}$ for $l_1\ge1$ .

$l_1\ne l_2:$\\
$l_1\equiv0,l_2\equiv0\ (\mathrm{mod}\ 2)$: $c_2(l_1,l_2)=\frac{l_1l_2(l_1+l_2-1)-2l_1^2-2l_2^2+2l_1+2l_2}{4}$ for $l_1,l_2\ge2$ ,\\[3pt]
$l_1\equiv1,l_2\equiv0\ (\mathrm{mod}\ 2)$: $c_2(l_1,l_2)=\Bigl\{\begin{array}{c}\frac{l_1l_2(l_1+l_2-1)-2l_1^2-2l_2^2+4l_2+2l_1}{4}\\1\end{array}$ for $\begin{array}{l}l_1\ge3,l_2\ge2\,,\\l_1=1,l_2\ge2\,,\end{array}$\\[3pt]
$l_1\equiv0,l_2\equiv1\ (\mathrm{mod}\ 2)$: $c_2(l_1,l_2)=\Bigl\{\begin{array}{c}\frac{l_1l_2(l_1+l_2-1)-2l_1^2-2l_2^2+4l_1+2l_2}{4}\\1\end{array}$ for $\begin{array}{l}l_1\ge2,l_2\ge3\,,\\l_1\ge2,l_2=1\,,\end{array}$\\[3pt]
$l_1\equiv1,l_2\equiv1\ (\mathrm{mod}\ 2)$: $c_2(l_1,l_2)=\Bigl\{\begin{array}{c}\frac{l_1l_2(l_1+l_2-1)-2l_1^2-2l_2^2+4l_1+4l_2-1}{4}\\1\end{array}$ for $\begin{array}{l}l_1,l_2\ge3\,,\\\mathrm{else}\,.\end{array}$

\blk{Theorem 2}\op{20}%
The number $c_2(n)$ of polyominoes in $\mathbb R^2$ with maximum area
of the convex hull is given by
\begin{align*}
n\equiv0 \pmod 4:\ c_2(n)&=\frac{n^3-2n^2+4n}{16},\\
n\equiv1 \pmod 4:\ c_2(n)&=\frac{n^3-2n^2+13n+20}{32},\\
n\equiv2 \pmod 4:\ c_2(n)&=\frac{n^3-2n^2+4n+8}{16},\\
n\equiv3 \pmod 4:\ c_2(n)&=\frac{n^3-2n^2+5n+8}{32}.
\end{align*}
\prf We may assume $l_1=\sfl{n+1}2$ and $l_2=\sfl{n+2}2$ so Theorem 2 follows
from the above.
\done

\blk{Conclusion 3.2} The ordinary generating function for the number $c_2(n)$ of
polyominoes in $\mathbb R^2$ with maximum area of the convex hull is given by
\[\frac{1+x-x^2-x^3+2x^5+8x^6+2x^7+4x^8+2x^9-x^{10}+x^{12}}{(1-x^2)^2(1-x^4)^2}\,.\]

\chapter{Proof of Theorem 3}
\blk{Theorem 3}\toB{sec:areas}{a shorter proof of sufficiency.}\op{21}%
There exists a 2-dimensional polyomino consisting of $n$ cells
with area $\alpha=n+\frac m2$ of the convex hull for $m\in\mathbb N_0$,
$0\le m\le\sfl{n-1}2\sfl n2$ excluded $m=1$ if $n+1$ is a prime number.
\prf\\ Since the vertex points of the convex hull of a polyomino are lattice points
on a unit square grid the area of the convex hull must be an integral multiple
of $\frac12$. With Lemma 2.3 and the fact that the area of $n$ unit squares is $n$ we
get that the set of possible areas of the convex hull of polyominoes with $n$
cells must be a subset of
\[\Bigl\{n+\frac m2\Big|m\le\fl{\frac{n-1}2}\fl{\frac n2},m\in\mathbb N_0\Bigr\}\,.\]
A polyomino consisting of $n$ cells with area $n$ of the convex hull must be
convex. If the area of the convex hull is $n+\frac12$ there must be a triangle of
area $\frac12$. If we extend the triangle to a square we get a polyomino consisting
of $n+1$ cells.

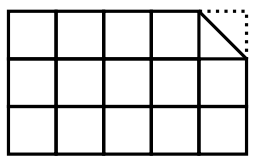
\begin{figure}[htbp]\centering\begin{tikzpicture}[x=0.0105cm,y=-0.0105cm,line width=0.6pt]
\draw (0,0) rectangle ++(30,30);
\draw (0,30) rectangle ++(30,30);
\draw (0,60) rectangle ++(30,30);
\draw (30,0) rectangle ++(30,30);
\draw (30,30) rectangle ++(30,30);
\draw (30,60) rectangle ++(30,30);
\draw (60,0) rectangle ++(30,30);
\draw (60,30) rectangle ++(30,30);
\draw (60,60) rectangle ++(30,30);
\draw (90,0) rectangle ++(30,30);
\draw (90,30) rectangle ++(30,30);
\draw (90,60) rectangle ++(30,30);
\draw (120,30) rectangle ++(30,30);
\draw (120,60) rectangle ++(30,30);
\draw (120,0)--(150,30); \draw[densely dotted] (120,0)--(150,0)--(150,30);
\end{tikzpicture}

\caption{Polyominoes with $n$ squares and area $n+\frac12$ of the convex hull.}\label{fig:half}
\end{figure}

\op{22}Thus we can construct all polyominoes consisting of $n$ unit squares with
area $n+\frac12$ of the convex hull by deleting a square at the corner of a convex
polyomino consisting of $n+1$ cells. These polyominoes are exactly the $s\times t$
rectangles. If $n+1$ being a prime number then there exists only the $1\times(n+1)$
rectangle. Since the deletion of one square yields for the convex hull an area
$n$ we have to exclude this case.

For $m=0$ we have the $s\times t$ rectangles with $st=n$ as examples. The
above consideration for area $n+\frac12$ of the convex hull yields a construction
for $n+1$ being a composite number that is the case $m=1$. Now we give 6
constructions to handle the other values for $m$, $m\ge2$.

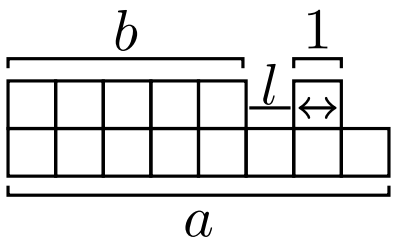
\begin{figure}[htbp]\centering\begin{tikzpicture}[x=0.0105cm,y=-0.0105cm,line width=0.6pt]
\draw (0,0) rectangle ++(30,30);
\draw (30,0) rectangle ++(30,30);
\draw (60,0) rectangle ++(30,30);
\draw (90,0) rectangle ++(30,30);
\draw (120,0) rectangle ++(30,30);
\draw (180,0) rectangle ++(30,30);
\draw (0,30) rectangle ++(30,30);
\draw (30,30) rectangle ++(30,30);
\draw (60,30) rectangle ++(30,30);
\draw (90,30) rectangle ++(30,30);
\draw (120,30) rectangle ++(30,30);
\draw (150,30) rectangle ++(30,30);
\draw (180,30) rectangle ++(30,30);
\draw (210,30) rectangle ++(30,30);
\draw (0,-8)--(0,-14)--(148,-14)--(148,-8); \node at (74,-32) {$b$};
\draw (180,-8)--(180,-14)--(210,-14)--(210,-8); \node at (195,-32) {$1$};
\draw (152,17)--(178,17); \node at (165,2) {$l$}; \draw[<->] (183,17)--(207,17);
\draw (0,66)--(0,72)--(240,72)--(240,66); \node at (120,90) {$a$};
\end{tikzpicture}

\caption{Construction 1.}\label{fig:c1}
\end{figure}

(i) For $2\le m\le2n-8$ we use Construction 1 depicted in Figure~\ref{fig:c1}.

Consider $n=a+b+1$ with $\cl n2\le a\le n-2$ and consider $0\le l\le a-b-1=2a-n$
then we get $a\ge b+1$ so that Construction 1 is possible.
If $n\equiv0\ (\mathrm{mod}\ 2)$ then we obtain successively for $a=\frac n2,\frac n2+1,\dots,n-2$
for $m$ the sets of values $\{0\},\{2,3,4\},\dots,\{2a-n,\dots,4a-2n\},\dots,\{n-4,\dots,2n-8\}=0,2,3,\dots,2n-8$,
respectively. If $n\equiv1\ (\mathrm{mod}\ 2)$ then
we obtain successively for $a=\frac{n+1}2,\frac{n+1}2+1,\dots,n-2$ for $m$ the sets of
values $\{1,2\},\{3,4,5,6\},\dots,\{2a-n,\dots,4a-2n\},\dots,\{n-4,\dots,2n-8\}=0,2,3,\dots,2n-8$, respectively.\probl{For odd $n$ the union of these sets is
$\{1,2,\dots,2n-8\}$. This does not affect the conclusion.}\\
So we can handle $2\le m\le2n-8$.

\op{23}(ii)
\begin{figure}[htbp]\centering\begin{tikzpicture}[x=0.0105cm,y=-0.0105cm,line width=0.6pt]
\draw (0,0) rectangle ++(30,30);
\draw (90,0) rectangle ++(30,30);
\draw (0,30) rectangle ++(30,30);
\draw (30,30) rectangle ++(30,30);
\draw (60,30) rectangle ++(30,30);
\draw (90,30) rectangle ++(30,30);
\draw (120,30) rectangle ++(30,30);
\draw (150,30) rectangle ++(30,30);
\draw (0,60) rectangle ++(30,30);
\draw (120,60) rectangle ++(30,30);
\node at (206,45) {$\cdots$};
\draw (232,30) rectangle ++(30,30);
\end{tikzpicture}

\caption{Construction 2.}\label{fig:c2}
\end{figure}
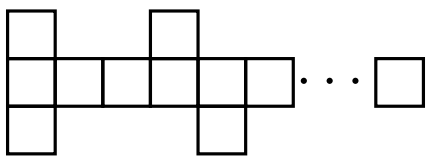

The case $m=2n-7$ is solved by Construction 2 for $n\ge9$ and by the
examples in Figure~\ref{fig:small27} for $5\le n\le8$.\probl{The fourth example
in Figure~\ref{fig:small27}, meant for $n=8$, consists of $9$ squares. An example with
$8$ squares and $m=9=2n-7$ is
\tikz[x=1.6mm,y=1.6mm,baseline=1.6mm]{\foreach \x/\y in {0/2,0/1,1/1,1/0,2/0,3/0,4/0,5/0}
\draw (\x,\y) rectangle ++(1,1);}\,.}

\begin{figure}[htbp]\centering\begin{tikzpicture}[x=0.0105cm,y=-0.0105cm,line width=0.6pt]
\draw (0,0) rectangle ++(30,30);
\draw (30,0) rectangle ++(30,30);
\draw (60,0) rectangle ++(30,30);
\draw (60,30) rectangle ++(30,30);
\draw (90,30) rectangle ++(30,30);
\draw (180,0) rectangle ++(30,30);
\draw (180,30) rectangle ++(30,30);
\draw (210,30) rectangle ++(30,30);
\draw (210,60) rectangle ++(30,30);
\draw (240,60) rectangle ++(30,30);
\draw (270,60) rectangle ++(30,30);
\draw (0,120) rectangle ++(30,30);
\draw (0,150) rectangle ++(30,30);
\draw (30,150) rectangle ++(30,30);
\draw (30,180) rectangle ++(30,30);
\draw (60,180) rectangle ++(30,30);
\draw (90,180) rectangle ++(30,30);
\draw (120,180) rectangle ++(30,30);
\draw (180,120) rectangle ++(30,30);
\draw (180,150) rectangle ++(30,30);
\draw (210,150) rectangle ++(30,30);
\draw (240,150) rectangle ++(30,30);
\draw (270,150) rectangle ++(30,30);
\draw (270,180) rectangle ++(30,30);
\draw (300,180) rectangle ++(30,30);
\draw (330,180) rectangle ++(30,30);
\draw (360,180) rectangle ++(30,30);
\end{tikzpicture}

\caption{$m=2n-7$ for $5\le n\le8$.}\label{fig:small27}
\end{figure}

(iii) Now we consider the cases $2n-6\le m\le\cl{n^2-4n}4$.

\begin{figure}[htbp]\centering\begin{tikzpicture}[x=0.0105cm,y=-0.0105cm,line width=0.6pt]
\draw (0,0) rectangle ++(30,30);
\draw (30,0) rectangle ++(30,30);
\draw (60,0) rectangle ++(30,30);
\draw (90,0) rectangle ++(30,30);
\draw (120,0) rectangle ++(30,30);
\draw (150,0) rectangle ++(30,30);
\draw (180,0) rectangle ++(30,30);
\draw (30,30) rectangle ++(30,30);
\draw (30,60) rectangle ++(30,30);
\draw (30,90) rectangle ++(30,30);
\draw (30,120) rectangle ++(30,30);
\draw (30,150) rectangle ++(30,30);
\draw (0,60) rectangle ++(30,30);
\draw (60,90) rectangle ++(30,30);
\draw (90,90) rectangle ++(30,30);
\draw (120,90) rectangle ++(30,30);
\draw (150,90) rectangle ++(30,30);
\draw (180,90) rectangle ++(30,30);
\draw (0,-4)--(0,-10)--(210,-10)--(210,-4); \node at (116,-26) {$b+1$};
\draw (27,33)--(21,33)--(21,57)--(27,57); \node[left] at (24,45) {$k_1$};
\draw (66,33)--(72,33)--(72,87)--(66,87); \node[right] at (74,62) {$k_2$};
\draw[<->] (-9,63)--(-9,87); \draw[<->] (220,93)--(220,117);
\draw (3,93)--(3,99)--(27,99)--(27,93); \node at (15,113) {$1$};
\end{tikzpicture}

\caption{Construction 3.}\label{fig:c3}
\end{figure}
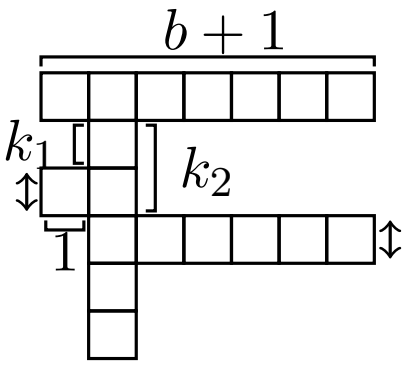

The conditions for a construction of Figure~\ref{fig:c3} are $0\le k_1,k_2\le n-2b-2$
and $2b+2\le n$. We demand $n-2b-2\ge b$ which is equivalent to $b\le\frac n3$.\probl{The
inequality $n-2b-2\ge b$ is equivalent to $b\le\frac{n-2}3$. This has no consequences: the
values $2\le b\le\sfl n4$ used below satisfy it for $n\ge8$.}
With given $k_1,k_2,b,n$ it holds $m=bn-2b^2-2b+k_1+k_2(b-1)$. Because
\op{24}we have demanded $n-2b-2\ge b-1$ we can vary $k_1$ at least between 0 and
$b-2$ and so we can get by changing $k_1$ and $k_2$ all values between $b(n-2b-2)$
and $2b(n-2b-2)$. Now we want to combine those intervals for successive
values for $b$. The assumption that the intervals do not intersect is equivalent
to
\begin{align*}
2(b-1)(n-2(b-1)-2)&<b(n-2b-2)\\
\Leftrightarrow\quad bn-2n-2b^2+6b&<0\\
\Leftrightarrow\quad n(b-2)&<2b(b-3)\\
\Leftrightarrow\quad n&<2b\tfrac{b-3}{b-2}<2b.
\end{align*}
As we already have to fulfill $b\le\frac n3$ the intervals intersect. We choose $2\le b\le\sfl n4$
and get constructions for m in the interval $2n-6,2n-5\ldots,\cl{n^2-4n}4$.

(iv) Now we handle $\sfl{n^2-4n}4\le m\le\sfl{n^2-2n-8}4$.

\begin{figure}[htbp]\centering\begin{tikzpicture}[x=0.0105cm,y=-0.0105cm,line width=0.6pt]
\draw (0,0) rectangle ++(30,30);
\draw (30,0) rectangle ++(30,30);
\draw (30,30) rectangle ++(30,30);
\draw (0,60) rectangle ++(30,30);
\draw (30,60) rectangle ++(30,30);
\draw (30,90) rectangle ++(30,30);
\draw (30,120) rectangle ++(30,30);
\draw (30,150) rectangle ++(30,30);
\draw (60,150) rectangle ++(30,30);
\draw (90,150) rectangle ++(30,30);
\draw (120,150) rectangle ++(30,30);
\draw (150,150) rectangle ++(30,30);
\draw[<->] (-10,62)--(-10,88); \draw (186,0)--(192,0)--(192,180)--(186,180); \node[right] at (196,90) {$\left\lfloor\frac n2\right\rfloor$};
\draw (30,184)--(30,190)--(180,190)--(180,184); \node at (105,220) {$\left\lfloor\frac{n-1}2\right\rfloor$};
\end{tikzpicture}

\caption{Construction 4.}\label{fig:c4}
\end{figure}
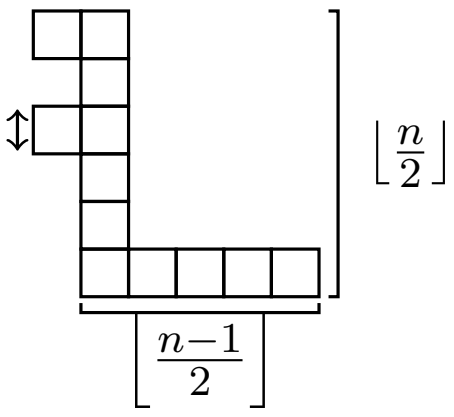

For $n\ge4$ Construction 4 is possible and for $n\equiv0\ (\mathrm{mod}\ 2)$ we can get $m$
from $\frac{n^2-4n}4$ to $\frac{n^2-2n-8}4$. For $n\equiv1\ (\mathrm{mod}\ 2)$ we can get $m$ from $\frac{n^2-4n-1}4$ to
$\frac{n^2-2n-11}4$.

\op{25}(v)
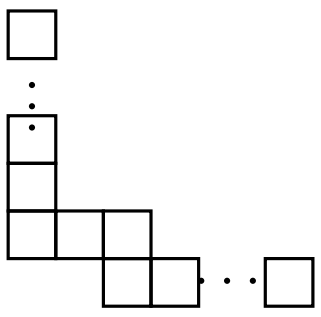
\begin{figure}[htbp]\centering\begin{tikzpicture}[x=0.0105cm,y=-0.0105cm,line width=0.6pt]
\draw (0,0) rectangle ++(30,30);
\node at (15,50) {$\vdots$};
\draw (0,66) rectangle ++(30,30);
\draw (0,96) rectangle ++(30,30);
\draw (0,126) rectangle ++(30,30);
\draw (30,126) rectangle ++(30,30);
\draw (60,126) rectangle ++(30,30);
\draw (60,156) rectangle ++(30,30);
\draw (90,156) rectangle ++(30,30);
\node at (141,171) {$\cdots$};
\draw (162,156) rectangle ++(30,30);
\end{tikzpicture}

\caption{Construction 5.}\label{fig:c5}
\end{figure}

The height and the width of Figure~\ref{fig:c5} is given by $\sfl{n+1}2$ and $\sfl{n+2}2$. For
$n\ge7$ Construction 5 is possible. We only need it for odd $n$ to obtain
$m=\frac{n^2-2n-7}4$. For $n\le5$ we remark $2n-7\ge\frac{n^2-2n-7}4$.

(vi)
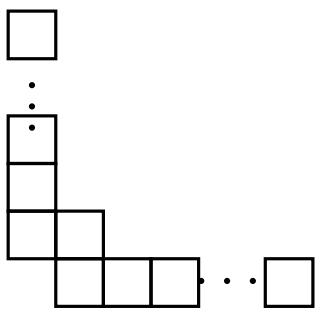
\begin{figure}[htbp]\centering\begin{tikzpicture}[x=0.0105cm,y=-0.0105cm,line width=0.6pt]
\draw (0,0) rectangle ++(30,30);
\node at (15,50) {$\vdots$};
\draw (0,66) rectangle ++(30,30);
\draw (0,96) rectangle ++(30,30);
\draw (0,126) rectangle ++(30,30);
\draw (30,126) rectangle ++(30,30);
\draw (30,156) rectangle ++(30,30);
\draw (60,156) rectangle ++(30,30);
\draw (90,156) rectangle ++(30,30);
\node at (141,171) {$\cdots$};
\draw (162,156) rectangle ++(30,30);
\end{tikzpicture}

\caption{Construction 6.}\label{fig:c6}
\end{figure}

The height and the width of Figure~\ref{fig:c6} is as in Figure~\ref{fig:c5}. For even $n$ we
get $m=\frac{n^2-2n-4}4$ and for odd $n$ we get $m=\frac{n^2-2n-3}4$.

The proof is completed by the maximum example depicted in Figure~\ref{fig:max2}.
\done

\op{26}We have enumerated the 2-dimensional polyominoes with maximum area of
the convex hull in Theorem 2. For the minimum area $n$ of the convex hull
we enumerate them in Lemma 4.1 and for area $n+\frac12$ of the convex hull we
enumerate them in Lemma 4.2. We denote the number of divisors of an integer
$n$ by $\tau(n)$.

\blk{Lemma 4.1} The number of polyominoes consisting of $n$ unit squares with
minimum area $n$ of the convex hull is given by $\cl{\tau(n)}2$.
\prf These polyominoes are convex and so they are all rectangular polyominoes.
Observing the symmetries yields the division by two and the ceiling
function.
\done

\blk{Lemma 4.2} The number of polyominoes consisting of $n$ unit squares with
area $n+\frac12$ of the convex hull is given by $\cl{\tau(n+1)}2-1$.
\prf See Figure~\ref{fig:half} and the proof of Theorem 3 for a description of these
polyominoes.
\done

We can also ask for an analogue version of Theorem 3 for the $d$-dimensional
case. Since the situation in higher dimensions is more complicated we can
only give partial answers.

\blk{Lemma 4.3} The volume of the convex hull of $d$-dimensional polyominoes
consisting of $n$ unit hypercubes is an integral multiple of $\frac1{d!}$.
\prf For the determination of the convex hull of a polyomino we must
only consider the set of corner points of its hypercubes. We can decompose
the convex hull into smaller pieces consisting of the convex hull of $d+1$ corner
points. (For $d=2$ this would be called a triangulation.) If we denote the
coordinates of the $i$-th corner point as $p_i=(x_{i,1},x_{i,2},\dots,x_{i,d})$ we know (for
example from [83]) that the volume spanned by the points $p_1,p_2,\dots,p_{d+1}$ is
given by
\[volume(p_1,\dots,p_{d+1})=\frac1{d!}\left|\begin{array}{cccc}x_{1,1}&\dots&x_{1,d}&1\\\vdots&\ddots&\vdots&\vdots\\x_{d+1,1}&\dots&x_{d+1,d}&1\end{array}\right|\,.\]
\op{27}Without loss of generality we assume that the corner points of the polyomino
lie on an integer grid, and so $volume(p_1,\dots,p_{d+1})$ is an integral multiple of $\frac1{d!}$.
\done

The combination of Lemma 4.3 and Theorem 1 yields a weaker version of
Theorem 3.

\blk{Conclusion 4.4}\toB{sec:areas}{which volumes occur for $d=3$.} If there exists a $d$-dimensional polyomino consisting of $n$
cells with volume $v$ of the convex hull, then $v\in V_{d,n}$ with\probl{The statement is correct, but the bound on $m$ is weaker than intended.
Theorem~1 gives
$m\le\sum_{I}\frac{d!}{|I|!}\prod_{i\in I}\sfl{n-2+i}{d}-d!\,n$.}
\[V_{d,n}=\Bigl\{n+\frac m{d!}\Big|m\le\sum_{I\subseteq\{1,\dots,d\}}\frac{d!}{|I|!}\prod_{i\in I}\fl{\frac{n-2+i}d}\ \ m\in\mathbb N_0\Bigr\}\,.\]

\blk{Lemma 4.5} The number of $d$-dimensional polyominoes consisting of $n$ unit
hypercubes with minimum volume $n$ is the number of ways to decompose $n$
into a set of $d$ factors.
\prf Those polyominoes are convex and so they are hyper rectangle polyominoes.
\done

\chapter{Prospect}
\op{29}In the last chapters we have enumerated the 2-dimensional polyominoes with
maximum and the $d$-dimensional polyominoes with minimum volume of the
convex hull. Our Theorem 1 gives the maximum possible volume of the convex
hull for a $d$-dimensional polyomino consisting of unit hypercubes. A task
for the future might be the enumeration of those $d$-dimensional polyominoes
with maximum volume of the convex hull.\toB{sec:cubes}{first numbers for $d=3,4$.}

Here we do not treat the equivalent problem for polyiamonds, polyhexes or
other kinds of polyominoes.\toB{sec:hex}{polyhexes with maximum convex hull.}\textsuperscript{,}\toB{sec:iamond}{polyiamonds with maximum convex hull.}
For polyiamonds consisting of $n$ unit equilateral
triangles the minimum area of the convex hull is $n$ since there are convex
polyiamonds for every integer $n$. It is not difficult to describe the shape of
those extremal animals, but to find an elegant way to enumerate their number
is another problem. Polyhexes with more than one cell cannot be convex.
We propose that the set of polyhexes with the minimum area of the convex
hull is a subset of the set of polyhexes with minimum perimeter. The latter
set is not enumerated yet, at least to the author's knowledge.\probl{The proposed inclusion
does not hold in general. The smallest counterexample has $n=121$ cells, see
Section~\ref{sec:min}.}

Another class of problems which is also related to our topic is the question
for the maximum area of the convex hull of all edge-to-edge packings of $n$
regular $k$-gons in the plane. We conjecture that for $k\ge6$ the arrangements
of $n$ regular $k$-gons in the plane with maximum area of the convex hull look
\op{30}like the boundaries of a semicircle.\toB{sec:kgons}{regular polygons.}

\begin{figure}[htbp]\centering\begin{tikzpicture}[x=0.0105cm,y=-0.0105cm,line width=0.6pt]
\draw (636,264) circle[radius=0.2205cm];
\draw (643,305) circle[radius=0.2205cm];
\draw (671,337) circle[radius=0.2205cm];
\draw (708,355) circle[radius=0.2205cm];
\draw (749,355) circle[radius=0.2205cm];
\draw (786,337) circle[radius=0.2205cm];
\draw (814,305) circle[radius=0.2205cm];
\draw (821,264) circle[radius=0.2205cm];
\end{tikzpicture}

\caption{An example of circles with big area of the convex hull.}
\end{figure}
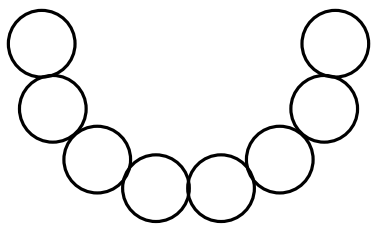

In Chapter 4 we characterized the possible values for the area of the convex
hull of a 2-dimensional polyomino consisting of $n$ unit squares. We can ask
for an analogous characterization for $d$-dimensional polyominoes with $d>2$.

\chapter*{Bibliography}\addcontentsline{toc}{chapter}{Bibliography}\markboth{BIBLIOGRAPHY}{BIBLIOGRAPHY}
{\small\textit{Note (not in the original):} The entries are
reproduced as printed. Some of them contain factual errors: [2] appeared in Physica~A (not
J.~Phys.~A); [9] is from 1986 (not 1968); the author of [32] is B.~A.~Cipra and the pages are
937--959; the page range of [47] is garbled (presumably 115--123); the first author of [67] is
I.~Gutman.\par}\medskip
\begingroup\small\sloppy\frenchspacing
\begin{enumerate}[label={[\arabic*]},leftmargin=3.2em,itemsep=3pt,parsep=0pt]
\item \op{31}F. Abn-Majdoub-Hassani. \emph{Combinatorics of Polyominoes and Oscillating Shifted Tableaux}. PhD thesis, Université Paris-Sud, 1996.
\item A.A. Ali. Enumeration of directed site animals on the decorated square lattices. \emph{J. Phys. A}, 202:520--528, 1994.
\item L. Alonso and R. Cerf. The three-dimensional polyominoes of minimal area. \emph{Electron. J. Combin.}, 3(1):39 pp., 1996. Symbolic computation in combinatorics $\Delta_1$ (Ithaca, NY, 1993).
\item E. Barcucci, A. Del Lungo, J.M. Fédou, and R. Pinzani. Steep polyominoes, $q$-motzkin numbers and $q$-bessel functions. \emph{Discrete Math.}, 189(1-3):21--42, 1998.
\item E. Barcucci, R. Pinzani, and R. Sprugnoli. Directed column-convex polyominoes by recurrence relations. In \emph{Lecture Notes in Comput. Sci.}, volume 668, pages 282--298. Springer, 1993. TAPSOFT '93: theory and practice of software development (Orsay, 1993).
\item C. Berge, C.C. Chen, V. Chvátal, and C.S. Seow. Combinatorial properties of polyominoes. \emph{Combinatorica}, 1(3):217--224, 1981.
\item J. Bétréma and J.-G. Penaud. Animaux et abres guingois. \emph{Theoret. Comput. Sci.}, 117:67--89, 1993.
\item K. Bezdek, P. Braß, and H. Harborth. Maximum convex hulls of connected systems of segments and of polyominoes. \emph{Beiträge Algebra Geom.}, 35(1):37--43, 1994. Festschrift on the occasion of the 65th birthday of Otto Krötenheerdt.
\item \op{32}V.K. Bhat et al. Enumeration of directed compact site animals in two dimensions. \emph{J. Phys. A}, 19:3261--3265, 1968.
\item D.P. Bhatia, M.A. Prassad, and D. Arora. Asymptotic results for the number of multidimensional partitions of an integer and directed compact lattice animals. \emph{J. Phys. A}, 30:2281--2285, 1997.
\item J.-P. Bode and H. Harborth. Hexagonal polyomino achievement. \emph{Discrete Math.}, 212(1-2):5--18, 2000. Graph theory (Dörnfeld, 1997).
\item J.-P. Bode and H. Harborth. Triangular mosaic polyomino achievement. \emph{Congr. Numer.}, 144:143--152, 2000. Proceedings of the Thirty-first Southeastern International Conference on Combinatorics, Graph Theory and Computing (Boca Raton, FL, 2000).
\item J.-P. Bode and H. Harborth. Triangle polyomino set achievement. \emph{Congr. Numer.}, 148:97--101, 2001. Proceedings of the Thirty-second Southeastern International Conference on Combinatorics, Graph Theory and Computing (Baton Rouge, LA, 2001).
\item J.-P. Bode and H. Harborth. Achievement games for polyominoes on archimedean tesselations. In Tor Helleseth Jong-Seon No, Hong-Yeop Song and P. Vijay Kumar, editors, \emph{Mathematical Properties Of Sequences And Other Combinatorial Structures}. Kluwer, 2003.
\item M. Bousquet-Mélou. \emph{$q$-Énumération de polyomios convexes}. PhD thesis, Université of Bordeaux I, 1991.
\item M. Bousquet-Mélou. Convex polyominoes and algebraic languages. \emph{J. Phys. A}, 25(7):1935--1944, 1992.
\item M. Bousquet-Mélou. Convex polyominoes and heaps of segments. \emph{J. Phys. A}, 25(7):1925--1934, 1992.
\item M. Bousquet-Mélou. Une bijection entre les polyominos convexes dirigés et les mots de dyck bilatères. (french) [a bijection between convex directed polyominoes and bilateral dyck words]. \emph{RAIRO Inform. Thor. Appl.}, 26(3):205--219, 1992.
\item M. Bousquet-Mélou. $q$-énumération de polyominos convexes. (french) [$q$-enumeration of convex polyominoes]. \emph{J. Combin. Theory Ser. A}, 64(2):265--288, 1993.
\item \op{33}M. Bousquet-Mélou. Codage des polyominos convexes et équations pour l'énumération suivant l'aire. (french) [coding of convex polyominos and equations for enumeration according to the area]. \emph{Discrete Appl. Math.}, 48(1):21--43, 1994.
\item M. Bousquet-Mélou. A method for the enumeration of various classes of column-convex polygons. \emph{Discrete Math.}, 154:1--25, 1996.
\item M. Bousquet-Mélou. New enumerative results on two-dimensional directed animals. \emph{Discrete Math.}, 180:73--106, 1998.
\item M. Bousquet-Mélou and J.-M. Fédou. The generating function of convex polyominoes: the resolution of a $q$-differential system. \emph{Discrete Math.}, 137(1-3):53--75, 1995.
\item M. Bousquet-Mélou and A.J. Guttmann. Enumeration of three-dimensional convex polygons. \emph{Ann. Comb.}, 1:27--53, 1997.
\item M. Bousquet-Mélou, A.J. Guttmann, W.P. Orrick, and A. Rechnitzer. Inversion relations, reciprocity and polyominoes. \emph{Ann. Comb.}, 3(2-4):223--249, 1999. On combinatorics and statistical mechanics.
\item M. Bousquet-Mélou and A. Rechnitzer. Lattice animals and heaps of dimers. \emph{Discrete Math.}, 258:235--274, 2002.
\item M. Bousquet-Mélou and G. Viennot. Empilements de segments et $q$-énumération de polyominos convexes dirigés. (french) [stacks of segments and $q$-enumeration of directed convex polyominoes]. \emph{J. Combin. Theory Ser. A}, 60(2):196--224, 1992.
\item R. Brak and A.J. Guttmann. Exact solution of the staircase and row-convex polygon perimeter and area generating function. \emph{J. Phys. A}, 23:4581--4588, 1990.
\item R. Brak, A.J. Guttmann, and I.G. Enting. Exact solution of the row-convex perimeter generation function. \emph{J. Phys. A}, 23:2319--2326, 1990. Symbolic computation in combinatorics $\Delta_1$ (Ithaca, NY, 1993).
\item G. Brinkmann, G. Caporossi, and P. Hansen. Number of benzenoids and fusenes. \emph{Commun. Math. Chem. (MATCH)}, 43:133--134, 2001.
\item \op{34}G. Caporossi and P. Hansen. Enumeration of polyhex hydrocarbons to h=21. \emph{J. Chem. Inf. Comput. Sci.}, 38:610--619, 1998.
\item B.A. Cibra. An introduction to the ising model. \emph{Amer. Math. Monthly}, 94:937--957, 1987.
\item A.R. Conway and A.J. Guttmann. On two-dimensional percolation. \emph{J. Phys. A}, 28:891--904, 1995.
\item A.R. Conway and A.J. Guttmann. Square lattice self-avoiding walks and corrections-to-scaling. \emph{Phys. Rev. Lett.}, 77:5284--5287, 1996.
\item M. Delest and S. Dulucq. Enumeration of directed column-convex animals with given perimeter and area. \emph{Croat. Chem. Acta}, 66:59--80, 1993.
\item M.-P. Delest. \emph{Utilisation des l'anguges algébraiques et du Calcul Formel pour le Codage et l'Enumeration des Polyominoes}. PhD thesis, Université Bordeaux I, May 1987.
\item M.-P. Delest. Generating functions for column-convex polyominoes. \emph{J. Combin. Theory Ser. A.}, 48(1):12--31, 1988. Symbolic computation in combinatorics $\Delta_1$ (Ithaca, NY, 1993).
\item M.-P. Delest. Enumeration of polyominoes using macsyma. \emph{Theoret. Comput. Sci.}, 79(1):209--226, 1991. Algebraic and computing treatment of noncommutative power series (Lille, 1988).
\item M.-P. Delest. Polyominoes and animals: some recent results. \emph{J. Math. Chem.}, 8(1-3):3--18, 1991. Mathematical chemistry and computation (Dubrovnik, 1990).
\item M.-P. Delest, J.P. Dubernard, and I. Dutour. Parallelogram polyominoes and corners. \emph{J. Symbolic Comput.}, 20(5-6):503--515, 1995. Symbolic computation in combinatorics $\Delta_1$ (Ithaca, NY, 1993).
\item M.-P. Delest and J.-M. Fédou. Counting polyominoes using attribute grammars. In \emph{Lecture Notes in Comput. Sci.}, volume 461, pages 46--60. Springer, 1990. Attribute grammars and their applications (Paris, 1990).
\item \op{35}M.-P. Delest, D. Gouyou-Beauchamps, and B. Vauquelin. Enumeration of parallelogram polyominoes with given bond and site perimeter. \emph{Graphs Combin.}, 3(4):325--339, 1987.
\item M.-P. Delest and G. Viennot. Algebraic languages and polyominoes enumeration. \emph{Theoret. Comput. Sci.}, 34(1-2):169--206, 1984.
\item E. Deutsch, S. Feretić, and M. Noy. Diagonally convex directed polyominoes and even trees: a bijection and related issues. \emph{Discrete Math.}, 256(3):645--654, 2002. LaCIM 2000 Conference on Combinatorics, Computer Science and Applications (Montreal, QC).
\item D. Dhar. Exact solution of a directed-site animals-enumeration problem in three dimensions. \emph{Phys. Rev. Lett.}, 51:853--856, 1983.
\item D. Dhar et al. Enumeration of directed site animals. \emph{J. Phys. A}, 15:L279--L284, 1982.
\item V. Domoco\c{s}. A combinatorial method for the enumeration of column-convex polyominoes. \emph{Discrete Math.}, 152(1-3):1155--123, 1996. Twelfth British Combinatorial Conference (Norwich, 1989).
\item K. Dongsu. The number of convex polyominos with given perimeter. \emph{Discrete Math.}, 70(1):47--51, 1988.
\item P. Duchon. $q$-grammars and wall polyominoes. \emph{Ann. Comb.}, 3(2-4):311--321, 1999. On combinatorics and statistical mechanics.
\item I.G. Enting. Series expansions from the finite lattice method. \emph{Nuclear Phys. B}, 43(1-3):180--187.
\item I.G. Enting. Generating functions for enumerating self-avoiding rings on the square lattice. \emph{J. Phys. A}, 13:3713--3722, 1980.
\item I.G. Enting and A.J. Guttmann. Polygons on the honeycomb lattice. \emph{J. Phys. A}, 22:1371--1384, 1989.
\item I.G. Enting and A.J. Guttmann. Statistics of lattice animals (polyominoes) and polygons. \emph{J. Phys. A}, 33:L257--L263, 2000.
\item S. Feretić. A new coding for column-convex directed animals. \emph{Croat. Chem. Acta}, 66:81--90, 1993.
\item \op{36}S. Feretić. The column-convex polyominoes perimeter generationg function for everybody. \emph{Croat. Chem. Acta}, 69:741--756, 1995.
\item S. Feretić. A new way of counting the column-convex polyominoes by perimeter. \emph{Discrete Math.}, 180(1-3):173--184, 1998. Proceedings of the 7th Conference on Formal Power Series and Algebraic Combinatorics (Noisy-le-Grand, 1995).
\item S. Feretić. An alternative method for $q$-counting directed column-convex polyominoes. \emph{Discrete Math.}, 210(1-3):55--70, 2000. Formal power series and algebraic combinatorics (Minneapolis, MN, 1996).
\item S. Feretić. A bijective perimeter enumeration of directed convex polyominoes. \emph{J. Statist. Plann. Inference}, 101(1-2):81--94, 2002. Special issue on lattice path combinatorics and applications (Vienna, 1998).
\item S. Feretić. A $q$-enumeration of directed diagonally convex polyominoes. \emph{Discrete Math.}, 246(1-3):99--109, 2002. Formal power series and algebraic combinatorics (Barcelona, 1999).
\item S. Feretić and D. Svrtan. The area generating function for the column-convex polyominoes on the checkerboard lattice. \emph{Croat. Chem. Acta}, 68(1):75--90, 1995. Proceedings of the Ninth Dubrovnik International Course and Conference MATH/CHEM/COMP (Dubrovnik, 1994).
\item S. Feretić and D. Svrtan. Combinatorics of diagonally convex directed polyominoes. \emph{Discrete Math.}, 157(1-3):147--168, 1996. Proceedings of the 6th Conference on Formal Power Series and Algebraic Combinatorics (New Brunswick, NJ, 1994).
\item G. Forgacs and V. Privman. Directed compact lattice animals: exact results. \emph{J. Statist. Phys.}, 49:1165--1180, 1987.
\item M. Gardner. \emph{Mathematical Magic Show}, chapter 11. Polyhexes and Polyaboloes, pages 175--187. Vintage, 1978.
\item M. Gardner. \emph{Time Travel and Other Mathematical Bewilderments}, chapter 14. Tiling with Polyominoes,Polyiamonds and Polyhexes, pages 175--187. W.H. Freeman, 1988.
\item \op{37}I.-M. Gessel. On the number of convex polyominoes. \emph{Ann. Sci. Math. Québec}, 24(1):63--66, 2000.
\item D. Gouyou-Beauchamps and G. Viennot. Equivalence of the two-dimensional directed animal problem to a one-dimensional path problem. \emph{Adv. in Appl. Math.}, 9(3):334--357, 1988.
\item I. Gutmann and S.J. Cyvin. \emph{Introduction to the Theory of Benzenoid Hydrocarbons}. Springer-Verlag, 1989.
\item A.J. Guttmann. The number of convex polygons on the squares and honeycomb lattices. \emph{J. Phys. A}, 21:467--474, 1988.
\item F. Harary and H. Harborth. Extremal animals. \emph{J. Combin. Inform. System Sci.}, 1(1):1--8, 1976.
\item F. Harary and H. Harborth. Achievement and avoidance games with triangular animals. \emph{J. Rec. Math.}, 18:110--115, 1985.
\item F. Harary, H. Harborth, and M. Seemann. Handicap achievement for polyominoes. \emph{Congr. Numer.}, 145:65--80, 2000. Proceedings of the Thirty-first Southeastern International Conference on Combinatorics, Graph Theory and Computing (Boca Raton, FL, 2000).
\item F. Harary and R.C. Read. The enumeration of tree-like polyhexes. \emph{Proc. Edinb. Math. Soc. (2)}, 17:1--13, 1970.
\item H. Harborth and C. Thürmann. Limited snakes of polyominoes. \emph{Congr. Numer.}, 133:211--218, 1998. Proceedings of the Twenty-ninth Southeastern International Conference on Combinatorics, Graph Theory and Computing (Boca Raton, FL, 1998).
\item D. Hickerson. Counting horizontally convex polyominoes. \emph{J. Integer Seq.}, 2, 1999. Article 99.1.8, 1 HTML document (electronic).
\item W. Hochstättler, M. Loebl, and C. Moll. Generating convex polyominoes at random. Technical Report No. 92.112, Angewandte Mathematik und Informatik Universitaet zu Koeln, 1992.
\item W. Hochstättler, M. Loebl, and C. Moll. \.Enumération de polyominos convexes dirigés. (french) [enumeration of directed convex polyominoes]. \emph{Discrete Math.}, 157(1-3):70--90, 1996. Proceedings of the \op{38}6th Conference on Formal Power Series and Algebraic Combinatorics (New Brunswick, NJ, 1994).
\item W. Hochstättler, M. Loebl, and C. Moll. Generating convex polyominoes at random. \emph{Discrete Math.}, 153(1-3):165--176, 1996. Proceedings of the 5th Conference on Formal Power Series and Algebraic Combinatorics (Florence, 1993).
\item I. Jensen. Enumeration of lattice animals and trees. \emph{J. Statist. Phys.}, 102:865--881, 2001.
\item I. Jensen and A.J. Guttmann. Self-avoiding polygons on the square lattice. \emph{J. Phys. A}, 32:4867--4876, 1999.
\item G.S. Joyce and A.J. Guttmann. Exact results for the generating function of directed column-convex animals on the square lattice. \emph{J. Phys. A}, 27:4359--4367, 1994.
\item D.A. Klarner. Cell growth problems. \emph{Canad. J. Math.}, 19:851--863, 1967.
\item D.A. Klarner. Polyominoes. In Jacob E. Goodman and Joseph O'Rourke, editors, \emph{Handbook of Discrete and Computational Geometry}, chapter 12, pages 225--242. CRC Press LLC, 1997.
\item F. Klein. \emph{Elementarmathemathik vom höheren Standpunkte aus II}. Springer, third edition, 1925.
\item J.V. Knop et al. On the total number of polyhexes. \emph{Commun. Math. Chem. (MATCH)}, 16:851--863, 1984.
\item S. Kurz. Counting polyominoes with minimum perimeter. in preparation, 2004.
\item J. Labelle. Self-avoiding walks and polyominoes in strips. \emph{Bull. Inst. Combin. Appl.}, 23:88--98, 1998.
\item R. Laue. Construction of combinatorial objects: A tutorial. Bayreuth. Math. Schr. 43, pages 53--96. 1993.
\item P. Leroux and \.E. Rassart. Enumeration of symmetry classes of parallelogram polyominoes. \emph{Ann. Sci. Math. Québec}, 25(1):71--90, 2001.
\item \op{39}P. Leroux, \.E. Rassart, and A. Robitaille. Enumeration of symmetry classes of convex polyominoes in the square lattice. \emph{Adv. in Appl. Math.}, 21(3):343--380, 1998.
\item K.Y. Lin. Perimeter generating function for row-convex polygons on the rectangular lattice. \emph{J. Phys. A}, 23:4703--4705, 1990.
\item K.Y. Lin. Exact solution of the convex polygon perimeter and area generating function. \emph{J. Phys. A}, 24:2411--2417, 1991.
\item K.Y. Lin and S.J. Chang. Rigorous results for the number of convex polygons on the square and honeycomb lattices. \emph{J. Phys. A}, 21:2635--2642, 1988.
\item K.Y. Lin and W.J. Tzeng. Perimeter and area generating functions of the staircase and row-convex polygons on the rectangular lattice. \emph{Internat. J. Modern Phys. B}, 5:1913--1925, 1991.
\item K.Y. Lin and F.Y. Wu. Unidirectional-convex polygons on the honeycomb lattice. \emph{J. Phys. A}, 23:5003--5010, 1990.
\item W.F. Lunnon. Counting polyominoes. In A. O. L. Atkin and B. J. Birch, editors, \emph{Computers in Number Theory}, pages 347--372. Academic Press, 1971.
\item W.F. Lunnon. Counting hexagonal and triangular polyominoes. In R. C. Read, editor, \emph{Graph Theory and Computing}, pages 87--100. Academic Press, 1972.
\item W.F. Lunnon. Counting multidimensional polyominoes. \emph{Comput. J.}, 18(4):366--367, 1975.
\item S. Mertens. Lattice animals: a fast enumeration algorithm and new perimeter polyominals. \emph{J. Statist. Phys.}, 58(5-6):1095--1108, 1990.
\item S. Mertens and M.E. Lautenbacher. Counting lattice animals: a parallel attack. \emph{J. Statist. Phys.}, 66(1-2):669--678, 1992.
\item J.P. Nadal, B. Derrida, and J. Vannimenus. Directed lattice animals in 2 dimensions: numerical and exact resultats. \emph{J. Physique}, 43:1561--1574, 1982.
\item \op{40}J.-G. Penaud. \emph{Arbres et Animaux}. PhD thesis, Université Bordeaux I, May 1990.
\item G. Pólya. On the number of certain lattice polygons. \emph{J. Combin. Theory}, 6:102--105, 1969.
\item V. Privman and N.M. \v{S}vrakić. Exact generating function for fully directed compact lattice animals. \emph{Phys. Rev. Lett.}, 60:1107--1109, 1988.
\item R.C. Read. Contributions to the cell growth problem. \emph{Canad. J. Math.}, 14:1--20, 1962.
\item R.C. Read. Some applications of computers in graph theory. In L. W. Beineke and R. J. Wilson, editors, \emph{Selected Topics in Graph Theory}, pages 417--444. Academic Press, 1978.
\item A.D. Rechnitzer. \emph{Some problems in the counting of lattice animals, polyominoes, polygons and walks}. PhD thesis, University of Melbourne, August 2000.
\item D.H. Redelmeier. Counting polyominoes: yet another attack. \emph{Discrete Math.}, 36(2):191--203, 1981.
\item N.J.A. Sloane. The on-line encyclopedia of integer sequences. published electronically at \texttt{http://www.research.att.com/} \texttt{njas/sequences/}, 2001.
\item N.J.A. Sloane. The on-line encyclopedia of integer sequences. \emph{Notices Amer. Math. Soc.}, 50(8):912--915, 2003.
\item I. Stewart. \emph{Die Reise nach Pentagonien - 16 mathematische Kurzgeschichten}. dtv, 1995.
\item R.A. Sulanke. Three recurrences for parallelogram polyominoes. \emph{J. Differ. Equations Appl.}, 5(2):155--176, 1999.
\item P.J. Torbijn. Polyiamonds. \emph{J. Rec. Math.}, 2:216--227, 1969.
\item L. Turban. Lattice animals on a staircase and fibonacci numbers. \emph{J. Phys. A}, 33:2587--2595, 2000.
\item W.J. Tzeng and K.Y. Lin. Exact solution of the row-convex polygon generating function for the checkerboard lattice. \emph{Internat. J. Modern Phys. B}, 5:2551--2562, 1991.
\item \op{41}M. Vöge and A.J. Guttmann. On the number of hexagonal polyominoes. (in preparation).
\item M. Vöge, A.J. Guttmann, and I. Jensen. On the number of benzenoid hydrocarbons. \emph{J. Chem. Inf. Comput. Sci.}, 42:456--466, 2002.
\item S.G. Whittington and C.E. Soteros. Lattice animals: rigorous results and wild guesses. In G. R. Grimmett and D. J. A. Welsh, editors, \emph{Disorder in physical systems: a volume in honour of J. M. Hammersley}. Clarendon Press, 1990.
\item D. Zeilberger. The umbral transfer-matrix method iii, counting animals. \emph{New York J. of Mathematics}, 7:223--231, 2001.
\end{enumerate}
\endgroup

\begingroup
\renewcommand{\chaptername}{Appendix}
\renewcommand{\thechapter}{\Alph{chapter}}
\renewcommand{\theHchapter}{app.\Alph{chapter}}
\setcounter{chapter}{0}
\chapter{Exact numbers of polyominoes}
\op{43}Since I am generally interested in enumerating of polyominoes the bibliog\-raphy, with most
entries concerning enumeration of polyominoes, will be followed by the, at least to me, known
exact numbers of some kinds of poly\-ominoes.

When we talk about enumeration of combinatorial objects we must distin\-guish wether we only
\textit{count} or \textit{construct} these objects. From a practical point of view the
construction of combinatorial objects is more worthy than the pure counting. Several authors
try to extend counting techniques to con\-struction techniques. In the case of polyominoes one
was only able to count polyominoes by an explicit construction of all polyominoes for a long
time. The paper of I.~G.~Enting [51] is regarded as a breakthrough. His methods were applied
and extended by several authors [115, 116]. The general method is named \textit{Finite Lattice
Method} and for polyominoes on the square lattice a specialized algorithm is called
\textit{Jensens algorithm} (also implemented by D.~Knuth).

In this context I would like to mention N.J.A. Sloane's marvellous \textbf{Online Encyclopedia
of Integer Sequences} [108, 109]. This archive contains over 92.000 integer sequences and
numerous references. Suppose you are working \op{44}on a topic where an integer sequence is
involved. Calculating the first few terms and using the Look-Up interface of the Online
Encyclopedia of Integer Sequences might give you the next terms, the name, references,
generating functions,\dots\,. Since there is a steady progress in the enumeration of
poly\-ominoes we cite the corresponding sequences of [108] to give the reader the chance of
getting the latest numbers.

Before we give the numbers we would like to encourage all mathematical authors to support this
archive by contributing the integer sequences from their mathematical work. The author himself
has submitted and extended over 600 sequences for this archive.

\section{Number of square polyominoes}

\begin{table}[H]\centering\small\setlength{\tabcolsep}{4pt}
\begin{tabular}{|l r|l r|l r|}\hline
n & A000105(n) & n & A000105(n) & n & A000105(n)\\\hline
0 & 1 & 10 & 4.655 & 20 & 2.870.671.950\\
1 & 1 & 11 & 17.073 & 21 & 11.123.060.678\\
2 & 1 & 12 & 63.600 & 22 & 43.191.857.688\\
3 & 2 & 13 & 238.591 & 23 & 168.047.007.728\\
4 & 5 & 14 & 901.971 & 24 & 654.999.700.403\\
5 & 12 & 15 & 3.426.576 & 25 & 2.557.227.044.764\\
6 & 35 & 16 & 13.079.255 & 26 & 9.999.088.822.075\\
7 & 108 & 17 & 50.107.909 & 27 & 39.153.010.938.487\\
8 & 369 & 18 & 192.622.052 & 28 & 153.511.100.594.603\\
9 & 1.285 & 19 & 742.624.232 &  & \\
\hline\end{tabular}
\caption{A000105 Polyominoes or square animals.}\end{table}

\op{45}\begin{table}[H]\centering\footnotesize\setlength{\tabcolsep}{4pt}
\begin{tabular}{|l r|l r|}\hline
n & A001168(n) & n & A001168(n)\\\hline
1 & 1 & 29 & 4.820.975.409.710.116\\
2 & 2 & 30 & 18.946.775.782.611.174\\
3 & 6 & 31 & 74.541.651.404.935.148\\
4 & 19 & 32 & 293.560.133.910.477.776\\
5 & 63 & 33 & 1.157.186.142.148.293.638\\
6 & 216 & 34 & 4.565.553.929.115.769.162\\
7 & 760 & 35 & 18.027.932.215.016.128.134\\
8 & 2.725 & 36 & 71.242.712.815.411.950.635\\
9 & 9.910 & 37 & 281.746.550.485.032.531.911\\
10 & 36.446 & 38 & 1.115.021.869.572.604.692.100\\
11 & 135.268 & 39 & 4.415.695.134.978.868.448.596\\
12 & 505.861 & 40 & 17.498.111.172.838.312.982.542\\
13 & 1.903.890 & 41 & 69.381.900.728.932.743.048.483\\
14 & 7.204.874 & 42 & 275.265.412.856.343.074.274.146\\
15 & 27.394.666 & 43 & 1.092.687.308.874.612.006.972.082\\
16 & 104.592.937 & 44 & 4.339.784.013.643.393.384.603.906\\
17 & 400.795.844 & 45 & 17.244.800.728.846.724.289.191.074\\
18 & 1.540.820.542 & 46 & 68.557.762.666.345.165.410.168.738\\
19 & 5.940.738.676 & 47 & 272.680.844.424.943.840.614.538.634\\
20 & 22.964.779.660 & 48 & 1.085.035.285.182.087.705.685.323.738\\
21 & 88.983.512.783 & 49 & 4.319.331.509.344.565.487.555.270.660\\
22 & 345.532.572.678 & 50 & 17.201.460.881.287.871.798.942.420.736\\
23 & 1.344.372.335.524 & 51 & 68.530.413.174.845.561.618.160.604.928\\
24 & 5.239.988.770.268 & 52 & 273.126.660.016.519.143.293.320.026.256\\
25 & 20.457.802.016.011 & 53 & 1.088.933.685.559.350.300.820.095.990.030\\
26 & 79.992.676.367.108 & 54 & 4.342.997.469.623.933.155.942.753.899.000\\
27 & 313.224.032.098.244 & 55 & 17.326.987.021.737.904.384.935.434.351.490\\
28 & 1.228.088.671.826.973 & 56 & 69.150.714.562.532.896.936.574.425.480.218\\
\hline\end{tabular}
\caption{A001168 Fixed polyominoes with $n$ cells.}\end{table}

\clearpage
\section{Number of polyiamonds}
\op{46}\begin{table}[H]\centering\small\setlength{\tabcolsep}{4pt}
\begin{tabular}{|l r|l r|l r|}\hline
n & A000577(n) & n & A000577(n) & n & A000577(n)\\\hline
1 & 1 & 11 & 1.186 & 21 & 41.835.738\\
2 & 1 & 12 & 3.334 & 22 & 121.419.260\\
3 & 1 & 13 & 9.235 & 23 & 353.045.291\\
4 & 3 & 14 & 26.166 & 24 & 1.028.452.717\\
5 & 4 & 15 & 73.983 & 25 & 3.000.800.627\\
6 & 12 & 16 & 211.297 & 26 & 8.769.216.722\\
7 & 24 & 17 & 604.107 & 27 & 25.661.961.260\\
8 & 66 & 18 & 1.736.328 & 28 & 75.195.166.667\\
9 & 160 & 19 & 5.000.593 &  & \\
10 & 448 & 20 & 14.448.984 &  & \\
\hline\end{tabular}
\caption{A000577 Triangular polyominoes (or polyiamonds) with $n$ cells (turning over is allowed, holes are allowed, must be connected along edges).}\end{table}

\begin{table}[H]\centering\small\setlength{\tabcolsep}{4pt}
\begin{tabular}{|l r|l r|l r|}\hline
n & A001420(n) & n & A001420(n) & n & A001420(n)\\\hline
1 & 2 & 11 & 14.016 & 21 & 501.994.070\\
2 & 3 & 12 & 39.169 & 22 & 1.456.891.547\\
3 & 6 & 13 & 110.194 & 23 & 4.236.446.214\\
4 & 14 & 14 & 311.751 & 24 & 12.341.035.217\\
5 & 36 & 15 & 886.160 & 25 & 36.009.329.450\\
6 & 94 & 16 & 2.529.260 & 26 & 105.229.462.401\\
7 & 250 & 17 & 7.244.862 & 27 & 307.942.754.342\\
8 & 675 & 18 & 20.818.498 & 28 & 902.338.712.971\\
9 & 1.838 & 19 & 59.994.514 &  & \\
10 & 5.053 & 20 & 173.338.962 &  & \\
\hline\end{tabular}
\caption{A001420 Fixed 2-dimensional triangular-celled animals with $n$ cells.}\end{table}

\section{Number of polyhexes}
\op{47}\begin{table}[H]\centering\small\setlength{\tabcolsep}{4pt}
\begin{tabular}{|l r|l r|l r|}\hline
n & A000228(n) & n & A000228(n) & n & A000228(n)\\\hline
1 & 1 & 8 & 1.448 & 15 & 76.581.875\\
2 & 1 & 9 & 6.572 & 16 & 372.868.101\\
3 & 3 & 10 & 30.490 & 17 & 1.822.236.628\\
4 & 7 & 11 & 143.552 & 18 & 8.934.910.362\\
5 & 22 & 12 & 683.101 & 19 & 43.939.164.263\\
6 & 82 & 13 & 3.274.826 & 20 & 216.651.036.012\\
7 & 333 & 14 & 15.796.897 &  & \\
\hline\end{tabular}
\caption{A000228 Hexagonal polyominoes.}\end{table}

\begin{table}[H]\centering\small\setlength{\tabcolsep}{4pt}
\begin{tabular}{|l r|l r|}\hline
n & A001207(n) & n & A001207(n)\\\hline
1 & 1 & 19 & 527.266.673.134\\
2 & 3 & 20 & 2.599.804.551.168\\
3 & 11 & 21 & 12.849.503.756.579\\
4 & 44 & 22 & 63.646.233.127.758\\
5 & 186 & 23 & 315.876.691.291.677\\
6 & 814 & 24 & 1.570.540.515.980.274\\
7 & 3.652 & 25 & 7.821.755.377.244.303\\
8 & 16.689 & 26 & 39.014.584.984.477.092\\
9 & 77.359 & 27 & 194.880.246.951.838.595\\
10 & 362.671 & 28 & 974.725.768.600.891.269\\
11 & 1.716.033 & 29 & 4.881.251.640.514.912.341\\
12 & 8.182.213 & 30 & 24.472.502.362.094.874.818\\
13 & 39.267.086 & 31 & 122.826.412.768.568.196.148\\
14 & 189.492.795 & 32 & 617.080.993.446.201.431.307\\
15 & 918.837.374 & 33 & 3.103.152.024.451.536.273.288\\
16 & 4.474.080.844 & 34 & 15.618.892.303.340.118.758.816\\
17 & 21.866.153.748 & 35 & 78.679.501.136.505.611.375.745\\
18 & 107.217.298.977 &  & \\
\hline\end{tabular}
\caption{A001207 Fixed hexagonal polyominoes with $n$ cells.}\end{table}

\section{Number of Benzenoids}
\op{48}In A.3 the numbers of polyhexes, polyominoes on the honeycomb lattice, were given. If we
disallow these polyominoes to have holes we get another important (especially in chemistry)
discrete structure - the \textit{benzenoids} [30, 31, 67].

\begin{table}[H]\centering\small\setlength{\tabcolsep}{4pt}
\begin{tabular}{|l r|l r|}\hline
n & A018190(n) & n & A018190(n)\\\hline
1 & 1 & 19 & 41.892.642.772\\
2 & 1 & 20 & 205.714.411.986\\
3 & 3 & 21 & 1.012.565.172.403\\
4 & 7 & 22 & 4.994.807.695.197\\
5 & 22 & 23 & 24.687.124.900.540\\
6 & 81 & 24 & 122.238.208.783.203\\
7 & 331 & 25 & 606.269.126.076.178\\
8 & 1.435 & 26 & 3.011.552.839.015.720\\
9 & 6.505 & 27 & 14.980.723.113.884.739\\
10 & 30.086 & 28 & 74.618.806.326.026.588\\
11 & 141.229 & 29 & 372.132.473.810.066.270\\
12 & 669.584 & 30 & 1.857.997.219.686.165.624\\
13 & 3.198.256 & 31 & 9.286.641.168.851.598.974\\
14 & 15.367.577 & 32 & 46.463.218.416.521.777.176\\
15 & 74.207.910 & 33 & 232.686.119.925.419.595.108\\
16 & 359.863.778 & 34 & 1.166.321.030.843.201.656.301\\
17 & 1.751.594.643 & 35 & 5.851.000.265.625.801.806.530\\
18 & 8.553.649.747 &  & \\
\hline\end{tabular}
\caption{A018190 Number of planar simply-connected polyhexes with $n$ hexagons.}\end{table}

\op{49}\begin{table}[H]\centering\small\setlength{\tabcolsep}{4pt}
\begin{tabular}{|l r|l r|}\hline
n &  & n & \\\hline
1 & 1 & 19 & 502.709.028.125\\
2 & 3 & 20 & 2.468.566.918.644\\
3 & 11 & 21 & 12.150.769.362.815\\
4 & 44 & 22 & 59.937.663.454.017\\
5 & 186 & 23 & 296.245.438.278.258\\
6 & 813 & 24 & 1.466.858.366.128.911\\
7 & 3.640 & 25 & 7.275.229.222.292.218\\
8 & 16.590 & 26 & 36.138.633.393.334.038\\
9 & 76.663 & 27 & 179.768.675.964.165.939\\
10 & 358.195 & 28 & 895.425.672.624.735.867\\
11 & 1.688.784 & 29 & 4.465.589.678.921.947.602\\
12 & 8.022.273 & 30 & 22.295.966.620.155.816.954\\
13 & 38.351.973 & 31 & 111.439.693.993.112.940.196\\
14 & 184.353.219 & 32 & 557.558.620.919.353.655.115\\
15 & 890.371.070 & 33 & 2.792.233.438.943.251.452.902\\
16 & 4.318.095.442 & 34 & 13.995.852.369.729.891.369.431\\
17 & 21.018.564.402 & 35 & 70.212.003.186.716.473.817.832\\
18 & 102.642.526.470 &  & \\
\hline\end{tabular}
\caption{Fixed Benzenoids with $n$ cells.}\end{table}

\section{Number of 3-dimensional polyominoes}
\begin{table}[H]\centering\small\setlength{\tabcolsep}{4pt}
\begin{tabular}{|l r|l r|l r|}\hline
n & A000162(n) & n & A000162(n) & n & A000162(n)\\\hline
1 & 1 & 6 & 166 & 11 & 2.522.522\\
2 & 1 & 7 & 1.023 & 12 & 18.598.427\\
3 & 2 & 8 & 6.922 & 13 & 138.462.649\\
4 & 8 & 9 & 48.311 &  & \\
5 & 29 & 10 & 346.543 &  & \\
\hline\end{tabular}
\caption{A000162 3-dimensional polyominoes (or polycubes) with $n$ cells.}\end{table}

\op{50}\begin{table}[H]\centering\small\setlength{\tabcolsep}{4pt}
\begin{tabular}{|l r|l r|l r|}\hline
n & A001931(n) & n & A001931(n) & n & A001931(n)\\\hline
1 & 1 & 7 & 23.502 & 13 & 3.322.769.321\\
2 & 3 & 8 & 162.913 & 14 & 24.946.773.111\\
3 & 15 & 9 & 1.152.870 & 15 & 188.625.900.446\\
4 & 86 & 10 & 8.294.738 & 16 & 1.435.074.454.755\\
5 & 534 & 11 & 60.494.549 & 17 & 10.977.812.452.428\\
6 & 3.481 & 12 & 446.205.905 &  & \\
\hline\end{tabular}
\caption{A001931 Fixed 3-dimensional polyominoes with $n$ cells; lattice animals in the simple cubic lattice (6 nearest neighbors), face-connected cubes.}\end{table}

\section{Number of polyominoes on Archimedean tessellations}
The numbers given in this section are all taken from [14]. The eight Archimedean tessellations
are depicted in Figure A.1 to A.8 where the cyclic sequences $(p_1,p_2,\dots,p_q)$ represent
the lists of the numbers of sides of all polygons sur\-rounding any vertex in this order. In the
tables $n$ denotes the number of cells and $a(n)$ denotes the number of free polyominoes with
$n$ cells on the given tessellation.

\op{51}\begin{figure}[H]\centering\scalebox{0.8}{\csname tess1\endcsname}\caption{(3,3,3,4,4).}\end{figure}

\begin{table}[H]\centering\small\setlength{\tabcolsep}{4pt}
\begin{tabular}{|l r|l r|}\hline
n & a(n) & n & a(n)\\\hline
1 & 2 & 9 & 2.822\\
2 & 3 & 10 & 9.207\\
3 & 5 & 11 & 30.117\\
4 & 13 & 12 & 99.708\\
5 & 32 & 13 & 331.219\\
6 & 96 & 14 & 1.106.870\\
7 & 281 & 15 & 3.710.728\\
8 & 891 &  & \\
\hline\end{tabular}
\caption{(3,3,3,4,4).}\end{table}

\begin{figure}[H]\centering\scalebox{0.8}{\csname tess2\endcsname}\caption{(3,3,3,3,6).}\end{figure}

\begin{table}[H]\centering\small\setlength{\tabcolsep}{4pt}
\begin{tabular}{|l r|l r|l r|l r|}\hline
n & a(n) & n & a(n) & n & a(n) & n & a(n)\\\hline
1 & 3 & 5 & 69 & 9 & 8.943 & 13 & 1.345.840\\
2 & 3 & 6 & 228 & 10 & 31.164 & 14 & 4.758.782\\
3 & 7 & 7 & 762 & 11 & 108.840 &  & \\
4 & 23 & 8 & 2.594 & 12 & 382.063 &  & \\
\hline\end{tabular}
\caption{(3,3,3,3,6).}\end{table}

\op{52}\begin{figure}[H]\centering\scalebox{0.8}{\csname tess3\endcsname}\caption{(3,3,4,3,4).}\end{figure}

\begin{table}[H]\centering\small\setlength{\tabcolsep}{4pt}
\begin{tabular}{|l r|l r|}\hline
n & a(n) & n & a(n)\\\hline
1 & 2 & 9 & 2.161\\
2 & 2 & 10 & 6.690\\
3 & 4 & 11 & 20.881\\
4 & 10 & 12 & 65.593\\
5 & 28 & 13 & 207.171\\
6 & 79 & 14 & 657.301\\
7 & 233 & 15 & 2.093.785\\
8 & 705 &  & \\
\hline\end{tabular}
\caption{(3,3,4,3,4).}\end{table}

\begin{figure}[H]\centering\scalebox{0.8}{\csname tess4\endcsname}\caption{(3,4,6,4).}\end{figure}

\begin{table}[H]\centering\small\setlength{\tabcolsep}{4pt}
\begin{tabular}{|l r|}\hline
n & a(n)\\\hline
1 & 3\\
2 & 2\\
3 & 7\\
4 & 16\\
5 & 59\\
6 & 194\\
7 & 790\\
8 & 3.116\\
9 & 13.091\\
10 & 55.021\\
11 & 235.754\\
12 & 1.015.101\\
13 & 4.408.515\\
\hline\end{tabular}
\caption{(3,4,6,4).}\end{table}

\op{53}\begin{figure}[H]\centering\scalebox{0.8}{\csname tess5\endcsname}\caption{(3,6,3,6).}\end{figure}

\begin{table}[H]\centering\small\setlength{\tabcolsep}{4pt}
\begin{tabular}{|l r|}\hline
n & a(n)\\\hline
1 & 2\\
2 & 1\\
3 & 4\\
4 & 9\\
5 & 29\\
6 & 90\\
7 & 330\\
8 & 1.167\\
9 & 4.393\\
10 & 16.552\\
11 & 63.618\\
12 & 245.732\\
13 & 957.443\\
14 & 3.745.541\\
\hline\end{tabular}
\caption{(3,6,3,6).}\end{table}

\begin{figure}[H]\centering\scalebox{0.8}{\csname tess6\endcsname}\caption{(4,8,8).}\end{figure}

\begin{table}[H]\centering\small\setlength{\tabcolsep}{4pt}
\begin{tabular}{|l r|l r|}\hline
n & a(n) & n & a(n)\\\hline
1 & 2 & 7 & 1.914\\
2 & 2 & 8 & 9.645\\
3 & 7 & 9 & 50.447\\
4 & 21 & 10 & 266.992\\
5 & 90 & 11 & 1.432.165\\
6 & 388 &  & \\
\hline\end{tabular}
\caption{(4,8,8).}\end{table}

\op{54}\begin{figure}[H]\centering\scalebox{0.8}{\csname tess7\endcsname}\caption{(3,12,12).}\end{figure}

\begin{table}[H]\centering\small\setlength{\tabcolsep}{4pt}
\begin{tabular}{|l r|l r|l r|l r|}\hline
n & a(n) & n & a(n) & n & a(n) & n & a(n)\\\hline
1 & 2 & 4 & 35 & 7 & 5.949 & 10 & 1.541.542\\
2 & 2 & 5 & 173 & 8 & 37.198 &  & \\
3 & 8 & 6 & 983 & 9 & 237.762 &  & \\
\hline\end{tabular}
\caption{(3,12,12).}\end{table}

\op{55}\begin{figure}[H]\centering\scalebox{0.8}{\csname tess8\endcsname}\caption{(4,6,12).}\end{figure}

\begin{table}[H]\centering\small\setlength{\tabcolsep}{4pt}
\begin{tabular}{|l r|l r|l r|l r|}\hline
n & a(n) & n & a(n) & n & a(n) & n & a(n)\\\hline
1 & 3 & 4 & 49 & 7 & 7.796 & 10 & 1.697.278\\
2 & 3 & 5 & 255 & 8 & 45.876 & 11 & 10.472.378\\
3 & 14 & 6 & 1.327 & 9 & 278.002 &  & \\
\hline\end{tabular}
\caption{(4,6,12).}\end{table}

\chapter{Deutsche Zusammenfassung}
\begin{otherlanguage}{ngerman}
\op{57}Ein \textbf{Polyomino} ist eine über Kanten verbundene Vereinigung von Zellen im ebenen
Quadratgitter. Es gibt mindestens 3 unterschiedliche Möglichkeiten zu definieren, wann 2
Polyominoes als äquivalent betrachtet werden sollen. Man bezeichnet diese als fixe Polyominoes
wenn äquivalente Polyominoes durch Verschiebungen auseinander hervorgehen, als chirale
Polyominoes wenn äquivalente Polyominoes durch Verschiebungen oder Drehungen auseinander
hervorgehen und man bezeichnet sie als freie Polyominoes wenn äquivalente Polyominoes durch
Verschiebungen, Drehungen oder Spiegelungen auseinander hervorgehen. In der Literatur werden
sie auch manchmal \textbf{animals} genannt, oder man spricht vom
\textbf{Zellwachstums-Problem} [81, 104]. Für den Ursprung von Polyominoes zitiere ich in freier
Übersetzung Klarner [82]: ``Polyominoes haben eine lange Geschichte, die bis zum Anfang des 20.
Jahrhunderts zurück geht. Aber einer breitern Öffentlichkeit bekannt gemacht wurden sie
zunächst von Solomon Golomb [66-73] und Martin Gardner in seinen Kolumnen des
\textit{Scientific American}.'' Um die abstrakt definierten Polyominoes zu veranschaulichen sind
in der Graphik 1.1 auf Seite 1 die Poly\-ominoes aus höchstens fünf Quadraten dargestellt.

Es gibt mehrere Verallgemeinerungen von Polyominoes, z.B. Polyiamonds (kantenbenachbarte
Vereinigungen von gleichseitigen Einheitsdreiecken) [13, 64, 70, 96, 112], Polyhexes
(kantenbenachbarte Vereinigungen von regulären Einheitssechsecken) [11, 63, 64, 96],
Polyabolos (kantenbenachbarte Vereini\op{58}gungen von rechtwinkligen gleichschenkligen
Einheitsdreiecken) [63], Poly\-cubes (flächenbenachbarte Vereinigungen von Einheitswürfeln)
[3, 97], usw. Des Weiteren kann man Polyominoes als Vereinigung von Zellen auf den
Archimedischen Parkettierungen [14] definieren. In dieser Arbeit betrachten wir
$d$-dimensionale Polyominoes als flächenbenachbarte Vereinigung von $d$-dimensionalen
Einheitswürfeln. Falls nicht anders erwähnt, sind mit dem Terminus Polyominoes die freien
Polyominoes gemeint.

Bevor die Sätze dieser Arbeit aufgelistet werden, sollen noch ein paar An\-wendungen und
Probleme von Polyominoes genannt werden. Der Ausdruck Zellwachstums-Problem suggeriert
Anwendungen in Medizin und Biologie. Polyominoes sind nützlich für das \textit{Ising Model}
[32] mit dem man z.B. Nerven\-netzwerke, Vogelschwärme, schlagende Herzzellen, Atome,
Proteinfaltungen, Membrane, soziales Verhalten, usw. modellieren kann. Weitere Anwendungen
liegen auf dem Gebiet der Chemie und der Physik. Als Probleme mit Polyominoes seien das
Abzählen von Polyominoes
[1,2,4,5,10,\allowbreak15-31,34-38,\allowbreak40-62,65,74,76,\allowbreak79,82-89,\allowbreak92,94,96-115,\allowbreak119,121-124,126]\probl{The numbers in this list follow the numbering of a bibliography that contains the
eight works of Golomb. For the printed bibliography, subtract 8 from every number above~73;
the exception is~79, which corresponds to [72].},
das Erzeugen von Poly\-ominoes [75, 77], Vollendungsspiele [11, 12, 13, 14, 70, 71] und
extremale Polyominoes [8, 69, 73, 85] erwähnt. Im Anhang A werden exakte Anzahlen für einige
Arten von Polyominoes aufgelistet.

Der Hauptteil dieser Arbeit handelt von Polyominoes mit maximalem Flächen\-inhalt der
konvexen Hülle. In [8] wurde gezeigt, daß der maximale Flächen\-inhalt der konvexen Hülle eines
Polyominoes aus $n$ Einheitsquadraten $n+\frac12\sfl{n-1}{2}\sfl{n}{2}$ beträgt. In dieser
Arbeit wird die Vermutung aus [8] für den $d$-dimensionalen Fall bewiesen.

\blk{Satz 1} Das $d$-dimensionale Volumen der konvexen Hülle einer flächenbe\-nachbarten
Vereinigung von $n$ Einheitshyperwürfeln ist höchstens
\[\sum_{I\subseteq\{1,\dots,d\}}\frac1{|I|!}\prod_{i\in I}\fl{\frac{n-2+i}{d}}\,.\]

Die Autoren von [8] fragten auch nach der Anzahl von verschiedenen Poly\-ominoes aus $n$
Quadraten mit maximalem Flächeninhalt der konvexen Hülle.

\op{59}\blk{Satz 2} Die Anzahl $c_2(n)$ von Polyominoes im $\mathbb R^2$ mit maximalem
Flächeninhalt der konvexen Hülle, bestehend aus $n$ Einheitsquadraten, ist gegeben durch
\begin{align*}
n\equiv0 \pmod 4:\ c_2(n)&=\frac{n^3-2n^2+4n}{16},\\
n\equiv1 \pmod 4:\ c_2(n)&=\frac{n^3-2n^2+13n+20}{32},\\
n\equiv2 \pmod 4:\ c_2(n)&=\frac{n^3-2n^2+4n+8}{16},\\
n\equiv3 \pmod 4:\ c_2(n)&=\frac{n^3-2n^2+5n+8}{32}.
\end{align*}

Wenn man den maximalen Flächeninhalt der konvexen Hülle kennt, kann man fragen welche
Flächeninhalte möglich sind. Für den zweidimensionalen Fall wird die Situation vollständig
durch den nächsten Satz beschrieben.

\blk{Satz 3} Die Existenz eines zweidimensionalen Polyomino bestehend aus $n$ Zellen mit einer
Fläche $\alpha=n+\frac m2$ der konvexen Hülle ist gegeben für $m\in\mathbb N_0$,
$0\le m\le\sfl{n-1}{2}\sfl n2$ ausgeschlossen $m=1$ falls $n+1$ eine Primzahl ist.
\end{otherlanguage}

\endgroup
\chapter*{Index}\addcontentsline{toc}{chapter}{Index (of the thesis)}\markboth{INDEX}{INDEX}
\op{60}{\small\itshape Page numbers refer to the original; see the numbers in the margin.\par}
\medskip
\begin{minipage}[t]{0.55\textwidth}\raggedright\setlength{\parskip}{0pt}
\newcommand{\sub}{\hspace*{2em}}
achievement games, 3, 58\\
animals, 1, 57\\
archimedean tessellation, 2, 50, 58\\
\sub (3,12,12), 54\\
\sub (3,3,3,3,6), 51, 52\\
\sub (3,3,3,4,4), 51\\
\sub (3,3,4,3,4), 52\\
\sub (3,4,6,4), 52\\
\sub (3,6,3,6), 53\\
\sub (4,6,12), 55\\
\sub (4,8,8), 53\\[6pt]
benzenoids, 48, 49\\[6pt]
cell-growth problem, 1, 2, 57\\
convex hull, 3, 4, 6--8, 10--13, 15,\\
\sub\sub 20--22, 26, 27, 29, 30, 58, 59\\[6pt]
finite lattice method, 43\\[6pt]
ising model, 2, 58\\[6pt]
Jensens algorithm, 43\\[6pt]
polyabolos, 2, 57\\
polyhexes, 2, 29, 47, 57\\
polyiamonds, 2, 29, 46\\
polyominoes, vii, 57\\
\sub chiral, 1, 57\\
\sub extremal, 3, 11, 13, 29, 58\\
\sub fixed, viii, 1, 57
\end{minipage}\hfill
\begin{minipage}[t]{0.4\textwidth}\raggedright
\hspace*{2em}free, 1, 57\\
\hspace*{2em}generating, 2, 58\\
\hspace*{2em}order, viii\\
\hspace*{2em}origin, 1, 57\\
polycubes, 2, 49, 50, 58
\end{minipage}

\part{Beyond the thesis}
\renewcommand{\thefootnote}{\arabic{footnote}}
\setcounter{chapter}{0}
\renewcommand{\thechapter}{II}
\renewcommand{\theHchapter}{partB.\arabic{chapter}}
\renewcommand{\thesection}{\thechapter.\arabic{section}}
\addtocontents{toc}{\protect\begingroup\protect\renewcommand\protect\numberline[1]{}}
\chapter{Developments and open questions}
\addtocontents{toc}{\protect\endgroup}
Part~II was written with intensive AI support (Claude). The author has looked at everything critically and considers all
that is reported here worthwhile, but the \emph{new} results (the proofs and computations that
go beyond the literature and Part~I) have \emph{not} yet been checked as intensively as is
required for a scientific publication. Computer checks were made, but they do not replace
human refereeing. This part is therefore meant above all as a \emph{source of inspiration}.
Natural next steps are generalizations, simpler arguments, a clearer view of the underlying
techniques, and answers to the obvious follow-up questions. The subject is very visual, and
some of it is accessible to non-mathematicians as well, possibly with the help of AI tools.
Each statement should be read as one of: proved here, taken from the literature, verified by computer,
or conjectured; the text says which. Statements that something is not known or not in the literature refer to a literature search up to December 2026 (journals, arXiv, zbMATH), and are not repeated below.

\subsection*{Reading guide}
\emph{Contents.}
\begin{itemize}
\item \textbf{II.1} explains the three techniques of the thesis and its successors (potential function, Minkowski sums, spanning trees) and compares what each of them achieves for squares, triangles and hexagons.
\item \textbf{II.2--II.3} relate Part~I to the journal article that grew out of it (numbering, what changed) and prove a corrected growth bound in one lemma of the thesis.
\item \textbf{II.4--II.6} put the results in context: segments, curves and connected sets in the plane and in higher dimensions (Bezdek--Bra\ss--Harborth, Siegel, Gori, Tilli), polycubes in dimension $d$, and which areas and volumes of convex hulls occur at all.
\item \textbf{II.7--II.9} treat the other regular cells: polyhexes (hexagons), polyiamonds (triangles) and general regular $k$-gons.
\item \textbf{II.10} treats the opposite question, \emph{minimum} convex hulls, for polyhexes.
\item \textbf{II.11} lists open problems; \textbf{II.12} (an appendix) proves a perimeter bound for minimum hulls of polyhexes, and \textbf{II.13} collects the computational evidence.
\end{itemize}
\emph{Main findings.} Each item carries a tag: [proved here], [literature], [computer] (checked by computer for the range stated, not proved) or [conjecture].
\begin{itemize}
\item \emph{Polyominoes in every dimension.} [literature, completed here] The maximum comes from one short inductive lemma (Lemma~1 of Bezdek, Bra\ss{} and Harborth, whose proof is completed by Lemma~A below; the derivation of the $d$-dimensional bound from it, Proposition~C, is proved here), which can equally be read as a statement about connected systems of axis-parallel segments; for segments in arbitrary directions the planar case is settled by Siegel.
\item \emph{Hexagons.} [literature] The conjecture of the article \cite{Kurz08} is too large by $\frac16$ for $3\mid n$; the maximum $\frac16\lceil n^2+\frac{14}3n\rceil$ is attained uniquely (Gaur, a preprint; the uniqueness is sketched in II.7 and computer-checked for $n\le16$). [proved here] A new proof by a potential function. [computer] The maximum was checked up to $n=16$, the step inequality of the potential proof up to $n=11$.
\item \emph{Triangles.} [proved here] The maximum is $\lfloor\frac{n^2+10n+4}{12}\rfloor$, by a potential function that removes dominoes and cherries rather than single cells; in the equality cases the cell graph is a tree. [proved here] The extremal members of this family are listed and counted: their number is a quasi-polynomial in $n$ for $n=13$ and $n\ge15$; for $n\ge18$ no other position of an extra cell is extremal, and extremal figures have at most four leaves. [computer] That every extremal figure is a straight middle row with up to four arms, possibly plus one extra cell (the family $H$), was checked for $6\le n\le72$; [conjecture] this holds for all $n$ (reduced to two conjectures).
\item \emph{The three techniques} play different roles: for squares the potential function alone gives the bound and the complete list of extremal figures; for hexagons Minkowski sums and trees give the bound and the uniqueness, and a potential function can be repaired to give the bound; for triangles the potential must be built from larger pieces. For regular $k$-gons with $k\ne3,4,6$ only a tree argument gives bounds.
\item \emph{Minimum hulls.} For squares and triangles the minimum is $n$, attained by the convex animals (elementary). For polyhexes [proved here] the minimizers are described by lattice hexagons, with one number-theoretic exceptional case (this uses Dickson's theorem [literature]; without it the description is verified for $n\lesssim5\cdot10^{11}$); [computer] the counts of minimizers were checked for all $n\le10^6$; [proved here] the list of $n$ with a unique minimizer is complete; this rests on a class number identity, derived from Eichler's theory of optimal embeddings in a quaternion order [literature], and on the classification of imaginary quadratic orders of class number at most $2$ [literature].
\item \emph{Open.} Counting extremal polycubes in $d\ge3$, exact maxima for other $k$-gons, segment systems in $d\ge3$, \dots; see Section~\ref{sec:open}.
\end{itemize}

\Needspace{14\baselineskip}
\subsection*{Known values at a glance}
Areas are in units of one cell, and $n$ is the number of cells.
\begin{center}\small
\begin{tabular}{p{1.9cm}|p{4.9cm}|p{5.1cm}|p{1.3cm}}
cells & maximum & minimum & where\\\hline
squares, cubes, $d\ge2$ & $\sum_{I}\frac1{|I|!}\prod_{i\in I}\lfloor\frac{n-2+i}d\rfloor$; [proved] Part~I (sketch for $d\ge3$), complete proof: Proposition~C (II.4); \cite{BBH94} ($d=2$); for $d=2$: $n+\frac12\lfloor\frac{n-1}2\rfloor\lfloor\frac n2\rfloor$ & $n$ & II.4, II.5\\\hline
triangles & $\lfloor\frac{n^2+10n+4}{12}\rfloor$; [proved here] & $n$ & II.8\\\hline
hexagons & $\frac16\lceil n^2+\frac{14}3n\rceil$; [literature] \cite{Gaur26}, proof by a potential here & $n+\frac{\lambda(n)}6$ with $\lambda(n)=\lceil\sqrt{12n-3}\rceil-3$, except $+\frac16$ in the exceptional case (b) (smallest $n=121$); [proved here] & II.7, II.10\\\hline
regular $k$-gons & $\gamma_kn^2+O(n)$ ($k$ even); only bounds for odd $k$ & open (apart from $k=3,4,6$) & II.9
\end{tabular}
\end{center}
The values for $n\le10$ (maximum for the three shapes; minimum for hexagons):
\begin{center}\small
\begin{tabular}{l|cccccccccc}
$n$ & 1 & 2 & 3 & 4 & 5 & 6 & 7 & 8 & 9 & 10\\\hline
squares, max & $1$ & $2$ & $3\tfrac{1}{2}$ & $5$ & $7$ & $9$ & $11\tfrac{1}{2}$ & $14$ & $17$ & $20$\\
triangles, max & $1$ & $2$ & $3$ & $5$ & $6$ & $8$ & $10$ & $12$ & $14$ & $17$\\
hexagons, max & $1$ & $2\tfrac{1}{3}$ & $3\tfrac{5}{6}$ & $5\tfrac{5}{6}$ & $8\tfrac{1}{6}$ & $10\tfrac{2}{3}$ & $13\tfrac{2}{3}$ & $17$ & $20\tfrac{1}{2}$ & $24\tfrac{1}{2}$\\
hexagons, min & $1$ & $2\tfrac{1}{3}$ & $3\tfrac{1}{2}$ & $4\tfrac{2}{3}$ & $5\tfrac{5}{6}$ & $7$ & $8$ & $9\tfrac{1}{6}$ & $10\tfrac{1}{3}$ & $11\tfrac{1}{3}$\\
\end{tabular}
\end{center}
(Computer checks of all entries: Section~\ref{sec:evidence}.)

\subsection*{Notation and terminology}
\emph{Terminology.} A \emph{polyform} (also called animal) is an edge-to-edge connected union of cells of a regular tiling: polyominoes (squares), polycubes (cubes), polyiamonds (triangles), polyhexes (hexagons). Counts of ``figures'' are up to translation and the symmetries of the lattice unless ``fixed'' is said. Counting sequences are quoted by their OEIS numbers (A001931 fixed polycubes, A000577 free polyiamonds, A001207 fixed polyhexes, A000055 trees, A122133 polyominoes with maximum hull). ``Extremal'' means maximum hull area, except in Section~\ref{sec:min}, where the minimizers are meant.

Some letters have a local meaning; the section where each is defined is given.
\begin{center}\small
\begin{tabular}{p{2.6cm}|p{9.5cm}}
$\operatorname{conv}P$ & convex hull of the union $P$ of the cells\\
$a_i$ & number of edges of a spanning tree in direction $i$, $\sum a_i=n-1$ (II.1)\\
$\triangle$ & the unit triangle (cell of a polyiamond) (II.1, II.8)\\
$A_3(n)$ & maximum hull area of a polyiamond with $n$ cells (II.8); $F(n)$ is the same value in the proofs of II.8, but $F(D)$ in II.10 is a different function\\
$\Psi(S,T)$, $\Phi_3(T)$ & potentials for polyiamonds, $\Psi\le\Phi_3$ (II.8)\\
$\operatorname{wd}(S)$, $w_k(S)$ & width terms of the polyhex potential (II.7)\\
$M_k(n)$, $\gamma_k$ & maximum area for $k$-gons and its leading constant (II.9)\\
$p_{\min}(n)$, $\lambda(n)$ & minimum perimeter of a polyhex, $p_{\min}=2\lambda+6$, $\lambda=\lceil\sqrt{12n-3}\rceil-3$ (II.10)\\
$D$, $F(D)$, $G(D)$, $H(D)$ & discriminant $h^2-12n+3$, counting functions for lattice hexagons and minimizers, and the Hurwitz class number (II.10)\\
$H(m;\dots)$ & family of extremal polyiamonds (II.8); in II.10, $H(D)$ is the Hurwitz class number\\
$\sigma$, $\varsigma$ & in II.8, $\sigma=x+y$ in lattice coordinates and $\varsigma$ the slack $\Psi-\operatorname{area}$ of $H(m;\dots)$; elsewhere $\sigma$ has local meanings (signs in II.7, a permutation in the congruence lemma of II.8, an auxiliary sum in II.10)\\
\end{tabular}
\end{center}

\section{Three techniques at a glance}\label{sec:techniques}
Three ideas recur in the proofs of this part. They are introduced here once, so that the sections
below can refer to them; the table afterwards says where each is used for squares ($k=4$),
triangles ($k=3$) and hexagons ($k=6$).

\textbf{(P) Potential (bounding) function.} Describe a cell animal by a few counters (in
Part~I the dimensions $l_i$ of the bounding box and the numbers $v_i$ of cells that do not enlarge
it), add the cells one by one, and find a function $f$ of the counters such that every step
enlarges the hull by at most the increase of $f$. Then $f$ of the final counters bounds the hull,
and its maximum under $\sum(\text{counters})=n$ is the bound. The method is elementary and, being
inductive, also yields the structure of the extremal animals (Lemma~3.1 and Theorem~2 of Part~I),
but it needs a clever $f$ and a careful check of \emph{every} possible step.

\textbf{(M) Minkowski sums.} The union of the cells is $P=V+Q$ with $V$ the set of cell centres
and $Q$ one cell (for polyiamonds, where cells are triangles, we write $\triangle$ for the unit triangle), so $\operatorname{conv}P=\operatorname{conv}V+Q$. Volumes and areas of
Minkowski sums are given by mixed volumes, which for a segment or a cell reduce to projections
(Cavalieri) or widths. Support functions are additive under Minkowski addition. This turns the
hull of $P$ into the hull of the point set $V$ plus explicit correction terms.

\textbf{(T) Spanning trees.} Fix a spanning tree of the cell adjacency graph. Its edges are
unit segments in a few directions, and only the numbers $a_i$ of edges in direction $i$
matter ($a_1+\dots+a_d=n-1$). The hull of $V$ is then bounded by the hull of a connected system
of segments with prescribed lengths, which is the problem of Section~\ref{sec:segments}. The
bound is a function of $(a_i)$ that is maximized when the $a_i$ differ by at most one; equality
forces equality in every step for \emph{every} spanning tree.

\begin{center}\small
\begin{tabular}{p{1.4cm}|p{3.9cm}|p{3.9cm}|p{3.9cm}}
 & squares, $k=4$ & triangles, $k=3$ & hexagons, $k=6$\\\hline
(P) & Part~I: $f(l_1,l_2,v_1,v_2)$; bound and all extremal polyominoes. & Single cells fail ($n=4$, Section~\ref{sec:iamond}); pieces of a tree work. & Possible after a repair (Section~\ref{sec:hex}): induction over leaves.\\\hline
(M) & $\operatorname{vol}(K+Q)=\sum_J\operatorname{vol}\pi_JK$, every $d$ (Sections~\ref{sec:segments}, \ref{sec:cubes}). & Support functionals $M_\varphi$; area of $K+\triangle$. & $P+H$ is a zonotope; for minima $K=Q+H_0$.\\\hline
(T) & Numbers $a_i$ of edges; equality criterion for all~$d$ (Section~\ref{sec:cubes}). & Edges ``supplied'' by down cells; basis of $A_3(n)$. & Gaur: $\operatorname{area}P\le\frac12(ab+bc+ca)$; uniqueness.
\end{tabular}
\end{center}

\emph{Remarks.} (1) The explicit list and count of the extremal polyominoes (Theorem~2 of Part~I) come from (P) alone;
(T) with (M) gives the bound and an equality criterion in every dimension. (2) For $k=3,6$ all three techniques
are tied to the lattice: tree edges and widths use the three lattice directions. (3) For other regular $k$-gons
only (T) is available (Section~\ref{sec:kgons}).

\section{The publication that grew out of the thesis}\label{sec:paper}
The results of Part~I appeared as S.~Kurz, \emph{Convex hulls of polyominoes} \cite{Kurz08}. The article cites
the thesis as ``Master's thesis, Bayreuth, 2004''.

\Needspace{9\baselineskip}
\textbf{Correspondence of the numbering.}
\begin{center}
\begin{tabular}{ll|ll}
Part~I & article & Part~I & article\\\hline
Definition 2.1 & Definition 1 & Theorem 2 (counting) & Theorem 1\\
Lemma 2.2 & Lemma 1 & Conclusion 3.2 & Corollary 1\\
Lemma 2.3 & Theorem 3 & Theorem 3 (areas) & Theorem 2\\
Lemma 3.1 & Lemma 2 & Definition 2.7 & Definition 2\\
Theorem 1 ($d$ dimensions) & Theorem 4 & Lemma 2.8 & Lemma 3\\
Definition 2.4 ($f_3$) & Example 2 & Lemma 4.3 + Conclusion 4.4 & Lemma 4
\end{tabular}
\end{center}
Omitted in the article: the separate treatment of $d=3$ (Lemmas~2.5, 2.6, including
the remark on the choice of the $v_i$ under projection), Lemmas~4.1, 4.2 and 4.5, the
case analysis of Chapter~3 (replaced by ``a short calculation applying the lemma of
Cauchy--Frobenius''), the preface and the appendices, and from Chapter~5 the semicircle conjecture for $k\ge6$, the
proposal on polyhexes with minimum convex hull and minimum perimeter, and the remark
on polyiamonds. New in the article:
Example~1 (the tuples of the $2\times3$ rectangle), a figure of all extremal polyominoes
with $n\le6$, the values $c_2(1),\dots,c_2(45)$ (OEIS A122133; they agree with Theorem~2
of Part~I, and the generating function of Conclusion~3.2 produces them as coefficients of
$x^n$), and Conjectures~1 and~2 below.

\textbf{Proofs.} The proofs of Lemma~1, Theorem~3, Lemma~3 and Theorem~4 are the proofs
of Part~I, almost word for word. Theorem~2 is now stated as an equivalence (the
necessity was already proved in the thesis), and the constructions for large $m$ are
rearranged: Construction~4 is stated for $n\ge5$, and Constructions~5 and~6 of the thesis
are replaced by three constructions (Figure~9 of the article) for
$m=\lfloor\frac{n^2-2n-6}4\rfloor,\lfloor\frac{n^2-2n-2}4\rfloor,\lfloor\frac{n^2-2n+2}4\rfloor$,
the last value being the maximum $\lfloor\frac{n-1}2\rfloor\lfloor\frac n2\rfloor$.

\textbf{Conjectures and open problems in the article.}
\begin{itemize}
\item \emph{Conjecture~1.} Every $d$-dimensional polyomino $P$ with maximum volume of
the convex hull has $v_1=\dots=v_d=0$ and contains a sub-polyomino $P'$ of height~$1$ in
some direction~$i$ whose projection along~$i$ has maximum volume with parameters
$l_1,\dots,l_{i-1},l_{i+1},\dots,l_d$, such that $P$ is $P'$ plus at most two orthogonal
linear arms. (The article remarks that $v_i=0$ and the maximality of sub-polyominoes and
projections follow from the proof of Theorem~4.) See Section~\ref{sec:cubes}.
\item \emph{Conjecture~2.} The area of the convex hull of $n$ edge-connected regular
unit hexagons is at most $\frac16\bigl\lfloor n^2+\frac{14}3n+1\bigr\rfloor$ (in units
of one hexagon). It holds, but is not attained for $3\mid n$ (Section~\ref{sec:hex}).
\item Open: describe and count the polyominoes with maximum volume for $d\ge3$; a
version of Theorem~2 (possible areas) for $d\ge3$ (see Section~\ref{sec:areas}); the maximum area of the convex hull of
connected edge-to-edge packings of $n$ regular $k$-gons, for which the methods of
Section~2 ``might be applicable''.
\end{itemize}

\subsection*{Corrections collected}\label{sec:errata}
All known errors and imprecisions in the thesis, the article \cite{Kurz08} and the other sources used here. Details are in the places indicated; footnotes in Part~I (marked ``Note'') carry the thesis items.
\begin{itemize}
\Needspace{4\baselineskip}
\item \textbf{Thesis (Part~I).}
\begin{enumerate}
\item The box of heptomino tiles claims order $77$; the order of this heptomino is $76$ (Dahlke, 1989). (Preface, footnote there.)
\item The printed bibliography lacks the eight works of Golomb as entries [66]--[73]; for the numbers in the Introduction and in Appendix~B subtract $8$ from every number above $73$ ($79$ is the exception, it corresponds to [72]).
\item Lemma 2.2\,(ii): ``less than $\frac{l_2-1}2$'' must read ``at most'' (Section~\ref{sec:growth}). Repeated in Lemma~1\,(ii) of the article.
\item Construction~1 for odd $n$: the union of the value sets is $\{1,\dots,2n-8\}$. Repaired in the article.
\item Figure of the small examples for $m=2n-7$: the example meant for $n=8$ has $9$ cells; an example with $8$ cells is given in the footnote there. Figure~7 of the article repeats the four examples and does not say that the general construction needs $n\ge9$, so $n=8$, $m=9$ is not covered there either.
\item Construction~3: $n-2b-2\ge b$ is equivalent to $b\le\frac{n-2}3$, not $\frac n3$; no consequence. The article states only $n-2b-2\ge b$.
\item Conclusion~4.4: the bound on $m$ is weaker than intended (the correct one comes from Theorem~1). Repeated in Lemma~4 of the article, although its proof says that $v\ge n$ and that the upper bound comes from Theorem~4 ($=$ Theorem~1).
\item Prospect: the proposed inclusion ``minimum hull $\Rightarrow$ minimum perimeter'' for polyhexes is false; the smallest counterexample has $n=121$ (Section~\ref{sec:min}).
\item Prospect: the semicircle conjecture for $k\ge6$ is right only in a limiting sense (Section~\ref{sec:kgons}).
\end{enumerate}
\item \textbf{New slips of the article.} The maximum area is printed as $n+\lfloor\frac{n-1}2\rfloor\lfloor\frac n2\rfloor$, without the factor $\frac12$ (introduction, start of Section~2, Theorem~3; its proof and the range of $m$ in Theorem~2 are correct); Theorem~4 says ``is'' for ``is at most''; the proof of Lemma~3 cites Theorem~3 for Lemma~1. The hexagon formula of Conjecture~2 is too large by $\frac16$ for $3\mid n$ (Section~\ref{sec:hex}).
\item \textbf{Other sources.} The abstract of \cite{BBH94} omits the factor $\frac12$ in the planar bound (Section~\ref{sec:segments}). Steffanov\'a's bound for polyiamonds (Theorem~12) is false from $n=4$ (Section~\ref{sec:iamond}); the justification of her hexagon bound $n+\frac n6$ (Theorem~21) is wrong, though the bound holds (Section~\ref{sec:min}). For Gori's theorem and the case $n=d+1$ see Section~\ref{sec:segments}: the maximizer is shown, uniqueness is not.
\end{itemize}

\section{The growth of the area in Lemma 2.2}\label{sec:growth}
In case~(ii) of the proof of Lemma~2.2 the growth of the area is said to be less than
$\frac{l_2-1}{2}$. Equality is possible. This section proves the bound with ``at most''
and shows that nothing else in the thesis' treatment of the plane is affected.

Let $Q_{\mathrm{new}}$ be a new square added to a polyomino $P$ next to a square $N$ of $P$, say with
$N$ the left neighbour of $Q_{\mathrm{new}}$, and let $H$ be the height of $P\cup Q_{\mathrm{new}}$ (which equals the
height of $P$).

\textbf{Proposition.} (a) The area of the convex hull grows by at most $1+\frac{H-1}{2}$.
(b) If the width $l_1$ of the bounding box does not increase (for instance, if the column of
$Q_{\mathrm{new}}$ already contains a square of $P$), it grows by at most $\frac{H-1}{2}$.

\emph{Proof.} Let $C$ be the set of lower left corners of the cells of $P$, $c_N\in C$ that of $N$
and $c=c_N+e_1$ that of $Q_{\mathrm{new}}$. By Lemma~B (Section~\ref{sec:segments}) for $d=2$,
$\operatorname{area}\operatorname{conv}P=\operatorname{area}\operatorname{conv}C+(l_1-1)+(H-1)+1$.
Adding $Q_{\mathrm{new}}$ leaves $H$ unchanged and raises $l_1$ by at most $1$, and by $0$ in case (b).
Since $\operatorname{conv}(C\cup\{c\})=\operatorname{conv}\bigl(\operatorname{conv}C\cup[c_N,c_N+e_1]\bigr)$,
Lemma~A of Section~\ref{sec:segments} (with $d=2$, $u=e_1$, $s=1$) bounds the growth of $\operatorname{area}\operatorname{conv}C$ by half
the length $H-1$ of the projection of $\operatorname{conv}C$ to the $y$-axis.\hfill$\square$

Equality in (b) occurs, e.g., for a column of $H$ squares with one square attached to the right of
its top square, when $Q_{\mathrm{new}}$ is attached to the right of its bottom square.

\textbf{Corollary.} For every order in which the polyomino can be built, and every admissible
choice of the index $i$ whose $v_i$ is increased,
$\text{area of the convex hull}\le f_2(l_1,l_2,v_1,v_2)-v_1-v_2$.

\emph{Proof.} Induction on $n$. When $l_1$ or $l_2$ increases, $f_2$ increases by at least
the bound in (a). When $v_1$ increases, $f_2$ increases by $1+\frac{l_2-1}2+\frac{v_2}2$,
which exceeds the bound in (b) by at least $1$; the case of $v_2$ is symmetric.\hfill$\square$

\textbf{Consequences.} The proof of Lemma~3.1 uses two facts from Lemma~2.2, and both remain
true. First, a polyomino with maximum area satisfies $v_1=v_2=0$: otherwise its area is smaller
than $f_2$ of its parameters, which is at most the maximum. Second, every connected
sub-polyomino $P'$ of an extremal polyomino has area $f_2(l_1',l_2',0,0)$: the polyomino can be
built starting with $P'$, and the difference between $f_2$ and the area never decreases on the
way. Hence the correction does not affect Lemma~3.1, Theorem~2 or Conclusion~3.2.

\section{Segments, curves and connected sets}\label{sec:segments}

Throughout, $\operatorname{vol}_d$ is Lebesgue measure, $\operatorname{conv}$ the
convex hull and $\mathcal H^1$ length.

\subsection*{The results of Bezdek, Bra\ss{} and Harborth}
K.~Bezdek, P.~Bra\ss{} and H.~Harborth \cite{BBH94} prove:

\emph{Lemma~1 (BBH).} If $S\subseteq\mathbb R^d$ is a connected union of finitely many
segments, each parallel to a coordinate axis, and the segments parallel to $e_i$ have
total length $l_i$, then $\operatorname{vol}_d\operatorname{conv}S\le\frac1{d!}\,l_1\cdots l_d$.

\emph{Theorem~1 (BBH).} Consequently, if the total length is $1$, then
$\operatorname{vol}_d\operatorname{conv}S\le\frac1{d^d d!}$, attained by $d$ orthogonal
segments of length $\frac1d$ with a common endpoint.

\emph{Theorem~2 (BBH).} A polyomino with $n$ cells in the plane has convex hull of area
at most $n+\frac12\sfl{n-1}2\sfl n2$, and this is attained. \footnote{The factor $\frac12$ is missing in the abstract of the article, but present in Theorem~2 and its proof.}

They conjectured the bound
$1+\sum_{\emptyset\neq I\subseteq\{1,\dots,d\}}\frac1{|I|!}\prod_{i\in I}\sfl{n-2+i}{d}$
for polyominoes in $\mathbb R^d$, which is Theorem~1 of Part~I (there the empty set is
included in the sum and contributes the~$1$). The proof of Theorem~2 in the article
is a case analysis that removes a cell from the leftmost column; it does not use
Lemma~1.

\subsection*{Lemma 1 implies the polyomino bound in every dimension}
The following short argument derives Theorem~1 of Part~I directly from Lemma~1 (BBH).
Neither Part~I nor \cite{Kurz08} uses this route.

\textbf{Lemma A.} Let $Y\subseteq\mathbb R^d$ be compact and convex, $q\in Y$, $u$ a unit
vector, $s>0$ and $Y'$ the orthogonal projection of $Y$ onto $u^\perp$. Then
$\operatorname{vol}_d\operatorname{conv}\bigl(Y\cup[q,q+su]\bigr)\le\operatorname{vol}_dY+\frac sd\operatorname{vol}_{d-1}Y'$.

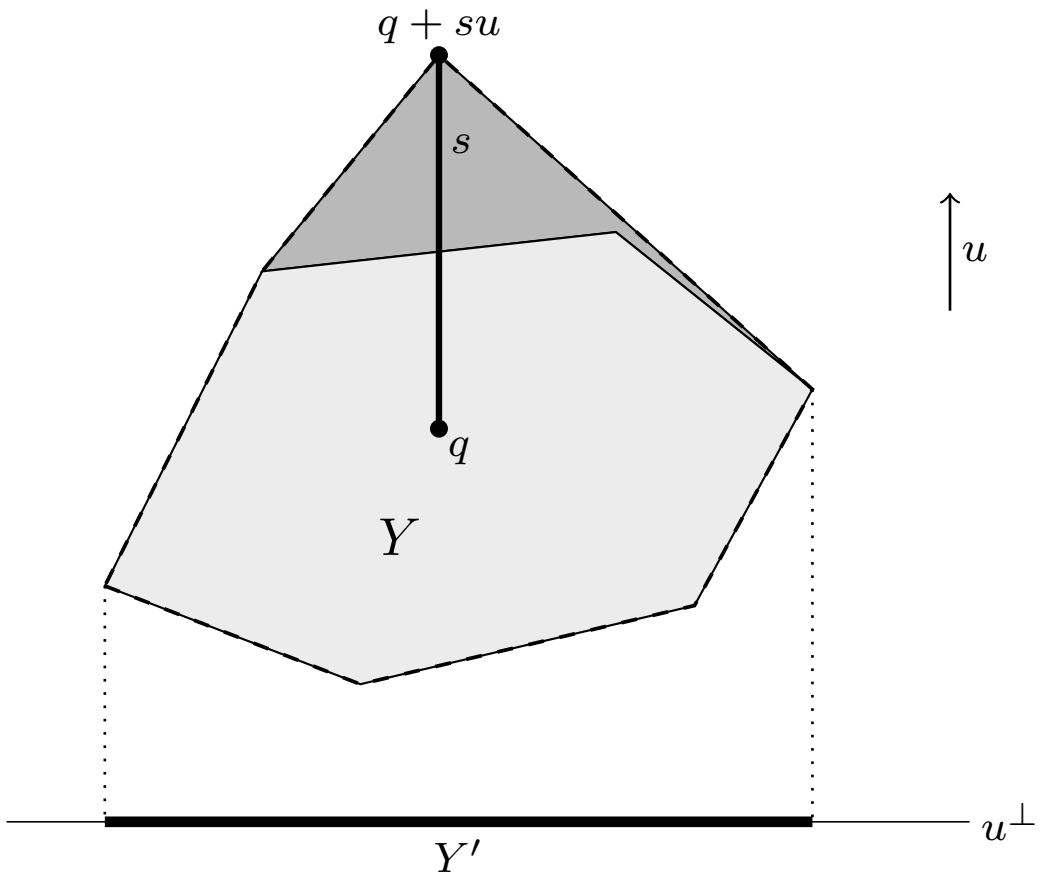
\begin{figure}[htbp]\centering
\begin{tikzpicture}[scale=1.3]
\path[fill=gray!55,draw=black,line width=0.4pt] (3.600,1.500) -- (1.700,3.200) -- (0.800,2.100) -- (2.600,2.300) -- cycle;
\path[fill=gray!15,draw=black,line width=0.4pt] (0.000,0.500) -- (1.300,0.000) -- (3.000,0.400) -- (3.600,1.500) -- (2.600,2.300) -- (0.800,2.100) -- cycle;
\path[draw=black,dashed,line width=0.7pt] (0.000,0.500) -- (1.300,0.000) -- (3.000,0.400) -- (3.600,1.500) -- (1.700,3.200) -- (0.800,2.100) -- cycle;
\draw[line width=1.2pt] (1.700,1.300) -- (1.700,3.200);
\fill (1.700,1.300) circle (1.3pt) node[font=\scriptsize,below right,inner sep=1.5pt] {$q$};
\fill (1.700,3.200) circle (1.3pt) node[font=\scriptsize,above,inner sep=2pt] {$q+su$};
\node[font=\scriptsize,right,inner sep=2pt] at (1.700,2.750) {$s$};
\node[font=\small] at (1.500,0.750) {$Y$};
\draw[->,line width=0.5pt] (4.300,1.900) -- (4.300,2.500) node[font=\scriptsize,right,inner sep=2pt,pos=0.5] {$u$};
\draw[dotted,line width=0.5pt] (0.000,0.500) -- (0.000,-0.700);
\draw[dotted,line width=0.5pt] (3.600,1.500) -- (3.600,-0.700);
\draw[line width=0.3pt] (-0.500,-0.700) -- (4.400,-0.700) node[font=\scriptsize,right,inner sep=2pt] {$u^\perp$};
\draw[line width=2pt] (0.000,-0.700) -- (3.600,-0.700);
\node[font=\scriptsize,below,inner sep=3pt] at (1.800,-0.700) {$Y'$};
\end{tikzpicture}

\caption{Lemma~A for $d=2$. A convex polygon $Y$ (light), a point $q\in Y$ and the segment $[q,q+su]$ of length $s$ in the direction of the unit vector $u$. The convex hull of $Y\cup[q,q+su]$ (dashed) exceeds $Y$ by the dark region. Below, the orthogonal projection $Y'$ of $Y$ onto the line $u^\perp$ (thick). The lemma states $\operatorname{vol}_2\operatorname{conv}\bigl(Y\cup[q,q+su]\bigr)\le\operatorname{vol}_2Y+\frac s2\operatorname{vol}_1Y'$.}\label{fig:lemmaA}
\end{figure}

\emph{Proof.} (Figure~\ref{fig:lemmaA} shows the case $d=2$.) Write points as $(y,t)$ with $y\in u^\perp$, $t\in\mathbb R$, and
$Y=\{(y,t):y\in Y',\ a(y)\le t\le b(y)\}$ with $a$ convex and $b$ concave. Let
$q=(z,t_0)$ and $p=q+su=(z,t_0+s)$. Since $q\in Y$, $\operatorname{conv}(Y\cup[q,p])=
\operatorname{conv}(Y\cup\{p\})$ consists of the points $\lambda p+(1-\lambda)c$,
$c\in Y$, $\lambda\in[0,1]$, and its projection is again $Y'$ because $z\in Y'$. Fix such a
point over $y=\lambda z+(1-\lambda)w$, $w\in Y'$, with height
$\lambda(t_0+s)+(1-\lambda)t_c$, $a(w)\le t_c\le b(w)$. Concavity of $b$ and
$b(z)\ge t_0$ give
$\lambda(t_0+s)+(1-\lambda)t_c-b(y)\le\lambda(t_0+s-b(z))\le\lambda s$; convexity of $a$
and $a(z)\le t_0$ give $\lambda(t_0+s)+(1-\lambda)t_c\ge a(y)$. So above $y$ the
fibre of $\operatorname{conv}(Y\cup\{p\})$ exceeds that of $Y$ by at most $s\,(1-g(y))$, where $g$ is the gauge of $Y'$ with
centre $z$, since $\max\{\lambda:\ y\in\lambda z+(1-\lambda)Y'\}=1-g(y)$. As $\operatorname{vol}_{d-1}\{g\le r\}=r^{d-1}\operatorname{vol}_{d-1}Y'$,
$\int_{Y'}(1-g)=\int_0^1(1-r)^{d-1}\,dr\cdot\operatorname{vol}_{d-1}Y'=\frac1d\operatorname{vol}_{d-1}Y'$.
\hfill$\square$

Bezdek, Bra\ss{} and Harborth use this inequality without proof; it is also Theorem~3.2 of Gori's paper discussed below, where it is proved in a longer way. With Lemma~A their proof of Lemma~1 becomes complete. First subdivide the segments so that they meet only at endpoints; this changes neither the $l_i$ nor the union. Then delete edges of cycles, which does not change the hull. Finally remove a leaf segment of length $s$, say parallel to $e_d$, and apply induction to the rest of $S$ and to its projection along $e_d$, which is a connected axis-parallel system in $\mathbb R^{d-1}$ with lengths $l_1,\dots,l_{d-1}$:
$\operatorname{vol}_d\operatorname{conv}S\le\frac{l_1\cdots l_{d-1}(l_d-s)}{d!}+\frac sd\cdot\frac{l_1\cdots l_{d-1}}{(d-1)!}$.

\textbf{Lemma B.} For a convex body $K\subseteq\mathbb R^d$,
\[\operatorname{vol}_d(K+[0,1]^d)=\sum_{J\subseteq\{1,\dots,d\}}\operatorname{vol}_{|J|}\pi_JK,\]
where $\pi_J$ is the orthogonal projection to the coordinates in~$J$ and $\operatorname{vol}_0=1$. In particular
$\operatorname{vol}_d(\operatorname{conv}P)=\sum_J\operatorname{vol}_{|J|}(\operatorname{conv}\pi_JC)$ for a polyomino
$P=C+[0,1]^d$ with set of lower corners $C\subset\mathbb Z^d$.

\emph{Proof.} By Cavalieri, $\operatorname{vol}_d(K+[0,e_i])=\operatorname{vol}_dK+\operatorname{vol}_{d-1}\pi_{\hat\imath}K$,
where $\pi_{\hat\imath}$ forgets the $i$-th coordinate. Add $[0,e_1],\dots,[0,e_d]$ one after the other; as projection
commutes with Minkowski addition, induction gives the formula.\hfill$\square$

\textbf{Proposition C.} Let $P$ be a polyomino in $\mathbb R^d$ with $n$ cells and let
$T$ be a spanning tree of its cell adjacency graph, with $a_i$ edges parallel to $e_i$, so $a_1+\dots+a_d=n-1$. Then
\[\operatorname{vol}_d\operatorname{conv}P\le F(a):=\sum_{I\subseteq\{1,\dots,d\}}\frac1{|I|!}\prod_{i\in I}a_i
\le\sum_{I\subseteq\{1,\dots,d\}}\frac1{|I|!}\prod_{i\in I}\fl{\frac{n-2+i}{d}}\,.\]

\emph{Proof.} Draw $T$ with the lower corners as vertices and unit segments as edges; then
$\operatorname{conv}C=\operatorname{conv}T$ and $\pi_J\operatorname{conv}T=\operatorname{conv}\pi_JT$, where $\pi_JT$
is a connected axis-parallel system in $\mathbb R^J$ (edges in directions outside $J$ collapse to points) with
total length $a_j$ parallel to $e_j$. Lemma~B and Lemma~1 give the first inequality.
$F$ is an affine function of $a_i+a_j$ and $a_ia_j$ whose coefficients do not depend on $a_i,a_j$, and the
coefficient of $a_ia_j$ is at least $\frac12$. So if $a_j\ge a_i+2$, replacing $(a_i,a_j)$ by $(a_i+1,a_j-1)$
raises $F$ by at least $\frac12(a_j-a_i-1)>0$. Hence the maximum under $\sum a_i=n-1$ is attained exactly at the
balanced vectors, i.e.\ at $a_i=\sfl{n-2+i}{d}$ up to order (Hermite's identity).\hfill$\square$

The bound is attained by $d$ orthogonal arms attached to one cell, as noted by
Bezdek, Bra\ss{} and Harborth. Proposition~C uses the numbers $a_i$ of a spanning tree,
not the dimensions $l_i$ and the parameters $v_i$ of Part~I, so it does not by itself
give the exact characterization of extremal polyominoes needed for Theorem~2 of Part~I.
Conversely, Theorem~1 of Part~I implies Theorem~1 (BBH): approximate a connected
axis-parallel system of length $L$ by one with endpoints in $\frac1N\mathbb Z^d$, take
the cells of side $\frac1N$ centred at its grid points (at most $NL+1$ of them), and let
$N\to\infty$; the leading term of the bound is $\frac{n^d}{d^d d!}$.

\subsection*{Arbitrary directions: Siegel and Gori}
For segments of prescribed lengths in arbitrary directions the problem was raised by
A.~Bezdek and K.~Bezdek \cite{BB89}: find the polygonally connected arrangement of the segments whose
convex hull has maximal volume. They conjecture that in the plane the extremal arrangement is
the polygonal path of the segments inscribed in a semicircle (the order being arbitrary), and that
these paths are the only extremal ones except for three segments, where a star is also extremal.
They prove the conjecture for connected simple graphs with $n\ge4$ edges (their Theorem~1, by a variational argument). They also show, in $\mathbb R^d$ with $d\ge2$, that among connected simple graphs with $d+1$ edges the convex hull is largest for the
star whose centre is the orthocentre of the simplex spanned by its endpoints (their Theorem~2, whose proof is only sketched).

\emph{Plane.} A.~Siegel \cite{Siegel01} proves that for segments in $\mathbb R^2$ whose
union is connected, and even for a ``weakly connected'' sequence (each segment meets the
convex hull of the previous ones), the area of the convex hull is at most the area of the
largest polygon with the given segments as sides plus one free side, i.e.\ the polygonal
path of the segments inscribed in a semicircle with the free side as diameter.
Siegel's second paper \cite{Siegel02} answers the original Dido problem of Fejes T\'oth and Haj\'os, which is not about hulls: for an arbitrary finite set of segments the area \emph{enclosed} by them is at most that of the polygon inscribed in a circle (with a diameter replacing the longest side in the ``Dido exception'').

\emph{Higher dimensions.} M.~Gori \cite{Gori07} proves:
\begin{itemize}
\item existence of a maximizer for every $n\ge d\ge2$ and lengths $l_1,\dots,l_n$;
\item (Theorem 1.4) for a connected system $\Sigma=\bigcup_{i=1}^n[q_i,q_i+s_i]$,
\[\operatorname{vol}_d\operatorname{conv}\Sigma\le\frac1{d!}\sum_{i_1<\dots<i_d}|\det(s_{i_1},\dots,s_{i_d})|,\]
i.e.\ at most $\frac1{d!}$ times the volume of the zonotope $\sum_i[0,s_i]$
(Shephard's formula \cite{Shephard74}); for axis-parallel segments the right-hand side is
$\frac1{d!}l_1\cdots l_d$, so this contains Lemma~1 (BBH);
\item for $d=2$, $n=d$ and $n=d+1$ a maximizer that is an injective convex polygonal
curve (convex in Schoenberg's sense); for $n=d$ the maximum is $\frac1{d!}l_1\cdots l_d$
(mutually orthogonal segments from a common point); for $n=d+1$ a maximizer is the
star $\bigcup[0,s_i]$ with $0$ the orthocentre of the simplex
$\operatorname{conv}\{s_1,\dots,s_{d+1}\}$ (uniqueness is not shown), extending Theorem~2 of Bezdek and Bezdek (above), on which the proof relies.
\end{itemize}
\emph{Conjecture} (Gori 1.9): for all $n\ge d$ and all lengths some maximizer is the
support of an injective convex polygonal curve. It is open for $d\ge3$ and $n\ge d+2$.
Theorem~3.2 of Gori only needs the new segment to meet the convex hull of the earlier ones, so his proof of Theorem~1.4 applies verbatim to the ``weakly connected'' sequences of Siegel.

\subsection*{Connected sets and curves of given length: Tilli}
P.~Tilli \cite{Tilli10} proves for compact connected
$\Gamma\subseteq\mathbb R^d$ with $L=\mathcal H^1(\Gamma)<\infty$:
\begin{itemize}
\item ($d=2$) $\operatorname{vol}_2\operatorname{conv}\Gamma\le\frac{L^2}{2\pi}$, with equality
only for a semicircle;
\item ($d\ge2$) $\operatorname{vol}_d\operatorname{conv}\Gamma\le\frac1{(d!)^2}\int_\Gamma\!\cdots\!\int_\Gamma
|\nu(x_1)\wedge\dots\wedge\nu(x_d)|\,d\mathcal H^1(x_1)\cdots d\mathcal H^1(x_d)$,
$\nu$ a measurable unit tangent field; hence
$\operatorname{vol}_d\operatorname{conv}\Gamma\le\frac{L^d}{(d!)^2}$, which is not sharp;
\item $\operatorname{vol}_d\operatorname{conv}\Gamma\le\frac{\theta(d)}{(d!)^2}L^d$ with
$\theta(d)=\max_\mu\int|x_1\wedge\dots\wedge x_d|\,d\mu(x_1)\cdots d\mu(x_d)$ over
probability measures on $S^{d-1}$; $\theta(2)=\frac2\pi$.
\end{itemize}
For segments the integral bound reduces to Gori's Theorem 1.4. For axis-parallel
$\Gamma$ (direction measure on $\pm e_i$ with masses $l_i/L$) it gives
$\frac1{d!}l_1\cdots l_d$ again, so Lemma~1 (BBH), Gori's Theorem 1.4 and Tilli's
Theorem 1.2 form a chain of generalizations, and Theorem~1 (BBH) is the axis-parallel
case of Tilli's problem.

\subsection*{What is open}
\begin{itemize}
\item $d\ge3$, connected sets (or curves) of length $L$: the maximum of
$\operatorname{vol}_d\operatorname{conv}\Gamma/L^d$ is unknown. Among curves convex in
Schoenberg's sense the optimum is known (Nudel'man \cite{Nudelman75}); Zalgaller \cite{Zalgaller96} conjectured that it is
optimal among all curves, and Gori states, without proof and with reference to Nudel'man's theorems, that his Conjecture~1.9 would imply this (also for connected sets),
with value $\bigl(\pi^j\,j!(2j+1)!(2j+1)^{j+1/2}\bigr)^{-1}$ for $d=2j+1$ and
$\bigl((\pi j)^j(2j)!(2j-1)!!\bigr)^{-1}$ for $d=2j$. For $d=3$ this is $\frac1{18\sqrt3\,\pi}$, the ratio attained by Nudel'man's helix (one full turn, the longest helix arc that is still convex in Schoenberg's sense), in agreement with Tilli. For \emph{closed} curves convex in $\mathbb R^{2n}$ Schoenberg \cite{Schoenberg54} proved $L^{2n}\ge(2\pi n)^n\,n!\,(2n)!\operatorname{vol}\operatorname{conv}C$, with equality only for the curve $(\cos t,\sin t,\frac12\cos2t,\frac12\sin2t,\dots,\frac1n\cos nt,\frac1n\sin nt)$. Tilli's measure problem $\theta(d)$, $d\ge3$, is open; his
candidate measure for $d=3$ is not optimal: as he remarks in a note added in proof, the uniform measure on $S^2$ gives a larger value.
\item $d\ge3$, segments of prescribed (equal or unequal) lengths and $n\ge d+2$:
Gori's Conjecture~1.9. In the plane the bound is known (Siegel), and the uniqueness of the extremal arrangements is proved for connected simple graphs (Bezdek and Bezdek).
\item Axis-parallel segments are completely settled by Lemma~1, and polyominoes in all
dimensions by Theorem~1 of Part~I (or Proposition~C); the number of extremal
polyominoes for $d\ge3$ is the open part (Section~\ref{sec:cubes}).
\end{itemize}

\section{Polycubes in higher dimensions}\label{sec:cubes}
Write $x_i=(l_i-1)+v_i$. Then Definition~2.7 of Part~I takes the compact form
\[f_d(l_1,\dots,l_d,v_1,\dots,v_d)=\sum_{I\subseteq\{1,\dots,d\}}\frac{1}{|I|!}\prod_{i\in I}x_i\,.\]
\emph{Proof.} In Definition~2.7 the product $\prod_{i\in I}q_{b,i}$ depends only on the bits
$b_i$ with $i\in I$. Each choice of these bits occurs $2^{d-|I|}$ times, which cancels
the factor $2^{-(d-|I|)}$, and the sum over the remaining choices factorizes into
$\prod_{i\in I}x_i$.\hfill$\square$

In this notation equation~$(\dagger)$ of Part~I reads $n-1=\sum_i x_i$, and Theorem~1 says that
the maximum is attained when the $x_i$ differ by at most one. If the polyomino is built
cell by cell and every new cell is joined to one old neighbour, these joints form a
spanning tree of the cell adjacency graph, and $x_i$ is the number of its edges in
direction~$i$; conversely every spanning tree arises in this way.

\paragraph{Literature.} The article \cite{Kurz08} leaves ``the description and the enumeration of the polyominoes
with maximum convex hull'' for $d\ge3$ to the reader and states Conjecture~1 (Section~\ref{sec:paper}).

\paragraph{A complete proof of Theorem~1.} The proof of Lemmas~2.5 and~2.8 in Part~I is a
sketch: the decomposition of the new part of the hull into boxes, prisms and pyramids with
non-overlapping projections, and the assignment of the factors $1/k$, are asserted but not
proved, and case~(ii) is only said to be ``analog''. Proposition~C (Section~\ref{sec:segments})
is a complete proof of the same estimate; it also yields the extremal configurations.
As there, $C$ is the set of lower corners of the cells.

\textbf{Theorem 1 with equality.} Let $P$, $T$, $a$ be as in Proposition~C and $l_i$ the extent of $P$ in
direction~$i$ (as in Part~I). Equality holds throughout in Proposition~C if and only if (a) $\sum_i(l_i-1)=n-1$,
(b) $|l_i-l_j|\le1$ for all $i,j$, and (c) $\operatorname{vol}_{|I|}(\operatorname{conv}\pi_IC)=\frac1{|I|!}\prod_{i\in I}(l_i-1)$
for every $I$ with $|I|\ge2$.

\emph{Proof.} Call the hyperplanes $\{x_i=t+\frac12\}$ with $\min_{c\in C}c_i\le t<\max_{c\in C}c_i$ the \emph{levels} in direction~$i$; there are $l_i-1$ of them. Each level is crossed by an edge of the spanning tree parallel to $e_i$, so $l_i-1\le a_i$. Equality therefore forces
$a_i=l_i-1$ (the terms with $|I|=1$ in Lemma~B), balance (proof of Proposition~C) and~(c). Conversely, (a) and $l_i-1\le a_i$ give $a_i=l_i-1$, and then (b), (c) and Lemma~B give equality.\hfill$\square$

Condition~(a) says that the polyomino is \emph{tight}: then its adjacency graph is a tree,
and for every direction~$i$ and every level between two cells exactly one adjacency crosses
that level (two crossing adjacencies would lie in a common spanning tree, which would then
have more than $l_i-1$ edges in direction~$i$). Call $P$ \emph{perfect} if (a) and (c) hold
(without~(b)). Condition~(c) cannot be weakened; two examples for $d=3$ (cells given by lower corners).
For $|I|<d$ it does not follow from $I=\{1,2,3\}$: the tight balanced set ($n=6$)
\[\{(0,1,0),(1,1,0),(1,1,1),(2,0,1),(2,0,2),(2,1,1)\}\]
has $l-1=(2,1,2)$ and the full volume $\frac16\cdot2\cdot1\cdot2$, but its projection to the first and third coordinate has area less than $\frac12\cdot2\cdot2$.
Nor does $I=\{1,2,3\}$ follow from the planar cases: the tight set ($n=7$)
\[\{(0,1,0),(0,1,1),(1,0,1),(1,1,1),(1,1,2),(1,2,2),(2,0,1)\}\]
has $l-1=(2,2,2)$ and all three planar projections of maximum area, but the hull volume of the corners is $\frac76<\frac86$.

\textbf{Heredity.} Every tight $P$ with $n\ge2$ has a cell whose removal leaves a tight
polyomino with one $l_i$ smaller, namely a leaf that is the only cell of an extreme layer. To find it, cut $P$ along a level, choosing the cut so that one of the two sides has as few cells as possible. If that side had more than one cell, a level inside it would give a cut with an even smaller side. If $P$ is perfect, so is $P$ minus such a cell, since for $I\not\ni i$ the set $\pi_IC$ does not change, and for $I\ni i$ the two estimates of the leaf-removal step in the proof of Lemma~1 (Section~\ref{sec:segments}; Lemma~A, then Lemma~1 for the rest), applied to $\pi_IT$ and its leaf $\pi_Ip$, must be equalities. Hence all perfect
polyominoes are obtained from one cell by adding, one at a time, cells outside the current
bounding box and keeping~(c).

\textbf{Proposition (small $n$).} For $1\le n\le d+1$ the number of $d$-dimensional polyominoes with
maximum volume of the convex hull (up to all symmetries of the lattice) equals the number
of trees with $n$ unlabelled vertices ($1,1,1,2,3,6,11,23,\dots$, OEIS A000055).

\emph{Proof.} For $n-1\le d$ the balanced vectors have entries $0$ and $1$, so the extremal
polyominoes are the tight ones whose $n-1$ adjacencies have pairwise different directions.
For these, (c) is automatic: the corner vectors relative to a root are sums along tree paths
of distinct $\pm e_i$, so each $\pi_IC$ is the vertex set of a lattice simplex of volume
$\frac1{|I|!}$ (a unitriangular determinant) or lower dimensional with $\prod_{i\in I}a_i=0$.
Such a polyomino is determined by the abstract tree together with a direction and a sign
for each edge, and since the directions are distinct, a permutation of coordinates with
sign changes maps any two choices for isomorphic trees onto each other.\hfill$\square$

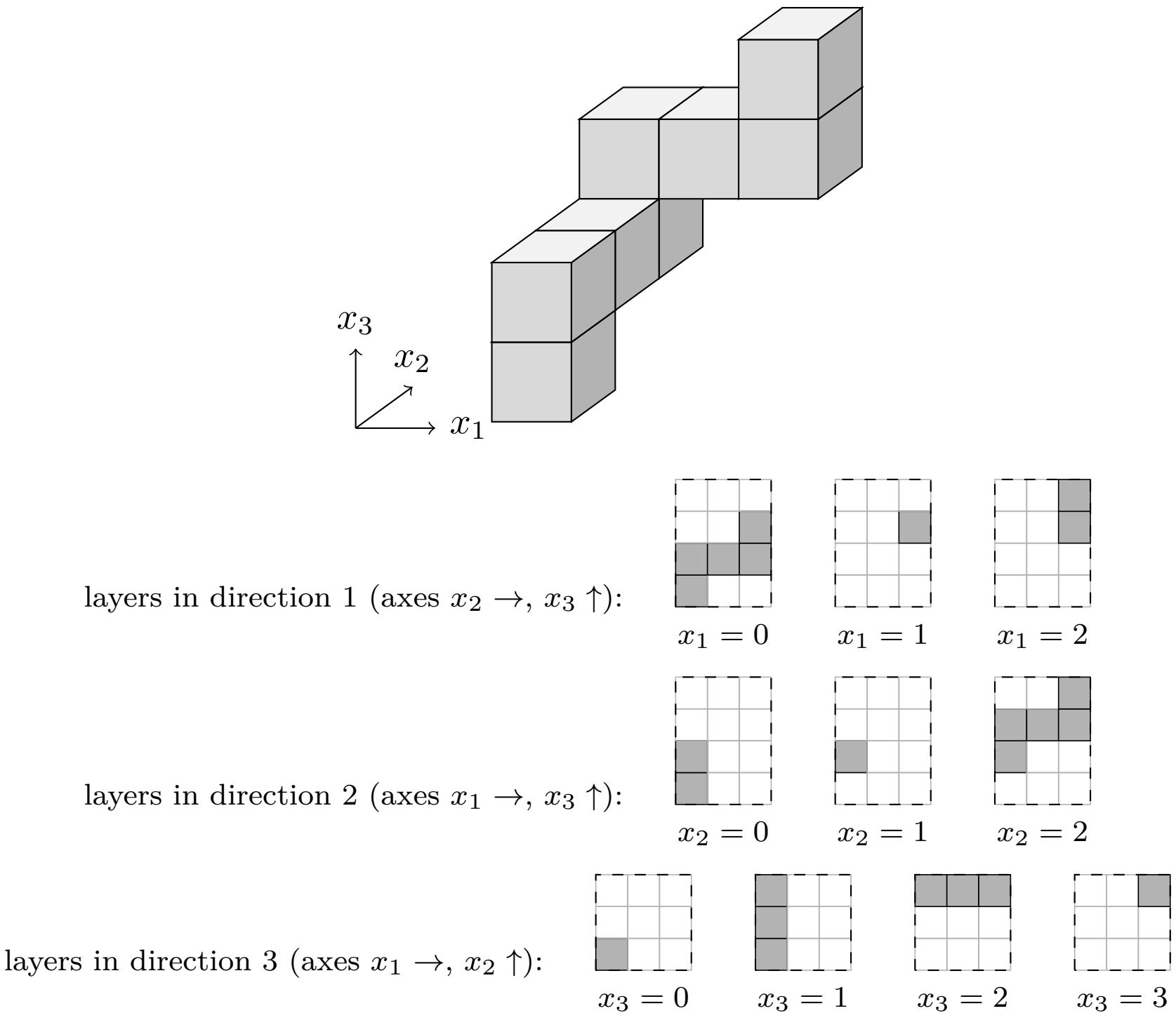
\begin{figure}[htbp]\centering
\begin{tikzpicture}[scale=0.75]
\path[fill=gray!30,draw=black] (1.1000,1.8000) -- (2.1000,1.8000) -- (2.1000,2.8000) -- (1.1000,2.8000) -- cycle;
\path[fill=gray!60,draw=black] (2.1000,1.8000) -- (2.6500,2.2000) -- (2.6500,3.2000) -- (2.1000,2.8000) -- cycle;
\path[fill=gray!10,draw=black] (1.1000,2.8000) -- (2.1000,2.8000) -- (2.6500,3.2000) -- (1.6500,3.2000) -- cycle;
\path[fill=gray!30,draw=black] (1.1000,2.8000) -- (2.1000,2.8000) -- (2.1000,3.8000) -- (1.1000,3.8000) -- cycle;
\path[fill=gray!60,draw=black] (2.1000,2.8000) -- (2.6500,3.2000) -- (2.6500,4.2000) -- (2.1000,3.8000) -- cycle;
\path[fill=gray!10,draw=black] (1.1000,3.8000) -- (2.1000,3.8000) -- (2.6500,4.2000) -- (1.6500,4.2000) -- cycle;
\path[fill=gray!30,draw=black] (0.5500,1.4000) -- (1.5500,1.4000) -- (1.5500,2.4000) -- (0.5500,2.4000) -- cycle;
\path[fill=gray!60,draw=black] (1.5500,1.4000) -- (2.1000,1.8000) -- (2.1000,2.8000) -- (1.5500,2.4000) -- cycle;
\path[fill=gray!10,draw=black] (0.5500,2.4000) -- (1.5500,2.4000) -- (2.1000,2.8000) -- (1.1000,2.8000) -- cycle;
\path[fill=gray!30,draw=black] (0.0000,0.0000) -- (1.0000,0.0000) -- (1.0000,1.0000) -- (0.0000,1.0000) -- cycle;
\path[fill=gray!60,draw=black] (1.0000,0.0000) -- (1.5500,0.4000) -- (1.5500,1.4000) -- (1.0000,1.0000) -- cycle;
\path[fill=gray!10,draw=black] (0.0000,1.0000) -- (1.0000,1.0000) -- (1.5500,1.4000) -- (0.5500,1.4000) -- cycle;
\path[fill=gray!30,draw=black] (2.1000,2.8000) -- (3.1000,2.8000) -- (3.1000,3.8000) -- (2.1000,3.8000) -- cycle;
\path[fill=gray!60,draw=black] (3.1000,2.8000) -- (3.6500,3.2000) -- (3.6500,4.2000) -- (3.1000,3.8000) -- cycle;
\path[fill=gray!10,draw=black] (2.1000,3.8000) -- (3.1000,3.8000) -- (3.6500,4.2000) -- (2.6500,4.2000) -- cycle;
\path[fill=gray!30,draw=black] (0.0000,1.0000) -- (1.0000,1.0000) -- (1.0000,2.0000) -- (0.0000,2.0000) -- cycle;
\path[fill=gray!60,draw=black] (1.0000,1.0000) -- (1.5500,1.4000) -- (1.5500,2.4000) -- (1.0000,2.0000) -- cycle;
\path[fill=gray!10,draw=black] (0.0000,2.0000) -- (1.0000,2.0000) -- (1.5500,2.4000) -- (0.5500,2.4000) -- cycle;
\path[fill=gray!30,draw=black] (3.1000,2.8000) -- (4.1000,2.8000) -- (4.1000,3.8000) -- (3.1000,3.8000) -- cycle;
\path[fill=gray!60,draw=black] (4.1000,2.8000) -- (4.6500,3.2000) -- (4.6500,4.2000) -- (4.1000,3.8000) -- cycle;
\path[fill=gray!10,draw=black] (3.1000,3.8000) -- (4.1000,3.8000) -- (4.6500,4.2000) -- (3.6500,4.2000) -- cycle;
\path[fill=gray!30,draw=black] (3.1000,3.8000) -- (4.1000,3.8000) -- (4.1000,4.8000) -- (3.1000,4.8000) -- cycle;
\path[fill=gray!60,draw=black] (4.1000,3.8000) -- (4.6500,4.2000) -- (4.6500,5.2000) -- (4.1000,4.8000) -- cycle;
\path[fill=gray!10,draw=black] (3.1000,4.8000) -- (4.1000,4.8000) -- (4.6500,5.2000) -- (3.6500,5.2000) -- cycle;
\draw[->] (-1.7100,-0.0800) -- (-0.7100,-0.0800) node[right] {\small $x_1$};
\draw[->] (-1.7100,-0.0800) -- (-0.9950,0.4400) node[above] {\small $x_2$};
\draw[->] (-1.7100,-0.0800) -- (-1.7100,0.9200) node[above] {\small $x_3$};
\end{tikzpicture}

\medskip
\mbox{\scriptsize layers in direction 1 (axes $x_2\to$, $x_3\uparrow$):}\quad \begin{tikzpicture}[scale=0.3,baseline=0pt]
\path[draw=gray!60,line width=0.3pt,fill=gray!60,draw=black] (0,0) rectangle ++(1,1);
\path[draw=gray!60,line width=0.3pt,fill=gray!60,draw=black] (0,1) rectangle ++(1,1);
\path[draw=gray!60,line width=0.3pt] (0,2) rectangle ++(1,1);
\path[draw=gray!60,line width=0.3pt] (0,3) rectangle ++(1,1);
\path[draw=gray!60,line width=0.3pt] (1,0) rectangle ++(1,1);
\path[draw=gray!60,line width=0.3pt,fill=gray!60,draw=black] (1,1) rectangle ++(1,1);
\path[draw=gray!60,line width=0.3pt] (1,2) rectangle ++(1,1);
\path[draw=gray!60,line width=0.3pt] (1,3) rectangle ++(1,1);
\path[draw=gray!60,line width=0.3pt] (2,0) rectangle ++(1,1);
\path[draw=gray!60,line width=0.3pt,fill=gray!60,draw=black] (2,1) rectangle ++(1,1);
\path[draw=gray!60,line width=0.3pt,fill=gray!60,draw=black] (2,2) rectangle ++(1,1);
\path[draw=gray!60,line width=0.3pt] (2,3) rectangle ++(1,1);
\draw[dashed] (0,0) rectangle (3,4);
\node[below] at (1.5,-0.1) {\scriptsize $x_1=0$};
\end{tikzpicture}\quad \begin{tikzpicture}[scale=0.3,baseline=0pt]
\path[draw=gray!60,line width=0.3pt] (0,0) rectangle ++(1,1);
\path[draw=gray!60,line width=0.3pt] (0,1) rectangle ++(1,1);
\path[draw=gray!60,line width=0.3pt] (0,2) rectangle ++(1,1);
\path[draw=gray!60,line width=0.3pt] (0,3) rectangle ++(1,1);
\path[draw=gray!60,line width=0.3pt] (1,0) rectangle ++(1,1);
\path[draw=gray!60,line width=0.3pt] (1,1) rectangle ++(1,1);
\path[draw=gray!60,line width=0.3pt] (1,2) rectangle ++(1,1);
\path[draw=gray!60,line width=0.3pt] (1,3) rectangle ++(1,1);
\path[draw=gray!60,line width=0.3pt] (2,0) rectangle ++(1,1);
\path[draw=gray!60,line width=0.3pt] (2,1) rectangle ++(1,1);
\path[draw=gray!60,line width=0.3pt,fill=gray!60,draw=black] (2,2) rectangle ++(1,1);
\path[draw=gray!60,line width=0.3pt] (2,3) rectangle ++(1,1);
\draw[dashed] (0,0) rectangle (3,4);
\node[below] at (1.5,-0.1) {\scriptsize $x_1=1$};
\end{tikzpicture}\quad \begin{tikzpicture}[scale=0.3,baseline=0pt]
\path[draw=gray!60,line width=0.3pt] (0,0) rectangle ++(1,1);
\path[draw=gray!60,line width=0.3pt] (0,1) rectangle ++(1,1);
\path[draw=gray!60,line width=0.3pt] (0,2) rectangle ++(1,1);
\path[draw=gray!60,line width=0.3pt] (0,3) rectangle ++(1,1);
\path[draw=gray!60,line width=0.3pt] (1,0) rectangle ++(1,1);
\path[draw=gray!60,line width=0.3pt] (1,1) rectangle ++(1,1);
\path[draw=gray!60,line width=0.3pt] (1,2) rectangle ++(1,1);
\path[draw=gray!60,line width=0.3pt] (1,3) rectangle ++(1,1);
\path[draw=gray!60,line width=0.3pt] (2,0) rectangle ++(1,1);
\path[draw=gray!60,line width=0.3pt] (2,1) rectangle ++(1,1);
\path[draw=gray!60,line width=0.3pt,fill=gray!60,draw=black] (2,2) rectangle ++(1,1);
\path[draw=gray!60,line width=0.3pt,fill=gray!60,draw=black] (2,3) rectangle ++(1,1);
\draw[dashed] (0,0) rectangle (3,4);
\node[below] at (1.5,-0.1) {\scriptsize $x_1=2$};
\end{tikzpicture}

\smallskip
\mbox{\scriptsize layers in direction 2 (axes $x_1\to$, $x_3\uparrow$):}\quad \begin{tikzpicture}[scale=0.3,baseline=0pt]
\path[draw=gray!60,line width=0.3pt,fill=gray!60,draw=black] (0,0) rectangle ++(1,1);
\path[draw=gray!60,line width=0.3pt,fill=gray!60,draw=black] (0,1) rectangle ++(1,1);
\path[draw=gray!60,line width=0.3pt] (0,2) rectangle ++(1,1);
\path[draw=gray!60,line width=0.3pt] (0,3) rectangle ++(1,1);
\path[draw=gray!60,line width=0.3pt] (1,0) rectangle ++(1,1);
\path[draw=gray!60,line width=0.3pt] (1,1) rectangle ++(1,1);
\path[draw=gray!60,line width=0.3pt] (1,2) rectangle ++(1,1);
\path[draw=gray!60,line width=0.3pt] (1,3) rectangle ++(1,1);
\path[draw=gray!60,line width=0.3pt] (2,0) rectangle ++(1,1);
\path[draw=gray!60,line width=0.3pt] (2,1) rectangle ++(1,1);
\path[draw=gray!60,line width=0.3pt] (2,2) rectangle ++(1,1);
\path[draw=gray!60,line width=0.3pt] (2,3) rectangle ++(1,1);
\draw[dashed] (0,0) rectangle (3,4);
\node[below] at (1.5,-0.1) {\scriptsize $x_2=0$};
\end{tikzpicture}\quad \begin{tikzpicture}[scale=0.3,baseline=0pt]
\path[draw=gray!60,line width=0.3pt] (0,0) rectangle ++(1,1);
\path[draw=gray!60,line width=0.3pt,fill=gray!60,draw=black] (0,1) rectangle ++(1,1);
\path[draw=gray!60,line width=0.3pt] (0,2) rectangle ++(1,1);
\path[draw=gray!60,line width=0.3pt] (0,3) rectangle ++(1,1);
\path[draw=gray!60,line width=0.3pt] (1,0) rectangle ++(1,1);
\path[draw=gray!60,line width=0.3pt] (1,1) rectangle ++(1,1);
\path[draw=gray!60,line width=0.3pt] (1,2) rectangle ++(1,1);
\path[draw=gray!60,line width=0.3pt] (1,3) rectangle ++(1,1);
\path[draw=gray!60,line width=0.3pt] (2,0) rectangle ++(1,1);
\path[draw=gray!60,line width=0.3pt] (2,1) rectangle ++(1,1);
\path[draw=gray!60,line width=0.3pt] (2,2) rectangle ++(1,1);
\path[draw=gray!60,line width=0.3pt] (2,3) rectangle ++(1,1);
\draw[dashed] (0,0) rectangle (3,4);
\node[below] at (1.5,-0.1) {\scriptsize $x_2=1$};
\end{tikzpicture}\quad \begin{tikzpicture}[scale=0.3,baseline=0pt]
\path[draw=gray!60,line width=0.3pt] (0,0) rectangle ++(1,1);
\path[draw=gray!60,line width=0.3pt,fill=gray!60,draw=black] (0,1) rectangle ++(1,1);
\path[draw=gray!60,line width=0.3pt,fill=gray!60,draw=black] (0,2) rectangle ++(1,1);
\path[draw=gray!60,line width=0.3pt] (0,3) rectangle ++(1,1);
\path[draw=gray!60,line width=0.3pt] (1,0) rectangle ++(1,1);
\path[draw=gray!60,line width=0.3pt] (1,1) rectangle ++(1,1);
\path[draw=gray!60,line width=0.3pt,fill=gray!60,draw=black] (1,2) rectangle ++(1,1);
\path[draw=gray!60,line width=0.3pt] (1,3) rectangle ++(1,1);
\path[draw=gray!60,line width=0.3pt] (2,0) rectangle ++(1,1);
\path[draw=gray!60,line width=0.3pt] (2,1) rectangle ++(1,1);
\path[draw=gray!60,line width=0.3pt,fill=gray!60,draw=black] (2,2) rectangle ++(1,1);
\path[draw=gray!60,line width=0.3pt,fill=gray!60,draw=black] (2,3) rectangle ++(1,1);
\draw[dashed] (0,0) rectangle (3,4);
\node[below] at (1.5,-0.1) {\scriptsize $x_2=2$};
\end{tikzpicture}

\smallskip
\mbox{\scriptsize layers in direction 3 (axes $x_1\to$, $x_2\uparrow$):}\quad \begin{tikzpicture}[scale=0.3,baseline=0pt]
\path[draw=gray!60,line width=0.3pt,fill=gray!60,draw=black] (0,0) rectangle ++(1,1);
\path[draw=gray!60,line width=0.3pt] (0,1) rectangle ++(1,1);
\path[draw=gray!60,line width=0.3pt] (0,2) rectangle ++(1,1);
\path[draw=gray!60,line width=0.3pt] (1,0) rectangle ++(1,1);
\path[draw=gray!60,line width=0.3pt] (1,1) rectangle ++(1,1);
\path[draw=gray!60,line width=0.3pt] (1,2) rectangle ++(1,1);
\path[draw=gray!60,line width=0.3pt] (2,0) rectangle ++(1,1);
\path[draw=gray!60,line width=0.3pt] (2,1) rectangle ++(1,1);
\path[draw=gray!60,line width=0.3pt] (2,2) rectangle ++(1,1);
\draw[dashed] (0,0) rectangle (3,3);
\node[below] at (1.5,-0.1) {\scriptsize $x_3=0$};
\end{tikzpicture}\quad \begin{tikzpicture}[scale=0.3,baseline=0pt]
\path[draw=gray!60,line width=0.3pt,fill=gray!60,draw=black] (0,0) rectangle ++(1,1);
\path[draw=gray!60,line width=0.3pt,fill=gray!60,draw=black] (0,1) rectangle ++(1,1);
\path[draw=gray!60,line width=0.3pt,fill=gray!60,draw=black] (0,2) rectangle ++(1,1);
\path[draw=gray!60,line width=0.3pt] (1,0) rectangle ++(1,1);
\path[draw=gray!60,line width=0.3pt] (1,1) rectangle ++(1,1);
\path[draw=gray!60,line width=0.3pt] (1,2) rectangle ++(1,1);
\path[draw=gray!60,line width=0.3pt] (2,0) rectangle ++(1,1);
\path[draw=gray!60,line width=0.3pt] (2,1) rectangle ++(1,1);
\path[draw=gray!60,line width=0.3pt] (2,2) rectangle ++(1,1);
\draw[dashed] (0,0) rectangle (3,3);
\node[below] at (1.5,-0.1) {\scriptsize $x_3=1$};
\end{tikzpicture}\quad \begin{tikzpicture}[scale=0.3,baseline=0pt]
\path[draw=gray!60,line width=0.3pt] (0,0) rectangle ++(1,1);
\path[draw=gray!60,line width=0.3pt] (0,1) rectangle ++(1,1);
\path[draw=gray!60,line width=0.3pt,fill=gray!60,draw=black] (0,2) rectangle ++(1,1);
\path[draw=gray!60,line width=0.3pt] (1,0) rectangle ++(1,1);
\path[draw=gray!60,line width=0.3pt] (1,1) rectangle ++(1,1);
\path[draw=gray!60,line width=0.3pt,fill=gray!60,draw=black] (1,2) rectangle ++(1,1);
\path[draw=gray!60,line width=0.3pt] (2,0) rectangle ++(1,1);
\path[draw=gray!60,line width=0.3pt] (2,1) rectangle ++(1,1);
\path[draw=gray!60,line width=0.3pt,fill=gray!60,draw=black] (2,2) rectangle ++(1,1);
\draw[dashed] (0,0) rectangle (3,3);
\node[below] at (1.5,-0.1) {\scriptsize $x_3=2$};
\end{tikzpicture}\quad \begin{tikzpicture}[scale=0.3,baseline=0pt]
\path[draw=gray!60,line width=0.3pt] (0,0) rectangle ++(1,1);
\path[draw=gray!60,line width=0.3pt] (0,1) rectangle ++(1,1);
\path[draw=gray!60,line width=0.3pt] (0,2) rectangle ++(1,1);
\path[draw=gray!60,line width=0.3pt] (1,0) rectangle ++(1,1);
\path[draw=gray!60,line width=0.3pt] (1,1) rectangle ++(1,1);
\path[draw=gray!60,line width=0.3pt] (1,2) rectangle ++(1,1);
\path[draw=gray!60,line width=0.3pt] (2,0) rectangle ++(1,1);
\path[draw=gray!60,line width=0.3pt] (2,1) rectangle ++(1,1);
\path[draw=gray!60,line width=0.3pt,fill=gray!60,draw=black] (2,2) rectangle ++(1,1);
\draw[dashed] (0,0) rectangle (3,3);
\node[below] at (1.5,-0.1) {\scriptsize $x_3=3$};
\end{tikzpicture}

\caption{The counterexample to Conjecture~1: the path of $8$ cubes and all its layers in the three
coordinate directions. Dashed: the full extents $l_j$ of the other two directions. No layer
reaches both of them.}\label{fig:cubes}
\end{figure}

\paragraph{Counterexample to Conjecture~1.} The path of $8$ cubes starting at the
origin with the steps $e_3,e_2,e_2,e_3,e_1,e_1,e_3$ (i.e.\ lower corners $(0,0,0)$,
$(0,0,1)$, $(0,1,1)$, $(0,2,1)$, $(0,2,2)$, $(1,2,2)$, $(2,2,2)$, $(2,2,3)$) has
$l-1=(2,2,3)$, $v=0$ and convex hull volume $18$, the maximum for $n=8$ (by Lemma~B, the terms with $|I|=0,1,2,3$ contribute $1$, $7$, $2+3+3$ and $2$). No layer of it (Figure~\ref{fig:cubes}) has the full extents in the other two directions, so it is
not a layer plus at most two arms. Up to symmetry there are $6$ such counterexamples for
$n=8$, $18$ for $n=9$ and $21$ for $n=10$.

\emph{Open:} a description of the perfect polycubes for $d\ge3$ (condition~(c) in
combinatorial terms) and a counting formula for $n>d+1$. As for $d=2$, the numbers of maximizers (Section~\ref{sec:evidence}) are
not monotone in~$n$.

\section{Which areas and volumes occur}\label{sec:areas}
\subsection*{The plane: a shorter proof of Theorem~3}
Necessity in Theorem~3 is proved in Part~I. We give a proof of sufficiency that replaces
Constructions~2--6 and the small examples of Figure~\ref{fig:small27} by one family with a
closed area formula. For a polyomino $P$ with $n$ cells write $\operatorname{area}(\operatorname{conv}P)=n+\frac m2$.

\textbf{Lemma (corners).} Let $C\subset\mathbb Z^2$ be the set of lower left corners of the cells of
$P$, and let $w+1$ and $h+1$ be the width and the height of $P$. Then
\[m=2\operatorname{area}(\operatorname{conv}C)+2(w+h+1-n).\]
\emph{Proof.} Lemma~B for $d=2$ reads
$\operatorname{area}(\operatorname{conv}P)=1+w+h+\operatorname{area}(\operatorname{conv}C)$.\hfill$\square$

(By Pick's theorem this can also be written as $m=\delta(Q)+2\,|Q\cap\mathbb Z^2\setminus C|$
with $Q=\operatorname{conv}C$ and $\delta(Q)=\sum_{e}(|\Delta x_e|+|\Delta y_e|-\gcd(\Delta x_e,\Delta y_e))$ over the edge vectors $(\Delta x_e,\Delta y_e)$ of $Q$; $\delta$ is the quantity of the definitions below.)

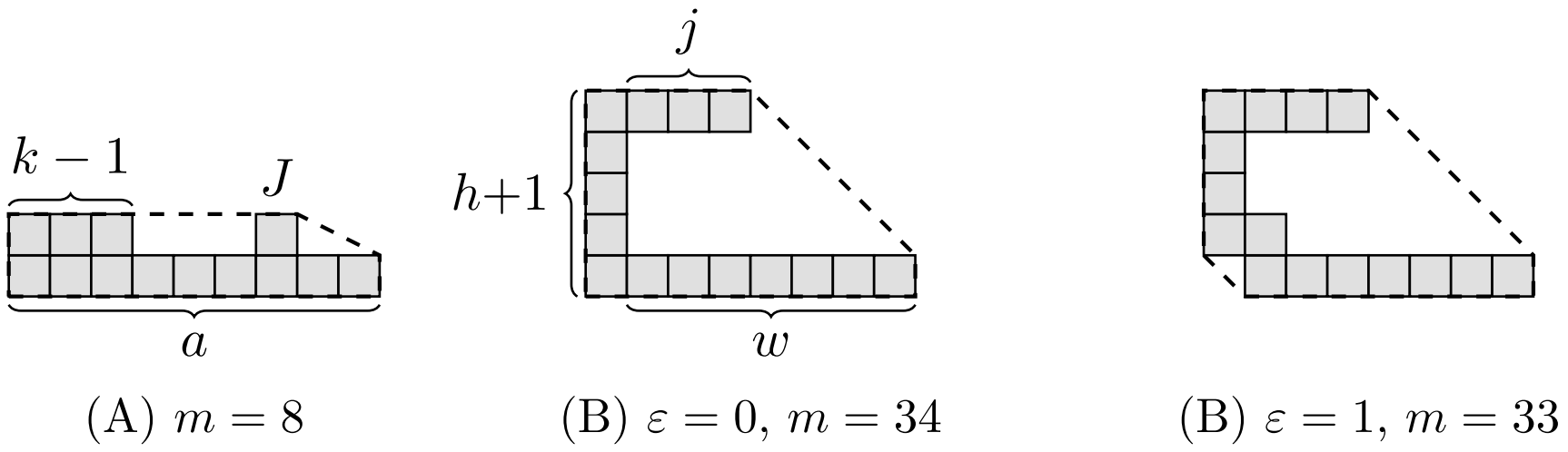
\begin{figure}[htbp]\centering
\begin{tikzpicture}[scale=0.3,line width=0.5pt]
\begin{scope}[xshift=0cm]
\draw[fill=black!12] (0,0) rectangle ++(1,1);
\draw[fill=black!12] (0,1) rectangle ++(1,1);
\draw[fill=black!12] (1,0) rectangle ++(1,1);
\draw[fill=black!12] (1,1) rectangle ++(1,1);
\draw[fill=black!12] (2,0) rectangle ++(1,1);
\draw[fill=black!12] (2,1) rectangle ++(1,1);
\draw[fill=black!12] (3,0) rectangle ++(1,1);
\draw[fill=black!12] (4,0) rectangle ++(1,1);
\draw[fill=black!12] (5,0) rectangle ++(1,1);
\draw[fill=black!12] (6,0) rectangle ++(1,1);
\draw[fill=black!12] (6,1) rectangle ++(1,1);
\draw[fill=black!12] (7,0) rectangle ++(1,1);
\draw[fill=black!12] (8,0) rectangle ++(1,1);
\draw[thick,dashed] (0,0) -- (9,0) -- (9,1) -- (7,2) -- (0,2) -- cycle;
\draw[decorate,decoration={brace,mirror}] (0,-0.2) -- (9,-0.2) node[midway,below=2pt] {$a$};\draw[decorate,decoration={brace}] (0,2.2) -- (3,2.2) node[midway,above=2pt] {$k-1$};\node[above] at (6.5,2) {$J$};\node at (4.5,-3) {\small (A) $m=8$};
\end{scope}
\begin{scope}[xshift=14cm]
\draw[fill=black!12] (0,0) rectangle ++(1,1);
\draw[fill=black!12] (0,1) rectangle ++(1,1);
\draw[fill=black!12] (0,2) rectangle ++(1,1);
\draw[fill=black!12] (0,3) rectangle ++(1,1);
\draw[fill=black!12] (0,4) rectangle ++(1,1);
\draw[fill=black!12] (1,0) rectangle ++(1,1);
\draw[fill=black!12] (1,4) rectangle ++(1,1);
\draw[fill=black!12] (2,0) rectangle ++(1,1);
\draw[fill=black!12] (2,4) rectangle ++(1,1);
\draw[fill=black!12] (3,0) rectangle ++(1,1);
\draw[fill=black!12] (3,4) rectangle ++(1,1);
\draw[fill=black!12] (4,0) rectangle ++(1,1);
\draw[fill=black!12] (5,0) rectangle ++(1,1);
\draw[fill=black!12] (6,0) rectangle ++(1,1);
\draw[fill=black!12] (7,0) rectangle ++(1,1);
\draw[thick,dashed] (0,0) -- (8,0) -- (8,1) -- (4,5) -- (0,5) -- cycle;
\draw[decorate,decoration={brace,mirror}] (1,-0.2) -- (8,-0.2) node[midway,below=2pt] {$w$};\draw[decorate,decoration={brace}] (1,5.2) -- (4,5.2) node[midway,above=2pt] {$j$};\draw[decorate,decoration={brace}] (-0.2,0) -- (-0.2,5) node[midway,left=2pt] {$h{+}1$};\node at (4,-3) {\small (B) $\varepsilon=0$, $m=34$};
\end{scope}
\begin{scope}[xshift=29cm]
\draw[fill=black!12] (0,1) rectangle ++(1,1);
\draw[fill=black!12] (0,2) rectangle ++(1,1);
\draw[fill=black!12] (0,3) rectangle ++(1,1);
\draw[fill=black!12] (0,4) rectangle ++(1,1);
\draw[fill=black!12] (1,0) rectangle ++(1,1);
\draw[fill=black!12] (1,1) rectangle ++(1,1);
\draw[fill=black!12] (1,4) rectangle ++(1,1);
\draw[fill=black!12] (2,0) rectangle ++(1,1);
\draw[fill=black!12] (2,4) rectangle ++(1,1);
\draw[fill=black!12] (3,0) rectangle ++(1,1);
\draw[fill=black!12] (3,4) rectangle ++(1,1);
\draw[fill=black!12] (4,0) rectangle ++(1,1);
\draw[fill=black!12] (5,0) rectangle ++(1,1);
\draw[fill=black!12] (6,0) rectangle ++(1,1);
\draw[fill=black!12] (7,0) rectangle ++(1,1);
\draw[thick,dashed] (0,1) -- (1,0) -- (8,0) -- (8,1) -- (4,5) -- (0,5) -- cycle;
\node at (4,-3) {\small (B) $\varepsilon=1$, $m=33$};
\end{scope}
\end{tikzpicture}
\caption{The two families. Dashed: the convex hull. (A) $n=13$ with $a=9$, $k=4$, $J=6$;
(B) $n=15$ with $h=4$, $w=7$, $j=3$, without and with the cut corner.}\label{fig:areas-families}
\end{figure}

We use two families (Figure~\ref{fig:areas-families}); all cells are given by their lower left corners.

\emph{Family A} (two rows; this is Construction~1). For $2\le k\le a$ and $k-1\le J\le a-1$ let
the polyomino consist of the cells $(x,0)$, $0\le x\le a-1$, the cells $(x,1)$, $0\le x\le k-2$, and
the cell $(J,1)$. It is connected and has $n=a+k$ cells; $w=a-1$, $h=1$, and $\operatorname{conv}C$
is a trapezoid with parallel sides $a-1$ and $J$ at distance~$1$. By the corner lemma
\[m=(a-1+J)+2(a+1-n)=3a+1+J-2n .\]

\emph{Family B} (brackets). For $h\ge2$, $0\le j\le w$ and $\varepsilon\in\{0,1\}$ let the polyomino consist
of the bar $(0,y)$, $0\le y\le h$, the lower arm $(x,0)$, $1\le x\le w$, and the upper arm
$(x,h)$, $1\le x\le j$; for $\varepsilon=1$ replace the cell $(0,0)$ by $(1,1)$. It is connected and has
$n=h+1+s$ cells, $s:=w+j$. For $\varepsilon=0$, $\operatorname{conv}C$ is the trapezoid with vertices
$(0,0),(w,0),(j,h),(0,h)$, of area $\frac12(w+j)h$. For $\varepsilon=1$ the triangle $(0,0),(1,0),(0,1)$ is
cut off, provided $(1,1)\in\operatorname{conv}C$, i.e.\ $h(w-1)\ge w-j$; this holds if $w\ge2$
(as $h(w-1)\ge2w-2\ge w$) and if $w=j=1$. By the corner lemma
\[m=(w+j)h-\varepsilon+2(w+h+1-n)=hs-2j-\varepsilon .\]

\textbf{Sufficiency in Theorem 3.} Every $m$ with $0\le m\le M:=\lfloor\frac{n-1}2\rfloor\lfloor\frac n2\rfloor$
is attained, except $m=1$ when $n+1$ is prime.

\emph{Proof.} For $n\le4$ inspect the I-, L-, T-polyominoes (computer checks: Section~\ref{sec:evidence}).
Let $n\ge5$. As in Part~I, $m=0$ is attained by a rectangle and, if $n+1=st$ with $s,t\ge2$,
$m=1$ by an $s\times t$ rectangle minus a corner cell.

\emph{Small $m$.} In Family A fix $n$ and $a$ with $\lceil\frac n2\rceil\le a\le n-2$, so $k=n-a$
satisfies $2\le k\le a$. Letting $J$ run from $k-1$ to $a-1$ gives every
$m\in[2a-n,\,4a-2n]$. For $a\ge\lfloor\frac n2\rfloor+1$ we have $2a\ge n+1$, i.e.\
$4a-2n\ge(2(a+1)-n)-1$, so these intervals overlap or abut. The first of them starts at
$2\lfloor\frac n2\rfloor+2-n\le2$ and the last ends at $2n-8$. Hence $[2,2n-8]$ is attained.

\emph{Large $m$.} In Family B fix $n$ and $h$ with $2\le h\le\lfloor\frac{n-1}2\rfloor$, so
$s=n-1-h\ge h\ge2$. Letting $j$ run from $0$ to $\lfloor s/2\rfloor$ (then $w=s-j\ge j$, and
$w\ge2$ or $w=j=1$) and $\varepsilon$ over $\{0,1\}$ gives every
\[m\in I_h:=\bigl[\,hs-2\lfloor s/2\rfloor-1,\ hs\,\bigr],\qquad s=n-1-h .\]
The lower end of $I_h$ is at most $hs-s$, and the upper end of $I_{h-1}$ is
$(h-1)(s+1)=hs-s+(h-1)\ge hs-s$, so consecutive intervals overlap. The lowest end is that of
$I_2$, namely $n-3$ or $n-4$, and the highest end is that of $I_{\lfloor(n-1)/2\rfloor}$, namely
$\lfloor\frac{n-1}2\rfloor\lceil\frac{n-1}2\rceil=M$. Hence $[n-3,M]$ is attained.

Since $2n-8\ge n-4$, the two ranges together cover $[2,M]$.\hfill$\square$

\subsection*{Dimension three}
Let $P$ be a polycube with $n$ cells, $C$ the set of
lower corners, and $m=6\operatorname{vol}(\operatorname{conv}P)-6n$; $m$ is a non-negative
integer (Lemma~4.3) and $m\le M(n):=6F(\text{balanced})-6n$ (Theorem~1), $M(n)=\frac{n^3}{27}+O(n^2)$.
If $P$ has height one in some direction, then $\operatorname{vol}(\operatorname{conv}P)$ equals the area of the planar hull, so
$m=3m'$ with the planar $m'$ of Theorem~3; hence every $m=3m'$ with $0\le m'\le\lfloor\frac{n-1}2\rfloor
\lfloor\frac n2\rfloor$, $m'\ne1$, occurs, and $m=3$ occurs if $n+1$ is composite.

\subsection*{The layer inequality}
This subsection decides the small values of $m$ ($m\le8$ completely, constructions for $m=10,11,13$) and shows that for $n\ge230$ all $m\le U(n)\approx\frac38M(n)$ occur apart from a finite set $E$. The tool is Lemma~L: slicing $\operatorname{conv}P$ between consecutive layers bounds $m$ from below by three non-negative sums, one for defective layers and two for changes between consecutive layers. A small $m$ therefore allows only few defective layers and few changes.

Let $P=C+[0,1]^3$ be a polycube with $n$ cells and $h$ layers in the $z$-direction, and let $m$ be as above. In what follows $|X|$ denotes the area of a polygon $X$ and the number of elements of a finite set $X$.

\textbf{Definitions.}
\begin{itemize}
\item For a lattice polygon $R$ put $\delta(R)=2\operatorname{area}(R+[0,1]^2)-2|R\cap\mathbb Z^2|$. By Lemma~B in the plane and Pick's formula, $\delta(R)=\sum_e(|\Delta x_e|+|\Delta y_e|-\gcd(\Delta x_e,\Delta y_e))$ over the edges $e$ of $R$ (a segment counted as two edges). Hence $\delta(R)\in\mathbb Z_{\ge0}$; $\delta(R)=0$ iff $R$ is an axis-parallel rectangle, and $\delta(R)=1$ iff $R$ is a rectangle with at least $2\times2$ lattice points minus one corner point (one edge of type $(\pm1,\pm1)$, all others axis-parallel).
\item For $t=0,\dots,h-1$ let $C_t=\{c\in C:c_3=t\}$ (the layers; all are non-empty because $P$ is connected), $K_t=\operatorname{conv}C_t+[0,1]^2$ and
$d_t=2|K_t|-2|C_t|=\delta(\operatorname{conv}C_t)+2(|\operatorname{conv}C_t\cap\mathbb Z^2|-|C_t|)\in\mathbb Z_{\ge0}$.
\item Let $S(z)$ be the section of $\operatorname{conv}P$ at height $z$. Put $A_t=\operatorname{conv}(K_{t-1}\cup K_t)$ and $B_t=\operatorname{conv}(K_t\cup K_{t+1})$, with $K_{-1}=K_h=\emptyset$. For two planar convex sets, $V(\cdot,\cdot)$ denotes their mixed area, so that $|(1-\lambda)A+\lambda B|=(1-\lambda)^2|A|+2\lambda(1-\lambda)V(A,B)+\lambda^2|B|$.
\end{itemize}

\textbf{Lemma L (layer inequality).} In the notation above,
\[ m\;\ge\;\sum_t3d_t+\sum_t2\bigl(|A_t|+|B_t|-2|K_t|\bigr)+\sum_t2\bigl(V(A_t,B_t)-|K_t|\bigr).\tag{L}\]
Moreover:
\begin{enumerate}[label=(\alph*)]
\item all three sums are $\ge0$;
\item with $w(K,K')=2(2|\mathrm{conv}(K\cup K')|-|K|-|K'|)$ the middle sum $\Sigma_{\mathrm{mid}}$ equals $\sum_{t=0}^{h-2}w(K_t,K_{t+1})$, and $w(K,K')$ is an integer, $\ge1$ if $K\ne K'$ ($\ge2$ if neither contains the other);
\item if two consecutive $K_t$ differ, the last sum $\Sigma_{\mathrm{last}}$ is positive.
\end{enumerate}
\emph{Proof.} Since $S(t)\supseteq K_{t-1}\cup K_t$, we have $S(t)\supseteq A_t$ and $S(t+1)\supseteq B_t$, and by convexity
$\operatorname{vol}(\operatorname{conv}P\cap\{t\le z\le t+1\})\ge\int_0^1|(1-\lambda)A_t+\lambda B_t|\,d\lambda
=\frac13(|A_t|+|B_t|+V(A_t,B_t))$. Summing over $t$ gives (L). For~(a): $d_t\ge0$; the middle sum is a sum of the numbers $w\ge0$ by~(b); and $V(A_t,B_t)\ge V(K_t,K_t)=|K_t|$ by monotonicity of the mixed area, since $K_t\subseteq A_t\cap B_t$. For~(b): each $\mathrm{conv}(K_t\cup K_{t+1})$ occurs once as $B_t$ and once as $A_{t+1}$, while $A_0=K_0$ and $B_{h-1}=K_{h-1}$; this gives the identity. The $K_t$ are lattice polygons, so $2|X|\in\mathbb Z$ for their hulls, and $|U|-|K|\in\frac12\mathbb Z_{>0}$ if $U\supsetneq K$; this gives the integrality and the bounds. For~(c), if $K_t\ne K_{t+1}$, say
$U=\operatorname{conv}(K_t\cup K_{t+1})\supsetneq K_t$, then $V(A_t,B_t)\ge V(K_t,U)>|K_t|$, because
$V(K,U)-|K|=\frac12\sum_e(h_U(u_e)-h_K(u_e))|e|$ over the edges of $K$ (outer normals $u_e$), and some
$h_U(u_e)>h_K(u_e)$.\hfill$\square$

\textbf{Theorem (small values).} (i) $m\in\{1,2,4\}$ never occurs. (ii) $m=3$ occurs iff $n+1$ is composite; then $P$ is a
planar rectangle minus a corner cell. (iii) $m=5$ occurs iff $n+1=abc$ with $a,b,c\ge2$; then $P$ is an
$a\times b\times c$ box minus a corner cell. In particular, unlike the planar case, some values are missing
for all $n$, and $m=3$ and $m=5$ are each missing for infinitely many $n$ and present for infinitely many~$n$.

\emph{Proof.} Idea: in (L) each defective layer contributes at least $3$, and every change between consecutive layers makes both other sums positive; for $m\le5$ only very few configurations remain. Apply (L) in each of the three directions. If in every direction every $d_t=0$, all layers in all
directions are full lattice rectangles. Consecutive $z$-layers $R_t,R_{t+1}$ overlap in projection (a vertical
adjacency joins them); the $y$-slice through a common point is a rectangle, so $R_t,R_{t+1}$ have the same
$x$-range, and likewise the same $y$-range: $P$ is a box and $m=0$. Otherwise choose a direction ($z$) with
$D:=\sum_td_t\ge1$. If $D\ge2$ then $m\ge6$. Let $D=1$: one layer $t_0$ is a rectangle with $\ge2\times2$ points
minus a corner, all other layers are full rectangles. If $h=1$, $m=3m'$ with $m'=1$, so $m=3$ and $P$ is as in
(ii). If $h\ge2$, then $K_{t_0}$ differs from its neighbour(s), so by (L) $m>3+1$, i.e.\ $m\ge5$. This proves (i)
and (ii). For (iii) let $m=5$; then in (L) the middle sum plus the last sum is $\le2$; since the last sum is
positive, the middle sum is $1$: exactly one consecutive pair differs, with $K\subsetneq K'$ and
$|K'|-|K|=\frac12$. Hence $t_0$ is an end layer and all other layers equal one rectangle $R$; put $K_R=R+[0,1]^2$. The case
$K_{t_0}\supsetneq K_R$ is impossible (a lattice rectangle inside $([0,p]\times[0,q])\setminus$corner triangle has
area $\le pq-\min(p,q)<pq-1$, as $p,q\ge2$), so $K_{t_0}\subsetneq K_R$, $K_R$ is the bounding rectangle of $K_{t_0}$, and $P$ is a
box with $h\ge2$ layers minus a corner cell. Conversely such a box minus a corner has hull volume $abc-\frac16$, i.e.\ $m=5$,
and a planar $a\times b$ rectangle minus a corner has $m=3$.\hfill$\square$

\textbf{Theorem ($m=7$).} No polycube has hull volume $n+\frac76$.

\emph{Proof.} Fix a direction. By Lemma~L(b) the middle sum in (L) equals $\sum_{t=0}^{h-2}w(K_t,K_{t+1})$, and its terms with $K_t\ne K_{t+1}$ are positive integers. If all $K_t$ are equal to some $K$, then $\mathrm{conv}\,P=K\times[0,h]$ and (L) becomes the
equality $m=3\sum_td_t$, a multiple of $3$. So if $m=7$, then in every direction two consecutive $K_t$
differ, the middle and the last sum are positive, and $3D<7-1$, i.e.\ $D\le1$. As $m\ne0$, not all $D$
vanish; take $z$ with $D=1$. Then $h\ge2$, one layer has $K_{t_0}=K_{\mathrm{def}}$, a rectangle $a\times b$
($a,b\ge2$) with one corner triangle of area $\frac12$ removed, all other $K_t$ are lattice rectangles,
and the middle sum is at most $3$, because the last sum is positive. Let $\beta$ be the $a\times b$
bounding box of $K_{\mathrm{def}}$.

\emph{Two different rectangles $R,R'$.} If neither contains the other, say $R'$ reaches beyond a side
of $R$, then $\mathrm{conv}(R\cup R')$ contains besides $R$ a trapezoid between two segments of length
$\ge1$ at distance $\ge1$; hence $|\mathrm{conv}(R\cup R')|-|R|\ge1$, similarly for $R'$, and
$w\ge4$. If $R\subsetneq R'$, then $w=2(|R'|-|R|)\ge2$, and $w\le3$ forces $|R'|=|R|+1$, so both have
width $1$.

\emph{The layer $K_{\mathrm{def}}$ and a rectangle $R_S$.} If $R_S\supseteq K_{\mathrm{def}}$, then $R_S\supseteq \beta$ and
$w=1+2(|R_S|-ab)$, which is $1$ for $R_S=\beta$ and at least $5$ otherwise. If $R_S\subseteq K_{\mathrm{def}}$, then
$|R_S|\le ab-\min(a,b)$, so $w=2(ab-\frac12-|R_S|)\ge3$, with equality only if $\min(a,b)=2$ and
$|R_S|=ab-2$. If neither contains the other and $R_S\subseteq \beta$, then $R_S$ contains the missing corner of
$\beta$, so $\mathrm{conv}(K_{\mathrm{def}}\cup R_S)=\beta$ and $w=2(ab+\frac12-|R_S|)\ge5$. If neither contains the other and
$R_S\not\subseteq \beta$, then as for two rectangles both differences of areas are at least $1$ (the extreme
sides of $K_{\mathrm{def}}$ have length $\ge1$), and $w\ge4$. Hence $w(K_{\mathrm{def}},R_S)\le3$ means $R_S=\beta$ ($w=1$), or $w=3$
and $R_S$ is obtained from $\beta$ by deleting the whole row of length $2$ containing the missing corner.

\emph{Conclusion.} The neighbours of the layer $t_0$ differ from $K_{\mathrm{def}}$, and their values of $w$ add up
to at most $3$. (i) If one of them is $\beta$, no further change of the rectangles is possible, since $\beta$
has width $\ge2$ and the remaining sum is at most $2$ (or $1$). So all other layers equal $\beta$:
if $t_0$ is an end layer, $P$ is a box minus a corner cell and $m=5$; if not,
$\mathrm{conv}\,P$ is a box, $P$ misses one cell of it and $m=6$. (ii) Otherwise $t_0$ is an end
layer, $w=3$, and all other $h-1$ layers equal $R_S$; say (up to symmetry; for $a=b=2$ one may delete the row or the column) $a=2$ and $R_S=[0,2]\times[0,b-1]$. Then
$\mathrm{conv}\,P$ is the prism $K_{\mathrm{def}}\times[0,1]$ together with
$\mathrm{conv}(K_{\mathrm{def}}\times\{1\}\cup R_S\times\{h\})$, so
\[m=3+2(h-1)\bigl(|K_{\mathrm{def}}|+V(K_{\mathrm{def}},R_S)-2|R_S|\bigr)=3+5(h-1),\]
since $|K_{\mathrm{def}}|=|R_S|+\frac32$ and $V(K_{\mathrm{def}},R_S)=|R_S|+1$. This is never $7$.\hfill$\square$

(For $h=2$ the last case gives $m=8$; it is the only source of this value.)

\textbf{Theorem ($m=8$).} A polycube with $n$ cells and hull volume $n+\frac43$ exists if and only if
$n\equiv1\pmod4$ and $n\ge5$. For $n=4k+1$ it is unique up to congruence: a $2\times2\times k$ box with
one further cube attached to one of its two square end faces.

\emph{Proof.} \emph{Existence.} The hull of this polycube is the box together with a frustum of height $1$
from a $2\times2$ square to a unit square, so its volume is $4k+\frac13(4+2+1)=n+\frac43$.

\emph{Uniqueness.} Let $m=8$, and with $\Sigma_{\mathrm{mid}}$ and $\Sigma_{\mathrm{last}}$ the middle and the last sum in (L) we have
$m\ge3D+\Sigma_{\mathrm{mid}}+\Sigma_{\mathrm{last}}$ with $D=\sum_td_t$. The sets $K_t,A_t,B_t$ are lattice polygons; by Pick's formula $2|X|\equiv b(X)\pmod2$ for a lattice polygon $X$ ($b$ the number of boundary lattice points), and $b(A+B)=b(A)+b(B)$, so $2V(A,B)=|A+B|-|A|-|B|$ is an integer and all terms are integers; hence every $t$ with $A_t\ne K_t$ or $B_t\ne K_t$ contributes at least $1$ to $\Sigma_{\mathrm{last}}$. In a
direction in which all $K_t$ are equal we would have $m=3D\ne8$. So in every direction $\Sigma_{\mathrm{mid}}\ge1$,
$\Sigma_{\mathrm{last}}\ge1$ and $D\le2$.

\emph{Step 1: $D=2$ is impossible.} Here $\Sigma_{\mathrm{mid}}=\Sigma_{\mathrm{last}}=1$ and (L) is an equality, so the section $S(z)$ of
$\mathrm{conv}\,P$ equals $(1-\lambda)A_t+\lambda B_t$ for $z=t+\lambda$, $0\le\lambda\le1$. As $\Sigma_{\mathrm{mid}}=1$, only
one pair of consecutive $K_t$ differs, say $K\subsetneq K'$ with $|K'|-|K|=\frac12$. If two or more layers
had $K_t=K$, then $S$ would be equal to $K$ on an interval of length $1$ and would then grow towards $K'$,
contradicting the concavity of sections of a convex body. So, after a reflection, $K_0=K$ and $K_t=K'$ for
$1\le t<h$, where $h\ge2$. Write $K=Q+[0,1]^2$ and $K'=Q'+[0,1]^2$ with lattice polygons $Q\subsetneq Q'$.
Since $|Q+[0,1]^2|=|Q|+w_x(Q)+w_y(Q)+1$, the two have the same extents $w_x,w_y$, hence the same
bounding rectangle $R$, and $|Q'|-|Q|=\frac12$. If $\delta(Q)=0$, then $Q=R\supseteq Q'$; so
$\delta(Q)\ge1$. Recall that $d_t\ge\delta(\mathrm{conv}\,C_t)$ and
$d_t\equiv\delta(\mathrm{conv}\,C_t)\pmod2$. If $\delta(Q')=0$, then $Q'=R$, and $Q$ misses a corner of $R$.
So $Q$ lies in the convex hull of the other lattice points of $R$, whose area is $|R|-\frac12$; hence $Q$ is
equal to it, $\delta(Q)=1$, and $D$ is odd, a contradiction. If $\delta(Q')\ge1$, then
$2=D\ge\delta(Q)+(h-1)\delta(Q')$ forces $h=2$ and $\delta(Q)=\delta(Q')=1$. Then $Q$ and $Q'$ are both $R$
minus one corner point and have the same area, contradicting $Q\subsetneq Q'$.

\emph{Step 2: $D=1$.} So $D\le1$ in every direction, and since $P$ is not a box we may take $z$ with $D=1$.
As in the proof for $m=7$, one layer has $K_{t_0}=K_{\mathrm{def}}$ ($a\times b$ rectangle minus a corner triangle,
bounding box $\beta$), all other $K_t$ are rectangles, and $h\ge2$. Now $\Sigma_{\mathrm{mid}}+\Sigma_{\mathrm{last}}\le5$, hence $\Sigma_{\mathrm{mid}}\le4$. By the
classification of pairs above, a rectangle with both sides $\ge2$ and any other rectangle give $w\ge4$,
and $w(K_{\mathrm{def}},R_S)\le4$ holds only if $R_S=\beta$ ($w=1$), if $R_S\subset K_{\mathrm{def}}$ is $\beta$ without a row of length $2$
($w=3$), or if neither of $K_{\mathrm{def}},R_S$ contains the other and $R_S\not\subseteq \beta$ ($w=4$).
Consequently no two rectangles that are consecutive layers differ: such a change costs $w\ge2$, so the
layer $t_0$ could only have neighbours equal to $\beta$, and a change away from $\beta$ costs $w\ge4$.

If $t_0$ is not an end layer, the rectangles below and above it are therefore constant, and their values
of $w$ against $K_{\mathrm{def}}$ add up to at most $4$. If both are $\beta$, then $m=6$. Otherwise one is $\beta$ ($w=1$) and
the other is the rectangle $R_S\subset K_{\mathrm{def}}$ with $w=3$; then $\Sigma_{\mathrm{mid}}=4$, and the layers $t_0$ and a neighbour of it
both contribute to $\Sigma_{\mathrm{last}}$, so $m\ge3+4+2=9$.

So $t_0$ is an end layer and all other $h-1$ layers equal one rectangle $R_S$. If $R_S=\beta$, then $m=5$. If
neither of $K_{\mathrm{def}},R_S$ contains the other, then the layers $t_0$ and $t_0+1$ both contribute to $\Sigma_{\mathrm{last}}$, and
again $m\ge3+w+2\ge9$. Hence $R_S\subset K_{\mathrm{def}}$ with $w=3$, and $m=3+5(h-1)$ as computed above. So $h=2$:
with $a=2$ and $k=b-1$ the two layers are a $2\times(k+1)$ rectangle minus a corner and a $2\times k$
rectangle, which together form a $2\times2\times k$ box with one cube on a square end face.\hfill$\square$

\textbf{Proposition (constructions for $m=10,11,13$).}
(i) $m=10$ occurs if $n+2=abc$ with $a,b,c\ge2$.
(ii) Let $n\ge7$. Then $m=11$ occurs if $n+2$ has at least three prime factors (counted with multiplicity), or if $n$ is odd and $(n+3)/2$ is composite, or if
$n\equiv2\pmod6$.
(iii) Let $n\ge7$. Then $m=13$ occurs if $n\equiv0\pmod4$ or $n\equiv1\pmod6$.

\emph{Proof.} Cells are given by their lower corners $(x,y,z)$.
(i) Remove two opposite corner cells from an $a\times b\times c$ box. Each removal cuts a tetrahedron of
volume $\frac16$ off the hull, so the volume is $abc-\frac13=n+\frac53$. (For $c\ge3$ one may instead remove
the two cells $(0,0,0)$, $(0,0,1)$; the hull then loses one tetrahedron of volume $\frac13$.)

(ii) First, let $n+2=abc$ with $a,b,c\ge2$; as $n\ge7$ we have $abc\ne8$, say $c\ge3$. Remove the corner cell
$(0,0,0)$ and the cell $(a-1,b-1,1)$ from the box. The second removal does not change the hull, so the volume
is $abc-\frac16=n+\frac{11}6$. Second, let $(n+3)/2=vw$ with $v\ge3$, $w\ge2$ (this covers all composite values
except $4$). Remove $(0,0,0)$, $(1,0,0)$, $(0,1,0)$ from a $2\times v\times w$ box. The hull has the section
$K_{\mathrm{def}}=\mathrm{conv}\{(0,2),(1,1),(2,1),(2,v),(0,v)\}$ at height $0$ and the full rectangle $G=[0,2]\times[0,v]$
at the heights $1,\dots,w$. Here $|K_{\mathrm{def}}|=2v-\frac52$ and $V(K_{\mathrm{def}},G)=|K_{\mathrm{def}}|+\frac32$, and the volume is
$2v(w-1)+\frac13(|K_{\mathrm{def}}|+|G|+V(K_{\mathrm{def}},G))=2vw-\frac76=n+\frac{11}6$. Third, let $n=6k+2$. Put the two cells
$(0,0,k)$, $(0,1,k)$ on the end face of a $2\times3\times k$ box; the volume is
$6k+\frac13\bigl(6+2+\frac72\bigr)=n+\frac{11}6$.

(iii) Let $n=6k+1$. One cube on a corner of the $2\times3$ end face of a $2\times3\times k$ box gives the volume
$6k+\frac13\bigl(6+1+\frac52\bigr)=n+\frac{13}6$. Let $n=4k+4$, $k\ge1$. On a $2\times2\times k$ box put a layer
of the three cells $(0,0,k)$, $(0,1,k)$, $(1,1,k)$ and on it the cube $(0,0,k+1)$. The sections of the hull are
$G=[0,2]^2$ up to height $k$, the unit square at height $k+2$, and at height $k+1$ the polygon
$S_1=\mathrm{conv}(K_L\cup\{(\frac32,0)\})$, where $K_L$ is $G$ without the triangle $(1,0),(2,0),(2,1)$; in
between they are interpolated linearly. The two upper slabs have the volumes $\frac{47}{12}$ and $\frac94$, so
the volume is $4k+\frac{37}6=n+\frac{13}6$.\hfill$\square$

\textbf{Reformulation.} Put $Q=\operatorname{conv}C$. Then $\operatorname{conv}P=Q+[0,1]^3$, so $\operatorname{vol}(\operatorname{conv}P)$
depends only on $Q$. The half-open cells $z+[0,1)^3$, $z\in Q\cap\mathbb Z^3$, are pairwise disjoint
and lie in $Q+[0,1]^3$; hence
\[
m=\operatorname{def}(Q)+6k,\qquad \operatorname{def}(Q):=6\operatorname{vol}(Q+[0,1]^3)-6|Q\cap\mathbb Z^3|\ \ge0,
\qquad k:=|Q\cap\mathbb Z^3|-n\ \ge0 .
\]
In particular $k=0$ if $m\le5$.

\textbf{Lemma R.} Let $Q$ be a lattice polytope such that $Q\cap\mathbb Z^3$ is connected in the grid
graph, and let $S\subseteq Q\cap\mathbb Z^3$ be connected and contain all vertices of $Q$. Then for
every $n$ with $|S|\le n\le|Q\cap\mathbb Z^3|$ there is a polycube with $n$ cells and
$\operatorname{conv}P=Q+[0,1]^3$.

\emph{Proof.} Order $Q\cap\mathbb Z^3\setminus S$ as $q_1,q_2,\dots$ in breadth-first order from $S$
in the (connected) graph on $Q\cap\mathbb Z^3$; then every $q_j$ has a neighbour in
$S\cup\{q_1,\dots,q_{j-1}\}$. The set $C=S\cup\{q_1,\dots,q_{n-|S|}\}$ is connected, and
$\operatorname{vert}Q\subseteq C\subseteq Q$ gives $\operatorname{conv}C=Q$.\hfill$\square$

\textbf{Lemma (capped boxes).} Let $A,B,H\ge1$ be integers, $G=[0,A]\times[0,B]$, and let
$R,R'\subseteq G$ be lattice polygons (possibly empty, a point or a segment). Put
\[
Q=\operatorname{conv}\bigl(G\times[0,H-1]\ \cup\ R\times\{H\}\ \cup\ R'\times\{-1\}\bigr),\qquad N=(A+1)(B+1).
\]
Then
\begin{gather*}
6\operatorname{vol}(Q+[0,1]^3)=6NH+\Delta(R)+\Delta(R'),\\
\Delta(R)=6+3A+3B+2AB+(B+3)\,w_x(R)+(A+3)\,w_y(R)+2|R|,
\end{gather*}
where $|R|$ is the area of $R$, and $\Delta(\emptyset)=0$. Moreover
$|Q\cap\mathbb Z^3|=NH+|R\cap\mathbb Z^2|+|R'\cap\mathbb Z^2|$, the set $Q\cap\mathbb Z^3$ is connected, and
\[
\operatorname{def}(Q)=\operatorname{def}_2(R)+\operatorname{def}_2(R'),\qquad \operatorname{def}_2(R):=\Delta(R)-6|R\cap\mathbb Z^2|\ \ (\ge0),
\]
which does not depend on $H$. Note $\Delta(G)=6(A+1)(B+1)$.

\emph{Proof.} We may assume $R,R'\neq\emptyset$ (otherwise omit the corresponding piece below).

\emph{(a) Shape of $Q$.} For $z\in[-1,H]$ let $u(z)=\max(0,-z)$, $v(z)=\max(0,z-H+1)$ and
$\Pi_z=u(z)R'+v(z)R+(1-u(z)-v(z))G$. Let $W=\{(p,z):-1\le z\le H,\ p\in \Pi_z\}$; $W$ is the union of
the box $G\times[0,H-1]$ and the two ``caps'' $\operatorname{conv}(G\times\{H-1\}\cup R\times\{H\})$ and
$\operatorname{conv}(R'\times\{-1\}\cup G\times\{0\})$, so $W\subseteq Q$, and $W$ contains the generating
set of $Q$. $W$ is convex: let $z=(1-\theta)z_1+\theta z_2$ and put $\bar u=(1-\theta)u(z_1)+\theta u(z_2)$,
$\bar v$ likewise. As $u,v$ are convex, $u(z)\le\bar u$, $v(z)\le\bar v$, and $1-\bar u-\bar v\ge0$. Using
$R,R'\subseteq G$ and $sG+tG=(s+t)G$ ($s,t\ge0$),
\[
\begin{aligned}(1-\theta)\Pi_{z_1}+\theta \Pi_{z_2}&=\bar uR'+\bar vR+(1-\bar u-\bar v)G\\
&\subseteq u(z)R'+v(z)R+\bigl((\bar u-u(z))+(\bar v-v(z))+1-\bar u-\bar v\bigr)G=\Pi_z.\end{aligned}
\]
Hence $Q=W$. The same argument in the plane shows that the projection of $Q$ to the $xz$-plane is the
rectangle $[0,A]\times[0,H-1]$ together with the trapezoids
$\operatorname{conv}([0,A]\times\{H-1\}\cup\pi_x R\times\{H\})$ and its analogue below (here
$\pi_xR=\pi_{\{1\}}R\subseteq[0,A]$ is an interval of length $w_x(R)$), and similarly for the $yz$-plane; the projection
to the $xy$-plane is $G$.

\emph{(b) Volume.} By Lemma~B,
$\operatorname{vol}(Q+[0,1]^3)$ is the sum of $\operatorname{vol}Q$, the areas of the three coordinate
projections, the three widths, and $1$. For the box alone ($R=R'=\emptyset$) this sum is
$(A+1)(B+1)H$. Adding the upper cap changes: the $z$-width by $1$; the $xz$- and $yz$-areas by
$\frac12(A+w_x(R))$ and $\frac12(B+w_y(R))$; the $xy$-area and the $x$-, $y$-widths not at all; and the volume
by $\int_0^1|(1-t)G+tR|\,dt=\frac13(|G|+V(G,R)+|R|)$ with the mixed area
$V(G,R)=\frac12(A\,w_y(R)+B\,w_x(R))$. Multiplying by $6$, the cap contributes
\[
6+3(A+w_x)+3(B+w_y)+2AB+2|R|+Aw_y+Bw_x=\Delta(R),
\]
and the lower cap $\Delta(R')$ in the same way.

\emph{(c) Lattice points.} $Q\cap\{z\in(H-1,H)\cup(-1,0)\}$ contains no lattice points, the sections at
$z=H$ and $z=-1$ are $R$ and $R'$, and those at $0\le z\le H-1$ are $G$. Every lattice point of
$R\times\{H\}$ (of $R'\times\{-1\}$) is adjacent to the point below (above) it in the box, which is
connected. The formula for $\operatorname{def}(Q)$ follows.\hfill$\square$

\textbf{Pentagon caps.} For integers $x,y\ge1$, $0\le i\le x$, $0\le k\le y$ let
\[
R(x,y,i,k)=\operatorname{conv}\{(0,0),(i,0),(x,1),(x,y),(0,k)\}.
\]
The five points are in convex position (all turns are non-negative), $w_x=x$, $w_y=y$ and, by the shoelace
formula, $2|R|=x(y-1)+i+xk$. As $i+xk$ runs through all integers in $[0,x+xy]$, $2|R|$ takes every integer
value in $[xy-x,2xy]$. In the rest of this subsection $A=B=a$, $G=[0,a]^2$, $c=c(a)=2a^2+6a+6$ and
$\Lambda_0=\Lambda_0(a)=6(a+1)^2$.

\textbf{Lemma P.} Let $a\ge12$, $x_0=\lceil\sqrt{a+2}\rceil$, $y_0(x)=\lceil\frac{a+2}x\rceil$,
\[
\mathrm{lo}_x=(a+2)x+(a+3+x)\,y_0(x),\qquad \alpha=\alpha(a)=c+\mathrm{lo}_{x_0}.
\]
Then every integer in $[\alpha,\Lambda_0]$ equals $\Delta(R)$ for a pentagon $R=R(x,y,i,k)\subseteq G$, and
$2\alpha\le \Lambda_0+1$.

\emph{Proof.} Idea: for fixed $x,y$ the pentagons realise an interval of values; these intervals join up, first in $y$ (once $xy\ge a+2$), then in $x$. For fixed $x$ and $y$, $\Delta(R)-c$ runs through
$I(x,y)=(a+3)(x+y)+[xy-x,2xy]$. The lower end of $I(x,y+1)$ exceeds the upper end of $I(x,y)$ by
$a+3-xy$, so $I(x,y)\cup I(x,y+1)$ is an interval as soon as $xy\ge a+2$. Hence, for $x\ge x_0$
(where $y_0(x)\le x_0\le a$), the union over $y_0(x)\le y\le a$ is the interval $[\mathrm{lo}_x,\mathrm{hi}_x]$ with
$\mathrm{hi}_x=(a+3)x+(a+3+2x)a$. For $x_0\le x<a$,
\[
\mathrm{hi}_x+1-\mathrm{lo}_{x+1}=x-a-1+(a+3+2x)a-(a+4+x)y_0(x+1)\ \ge\ x-1+(x-2)a\ \ge0,
\]
using $y_0(x+1)\le a$. As $\mathrm{hi}_x$ increases with $x$, the union of $[\mathrm{lo}_x,\mathrm{hi}_x]$, $x_0\le x\le a$, contains
$[\mathrm{lo}_{x_0},\mathrm{hi}_a]$, and $c+\mathrm{hi}_a=\Lambda_0$ (this is $R=G$). Finally $2\alpha\le \Lambda_0+1$ is equivalent to
$\mathrm{lo}_{x_0}\le a^2-3$. With $s=\sqrt{a+2}$ we have $x_0\le s+1$, $y_0(x_0)\le\lceil s\rceil\le s+1$, so
$\mathrm{lo}_{x_0}\le(s+1)(2s^2+s+2)$, and $s^4-4s^2+1-(s+1)(2s^2+s+2)=s^4-2s^3-7s^2-3s-1>0$ for $s\ge4$,
i.e.\ $a\ge14$; for $a=12,13$ one has $\mathrm{lo}_{x_0}=132,140$.\hfill$\square$

\textbf{Lemma S (a small connected set).} Let $a\ge1$, $H\ge1$, $R=R(x,y,i,k)$, $R'=R(x',y',i',k')$ with
$x,x',y,y'\le a$, and let $Q$ be the capped box of the lemma with $A=B=a$. Then $Q\cap\mathbb Z^3$
contains a connected set $S$ containing all vertices of $Q$ with $|S|\le 8a+10+H$.

\emph{Proof.} The vertices of $Q$ lie among the corners of the layers $G\times\{0\}$ and
$G\times\{H-1\}$ and the (at most $5+5$) vertices of $R\times\{H\}$ and $R'\times\{-1\}$. In the layer
$z=H-1$ take the ``U'' consisting of the row $y=0$, the column $x=0$ and the row $y=a$ ($3a+1$ points,
containing the four corners) and the segment $\{x\}\times[1,y]$ ($y\le a$ points, attached to the U at
$(x,0)$). Then each vertex $(0,0),(i,0),(0,k),(x,1),(x,y)$ of $R$, lifted to $z=H$, lies directly above a
point of this set. Do the same in the layer $z=0$ for $R'$, and join the two layers by the column
$\{(0,0)\}\times[1,H-2]$ ($H-2$ points if $H\ge2$; if $H=1$ the two layers coincide and only one U is
needed). Adding the at most $10$ cap vertices gives a connected set with at most
$2(3a+1)+2a+(H-2)+10=8a+10+H$ points.\hfill$\square$

\textbf{Theorem (a long range; part (iii) of the proof rests on a finite computation, Section~\ref{sec:evidence}).} Let $n\ge230$, $a_1=\lfloor n/12\rfloor$ and
\[
U(n)=6(a_1+1)^2(n-8a_1-10)-6n=\tfrac{n^3}{72}+O(n^2)\approx\tfrac38M(n).
\]
Every $m$ with $0\le m\le U(n)$ occurs, except possibly the $m$ in
\[
E=\{1,2,3,4,5,7,8,10,11,13,14,16,17,19,20,23,25,29,31,35,37,41,43,49,55,61,67\}.
\]

\emph{Proof.} Small multiples of $3$ come from planar polyominoes (i), large values from capped boxes with pentagon caps (ii, Lemmas P, S, R), and the remaining small values from capped boxes over small rectangles by a finite computation (iii). \emph{(i) $m\equiv0\pmod3$, $m\le2026$.} $m=0$ is a box, and $m=3m'$ with
$2\le m'\le\lfloor\frac{n-1}2\rfloor\lfloor\frac n2\rfloor$ is realised by a polycube of height one (Theorem~3);
this bound exceeds $676$. ($m=3\in E$.)

\emph{(ii) $2027\le m\le U(n)$.} For $12\le a\le a_1$ put $\ell(a)=2\alpha(a)+\Lambda_0(a)-1$ and
$U_a(n)=6(a+1)^2(n-8a-10)-6n$. Let $\ell(a)\le m\le U_a(n)$ and $T=m+6n$. Let $H$ be the largest integer
with $T-\Lambda_0H\ge2\alpha$; since $T=m+6n>\ell(a)+1=\Lambda_0+2\alpha$, $H\ge1$, and $T-\Lambda_0H\in[2\alpha,2\alpha+\Lambda_0-1]
\subseteq[2\alpha,2\Lambda_0]$ by Lemma~P. By Lemma~P there are pentagons $R,R'$ with $\Delta(R),\Delta(R')\in[\alpha,\Lambda_0]$
and $\Delta(R)+\Delta(R')=T-\Lambda_0H$. For the capped box $Q$
we get $6\operatorname{vol}(Q+[0,1]^3)=T$. Moreover
$\operatorname{def}(Q)\le\Delta(R)+\Delta(R')-12<\ell(a)\le m$, so $|Q\cap\mathbb Z^3|-n=(m-\operatorname{def}Q)/6>0$.
From $T\le \Lambda_0\,(n-8a-10)$ we get $H\le(T-2\alpha)/\Lambda_0<n-8a-10$, so the set $S$ of Lemma~S has at most
$8a+10+H<n$ points. By Lemma~R there is a polycube with $n$ cells and $6\operatorname{vol}(\operatorname{conv}P)=T$, i.e.\ with the value $m$.

It remains to see that the intervals $[\ell(a),U_a(n)]$, $12\le a\le a_1$, cover $[2027,U(n)]$, where
$U(n)=U_{a_1}(n)$. From $2\mathrm{lo}_{x_0}\le2a^2-6$ (Lemma~P), $\ell(a)\le12a^2+24a+11$; in particular
$\ell(12)\le2027$ (in fact $\ell(12)=2009$). (Any threshold above $2009$ would do; $2027$ is the value of $12a^2+24a+11$ at $a=12$.) For $12\le a<a_1$ we have $n\ge12(a+1)>12a$, and since
$U_a(n)$ increases with $n$,
\[
U_a(n)+1\ \ge\ 24a^3-12a^2-168a-59\ \ge\ 12a^2+48a+47\ \ge\ \ell(a+1).
\]
If $2027\le m\le U(n)$, let $a^*$ be the largest $a\le a_1$ with $\ell(a)\le m$; if $a^*<a_1$ then
$m<\ell(a^*+1)\le U_{a^*}(n)+1$, and if $a^*=a_1$ then $m\le U_{a_1}(n)$. In both cases
$m\in[\ell(a^*),U_{a^*}(n)]$. 

\emph{(iii) $m\le2026$, $3\nmid m$, $m\notin E$.} Use capped boxes with $1\le A\le B\le5$ (so
$N\in[4,36]$) and caps $R,R'$ that are empty or convex hulls of at most four lattice points of
$G$. For a pair of caps put $p_{\mathrm{cap}}=|R\cap\mathbb Z^2|+|R'\cap\mathbb Z^2|$ and note $\operatorname{def}_2(R)+\operatorname{def}_2(R')=\operatorname{def}(Q)$.
If $\operatorname{def}_2(R)+\operatorname{def}_2(R')\le m$ and $\operatorname{def}_2(R)+\operatorname{def}_2(R')\equiv m\pmod 6$, put $k=(m-\operatorname{def}_2(R)-\operatorname{def}_2(R'))/6$; then for every $n\equiv p_{\mathrm{cap}}-k\pmod N$ the capped box
with $H=(n-p_{\mathrm{cap}}+k)/N$ satisfies $6\operatorname{vol}(Q+[0,1]^3)-6n=\operatorname{def}(Q)+6k=m$ and $|Q\cap\mathbb Z^3|=n+k\ge n$.
For $n\ge230$ (indeed $n\ge144$) the remaining conditions hold automatically: $p_{\mathrm{cap}}\le72$ gives
$H\ge(n-72)/36\ge1$, and the connected set $S$ formed by the two full layers $z=0$ and $z=H-1$, the column
$\{(0,0)\}\times[1,H-2]$ and the at most $8$ cap vertices contains all vertices of $Q$ and has
$|S|\le\max(N+8,\,2N+H+6)$. Since $k\le\lfloor2026/6\rfloor=337$, $p_{\mathrm{cap}}\ge0$ and $H\le(n+337)/N$,
\[
n-|S|\ \ge\ f(N):=n-6-2N-\frac{n+337}N ,
\]
and $f$ is concave in $N$ with $f(4)>0$, $f(36)>0$ for $n\ge144$; hence $|S|\le n$ and Lemma~R applies.
So $m$ occurs for all $n\ge230$ in the residue class $p_{\mathrm{cap}}-k\bmod N$. A finite computation (all such caps
for the $15$ boxes; $3600=\operatorname{lcm}$ of the moduli $N$) shows that for every
$m\le2026$ with $3\nmid m$ the union of these classes, lifted to $\mathbb Z/3600$, is all of
$\mathbb Z/3600$ exactly when $m\notin E$.\hfill$\square$

\emph{Remarks.} The argument works verbatim for $n\ge144$ (where $a_1\ge12$), and $U(n)$ may
be replaced by $\max_{12\le a\le a_1}U_a(n)$.

\emph{The set $E$.} $E$ is the set of values $m\le2026$ not reached by the constructions (i)--(iii); it is
not claimed that these values are missing. The values $1,2,4,7$ never occur; $3$, $5$ and $8$ occur exactly
under the arithmetic conditions proved above; $10,11,13$ occur under the sufficient conditions of the
proposition. The heuristic data for $n=230$ (Section~\ref{sec:evidence}) suggest that the
members $\ge14$ of $E$ are artefacts of the constructions.

\emph{Summary.} For a polycube with $n$ cells and $m=6\operatorname{vol}(\operatorname{conv}P)-6n$:
\begin{center}\small
\begin{tabular}{l|l|l}
$m$ & occurs & reference\\\hline
$0$ & for all $n$ & a box (subsection \emph{Dimension three})\\
$1,2,4$ & never & Theorem (small values)(i)\\
$7$ & never & Theorem ($m=7$)\\
$3$ & iff $n+1$ is composite & Theorem (small values)(ii)\\
$5$ & iff $n+1=abc$ with $a,b,c\ge2$ & Theorem (small values)(iii)\\
$8$ & iff $n\equiv1\pmod4$ and $n\ge5$ & Theorem ($m=8$)\\
$10,11,13$ & under the sufficient conditions & Proposition (constructions\\
 & stated there & for $m=10,11,13$)\\
$m\le U(n)$, $m\notin E$ & for all $n\ge230$ & Theorem (a long range)
\end{tabular}
\end{center}

\textbf{Top range.} If some spanning tree of $P$ has an unbalanced edge vector, then $m\le M(n)-\rho(n)$ with
$\rho(n)-3$ the middle entry of the unique vector $v_2$ with entries differing by at most $2$ and spread
exactly $2$ (so $\rho(n)=\frac{n-1}3+O(1)$). Indeed, every unbalanced integer vector with the same sum majorizes
$v_2$ (check the three residue classes of $n-1$ modulo~$3$), a unit transfer from $a_i$ to $a_j$ with
$a_i\ge a_j+2$ changes $F$ by $(\frac12+\frac{a_k}6)(a_i-a_j-1)\ge0$ ($k$ the third index), so $F\le F(v_2)$, and $6F(\text{balanced})-6F(v_2)=\rho(n)$. Hence values $M(n)-\rho(n)<m\le M(n)$ come only from polycubes whose spanning trees
are all balanced; by the enumeration in Section~\ref{sec:evidence}, for $n\le13$ such gaps occur only for $n\le8$.
The range between $U(n)$ and $M(n)-\rho(n)$ is not covered by a proof.

\subsection*{Conjectures for $d=3$}
The computer data on which the following conjectures rest are collected in Section~\ref{sec:evidence}.
\begin{enumerate}
\item The sufficient conditions of the proposition above for $m=10$ ($n\ge5$), $m=11$ and $m=13$ ($n\ge7$) are
also necessary.
\item For $n\ge5$ every polycube with $m=10$ is a box with two cells removed.
\item For $n\ge12$ every $m\in[0,M(n)]\setminus\{1,2,3,4,5,7,8,10,11,13,14\}$ occurs, and
for $n\ge 9$ all values close to $M(n)$ occur.
\end{enumerate}
\section{Polyhexes}\label{sec:hex}
\textbf{The conjecture.} In S.~Kurz, \emph{Convex hulls of polyominoes} (Section~\ref{sec:paper}),
Conjecture~2 states (quoted after Gaur, below) that the convex hull of $n$ edge-to-edge
connected regular hexagons of area $1$ has area at most
$\frac16\bigl\lfloor n^2+\frac{14}{3}n+1\bigr\rfloor$. H.~Harborth, M.~Koch and S.~Kurz,
\emph{Enumeration of generalized polyominoes} (Section~10), state this formula as the maximum,
with a reference to a paper ``in preparation'' that did not appear. For $3\mid n$ the formula
is too large by $\frac16$. The maxima $M(n)$ of the hull area for $n\le16$ (computer checks: Section~\ref{sec:evidence}) are listed below as $6M(n)$, together with the integers $6\cdot\frac16\lfloor n^2+\frac{14}3n+1\rfloor$ of the conjectured formula (they differ exactly for $n=3,6,9,12,15$).
\begin{center}\footnotesize\setlength{\tabcolsep}{3pt}
\begin{tabular}{l|rrrrrrrrrrrrrrrr}
$n$ & 1 & 2 & 3 & 4 & 5 & 6 & 7 & 8 & 9 & 10 & 11 & 12 & 13 & 14 & 15 & 16\\\hline
$6M(n)$ & 6 & 14 & 23 & 35 & 49 & 64 & 82 & 102 & 123 & 147 & 173 & 200 & 230 & 262 & 295 & 331\\
 formula & 6 & 14 & 24 & 35 & 49 & 65 & 82 & 102 & 124 & 147 & 173 & 201 & 230 & 262 & 296 & 331
\end{tabular}
\end{center}
For example, for $n=3$ the bent triple of cells has hull area $\frac{23}{6}$ and the other two triples have less, whereas the formula gives $\frac{24}6=4$. V.~Steffanov\'a,
\emph{Extremal polyominoes} (master thesis, Prague 2014, Section~3.2.3) also says that her
``washtub'' attains Kurz's estimate; this is likewise true only for $3\nmid n$.

\textbf{The theorem.} P.~Gaur, \emph{The maximum area of the convex hull of a polyhex},
\cite{Gaur26} proves that the maximum is
\[
M(n)=\tfrac16\bigl\lceil n^2+\tfrac{14}{3}n\bigr\rceil
     =\tfrac16\bigl(\bigl\lfloor n^2+\tfrac{14}{3}n+1\bigr\rfloor-[3\mid n]\bigr),
\]
and that the extremal polyhex is unique up to lattice symmetries and translations. It is
a path of three straight runs, see below. As the preprint states, its Section~5 (uniqueness) was generated with the AI model Claude.
We sketch the proof; the computer checks are listed in Section~\ref{sec:evidence}.

\emph{Coordinates.} Cell centres are the points $(q,r)\in\mathbb Z^2$ (axial coordinates; a
linear map of determinant $1$ carries this to the hexagonal tiling). Neighbouring centres
differ by $\pm d_1,\pm d_2,\pm d_3$ with $d_1=(1,0)$, $d_2=(0,1)$, $d_3=(1,-1)$. The central cell is
$H=\operatorname{conv}\{\pm(\frac13,\frac13),\pm(-\frac13,\frac23),\pm(\frac23,-\frac13)\}$, of
area $1$. For a polyhex $S\subset\mathbb Z^2$ we have $\operatorname{conv}(S+H)=P+H$ with
$P=\operatorname{conv}S$. Let $w_i$ be the width of $P$ under $f_1=q+2r$, $f_2=q-r$,
$f_3=2q+r$.

\begin{figure}[htbp]\centering
\begin{tikzpicture}[scale=0.85]
\path[fill=gray!25,draw=black,line width=0.4pt] (0.5000,0.2887) -- (0.0000,0.5774) -- (-0.5000,0.2887) -- (-0.5000,-0.2887) -- (0.0000,-0.5774) -- (0.5000,-0.2887) -- cycle;
\path[fill=gray!25,draw=black,line width=0.4pt] (1.0000,1.1547) -- (0.5000,1.4434) -- (0.0000,1.1547) -- (0.0000,0.5774) -- (0.5000,0.2887) -- (1.0000,0.5774) -- cycle;
\path[fill=gray!25,draw=black,line width=0.4pt] (1.5000,2.0207) -- (1.0000,2.3094) -- (0.5000,2.0207) -- (0.5000,1.4434) -- (1.0000,1.1547) -- (1.5000,1.4434) -- cycle;
\path[fill=gray!25,draw=black,line width=0.4pt] (2.0000,2.8868) -- (1.5000,3.1754) -- (1.0000,2.8868) -- (1.0000,2.3094) -- (1.5000,2.0207) -- (2.0000,2.3094) -- cycle;
\path[fill=gray!25,draw=black,line width=0.4pt] (3.0000,2.8868) -- (2.5000,3.1754) -- (2.0000,2.8868) -- (2.0000,2.3094) -- (2.5000,2.0207) -- (3.0000,2.3094) -- cycle;
\path[fill=gray!25,draw=black,line width=0.4pt] (4.0000,2.8868) -- (3.5000,3.1754) -- (3.0000,2.8868) -- (3.0000,2.3094) -- (3.5000,2.0207) -- (4.0000,2.3094) -- cycle;
\path[fill=gray!25,draw=black,line width=0.4pt] (5.0000,2.8868) -- (4.5000,3.1754) -- (4.0000,2.8868) -- (4.0000,2.3094) -- (4.5000,2.0207) -- (5.0000,2.3094) -- cycle;
\path[fill=gray!25,draw=black,line width=0.4pt] (5.5000,2.0207) -- (5.0000,2.3094) -- (4.5000,2.0207) -- (4.5000,1.4434) -- (5.0000,1.1547) -- (5.5000,1.4434) -- cycle;
\path[fill=gray!25,draw=black,line width=0.4pt] (6.0000,1.1547) -- (5.5000,1.4434) -- (5.0000,1.1547) -- (5.0000,0.5774) -- (5.5000,0.2887) -- (6.0000,0.5774) -- cycle;
\path[fill=gray!25,draw=black,line width=0.4pt] (6.5000,0.2887) -- (6.0000,0.5774) -- (5.5000,0.2887) -- (5.5000,-0.2887) -- (6.0000,-0.5774) -- (6.5000,-0.2887) -- cycle;
\fill (0.0000,0.0000) circle (1.6pt);
\fill (0.5000,0.8660) circle (1.6pt);
\fill (1.0000,1.7321) circle (1.6pt);
\fill (1.5000,2.5981) circle (1.6pt);
\fill (2.5000,2.5981) circle (1.6pt);
\fill (3.5000,2.5981) circle (1.6pt);
\fill (4.5000,2.5981) circle (1.6pt);
\fill (5.0000,1.7321) circle (1.6pt);
\fill (5.5000,0.8660) circle (1.6pt);
\fill (6.0000,0.0000) circle (1.6pt);
\path[draw=black,dashed,line width=0.8pt] (-0.5000,0.2887) -- (-0.5000,-0.2887) -- (0.0000,-0.5774) -- (6.0000,-0.5774) -- (6.5000,-0.2887) -- (6.5000,0.2887) -- (5.0000,2.8868) -- (4.5000,3.1754) -- (1.5000,3.1754) -- (1.0000,2.8868) -- cycle;
\end{tikzpicture}\hfill
\begin{tikzpicture}[scale=0.85]
\path[fill=gray!70,draw=black] (0.0000,0.0000) -- (6.0000,0.0000) -- (4.5000,2.5981) -- (1.5000,2.5981) -- cycle;
\path[fill=gray!35,draw=black,line width=0.3pt] (0.0000,0.0000) -- (0.0000,-0.5774) -- (6.0000,-0.5774) -- (6.0000,0.0000) -- cycle;
\path[fill=gray!35,draw=black,line width=0.3pt] (6.0000,0.0000) -- (6.5000,0.2887) -- (5.0000,2.8868) -- (4.5000,2.5981) -- cycle;
\path[fill=gray!35,draw=black,line width=0.3pt] (4.5000,2.5981) -- (4.5000,3.1754) -- (1.5000,3.1754) -- (1.5000,2.5981) -- cycle;
\path[fill=gray!35,draw=black,line width=0.3pt] (1.5000,2.5981) -- (1.0000,2.8868) -- (-0.5000,0.2887) -- (0.0000,0.0000) -- cycle;
\path[fill=gray!10,draw=black,line width=0.3pt] (0.0000,0.0000) -- (-0.5000,0.2887) -- (-0.5000,-0.2887) -- (0.0000,-0.5774) -- cycle;
\path[fill=gray!10,draw=black,line width=0.3pt] (6.0000,0.0000) -- (6.0000,-0.5774) -- (6.5000,-0.2887) -- (6.5000,0.2887) -- cycle;
\path[fill=gray!10,draw=black,line width=0.3pt] (4.5000,2.5981) -- (5.0000,2.8868) -- (4.5000,3.1754) -- cycle;
\path[fill=gray!10,draw=black,line width=0.3pt] (1.5000,2.5981) -- (1.5000,3.1754) -- (1.0000,2.8868) -- cycle;
\begin{scope}[dotted]
\path[draw=black,line width=0.3pt] (0.5000,0.2887) -- (0.0000,0.5774) -- (-0.5000,0.2887) -- (-0.5000,-0.2887) -- (0.0000,-0.5774) -- (0.5000,-0.2887) -- cycle;
\path[draw=black,line width=0.3pt] (1.0000,1.1547) -- (0.5000,1.4434) -- (0.0000,1.1547) -- (0.0000,0.5774) -- (0.5000,0.2887) -- (1.0000,0.5774) -- cycle;
\path[draw=black,line width=0.3pt] (1.5000,2.0207) -- (1.0000,2.3094) -- (0.5000,2.0207) -- (0.5000,1.4434) -- (1.0000,1.1547) -- (1.5000,1.4434) -- cycle;
\path[draw=black,line width=0.3pt] (2.0000,2.8868) -- (1.5000,3.1754) -- (1.0000,2.8868) -- (1.0000,2.3094) -- (1.5000,2.0207) -- (2.0000,2.3094) -- cycle;
\path[draw=black,line width=0.3pt] (3.0000,2.8868) -- (2.5000,3.1754) -- (2.0000,2.8868) -- (2.0000,2.3094) -- (2.5000,2.0207) -- (3.0000,2.3094) -- cycle;
\path[draw=black,line width=0.3pt] (4.0000,2.8868) -- (3.5000,3.1754) -- (3.0000,2.8868) -- (3.0000,2.3094) -- (3.5000,2.0207) -- (4.0000,2.3094) -- cycle;
\path[draw=black,line width=0.3pt] (5.0000,2.8868) -- (4.5000,3.1754) -- (4.0000,2.8868) -- (4.0000,2.3094) -- (4.5000,2.0207) -- (5.0000,2.3094) -- cycle;
\path[draw=black,line width=0.3pt] (5.5000,2.0207) -- (5.0000,2.3094) -- (4.5000,2.0207) -- (4.5000,1.4434) -- (5.0000,1.1547) -- (5.5000,1.4434) -- cycle;
\path[draw=black,line width=0.3pt] (6.0000,1.1547) -- (5.5000,1.4434) -- (5.0000,1.1547) -- (5.0000,0.5774) -- (5.5000,0.2887) -- (6.0000,0.5774) -- cycle;
\path[draw=black,line width=0.3pt] (6.5000,0.2887) -- (6.0000,0.5774) -- (5.5000,0.2887) -- (5.5000,-0.2887) -- (6.0000,-0.5774) -- (6.5000,-0.2887) -- cycle;
\end{scope}
\fill (0.0000,0.0000) circle (1.6pt);
\fill (0.5000,0.8660) circle (1.6pt);
\fill (1.0000,1.7321) circle (1.6pt);
\fill (1.5000,2.5981) circle (1.6pt);
\fill (2.5000,2.5981) circle (1.6pt);
\fill (3.5000,2.5981) circle (1.6pt);
\fill (4.5000,2.5981) circle (1.6pt);
\fill (5.0000,1.7321) circle (1.6pt);
\fill (5.5000,0.8660) circle (1.6pt);
\fill (6.0000,0.0000) circle (1.6pt);
\end{tikzpicture}

\caption{Left: the extremal polyhex $W(3,3,3)$ with $10$ cells; its convex hull (dashed) has area
$\frac{147}6=\frac{49}2$ cells. Right: the decomposition of this hull $P+H$ into the hull $P$ of the
centres (dark, area $\frac{27}2$), parallelograms along the edges of $P$ (medium, total area $10$),
and sectors at the corners of $P$ which together form one cell (light, area $1$).}\label{fig:washtub}
\end{figure}
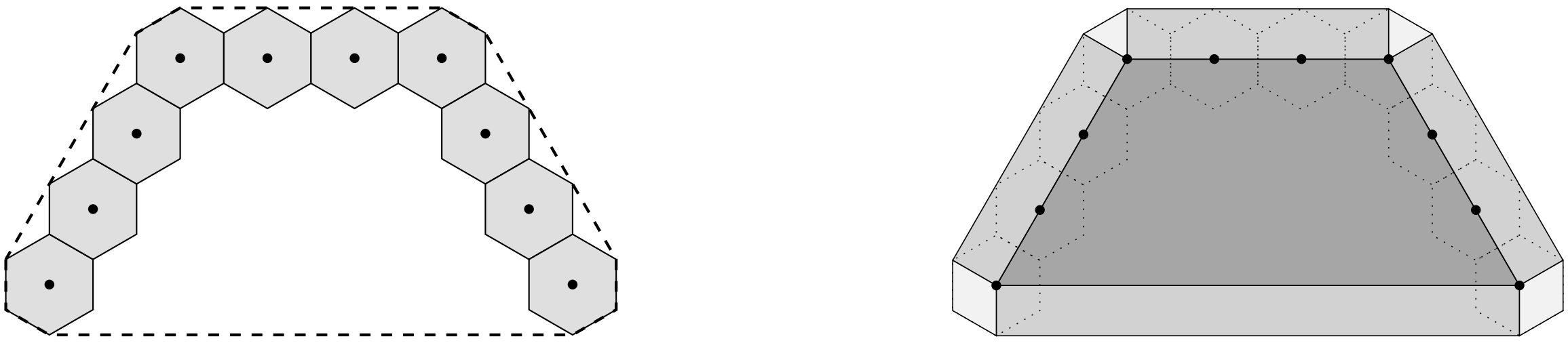

\emph{Step 1 (area identity).} $H$ is a translate of the zonotope
$[0,(\frac23,-\frac13)]+[0,(\frac13,\frac13)]+[0,(-\frac13,\frac23)]$, and $\operatorname{area}(K+[0,g])=\operatorname{area}K+
\operatorname{width}_{\det(g,\cdot)}K$. Hence
$\operatorname{area}(P+H)=\operatorname{area}P+1+\frac13(w_1+w_2+w_3)$ (Figure~\ref{fig:washtub}).

\emph{Step 2 (area of $P$).} Fix a spanning tree of $S$ with $a,b,c$ edges parallel to $d_1,d_2,d_3$;
$a+b+c=n-1$, $m=\max(a,b,c)$. Its edges are unit segments with $|\det(d_i,d_j)|=1$ for $i\ne j$, so
Gori's Theorem~1.4 for $d=2$ (Section~\ref{sec:segments}; its proof is the leaf-by-leaf induction with
Lemma~A, cf.\ Corollary~7.3 below) gives $\operatorname{area}P\le\frac12(ab+bc+ca)$.

\emph{Step 3 (widths).} Join cells where $f_i$ is minimal and maximal by the tree path
$Q_i$; then $w_1+w_2+w_3=\sum_e \gamma(e)$, where $\gamma(e)$ is the sum of the increments
along $e$ of those $f_i$ with $e\in Q_i$, each taken in the direction in which $Q_i$
passes $e$. The increments of $(f_1,f_2,f_3)$ along $d_1,d_2,d_3$ are $(1,1,2)$, $(2,-1,1)$,
$(-1,2,1)$. So $\gamma(e)\le3$, unless $e$ lies on all three paths with three positive
increments ($\gamma(e)=4$, ``full'' edge). The three paths pass their common subpath in fixed
directions, and the sign patterns of $(f_1,f_2)$ for $d_1,d_2,d_3$ are distinct. Hence all
full edges are parallel, and $w_1+w_2+w_3\le3(n-1)+m$.

\emph{Step 4 (arithmetic).} Combining Steps~1--3, $6\operatorname{area}(P+H)\le L:=3(ab+bc+ca)+6+6(n-1)+2m$.
With $c=m$, $a=c-x$, $b=c-y$ ($x,y\ge0$) one checks
\[3n^2+14n+2-3L=\tfrac32(x-y)^2+\tfrac12(x-1)(3x-1)+\tfrac12(y-1)(3y-1)\ge0,\]
so $L\le\lceil n^2+\frac{14}{3}n\rceil$, since $3n^2+14n\equiv2n \pmod 3$.

\emph{Construction.} With $\{a,b,c\}$ as equal as possible and $b$ largest, the walk
$d_2^{\,a}d_1^{\,b}d_3^{\,c}$ from the origin gives a polyhex $W(a,b,c)$. Its centre hull is the
quadrilateral with vertices $(0,0),(0,a),(b,a),(b+c,a-c)$, of area
$\frac12(ab+bc+ca)$, and $w_1+w_2+w_3=3(n-1)+b$. Thus every inequality is an equality, and
$6\operatorname{area}=\lceil n^2+\frac{14}{3}n\rceil$.

\emph{Uniqueness.} If $S$ is extremal, then for every spanning tree all bounds are sharp.
Since the quadratic form in Step~4 equals $0,1,2$ for $n\equiv2,1,0\pmod 3$, we get
$x,y\in\{0,1\}$, so $\{a,b,c\}$ is balanced, and $w_1+w_2+w_3=3(n-1)+m$. So there
are exactly $m$ full edges, which form the whole class of $m$ parallel tree edges, and
$\gamma(e)=3$ for every other edge. Now $\gamma(e)=3$ means: $e$ lies on exactly two paths, one of them
the path of its ``own'' functional (the one with increment $\pm2$), and both increments are positive. After a
rotation the full edges are a straight run $p_0,\dots,p_m$ in direction $d_1$, traversed by all
three paths. Tree edges attached to inner points $p_l$ would have $\gamma(e)=0$, so there are none. In the
subtree at $p_0$, every edge has exactly two of the three starting cells below it; so this subtree is a path, and
the same two paths $Q_j,Q_k$ traverse it. The condition $\gamma(e)=3$ then forces all its steps,
oriented towards $p_0$, to be the same $d_2$ (pair $\{Q_1,Q_3\}$) or the same $d_3$ (pair $\{Q_2,Q_3\}$).
The same holds at $p_m$. Hence the tree is the walk $A^\alpha d_1^{\,m}B^\beta$ with
$A,B\in\{d_2,d_3\}$. Since for $n\ge4$ all three classes occur, $A\ne B$, and after the reflection
$(q,r)\mapsto(q+r,-r)$ the polyhex is $W(\alpha,m,\beta)$; $W(i,j,k)$ and $W(k,j,i)$ are
congruent. \hfill$\square$

\emph{Remarks.} The reduction by a lattice symmetry in the uniqueness proof is simpler if one notes that
the analysis of equality holds for any choice of the extremal cells. Section~4 of the preprint identifies the extremal
shape with Steffanov\'a's ``washtub'' only as a belief and dates her thesis 2015 (its title page says 2014). The preprint links a Lean~4
formalisation.\footnote{\url{https://github.com/pragyaangaur/Polyhex-Hull}}

\subsection*{A potential-function proof of the polyhex bound}\label{sec:hexpot}
Steffanov\'a's potential-function method fails for
triangles (Section~\ref{sec:iamond}; see also the table in Section~\ref{sec:techniques}). For hexagons it can be repaired. The repaired method replaces Steps~2 and~3 above by a single induction, which proves the sum of the two bounds,
\[6\operatorname{area}P+2\operatorname{wd}(S)\le3(ab+bc+ca)+6(n-1)+2m.\]
The induction removes a leaf of a spanning tree, and this leaf must not be a ``corner leaf'' (defined below) whenever such a leaf exists.

Notation as above; in addition $w_k(S)$ is the width of $f_k$ on $S$, $\operatorname{wd}(S)=w_1+w_2+w_3$, and
$A(S)=6\operatorname{area}\operatorname{conv}(S+H)$. By Step~1
\begin{equation}A(S)=6\operatorname{area}P+6+2\operatorname{wd}(S).\label{eq:AS}\end{equation}
For a spanning tree $T$ of $S$ let $a_k(T)$ be the number of its edges parallel to $d_k$,
$m(T)=\max_ka_k(T)$, and
\[\Phi(T)=3(a_1a_2+a_2a_3+a_3a_1)+6+6(n-1)+2m(T),\]
the right-hand side of Step~4. With the increments of Step~3, write $\sigma(e)=(\operatorname{sgn}f_k(e))_k$; then
$\sigma(\pm d_1)=\pm(+,+,+)$, $\sigma(\pm d_2)=\pm(+,-,+)$, $\sigma(\pm d_3)=\pm(-,+,+)$, and
\begin{equation}\text{if }e'\notin\{e,-e\}\text{, then }\sigma(e),\sigma(e')\text{ agree in some coordinate.}\tag{F}\end{equation}
The rotation $\rho(q,r)=(-r,q+r)$ maps $d_1\mapsto d_2\mapsto-d_3$, $d_3\mapsto d_1$ and satisfies
$f_1\circ\rho=f_3$, $f_2\circ\rho=-f_1$, $f_3\circ\rho=f_2$; it permutes the three classes
of edges cyclically and preserves all notions below.

\textbf{Definition.} Let $p$ be a leaf of $T$ with neighbour $x$ and $e=p-x$. If $e=\pm d_i$,
then $i$ is the \emph{class} of $p$ and $e$ its \emph{type}. The leaf $p$ is a \emph{corner
leaf} if $\sigma_k(e)f_k(y)\le\sigma_k(e)f_k(x)$ for all $y\in S\setminus\{p\}$ and $k=1,2,3$.

\textbf{Lemma 7.1.} If $p$ is a leaf of $T$, then $\operatorname{wd}(S)-\operatorname{wd}(S\setminus p)\le4$, with equality
only if $p$ is a corner leaf; otherwise the difference is at most $3$.

\emph{Proof.} Let $O=S\setminus p$, so $x\in O$ and $f_k(p)=f_k(x)+f_k(e)$ with $f_k(e)\ne0$.
If $f_k(e)>0$, then $f_k(p)>\min_Of_k$, hence
$w_k(S)-w_k(O)=\max(0,f_k(p)-\max_Of_k)\le f_k(e)$, with equality iff $\max_Of_k=f_k(x)$;
the case $f_k(e)<0$ is symmetric. Sum over $k$ and use $\sum_k|f_k(e)|=4$.\hfill$\square$

\textbf{Lemma 7.2 (slicing).} Let $K$ be compact convex, $x\in K$, $v\in\mathbb R^2$ and
$g=\det(v,\cdot)$. Then
$\operatorname{area}\operatorname{conv}(K\cup\{x+v\})-\operatorname{area}K\le\frac12(\max_Kg-\min_Kg)$.

\emph{Proof.} For $v=0$ there is nothing to prove. Otherwise this is Lemma~A of Section~\ref{sec:segments} for $d=2$, with $u=v/|v|$ and $s=|v|$:
the projection of $K$ onto $u^\perp$ has length $(\max_Kg-\min_Kg)/|v|$.\hfill$\square$

\textbf{Corollary 7.3.} Let $p$ be a leaf of class $i$ and type $e$, and put
$\Delta=\operatorname{area}P-\operatorname{area}\operatorname{conv}(S\setminus p)$. Then
$6\Delta$ is at most $3$ times the width of $\det(e,\cdot)$ on $S\setminus p$, and this width is at most $n-1-a_i(T)$.

\emph{Proof.} Lemma~7.2 with $K=\operatorname{conv}(S\setminus p)$ and $v=e$. Since
$\det(d_i,d_i)=0$ and $|\det(d_i,d_k)|=1$ for $k\ne i$, the function $\det(e,\cdot)$ changes along
each edge of $T-p$ by $0$ (class $i$) or $\pm1$ (otherwise), and $T-p$ has $n-1-a_i(T)$ edges of
the other two classes.\hfill$\square$

\textbf{Lemma 7.4.} $T$ has at most two corner leaves; if it has two, their types are opposite.
Hence, if every leaf of $T$ is a corner leaf, then $T$ is a path whose end leaves have types $d_j$
and $-d_j$ for some $j$.

\emph{Proof.} If $p$ is a corner leaf of type $e$, then
$\sigma_k(e)f_k(p)=\sigma_k(e)f_k(x)+|f_k(e)|>\sigma_k(e)f_k(y)$ for all $y\ne p$, so $p$ is the
\emph{unique} maximizer on $S$ of each of the three functions $\sigma_k(e)f_k$. Two corner leaves
cannot share such a function, so by (F) their types are opposite; a third corner leaf would have a
type that is not opposite to one of the first two. A tree with $n\ge2$ cells has at least two
leaves, and exactly two only if it is a path.\hfill$\square$

\textbf{Lemma 7.5.} Let $T$ be a path whose ends $p,p'$ have types $e$ and $-e$, $e\in\{\pm d_j\}$, such that $p'$ is a corner leaf and $a_j(T)\le\max_{k\ne j}a_k(T)$. Then the width of $\det(d_j,\cdot)$ on $S\setminus p$ is at
most $n-2-a_j(T)$.

\emph{Proof.} Since $\rho^3=-\mathrm{id}$, some power of $\rho$ maps $e$ to $d_1$, so we may take $e=d_1$ ($j=1$), and $\det(d_1,(q,r))=r$. Since $n=2$ would give
$a_1=1>0$, we have $n\ge3$, and $T$ is $p',x',\dots,x,p$ with $x'=p'+d_1$, $x=p-d_1$ and
$x\ne p'$. Suppose the width of $r$ on $S\setminus p$ equals $a_2+a_3=n-1-a_1$, the total
variation of $r$ along $p',x',\dots,x$. Then $r$ is monotone along this path.
\par\emph{Case 1: $r$ is non-decreasing.} Every class-$2$ edge is traversed as $+d_2$ and every class-$3$
edge as $-d_3$. Their $f_2$-increments are $-1$ and $-2$, and those of $\pm d_1$ are $\pm1$.
Since $p'$ is a corner leaf of type $-d_1$ and $x\ne p'$, we have $f_2(x)\ge f_2(x')$. Summing
the increments from $x'$ to $x$ gives $N_+-N_--a_2-2a_3\ge0$, where $N_\pm$ counts the $\pm d_1$
steps between $x'$ and $x$. Hence $a_1\ge N_++2\ge a_2+2a_3+2>\max(a_2,a_3)$, a contradiction.
\par\emph{Case 2: $r$ is non-increasing.} The reflection $(q,r)\mapsto(q+r,-r)$ of the uniqueness proof fixes $d_1$ and $f_3$,
swaps $d_2,d_3$ and $f_1,f_2$, reverses the monotonicity of $r$ and preserves corner leaves; it reduces Case~2 to Case~1.\hfill$\square$

\textbf{Theorem.} For every polyhex $S$ and every spanning tree $T$ of $S$: $A(S)\le\Phi(T)$.
Consequently $6\operatorname{area}\operatorname{conv}(S+H)\le\lceil n^2+\frac{14}3n\rceil$.

\emph{Proof.} Induction on $n$; for $n=1$, $A=6=\Phi$. Let $n\ge2$. Choose a leaf $p$ of $T$ that
is not a corner leaf if one exists; otherwise, by Lemma~7.4, $T$ is a path with corner ends of types
$\pm d_j$, and we choose either end. Then $S'=S\setminus p$ is a polyhex with spanning tree
$T'=T-p$, and $A(S')\le\Phi(T')$ by induction. Let $i$ be the class of $p$. Then
$\delta:=\Phi(T)-\Phi(T')=3(n-1-a_i(T))+6+2(m(T)-m(T'))$, and by \eqref{eq:AS},
$A(S)-A(S')=6\Delta+2\,\Delta\operatorname{wd}$, where $\Delta=\operatorname{area}P-\operatorname{area}\operatorname{conv}S'$ and $\Delta\operatorname{wd}=\operatorname{wd}(S)-\operatorname{wd}(S')$.
(a) $p$ not a corner leaf: $\Delta\operatorname{wd}\le3$ (Lemma~7.1) and $6\Delta\le3(n-1-a_i)$ (Corollary~7.3), so
$A(S)-A(S')\le\delta$.
(b) $p$ a corner leaf and $a_i(T)>a_k(T)$ for $k\ne i$: then $m(T')=m(T)-1$, so
$\delta=3(n-1-a_i)+8\ge6\Delta+2\cdot4$.
(c) $p$ a corner leaf and $a_i(T)\le\max_{k\ne i}a_k(T)$: by Lemma~7.5 and Corollary~7.3,
$6\Delta\le3(n-1-a_i)-3$, so $A(S)-A(S')\le3(n-1-a_i)+5<\delta$.
In all cases $A(S)\le A(S')+\delta\le\Phi(T)$. The last claim is Step~4.\hfill$\square$

\emph{Remarks.}
\begin{enumerate}[label=(\roman*)]
\item The choice of the leaf is essential: removing an arbitrary leaf breaks the
step already for $n=7$, for $S=\{(0,0),(1,0),(2,0),(3,0),(0,1),(-1,2),(-2,3)\}$ and the tree
consisting of the path $(-2,3),(-1,2),(0,1),(1,0),(2,0),(3,0)$ plus the edge $(0,0)(1,0)$, which has
counts $(3,0,3)$: removing the corner leaf $(-2,3)$ gives $A(S)-A(S')=71-54=17>15=\delta$.
\item The width part alone cannot be proved by leaf removal: for the path $d_1d_1(d_2d_3)^4d_1d_1$
($n=13$, counts $(4,4,4)$) both leaves are corner leaves with $\Delta\operatorname{wd}=4$ and $\Delta m=0$, so $\Delta\operatorname{wd}$ exceeds the increment $3$ of $3(n-1)+m$. In the combined step, the width bound $n-1-a_1$ of Corollary~7.3 would only give $32>30=\delta$, so Lemma~7.5 is needed. Case~(c) first occurs at $n=11$, for example for the path $d_1d_1d_2d_3d_2d_2d_3d_2d_1d_1$ with counts $(4,4,2)$.
\item Equality is only partly understood: an extremal
$S$ forces every spanning tree to be balanced and every removal step to be tight (for the tight pairs with $n\le10$ see Section~\ref{sec:evidence}). The
classification is not proved here, so uniqueness still rests on the argument above.
\item \emph{Polyiamonds.} The tree bound $\operatorname{area}\operatorname{conv}S\le\Phi_3(T)=n+\frac14(\sum a_ia_j+1)$ of Section~\ref{sec:iamond} holds for every pair (polyiamond, spanning tree). The direct analogue of the induction above fails, however: for $\Phi_3$ there are pairs $(S,T)$ in which \emph{no} leaf of $T$ can be removed with $\operatorname{area}\operatorname{conv}S-\operatorname{area}\operatorname{conv}(S\setminus p)\le\Phi_3(T)-\Phi_3(T-p)$; the smallest is the path of $4$ cells with counts $(1,1,1)$, where $\Phi_3$ is not tight on the smaller polyiamond (area $3<3\frac12$). A potential for triangles must carry more information than the three counts, as the width term $\operatorname{wd}(S)$ does for hexagons; a corrected potential, which removes a domino or a cherry per step, is given in Section~\ref{sec:iamondpot}.
\end{enumerate}

\section{Polyiamonds}\label{sec:iamond}
A \emph{polyiamond} is an edge-connected union of $n$ cells of the regular triangular
tiling; the area unit is one cell. Let $A_3(n)$ denote the maximum area of the convex
hull of a polyiamond with $n$ cells. We use the lattice vectors $u_1=(1,0)$,
$u_2=(\frac12,\frac{\sqrt3}2)$, $u_3=u_2-u_1$; the cell $(x,y,0)$ is the triangle
$xu_1+yu_2+\mathrm{conv}\{0,u_1,u_2\}$ (``up''), the cell $(x,y,1)$ is
$xu_1+yu_2+\mathrm{conv}\{u_1,u_1+u_2,u_2\}$ (``down''). A cell has area $\frac{\sqrt3}4$,
so the area of a lattice polygon in cells is its Euclidean area divided by
$\frac{\sqrt3}4$; in particular it is an integer (twice the area with respect to the
lattice basis $u_1,u_2$).

\emph{Outline.} The maximum $A_3(n)=\lfloor(n^2+10n+4)/12\rfloor$ is proved twice: by the geometric argument in ``The upper bound'' and by a potential function in ``A potential function for polyiamonds''. The potential also shows that every extremal figure has a tree as cell graph and balanced class numbers, and it yields a recursive generation of all candidates. For the explicit family (a straight row with up to four arms, possibly plus one cell) the hull area, the extremality criterion, the list of extremal members and their counts are proved (for $n=13$ and $n\ge15$; positions of an extra cell settled for $N\ge18$); that the family contains all extremal figures (Claim~C) is computer-checked for $6\le n\le72$ and open.

\subsection*{The bound of Steffanov\'a}
V.~Steffanov\'a \cite{Steff14} states as Theorem~12 that the convex hull of a polyiamond with $n$ cells has area at
most $\frac{n^2+10n+1}{12}$ (unit: one cell, as her value $1$ for $n=1$ confirms).
This is false. For $n=4$ the polyiamond with the cells $(0,0,1)$, $(1,0,0)$,
$(0,1,0)$, $(0,1,1)$ (a down cell with two neighbours, one of which carries a
further cell) has the hull with vertices $u_1$, $2u_1$, $u_1+2u_2$, $2u_2$, $u_2$,
of area $5>\frac{57}{12}$ (Figure~\ref{fig:iamondhull}, left). The stars of the Proposition below give
$\frac{n^2+10n+4}{12}$ for every $n\equiv4\pmod 6$; together with the Theorem (maximum area), her bound
fails exactly for $n\equiv4\pmod6$ (for all other $n$ the integer parts agree).

\emph{Where the proof fails.} Her proof follows the scheme of Lemma~2.2 of Part~I. A description
$(l_1,l_2,l_3,v_1,v_2,v_3)$ is built cell by cell, and every step raises exactly one
entry by one. With $a_i=l_i-1+v_i$ her bounding function is
$f=n+\frac14(a_1a_2+a_1a_3+a_2a_3)$, where $a_1+a_2+a_3=n-1$, and the induction step
claims that a new cell that raises $a_i$ enlarges the hull by at most
$1+\frac14(a_j+a_k)$. That claim is wrong. In the example above, add $(0,1,1)$ last:
the hull grows from $3$ to $5$, but the claim allows only $1+\frac24$. Changing the
order of construction does not help. The cell graph of the example is a path, and its
three edges cross cell edges of three different directions, so every order gives
$a=(1,1,1)$ and the final value $f=4\frac34<5$. Hence some step must break the claimed
bound.

The introduction of Gaur's preprint \cite{Gaur26} on polyhexes reports that Steffanov\'a solved the case
of triangles; by the above this is not so.

Her Theorem~13 says that for $n\ge7$ the extremal polyiamonds are one three-pointed
star, and for odd $n$ also one washtub. Its proof rests on Theorem~12, and the count
does not match an exhaustive enumeration (see the table under ``Numerical data'' in the subsection ``A potential function for polyiamonds''; e.g.\ $5$ extremal polyiamonds for $n=7$).

\subsection*{The lower bound: stars}
\textbf{Proposition (lower bound).} For every $n\ge1$,
\[A_3(n)\ \ge\ \Bigl\lfloor\frac{n^2+10n+4}{12}\Bigr\rfloor
 = n+\Bigl\lfloor\frac{(n-1)^2+3}{12}\Bigr\rfloor .\]

\begin{figure}[htbp]\centering
\begin{tikzpicture}[scale=0.55]
\filldraw[fill=gray!45,draw=black] (0.000,0.000) -- (1.000,0.000) -- (0.500,0.866) -- cycle;
\filldraw[fill=gray!15,draw=black] (1.000,0.000) -- (1.500,0.866) -- (0.500,0.866) -- cycle;
\filldraw[fill=gray!15,draw=black] (1.000,0.000) -- (2.000,0.000) -- (1.500,0.866) -- cycle;
\filldraw[fill=gray!15,draw=black] (2.000,0.000) -- (2.500,0.866) -- (1.500,0.866) -- cycle;
\filldraw[fill=gray!15,draw=black] (2.000,0.000) -- (3.000,0.000) -- (2.500,0.866) -- cycle;
\filldraw[fill=gray!15,draw=black] (0.500,-0.866) -- (1.000,0.000) -- (0.000,0.000) -- cycle;
\filldraw[fill=gray!15,draw=black] (-0.500,-0.866) -- (0.500,-0.866) -- (0.000,0.000) -- cycle;
\filldraw[fill=gray!15,draw=black] (0.000,-1.732) -- (0.500,-0.866) -- (-0.500,-0.866) -- cycle;
\filldraw[fill=gray!15,draw=black] (-1.000,-1.732) -- (0.000,-1.732) -- (-0.500,-0.866) -- cycle;
\filldraw[fill=gray!15,draw=black] (-0.500,-2.598) -- (0.000,-1.732) -- (-1.000,-1.732) -- cycle;
\filldraw[fill=gray!15,draw=black] (-1.500,-2.598) -- (-0.500,-2.598) -- (-1.000,-1.732) -- cycle;
\filldraw[fill=gray!15,draw=black] (0.000,0.000) -- (0.500,0.866) -- (-0.500,0.866) -- cycle;
\filldraw[fill=gray!15,draw=black] (-0.500,0.866) -- (0.500,0.866) -- (0.000,1.732) -- cycle;
\filldraw[fill=gray!15,draw=black] (-0.500,0.866) -- (0.000,1.732) -- (-1.000,1.732) -- cycle;
\filldraw[fill=gray!15,draw=black] (-1.000,1.732) -- (0.000,1.732) -- (-0.500,2.598) -- cycle;
\filldraw[fill=gray!15,draw=black] (-1.000,1.732) -- (-0.500,2.598) -- (-1.500,2.598) -- cycle;
\draw[dashed,thick] (-1.500,2.598) -- (-1.500,-2.598) -- (-0.500,-2.598) -- (3.000,0.000) -- (2.500,0.866) -- (-0.500,2.598) -- cycle;

\end{tikzpicture}
\caption{The star $S(4,6,5)$ with $16$ cells ($O$ dark). Its convex hull (dashed) has
area $35=\frac{16^2+160+4}{12}$, while Steffanov\'a's bound is $34\frac34$.}
\label{fig:iamondstar}
\end{figure}
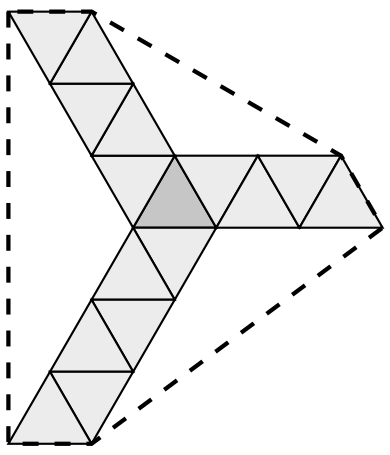

Let $O=(0,0,0)$ and let $\alpha,\beta,\gamma\ge0$. The \emph{star} $S(\alpha,\beta,\gamma)$ consists of $O$ and
three arms. Arm~1 is made of the $\alpha$ cells $(0,0,1),(1,0,0),(1,0,1),\dots$ of the
horizontal row of $O$, to the right of $O$. Arm~2 is made of the $\beta$ cells
$(0,-1,1),(0,-1,0),(0,-2,1),\dots$ of the row of $O$ parallel to $u_2$, below $O$.
Arm~3 is made of the $\gamma$ cells $(-1,0,1),(-1,1,0),(-2,1,1),\dots$ of the row of $O$
parallel to $u_3$, above $O$. Thus $n=1+\alpha+\beta+\gamma$. The rotation $\rho$ by $120^\circ$
about the centroid $g$ of $O$ maps the cells of the tiling to cells. It maps arm~1 of
$S(\gamma,\cdot,\cdot)$ onto arm~3 and, applied twice, arm~1 of $S(\beta,\cdot,\cdot)$ onto
arm~2. Figure~\ref{fig:iamondstar} shows $S(4,6,5)$.

\emph{Proof.} Write $e_X=\lfloor X/2\rfloor$ and $f_X=\lceil X/2\rceil$. The last cell
of arm~1 (or $O$, if $\alpha=0$) has the vertices $E_1=(e_{\alpha}+1)u_1$ and
$F_1=f_{\alpha}u_1+u_2$. Put $E_3=\rho(E_1)$, $F_3=\rho(F_1)$ with $\gamma$ in place of $\alpha$, and
$E_2=\rho^2(E_1)$, $F_2=\rho^2(F_1)$ with $\beta$ in place of $\alpha$. These six points are
vertices of $S(\alpha,\beta,\gamma)$. In Euclidean coordinates $g=(\frac12,\frac{\sqrt3}6)$,
$E_1-g=(e_{\alpha}+\frac12,-\frac{\sqrt3}6)$ and $F_1-g=(f_{\alpha},\frac{\sqrt3}3)$. Hence the
direction of $E_1-g$ lies in $[-30^\circ,0^\circ)$ and that of $F_1-g$ in
$(0^\circ,90^\circ]$. By the rotation, the directions of
$E_1,F_1,E_3,F_3,E_2,F_2$ (seen from $g$) increase weakly and wind exactly once around
$g$. So the six triangles $gE_1F_1$, $gF_1E_3$, $gE_3F_3$, $gF_3E_2$, $gE_2F_2$,
$gF_2E_1$ have disjoint interiors, and they lie in the convex hull, since $g\in O$.
Their areas in cells are $\frac13(2e_{\alpha}+1+f_{\alpha})$ for $gE_1F_1$ and
$f_{\alpha}(e_{\gamma}+\frac23)+\frac13e_{\gamma}$ for $gF_1E_3$, by a direct computation of the cross
products. The other four follow by symmetry. Using $e_X+f_X=X$, the sum is
\[n+f_{\alpha}e_{\gamma}+f_{\gamma}e_{\beta}+f_{\beta}e_{\alpha},\]
so the convex hull has at least this area. For $n-1=6k+j$ choose
$(\alpha,\beta,\gamma)=(2k,2k,2k)$, $(2k,2k,2k+1)$, $(2k,2k+1,2k+1)$, $(2k,2k+2,2k+1)$,
$(2k,2k+2,2k+2)$, $(2k+1,2k+2,2k+2)$ for $j=0,\dots,5$. Then
$f_{\alpha}e_{\gamma}+f_{\gamma}e_{\beta}+f_{\beta}e_{\alpha}$ equals $3k^2$, $3k^2+k$, $3k^2+2k$, $3k^2+3k+1$,
$3k^2+4k+1$, $3k^2+5k+2$, respectively. In each case this is
$\lfloor((n-1)^2+3)/12\rfloor$.\hfill$\square$

\begin{figure}[htbp]\centering
\begin{tikzpicture}[scale=1.2]
\path[fill=gray!50,draw=black,line width=0.3pt] (0.000,0.000) -- (1.000,0.000) -- (0.500,0.866) -- cycle;
\path[fill=gray!15,draw=black,line width=0.3pt] (1.000,0.000) -- (1.500,0.866) -- (0.500,0.866) -- cycle;
\path[fill=gray!15,draw=black,line width=0.3pt] (1.000,0.000) -- (2.000,0.000) -- (1.500,0.866) -- cycle;
\path[fill=gray!15,draw=black,line width=0.3pt] (0.500,0.866) -- (-0.500,0.866) -- (0.000,0.000) -- cycle;
\path[fill=gray!15,draw=black,line width=0.3pt] (0.500,0.866) -- (0.000,1.732) -- (-0.500,0.866) -- cycle;
\path[fill=gray!15,draw=black,line width=0.3pt] (-0.000,0.000) -- (0.500,-0.866) -- (1.000,-0.000) -- cycle;
\path[fill=gray!15,draw=black,line width=0.3pt] (-0.000,0.000) -- (-0.500,-0.866) -- (0.500,-0.866) -- cycle;
\path[draw=black,dashed,line width=0.7pt] (-0.500,-0.866) -- (0.500,-0.866) -- (2.000,0.000) -- (1.500,0.866) -- (0.000,1.732) -- (-0.500,0.866) -- cycle;
\fill (0.500,0.289) circle (1.2pt) node[font=\scriptsize,right,inner sep=2pt] {$g$};
\end{tikzpicture}

\caption{The star $S(2,2,2)$ with $n=7$ cells ($O$ dark) and the centroid $g$ of $O$. Its convex hull (dashed) has
area $10=\lfloor\frac{7^2+70+4}{12}\rfloor$; the six triangles $gE_1F_1$, $gF_1E_3$, $gE_3F_3$, $gF_3E_2$, $gE_2F_2$, $gF_2E_1$ of the proof have the areas $\frac43,2,\frac43,2,\frac43,2$.}
\label{fig:starS222}
\end{figure}
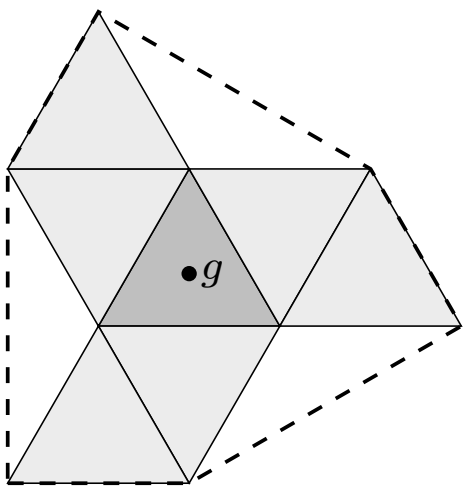

\begin{figure}[htbp]\centering
\begin{tikzpicture}[scale=1.1]
\path[fill=gray!12,draw=black,line width=0.4pt] (1.0000,0.0000) -- (1.5000,0.8660) -- (0.5000,0.8660) -- cycle;
\path[fill=gray!35,draw=black,line width=0.4pt] (1.0000,0.0000) -- (2.0000,0.0000) -- (1.5000,0.8660) -- cycle;
\path[fill=gray!35,draw=black,line width=0.4pt] (0.5000,0.8660) -- (1.5000,0.8660) -- (1.0000,1.7321) -- cycle;
\path[fill=gray!12,draw=black,line width=0.4pt] (1.5000,0.8660) -- (2.0000,1.7321) -- (1.0000,1.7321) -- cycle;
\path[draw=black,dashed,line width=0.9pt] (0.5000,0.8660) -- (1.0000,0.0000) -- (2.0000,0.0000) -- (2.0000,1.7321) -- (1.0000,1.7321) -- cycle;
\end{tikzpicture}\hfill
\begin{tikzpicture}[scale=0.9]
\path[fill=gray!35,draw=black,line width=0.4pt] (0.0000,0.0000) -- (1.0000,0.0000) -- (0.5000,0.8660) -- cycle;
\path[fill=gray!12,draw=black,line width=0.4pt] (0.5000,-0.8660) -- (1.0000,0.0000) -- (0.0000,0.0000) -- cycle;
\path[fill=gray!35,draw=black,line width=0.4pt] (0.5000,-0.8660) -- (1.5000,-0.8660) -- (1.0000,0.0000) -- cycle;
\path[fill=gray!12,draw=black,line width=0.4pt] (1.0000,0.0000) -- (1.5000,0.8660) -- (0.5000,0.8660) -- cycle;
\path[fill=gray!35,draw=black,line width=0.4pt] (0.5000,0.8660) -- (1.5000,0.8660) -- (1.0000,1.7321) -- cycle;
\path[fill=gray!12,draw=black,line width=0.4pt] (0.0000,0.0000) -- (0.5000,0.8660) -- (-0.5000,0.8660) -- cycle;
\path[fill=gray!35,draw=black,line width=0.4pt] (-1.0000,0.0000) -- (0.0000,0.0000) -- (-0.5000,0.8660) -- cycle;
\path[fill=gray!12,draw=black,line width=0.4pt] (1.5000,0.8660) -- (2.0000,1.7321) -- (1.0000,1.7321) -- cycle;
\path[fill=gray!35,draw=black,line width=0.4pt] (1.5000,0.8660) -- (2.5000,0.8660) -- (2.0000,1.7321) -- cycle;
\fill (0.5000,0.2887) circle (1.4pt);
\fill (1.0000,-0.5774) circle (1.4pt);
\fill (1.0000,1.1547) circle (1.4pt);
\fill (-0.5000,0.2887) circle (1.4pt);
\fill (2.0000,1.1547) circle (1.4pt);
\path[draw=black,dashed,line width=0.9pt] (-1.0000,0.0000) -- (0.5000,-0.8660) -- (1.5000,-0.8660) -- (2.5000,0.8660) -- (2.0000,1.7321) -- (1.0000,1.7321) -- (-0.5000,0.8660) -- cycle;
\end{tikzpicture}\hfill
\begin{tikzpicture}[scale=0.9]
\path[fill=gray!35,draw=black,line width=0.4pt] (0.0000,0.0000) -- (1.0000,0.0000) -- (0.5000,0.8660) -- cycle;
\path[fill=gray!12,draw=black,line width=0.4pt] (1.0000,0.0000) -- (1.5000,0.8660) -- (0.5000,0.8660) -- cycle;
\path[fill=gray!35,draw=black,line width=0.4pt] (1.0000,0.0000) -- (2.0000,0.0000) -- (1.5000,0.8660) -- cycle;
\path[fill=gray!12,draw=black,line width=0.4pt] (2.0000,0.0000) -- (2.5000,0.8660) -- (1.5000,0.8660) -- cycle;
\path[fill=gray!35,draw=black,line width=0.4pt] (2.0000,0.0000) -- (3.0000,0.0000) -- (2.5000,0.8660) -- cycle;
\path[fill=gray!70,draw=black,line width=0.4pt] (0.5000,-0.8660) -- (1.0000,0.0000) -- (0.0000,0.0000) -- cycle;
\fill (0.5000,0.2887) circle (1.4pt);
\fill (1.5000,0.2887) circle (1.4pt);
\fill (2.5000,0.2887) circle (1.4pt);
\path[draw=black,line width=1.2pt] (0.0000,0.0000) -- (3.0000,0.0000) -- (2.5000,0.8660) -- (0.5000,0.8660) -- cycle;
\path[draw=black,dashed,line width=0.9pt] (0.0000,0.0000) -- (0.5000,-0.8660) -- (3.0000,0.0000) -- (2.5000,0.8660) -- (0.5000,0.8660) -- cycle;
\end{tikzpicture}

\caption{Left: the polyiamond with $4$ cells and hull area $5$ (dashed), which violates the bound of
Steffanov\'a. Middle: a tree with $9$ cells in which every down cell (light) has two neighbours;
the hull (dashed, area $14$) equals $K+\triangle$, where $K$ is the hull of the centroids of the up cells and
$\triangle$ an up cell centred at the origin. Right: a down cell with only one neighbour (a \emph{down leaf},
dark) sticks out: the hull (dashed, area $8$) is larger than $K+\triangle$ (solid, area $5$).}\label{fig:iamondhull}
\end{figure}
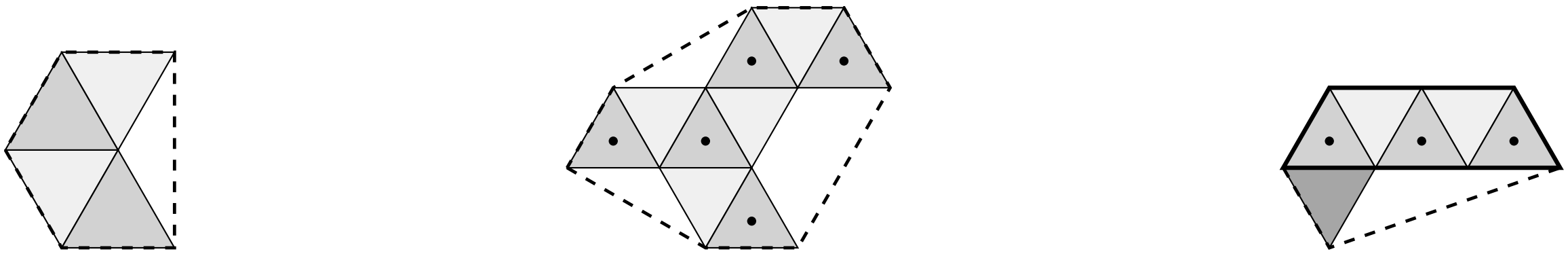

Figure~\ref{fig:starS222} shows the smallest case $n=7$ ($k=1$, $j=0$) of this choice.

\subsection*{The upper bound}
The lower bound is sharp: the theorem at the end of this subsection shows that
$A_3(n)=\lfloor\frac{n^2+10n+4}{12}\rfloor$ for all $n$.

The upper bound uses the method of K.~Bezdek, P.~Bra\ss{} and H.~Harborth \cite{BBH94} (Lemma~1 there, for axis-parallel segments), adapted to the three lattice directions.

\textbf{Lemma 8.1.} Let $K$ be a compact convex set, $p\in K$, $v$ a unit vector, $s\ge0$
and $q=p+sv$. Let $w$ be the length of the orthogonal projection of $K$ onto
$v^\perp$. Then $\mathrm{area}\,\mathrm{conv}(K\cup\{q\})\le\mathrm{area}\,K+\frac s2w$.

\emph{Proof.} This is Lemma~A of Section~\ref{sec:segments} for $d=2$ (for $s=0$ there is nothing to prove).\hfill$\square$

\textbf{Lemma 8.2.} Let $S$ be a connected union of finitely many segments, each
parallel to $u_1$, $u_2$ or $u_3$, with total lengths $L_1,L_2,L_3$. Then the convex
hull of $S$ has area at most $Q(L):=L_1L_2+L_1L_3+L_2L_3$ cells.

\emph{Proof.} This is Gori's Theorem~1.4 (Section~\ref{sec:segments}) for $d=2$, as in Step~2 of Section~\ref{sec:hex}:
$|\det(u_i,u_j)|=\frac{\sqrt3}2$ for $i\ne j$, and a cell has area $\frac{\sqrt3}4$. (It is also the case $n_\triangle=0$
of Lemma~8.8 below, whose proof is the leaf-by-leaf induction with Lemma~8.1.)\hfill$\square$

Three segments of length $\frac L3$ from one point at angles of $120^\circ$, or half of
a regular hexagon, give equality; so for total length $L$ the maximum is $\frac{L^2}3$.

\emph{Outline.} Lemmas~8.1 and~8.2 treat the continuous model, connected systems of segments, and give a bound $Q(L)$ in terms of the total lengths per direction. For a polyiamond $P$ the proof then has three parts.
(a) Lemma~8.3 reduces $\operatorname{conv}P$ to the hull $\operatorname{conv}U+\triangle$ of the up cells, together with the apexes of the down leaves, and computes $\mathrm{area}(K+\triangle)$.
(b) Lemma~8.4 (sharp corner lemma) bounds the area gained by adding one point, and Lemma~8.5 uses it to bound the total cost of all down leaves.
(c) The up cells, joined through their common down neighbours, form a connected system of segments and up triangles; Lemmas~8.6--8.8 bound the hull of such a system by a quadratic expression in its numbers of segments and triangles (Lemma~8.8 extends Lemma~8.2 to systems with triangles).
The Theorem combines (a)--(c) along a spanning tree of the cell graph and maximizes the resulting bound.

\emph{Notation.} We write points in lattice coordinates, $(x,y)=xu_1+yu_2$, and put
$\sigma=x+y$. In this subsection $\triangle=\mathrm{conv}\{0,u_1,u_2\}$ is the cell $(0,0,0)$. The up
cell $(x,y,0)$ is $(x,y)+\triangle$; we call $(x,y)$ its \emph{base point}. Let $U$ be the set of base
points of the up cells of a polyiamond $P$, and $u=|U|$. A
down cell with exactly one neighbour in $P$ is a \emph{down leaf}; its vertex that is not on
the common edge is its \emph{apex}. For a compact set $K$ and a linear functional $\varphi$ let
$M_\varphi(K)=\max_K\varphi$, and put
\[\omega(K)=\max_K(x+y)-\min_Kx-\min_Ky .\]
All areas are in cells. A point reflection exchanges up and down cells, so everything below
also holds with the colours exchanged.

\textbf{Lemma 8.3.} Let $n\ge2$. Then $\mathrm{conv}\,P$ is the convex hull of
$\mathrm{conv}\,U+\triangle$ and the apexes of the down leaves, and for every compact
convex set $K$
\[\mathrm{area}(K+\triangle)=\mathrm{area}\,K+2\omega(K)+1 .\]

\emph{Proof.} A down cell with at least two neighbours has all three vertices in up cells of
$P$, and a down leaf has two of them in its neighbour. This gives the first claim. For the
second, $\mathrm{area}(K+\triangle)=\mathrm{area}\,K+2V(K,\triangle)+\mathrm{area}\,\triangle$ with the mixed area
$V$. In units of the basis parallelogram (two cells), $2V(K,\triangle)$ is the sum of
$\max_K\det(\cdot,e)$ over the edge vectors $e=(1,0),(-1,1),(0,-1)$ of $\triangle$, which is
$\max_K(-y)+\max_K(x+y)+\max_K(-x)=\omega(K)$.\hfill$\square$

A down leaf attached to the up cell with base point $b$ across its edge parallel to $u_3$, $u_1$
or $u_2$ has its apex at $b+(1,1)$, $b+(1,-1)$ or $b+(-1,1)$; call this its \emph{type} $i=3,1,2$.
Let $K'=\mathrm{conv}\,U+\triangle$. Call two up cells \emph{adjacent} if they have a common down neighbour
in $P$. Their base points differ by a unit lattice vector, and for $n\ge2$ the resulting graph $G$
on the up cells is connected.

For a compact convex set $B$ put
\begin{gather*}\mu_3(B)=M_x+M_y-M_\sigma,\qquad\mu_1(B)=M_x+M_{-\sigma}-M_{-y},\\
\mu_2(B)=M_y+M_{-\sigma}-M_{-x}\qquad(\text{maxima over }B).\end{gather*}
They are side lengths of the smallest hexagon with lattice-parallel sides containing $B$, hence
$\ge0$; each $M_\varphi$ is additive under Minkowski addition, and $\mu_i(\triangle)=1$, so
$\mu_i(K+\triangle)=\mu_i(K)+1$. For $B=\mathrm{conv}\,U$ we simply write $\mu_i$.
We call a functional of the form $\Phi(K)=\sum_\varphi a_\varphi M_\varphi(K)$, summed over
$\varphi\in\{\pm x,\pm y,\pm\sigma\}$, \emph{admissible} if all $a_\varphi\ge0$ and $\Phi$ is
translation invariant. Examples: $\omega$; $r_{u_1}=M_y+M_{-y}$, $r_{u_2}=M_x+M_{-x}$,
$r_{u_3}=M_\sigma+M_{-\sigma}$ (the projection widths $w$ of Lemma~8.1 in the three directions, measured in cells); and, for
$c_1,c_2,c_3\in[0,2]$,
\[F_c=2\omega+c_1\mu_1+c_2\mu_2+c_3\mu_3,\]
whose coefficients are $c_3+c_1$ at $M_x$, $c_3+c_2$ at $M_y$, $c_1+c_2$ at $M_{-\sigma}$,
$2-c_3$ at $M_\sigma$, $2-c_2$ at $M_{-x}$, $2-c_1$ at $M_{-y}$.

\textbf{Leaves of one type.} All down leaves of one type $i$ together cost at most $2\mu_i+1$, where
$\mu_i=\mu_i(\mathrm{conv}\,U)$.
For $i=3$: the apexes and $K'$ lie in $\mathrm{conv}\,U+Z_3$ with the rhombus
$Z_3=[0,u_1]+[0,u_2]\supset \triangle$, and the Minkowski formula for the area gives
$\mathrm{area}(\mathrm{conv}\,U+Z_3)-\mathrm{area}\,K'=2\mu_3+1$; the other types follow by
rotation. These bounds may be added: the union of the rhombi $Z_i$ of any set of types is
convex, and two of them meet exactly in $\triangle$. By the inclusion--exclusion property of support
functions, and hence of mixed areas, the increments over $K'$ add up.

\textbf{Lemma 8.4 (sharp corner lemma).} Let $g,g'$ be unit lattice vectors with $\det(g,g')=1$, let $\varphi,\varphi'$ be the linear
functionals with $\varphi(g)=0$, $\varphi(g')=1$, $\varphi'(g')=0$, $\varphi'(g)=1$, let $B$ be a convex polygon (a segment counts as a degenerate polygon) and $q$ a point with $q-g,\,q-g'\in B$. Then
\[\mathrm{area}\,\mathrm{conv}(B\cup\{q\})-\mathrm{area}\,B\le
M_\varphi(B)+M_{\varphi'}(B)-M_{\varphi+\varphi'}(B).\]

\begin{figure}[htbp]\centering
\begin{tikzpicture}[scale=0.95]
\draw[gray!35,line width=0.3pt] (-5.6,-3.6) grid (1.6,1.9);
\path[fill=gray!15,draw=black,line width=0.5pt] (0,-3) -- (0,-1) -- (-1,0) -- (-3,1) -- (-5,0) -- (-5,-3) -- cycle;
\path[fill=gray!60,draw=black,line width=0.5pt] (0,0) -- (0,-1) -- (-1,0) -- cycle;
\path[fill=gray!60,draw=black,line width=0.5pt] (0,0) -- (-1,0) -- (-3,1) -- cycle;
\draw[dotted,line width=0.6pt] (0,-3.6) -- (0,1.9) node[font=\scriptsize,above,inner sep=1pt] {$x=X$};
\draw[dotted,line width=0.6pt] (-5.6,1) -- (1.6,1) node[font=\scriptsize,right,inner sep=1pt] {$y=Y$};
\draw[dotted,line width=0.6pt] (-2.9,1.9) -- (1.6,-2.6) node[font=\scriptsize,below right,inner sep=0pt] {$\sigma=\Sigma$};
\fill (0,0) circle (2.2pt) node[font=\scriptsize,above right,inner sep=2pt] {$q$};
\fill (0,-1) circle (2.2pt) node[font=\scriptsize,right,inner sep=3pt] {$P_X$};
\fill (-1,0) circle (2.2pt) node[font=\scriptsize,below left,inner sep=2pt] {$P_\Sigma$};
\fill (-3,1) circle (2.2pt) node[font=\scriptsize,above left,inner sep=2pt] {$P_Y$};
\node[font=\small] at (-2.8,-1.6) {$B$};
\end{tikzpicture}

\caption{The sharp corner lemma (Lemma~8.4) in the coordinates of its proof: basis $g,g'$, $q=0$, areas in cells (a unit square of the grid has area $2$). The polygon $B$ (light) with vertices $(0,-3)$, $(0,-1)$, $(-1,0)$, $(-3,1)$, $(-5,0)$, $(-5,-3)$ contains $q-g=(-1,0)$ and $q-g'=(0,-1)$; here $X=0$, $Y=1$, $\Sigma=-1$, $P_X=(0,-1)$, $P_\Sigma=(-1,0)$ and $P_Y=(-3,1)$. The edges visible from $q$ form the arc from $P_X$ to $P_Y$; the triangles over them (dark) have area $1$ each. So the area grows by $2=X+Y-\Sigma$, and the bound of the lemma is attained.}\label{fig:sharpcorner}
\end{figure}
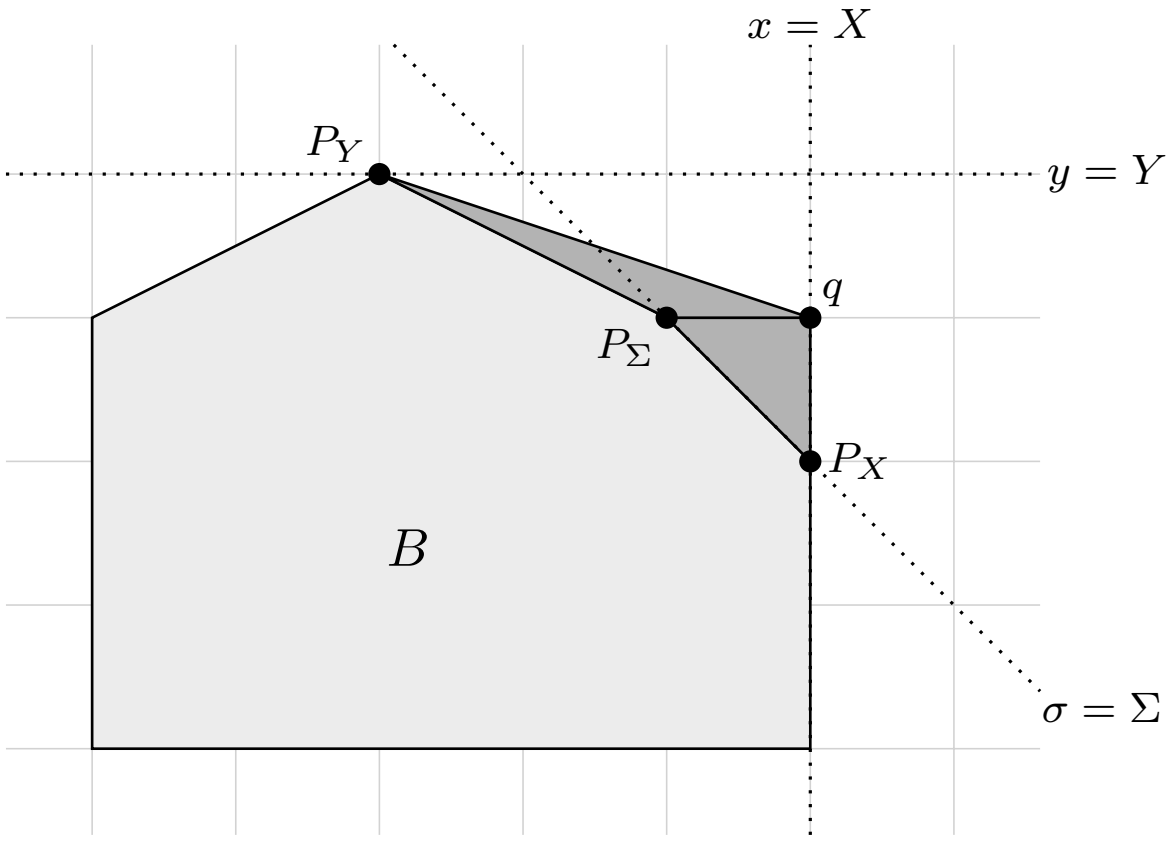

\emph{Proof.} (An example is shown in Figure~\ref{fig:sharpcorner}.) The unimodular change to the coordinates with respect to the basis $g,g'$ preserves areas and
turns $g,g',\varphi,\varphi',\varphi+\varphi'$ into $(1,0),(0,1),y,x,\sigma$. After a translation
$q=0$, so $(-1,0)$ and $(0,-1)$ lie in $B$; put $X=M_x(B)$, $Y=M_y(B)$, $\Sigma=M_\sigma(B)$.
Run through $\partial B$ counterclockwise; for an edge $e$ with vector $d_e=(d_1,d_2)$ the functional
$z\mapsto\det(z,d_e)$ is maximal on $B$ along $e$; let $h_e$ be its maximum. The
new hull is $B$ together with the triangles $\mathrm{conv}(\{0\}\cup e)$ over the edges with
$h_e<0$ (those visible from $0$), and such a triangle has area $-h_e$. So the increase is
$\sum_e(-h_e)_+$. Evaluating at $(-1,0),(0,-1)\in B$ gives $h_e\ge\max(-d_2,d_1)$. Hence $h_e<0$ forces
$d_e=(-\varepsilon_e,\eta_e)$ with $\varepsilon_e,\eta_e>0$, and then
$(-h_e)_+\le\min(\varepsilon_e,\eta_e)$. The edges with such directions form the arc of $\partial B$
from the upper end $P_X$ of the face $\{x=X\}$ to the left end $P_Y$ of the face $\{y=Y\}$. Let $P_\Sigma$
be the upper end of the face $\{\sigma=\Sigma\}$; it lies on this arc. Since the edge directions turn
monotonically, $\sigma$ does not decrease from $P_X$ to $P_\Sigma$ ($\eta_e\ge\varepsilon_e$) and
decreases from $P_\Sigma$ to $P_Y$ ($\eta_e<\varepsilon_e$). Therefore the increase is at most
$\sum_{P_X\to P_\Sigma}\varepsilon_e+\sum_{P_\Sigma\to P_Y}\eta_e=(X-x(P_\Sigma))+(Y-y(P_\Sigma))=X+Y-\Sigma$.\hfill$\square$

(The increase of the area is not monotone in $B$, so Lemma~8.4 must be applied with the support
numbers of the current set.)

\textbf{Lemma 8.5 (the down leaves).} Let $P$ have $n\ge2$ cells, let $\ell_i$ be the number of down
leaves of type $i$, $\ell=\ell_1+\ell_2+\ell_3$, $c_i=\min(\ell_i,2)$, $C=c_1+c_2+c_3$ and
$k_2=\#\{i:\ell_i\ge2\}$. Then
\[\mathrm{area}\,\mathrm{conv}\,P\le\mathrm{area}\,\mathrm{conv}\,U+F_c(\mathrm{conv}\,U)+1+C-k_2 .\]

\emph{Proof.} Let $\mu_i=\mu_i(\mathrm{conv}\,U)$ and $K'=\mathrm{conv}\,U+\triangle$. By Lemma~8.3 it suffices to show that adding the
apexes to $K'$ raises the area by at most $\sum_ic_i(\mu_i+1)-k_2$. First add all apexes of
the types $i$ with $\ell_i\ge2$: by the type-wise bound (rhombi $Z_i$, whose increments add up)
this costs at most $\sum_{\ell_i\ge2}(2\mu_i+1)=\sum_{\ell_i\ge2}(c_i\mu_i+c_i-1)$. Then add
the remaining apexes, one of each type with $\ell_i=1$, one at a time, $B_j=\mathrm{conv}(B_{j-1}\cup\{q_j\})$. The two vertices of
the common edge of a leaf lie in $b+\triangle\subset B_{j-1}$, $b$ the base point of its up neighbour, and the pair of functionals of Lemma~8.4 for
its apex is the pair of its type, with sum $\sigma$, $-y$, $-x$ for $i=3,1,2$. By Lemma~8.4 the
area grows by at most $\mu_i(B_{j-1})$. No apex exceeds the maxima of $x,y,-\sigma$ over $K'$,
and all $B_j$ lie in $\mathrm{conv}\,P$, so $M_x,M_y,M_{-\sigma}$ are the same for all $B_j$ as for
$K'$, while $M_\sigma,M_{-x},M_{-y}$ can only grow. Hence $\mu_i(B_{j-1})\le\mu_i(K')=\mu_i+1=c_i(\mu_i+1)$.
Finally $\mathrm{area}\,K'=\mathrm{area}\,\mathrm{conv}\,U+2\omega(\mathrm{conv}\,U)+1$
(Lemma~8.3).\hfill$\square$

A \emph{system} is a finite union $S$ of \emph{pieces}, each a unit lattice segment parallel to
some $u_i$ or an \emph{up triangle} $b+\triangle$ ($b$ a lattice point), such that the bipartite graph
between the pieces and the lattice points they contain is a tree. We write $s_i$ for the number
of segments parallel to $u_i$, $n_\triangle$ for the number of triangles, and $L_i=s_i+\frac{n_\triangle}2$ (each
triangle counts as a ``tripod'' of three half segments).

\textbf{Lemma 8.6 (subadditivity).} If $S$ is a system and $\Phi$ is admissible, then
$\Phi(\mathrm{conv}\,S)\le\sum_{\text{pieces }A}\Phi(A)$.

\emph{Proof.} Root the incidence tree at a lattice point $p$ of $S$, and give each piece $A$ its
entry point $q_A$ (its lattice point nearest to $p$ in the tree). Every point of $S$ (also inside a segment or a triangle) is
$p+\sum_A(z_A-q_A)$ with $z_A\in A$, summed over the pieces on its path. Hence
$\mathrm{conv}\,S\subset p+\sum_A(A-q_A)$. An admissible functional is monotone, additive under
Minkowski sums and translation invariant.\hfill$\square$

For a unit segment parallel to $u_i$: $\omega=1$, $r_{u_i}=0$, $r_{u_j}=1$ ($j\ne i$),
$F_c=2+c_i$. For an up triangle: $\omega=1$, $r_{u_j}=1$ for all $j$, $F_c=2+C$.

\textbf{Lemma 8.7 (adding an up triangle).} Let $K$ be a convex polygon (or a point) and $\Xi$ an up triangle
with a vertex $p\in K$. Then $\mathrm{area}\,\mathrm{conv}(K\cup\Xi)-\mathrm{area}\,K\le
\omega(K)+1$.

\emph{Proof.} The rotation by $120^\circ$ about the centroid of a cell maps the tiling to itself,
permutes the three outer normals of $\triangle$ and hence preserves $\omega$ (which is $2V(K,\triangle)$ in basis
units). So we may assume $\Xi=p+\triangle$. Adding $a=p+u_1$ costs at most $r_{u_1}(K)=M_y+M_{-y}$ by
Lemma~8.1. Then $p+u_2=a+u_3$ with $p,a\in K_1=\mathrm{conv}(K\cup\{a\})$; Lemma~8.4 with $g=u_2$,
$g'=u_3$, $\varphi=-x$, $\varphi'=\sigma$ bounds the second step by
$M_{-x}(K_1)+M_\sigma(K_1)-M_y(K_1)$. Here $M_{-x}(K_1)=M_{-x}(K)$, $M_y(K_1)=M_y(K)$ and
$M_\sigma(K_1)\le M_\sigma(K)+1$. The sum is at most $M_{-y}+M_{-x}+M_\sigma+1=\omega(K)+1$.
\hfill$\square$

\textbf{Lemma 8.8 (Lemma 8.2 for systems with triangles).} Put $\varepsilon(m)=\frac{m(2-m)}4$ $(m\ge0)$. For a system $S$ with $n_\triangle$ triangles,
\[\mathrm{area}\,\mathrm{conv}\,S\le Q(L)+\varepsilon(n_\triangle);\]
for $n_\triangle=0$ this is the bound $Q(L)$ of Lemma~8.2.

\emph{Proof.} Put $\Lambda(S)=Q(L)+\varepsilon(n_\triangle)$. Induction on the number of pieces. One segment: $0\le0$; one
triangle: $1\le\frac34+\frac14$. Otherwise delete from the incidence tree all lattice points of degree~$1$; the remaining tree has at least two leaves, and these are pieces, so there is a leaf piece $A$, which meets the
rest $S'$ (again a system, with $L'$, $n'_\triangle$) in a single lattice point $p$; let $K=\mathrm{conv}\,S'$.
If $A$ is a segment parallel to $u_i$, Lemma~8.1 and Lemma~8.6 give an increase of at most
$r_{u_i}(K)\le\sum_{j\ne i}s'_j+n'_\triangle=\sum_{j\ne i}L'_j=Q(L)-Q(L')$, and $\varepsilon$ is unchanged.
If $A$ is a triangle, Lemma~8.7 and Lemma~8.6 give an increase of at most
$\omega(K)+1\le s'+n'_\triangle+1$, where $s'=s'_1+s'_2+s'_3$. On the other hand
$Q(L)=Q(L'+\frac12(1,1,1))=Q(L')+s'+\frac32n'_\triangle+\frac34$ and
$\varepsilon(n'_\triangle+1)-\varepsilon(n'_\triangle)=\frac{1-2n'_\triangle}4$, so
$\Lambda(S)-\Lambda(S')=s'+n'_\triangle+1$, as required.\hfill$\square$

(The bound is attained for $n_\triangle=1$ by a triangle with three straight arms of length $k$ attached at
its vertices in the directions $u_1,u_3,-u_2$: the hull has area $3k^2+3k+1=Q+\frac14$.)

\textbf{Theorem (maximum area).} Let $P$ be a polyiamond with $n\ge2$ cells. Then
$\mathrm{area}\,\mathrm{conv}\,P\le\frac{n^2+10n+4}{12}$. Since $A_3(1)=1=\lfloor\frac{15}{12}\rfloor$, it follows that
\[A_3(n)=\Bigl\lfloor\frac{n^2+10n+4}{12}\Bigr\rfloor\qquad\text{for all }n\ge1.\]

\emph{Proof.} Take any spanning tree of $G$. Each of its edges joins two up neighbours of a unique
down cell, which \emph{supplies} the edge; a down cell with $k$ neighbours supplies at most $k-1$
tree edges, a down leaf none. Let $n_\triangle$ be the number of down cells that supply two edges and $m_1$
the number of edges supplied by the other down cells. Then $u-1=m_1+2n_\triangle$, and the number $n-u$ of down cells is at least $m_1+n_\triangle+\ell$.
Replace each pair of edges supplied by one down cell by the up triangle on its three up neighbours
(their base points are $b,b+u_1,b+u_2$). This gives a system $S$ with $s_1+s_2+s_3=m_1$ segments and
$n_\triangle$ triangles, and $\mathrm{conv}\,S=\mathrm{conv}\,U$ (the incidence graph is connected and has
$u+(m_1+n_\triangle)-1=2m_1+3n_\triangle$ edges, so it is a tree; if $u=1$, $S$ is a single point and all
terms below vanish). By Lemma~8.5, Lemma~8.6 and Lemma~8.8,
\[\mathrm{area}\,\mathrm{conv}\,P\le Q(L)+\varepsilon(n_\triangle)+\textstyle\sum_is_i(2+c_i)+n_\triangle(2+C)+1+C-k_2 .\]
With $s_i=L_i-\frac{n_\triangle}2$ and $\lambda=L_1+L_2+L_3=m_1+\frac32n_\triangle$ the right side equals
$Q(L)+\sum_ic_iL_i+2\lambda+n_\triangle(\frac C2-1)+\varepsilon(n_\triangle)+1+C-k_2$. On the plane
$\sum L_i=\lambda$ (we maximize without the constraint $L_i\ge0$, which only enlarges the bound) the function $Q(L)+\sum c_iL_i=\frac12(\lambda^2-\sum L_i^2)+\sum c_iL_i$ is
concave with maximum $\frac{\lambda^2}3+\frac{\lambda C}3-\frac{C^2}6+\frac12\sum c_i^2$, and
$\frac12\sum c_i^2=\frac C2+k_2$ because $c_i\in\{0,1,2\}$. So
\[\mathrm{area}\,\mathrm{conv}\,P\le\frac{\lambda^2}3+\frac{\lambda C}3+2\lambda+\frac C2-\frac{C^2}6
+n_\triangle\Bigl(\frac C2-1\Bigr)+\varepsilon(n_\triangle)+1+C .\]
On the other hand $n-1=(u-1)+(n-u)\ge2m_1+3n_\triangle+\ell=2\lambda+\ell\ge2\lambda+C$, and
$\frac{n^2+10n+8}{12}=\frac{(n-1)^2+12(n-1)+19}{12}$ increases with $n$, so it is at least
$\frac{\lambda^2}3+\frac{\lambda C}3+2\lambda+\frac{C^2}{12}+C+\frac{19}{12}$. The difference of the two bounds is
\[D=\frac C2-\frac{C^2}4+n_\triangle\Bigl(\frac C2-1\Bigr)+\varepsilon(n_\triangle)-\frac7{12}.\]
Since $\varepsilon(n_\triangle)=\frac{n_\triangle(2-n_\triangle)}4$, $D=-\frac14(n_\triangle-C+1)^2-\frac13\le-\frac13$. Hence
$\mathrm{area}\,\mathrm{conv}\,P\le\frac{n^2+10n+8}{12}-\frac13=\frac{n^2+10n+4}{12}$. The area
is an integer, and the stars of the Proposition (lower bound) attain
$\lfloor\frac{n^2+10n+4}{12}\rfloor$.\hfill$\square$

\emph{Remarks.} (1) The colouring plays no role: the argument works for either choice of the up
cells. (2) For the star $S(2k,2k,2k+1)$ in the up colouring ($n=6k+2$, $n_\triangle=0$, $L=(k,k,k)$, one down
leaf) the chain of inequalities in the proof gives $3k^2+7k+2$, which is the actual area.

The theorem has the following refinement (tree bound): for every polyiamond $S$ and every spanning tree $T$ of its cell graph,
$\operatorname{area}\operatorname{conv}S\le\Phi_3(T):=n+\frac14(a_1a_2+a_1a_3+a_2a_3+1)$, where $a_i$ is the number of edges of $T$ across cell edges parallel
to $u_i$. This follows from the theorem of the next subsection, since $\Psi(S,T)\le\Phi_3(T)$ by the definition of $\Psi$.

\subsection*{A potential function for polyiamonds}\label{sec:iamondpot}
The naive tree potential fails (Remark~(iv) at the end of Section~\ref{sec:hex}). A corrected potential, which removes dominoes and cherries instead of single cells, is proved below.
It gives a second proof of the upper bound and, in addition, a description of the cases of equality.
Every step removes either a \emph{domino} (a leaf together with its neighbour of degree~$2$) or a
\emph{cherry} (a cell of degree $3$ together with two leaves attached to it) (Figure~\ref{fig:domcherry}).

Let $S$ be a polyiamond with $n$ cells, $n_U$ up and $n_D$ down cells, $\iota=n_U-n_D$, and $T$ a spanning
tree of its cell graph with $a_k$ edges of class $k$ (the common cell edge is parallel to $u_k$);
every edge of $T$ joins an up and a down cell, and each cell has at most one edge of each class. Put
\begin{align*}\Psi(S,T)&=n+Q(a)-\tfrac14\bigl((n-1)^2-1+\iota^2\bigr)\\
&=\Phi_3(T)-\tfrac18\textstyle\sum_{i<j}(a_i-a_j)^2-\tfrac14\iota^2
=B(n)-\tfrac16\textstyle\sum_{i<j}(a_i-a_j)^2-\tfrac14\iota^2,\end{align*}
where $Q(a)=a_1a_2+a_1a_3+a_2a_3$ (the function $Q$ of Lemma~8.2), $\Phi_3(T)=n+\frac14(Q(a)+1)$ and
$B(n)=\frac{n^2+10n+4}{12}$; the last two forms use only $a_1+a_2+a_3=n-1$. For $n=1$, $\Psi=1$.

\textbf{Proposition P1.} Let $s=n-1$, $\iota_0=n\bmod2$ and $F(n)=\lfloor B(n)\rfloor$. Then
$\Psi(S,T)\le B(n)-\frac{\iota^2}4$. Moreover $\Psi(S,T)$ is an integer, $\Psi(S,T)\le F(n)$, and
$\Psi(S,T)=F(n)$ if and only if $(a_1,a_2,a_3)$ is \emph{balanced}, i.e.\ a permutation of
$(\lfloor\frac s3\rfloor,\lfloor\frac{s+1}3\rfloor,\lfloor\frac{s+2}3\rfloor)$, and $|\iota|=\iota_0$.

\emph{Proof.} The first claim is the third form. Let $Q^*=\lfloor\frac{s^2}3\rfloor$. The number
$n+Q^*-\frac14(s^2-1+\iota_0^2)=B(n)-\{\frac{s^2}3\}-\frac{\iota_0^2}4$ is an integer ($s$ is odd exactly when
$\iota_0=0$, so $s^2-1+\iota_0^2\equiv0\pmod4$) and lies in $(B(n)-1,B(n)]$; hence it is $F(n)$, and by the first form
\[\Psi(S,T)=F(n)-\bigl(Q^*-Q(a)\bigr)-\tfrac14\bigl(\iota^2-\iota_0^2\bigr).\]
If $a_i-a_j\ge2$, moving one unit from $a_i$ to $a_j$ raises $Q(a)$ by $a_i-a_j-1\ge1$; so on the finitely many triples of non-negative integers with sum $s$ the integer $Q(a)$ is
maximal exactly for balanced $a$, where it equals $Q^*$ ($3k^2$, $3k^2+2k$, $3k^2+4k+1$ for $s=3k,3k+1,3k+2$).
Since $n_U+n_D=n$, $\iota\equiv\iota_0\pmod2$, so $\iota^2-\iota_0^2\in4\mathbb Z_{\ge0}$, with $0$ exactly for
$|\iota|=\iota_0$.\hfill$\square$

\emph{Outline.} The proof is an induction that removes pieces of the tree. Lemma~P2 computes how $\Psi$ changes when a leaf is removed, Lemma~P3 how the hull area can change. Lemmas~I and~II and Corollary~III express the change of $\Psi-\operatorname{area}$ through the slack of Lemma~P3 and a few non-negative integers ($b_k$, $d_c$ and $\delta_p$ below). Lemma~IV shows that removing a pendant domino or cherry does not increase $\Psi-\operatorname{area}$, and Lemma~V shows that every tree contains one of them. Hence the induction closes.

\begin{figure}[htbp]\centering
\begin{tikzpicture}[scale=2.4]
\path[fill=gray!32,draw=black,line width=0.4pt] (0.000,0.000) -- (1.000,0.000) -- (0.500,0.866) -- cycle;
\path[fill=gray!70,draw=black,line width=0.4pt] (0.500,-0.866) -- (1.000,0.000) -- (0.000,0.000) -- cycle;
\node[font=\scriptsize,inner sep=0pt,white] at (0.500,-0.289) {$k{=}1$};
\fill (0.500,-0.866) circle (0.04);
\node[font=\scriptsize,inner sep=0pt] at (0.500,-1.036) {$q$};
\path[fill=gray!70,draw=black,line width=0.4pt] (0.000,0.000) -- (0.500,0.866) -- (-0.500,0.866) -- cycle;
\node[font=\scriptsize,inner sep=0pt,white] at (0.000,0.577) {$k{=}2$};
\fill (-0.500,0.866) circle (0.04);
\node[font=\scriptsize,inner sep=0pt] at (-0.670,1.036) {$q$};
\path[fill=gray!70,draw=black,line width=0.4pt] (1.000,0.000) -- (1.500,0.866) -- (0.500,0.866) -- cycle;
\node[font=\scriptsize,inner sep=0pt,white] at (1.000,0.577) {$k{=}3$};
\fill (1.500,0.866) circle (0.04);
\node[font=\scriptsize,inner sep=0pt] at (1.670,1.036) {$q$};
\end{tikzpicture}\hfill
\begin{tikzpicture}[scale=2.4]
\path[fill=gray!32,draw=black,line width=0.4pt] (1.000,0.000) -- (1.500,0.866) -- (0.500,0.866) -- cycle;
\path[fill=gray!70,draw=black,line width=0.4pt] (0.500,0.866) -- (1.500,0.866) -- (1.000,1.732) -- cycle;
\node[font=\scriptsize,inner sep=0pt,white] at (1.000,1.155) {$k{=}1$};
\fill (1.000,1.732) circle (0.04);
\node[font=\scriptsize,inner sep=0pt] at (1.000,1.902) {$q$};
\path[fill=gray!70,draw=black,line width=0.4pt] (1.000,0.000) -- (2.000,0.000) -- (1.500,0.866) -- cycle;
\node[font=\scriptsize,inner sep=0pt,white] at (1.500,0.289) {$k{=}2$};
\fill (2.000,0.000) circle (0.04);
\node[font=\scriptsize,inner sep=0pt] at (2.170,-0.170) {$q$};
\path[fill=gray!70,draw=black,line width=0.4pt] (0.000,0.000) -- (1.000,0.000) -- (0.500,0.866) -- cycle;
\node[font=\scriptsize,inner sep=0pt,white] at (0.500,0.289) {$k{=}3$};
\fill (0.000,0.000) circle (0.04);
\node[font=\scriptsize,inner sep=0pt] at (-0.170,-0.170) {$q$};
\end{tikzpicture}

\caption{The six types of a leaf. Left: a cell $x$ of colour $U$ (light) with the three possible leaves $p$ (dark) of colour $D$, attached across an edge of class $k=1,2,3$ (the edge is parallel to $u_k$); this is the type $(D,k)$. Right: the same for a cell $x$ of colour $D$ and leaves of type $(U,k)$. The dot $q$ is the apex of $p$, the vertex of $p$ not on the common edge.}\label{fig:leaftypes}
\end{figure}
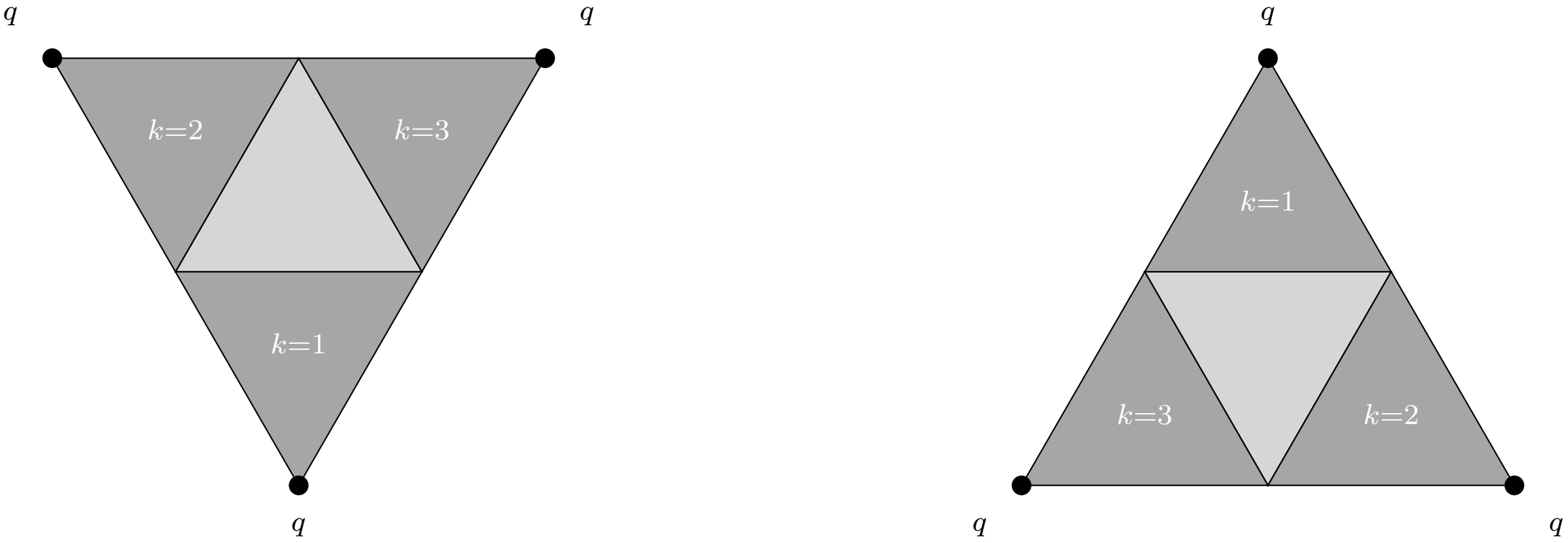

\begin{figure}[htbp]\centering
\begin{tikzpicture}[scale=1.7]
\path[draw=black,dotted,line width=0.6pt] (0.000,0.000) -- (0.500,0.866) -- (-0.500,0.866) -- cycle;
\path[draw=black,dotted,line width=0.6pt] (-1.000,0.000) -- (0.000,0.000) -- (-0.500,0.866) -- cycle;
\path[draw=black,dotted,line width=0.6pt] (-1.000,0.000) -- (-0.500,0.866) -- (-1.500,0.866) -- cycle;
\path[fill=gray!20,draw=black,line width=0.4pt] (0.000,0.000) -- (1.000,0.000) -- (0.500,0.866) -- cycle;
\path[fill=gray!70,draw=black,line width=0.4pt] (0.000,0.000) -- (1.000,0.000) -- (0.500,-0.866) -- cycle;
\node[font=\small] at (0.500,0.330) {$x$};
\node[font=\small,white] at (0.500,-0.360) {$p$};
\node[font=\scriptsize,fill=white,inner sep=1pt] at (0.500,0.000) {$k$};
\node[font=\scriptsize,fill=white,inner sep=1pt] at (0.250,0.433) {$j$};
\node[font=\scriptsize,right,inner sep=2pt] at (0.750,0.433) {$i$};
\end{tikzpicture}\hspace{18mm}
\begin{tikzpicture}[scale=1.7]
\path[draw=black,dotted,line width=0.6pt] (1.000,0.000) -- (1.500,0.866) -- (0.500,0.866) -- cycle;
\path[draw=black,dotted,line width=0.6pt] (1.000,0.000) -- (2.000,0.000) -- (1.500,0.866) -- cycle;
\path[draw=black,dotted,line width=0.6pt] (2.000,0.000) -- (2.500,0.866) -- (1.500,0.866) -- cycle;
\path[fill=gray!20,draw=black,line width=0.4pt] (0.000,0.000) -- (1.000,0.000) -- (0.500,0.866) -- cycle;
\path[fill=gray!70,draw=black,line width=0.4pt] (0.000,0.000) -- (1.000,0.000) -- (0.500,-0.866) -- cycle;
\path[fill=gray!70,draw=black,line width=0.4pt] (0.000,0.000) -- (0.500,0.866) -- (-0.500,0.866) -- cycle;
\node[font=\small] at (0.500,0.330) {$x$};
\node[font=\small,white] at (0.500,-0.360) {$p$};
\node[font=\small,white] at (0.000,0.620) {$q$};
\node[font=\scriptsize,fill=white,inner sep=1pt] at (0.500,0.000) {$k$};
\node[font=\scriptsize,fill=white,inner sep=1pt] at (0.250,0.433) {$l$};
\node[font=\scriptsize,fill=white,inner sep=1pt] at (0.750,0.433) {$i$};
\end{tikzpicture}

\caption{Left: a pendant domino $\{p,x\}$, the leaf $p$ (dark) of class $k$ and its neighbour $x$ (light) of degree $2$, whose other edge has class $j$; $i$ is the third class. Right: a pendant cherry $\{p,q,x\}$, the cell $x$ (light) of degree $3$ with the leaves $p,q$ (dark) of classes $k,l$ and the third edge of class $i$. The rest of the figure is dotted. Each edge is labelled with its class, the index of the direction $u_1,u_2,u_3$ parallel to it; here $(k,j,i)=(1,2,3)$ and $(k,l,i)=(1,2,3)$.}\label{fig:domcherry}
\end{figure}
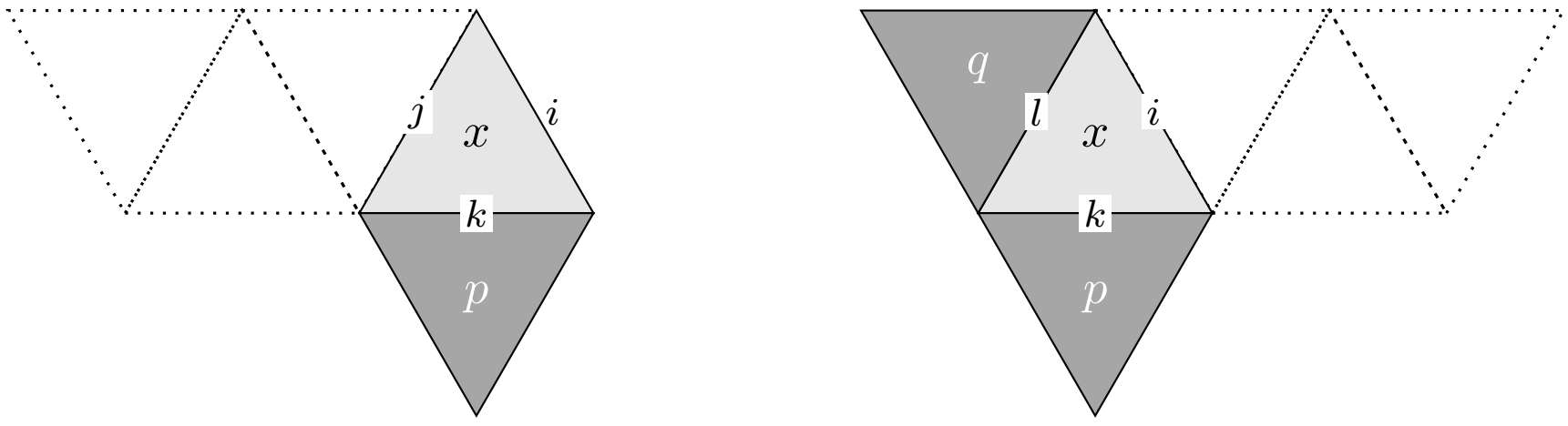

\textbf{Lemma P2 (increment).} Let $p$ be a leaf of $T$ of colour $c$ (up or down) and class $k$ (Figure~\ref{fig:leaftypes}), and
let $\bar c$ be the other colour. Then
\[\Psi(S,T)-\Psi(S\setminus p,T-p)=1+n_{\bar c}-a_k(T)=:N_{c,k}(T-p),\]
the number of cells of colour $\bar c$ in $S\setminus p$ without a class-$k$ edge in $T-p$.

\emph{Proof.} Removing $p$ lowers $a_k$ by $1$ and hence $\sum_{i<j}a_ia_j$ by $\sum_{j\ne k}a_j=n-1-a_k$, and
$\frac14((n-1)^2-(n-2)^2)=\frac{2n-3}4$. Moreover $\iota$ becomes $\iota\mp1$ for $c=U$ resp.\ $D$, so
$\frac14(\iota^2-(\iota\mp1)^2)=\frac{\pm2\iota-1}4$. Summing gives $\frac{n\mp\iota}2+1-a_k=1+n_{\bar c}-a_k$.
The class-$k$ edges of $T-p$ form a matching, each with exactly one endpoint of colour $\bar c$, and there
are $a_k-1$ of them.\hfill$\square$

\emph{Notation.} We use the numbers of the preceding subsection for $K=\operatorname{conv}S$ and write
$M_\varphi=M_\varphi(S)$, $w_k=r_{u_k}(S)$ (so $w_1=M_y+M_{-y}$, $w_2=M_x+M_{-x}$, $w_3=M_\sigma+M_{-\sigma}$),
\[A_U=\omega(S)=M_\sigma+M_{-x}+M_{-y},\qquad A_D=M_x+M_y+M_{-\sigma}\]
(the side lengths of the smallest up and down triangles containing $S$; the three functionals in $A_U$ sum to $0$,
and so do those in $A_D$), and $\mu_{c,k}=A_c-w_k$. Thus $\mu_{D,k}=\mu_k(S)$, and a down leaf of type $k$ there is a
leaf of type $(D,k)$ here; $\mu_{U,k}$ is the same for the colours exchanged. For a leaf of type $\tau=(c,k)$
(colour $c$, class $k$) let $\varphi_\tau$ be the functional $\varphi_{U,1}=y$, $\varphi_{U,2}=x$,
$\varphi_{U,3}=-\sigma$, $\varphi_{D,k}=-\varphi_{U,k}$; then $w_k=M_{\varphi_{U,k}}+M_{\varphi_{D,k}}$.

\textbf{Lemma P3 (apex lemma).} For a leaf $p$ of type $\tau=(c,k)$,
$\operatorname{area}\operatorname{conv}S-\operatorname{area}\operatorname{conv}(S\setminus p)\le
\mu_\tau(S\setminus p)$.

\emph{Proof.} Let $q$ be the apex of $p$ and $B=\operatorname{conv}(S\setminus p)$.
Since $p$ is the convex hull of $q$ and the common edge, which lies in $S\setminus p$, $\operatorname{conv}S=\operatorname{conv}(B\cup\{q\})$. Choose $g,g'$ such that $q-g$ and $q-g'$
are the endpoints of the common edge (so $g,g'$ point from the endpoints to the apex) and $\det(g,g')=1$. For up cells:
\begin{center}\begin{tabular}{c|ccccc}
type & $g$ & $g'$ & $\varphi$ & $\varphi'$ & $\varphi+\varphi'$\\\hline
$(U,1)$ & $(0,1)$ & $(-1,1)$ & $-x$ & $\sigma$ & $y$\\
$(U,2)$ & $(1,-1)$ & $(1,0)$ & $\sigma$ & $-y$ & $x$\\
$(U,3)$ & $(-1,0)$ & $(0,-1)$ & $-y$ & $-x$ & $-\sigma$
\end{tabular}\end{center}
In each row $\varphi+\varphi'=\varphi_\tau$, the three functionals of $A_U$ are $\varphi,\varphi',-\varphi_\tau$, and
$w_k=M_{\varphi_\tau}+M_{-\varphi_\tau}$; hence the right-hand side of the sharp corner lemma (Lemma~8.4 above) is
$M_\varphi+M_{\varphi'}-M_{\varphi_\tau}=A_U-w_k=\mu_{U,k}(B)$. The point reflection $z\mapsto-z$ maps leaves of
type $(U,k)$ to leaves of type $(D,k)$, and $M_\psi(-B)=M_{-\psi}(B)$ turns $A_U,w_k$ into $A_D,w_k$; this gives
the down cases.\hfill$\square$

For a pair $(S,T)$ put $b_k=a_k+1-w_k$ $(k=1,2,3)$, $d_U=n_D+1-A_U$, $d_D=n_U+1-A_D$.

\textbf{Lemma I (one leaf).} Let $p$ be a leaf of $T$ of type $\tau$. Then $M_\varphi(S\setminus p)=M_\varphi(S)$
for $\varphi\ne\varphi_\tau$, and $M_{\varphi_\tau}(S\setminus p)=M_{\varphi_\tau}(S)-\delta_p$ with
$\delta_p\in\{0,1\}$. In particular $\mu_\tau(S\setminus p)=\mu_\tau(S)+\delta_p$.

\emph{Proof.} The cell $p$ is the convex hull of its common edge, which lies in $S\setminus p$, and its
apex. For the up cell $(x,y,0)$ the apex of a leaf of class $1,2,3$ is $(x,y+1)$, $(x+1,y)$, $(x,y)$,
respectively. Comparing with the two endpoints of the common edge, the apex exceeds them in exactly one of
the six functionals, namely $\varphi_{U,k}$, and there by exactly $1$. Since all $M_\varphi$ are attained at lattice points, they are integers, so $M_{\varphi_\tau}(S)=\max\bigl(M_{\varphi_\tau}(S\setminus p),\varphi_\tau(q)\bigr)$ exceeds $M_{\varphi_\tau}(S\setminus p)$ by $\delta_p\in\{0,1\}$. For down cells apply the point
reflection. Finally $\mu_\tau=M_\varphi+M_{\varphi'}-M_{\varphi_\tau}$ with $\varphi+\varphi'=\varphi_\tau$
and $\varphi,\varphi'\ne\varphi_\tau$.\hfill$\square$

\textbf{Lemma II.} (a) $\mu_{c,k}(S)-N_{c,k}(T)=b_k-d_c$, where $N_{c,k}(T)=n_{\bar c}-a_k$.
(b) $d_U+d_D=b_1+b_2+b_3$.
(c) If $p$ is a leaf of type $(c,k)$, then $d_c$ and $b_j$ $(j\ne k)$ do not change when $p$ is removed,
while $d_{\bar c}$ and $b_k$ decrease by $1-\delta_p$.
(d) $b_1,b_2,b_3,d_U,d_D\ge0$.

\emph{Proof.} (a) $\mu_{c,k}=A_c-w_k$. (b) $A_U+A_D=\sum_\varphi M_\varphi=w_1+w_2+w_3$ and
$a_1+a_2+a_3=n-1$. (c) By Lemma~I only $M_{\varphi_\tau}$ changes; it occurs in $w_k$ and in $A_{\bar c}$,
but not in $A_c$; also $a_k$ and $n_c$ drop by $1$ while $n_{\bar c}$ is unchanged. (d) By (c), removing a
leaf never increases any of the five numbers. For a single cell, $w_k=1$, $a_k=0$ and
$(A_U,A_D)=(1,2)$ for an up cell, $(2,1)$ for a down cell, so all five numbers are $0$. Induct on $n$.\hfill$\square$

\textbf{Corollary III (one leaf, exact).} For a leaf $p$ of type $\tau=(c,k)$ let
$\mathrm{sl}_p=\mu_\tau(S\setminus p)-\bigl(\operatorname{area}\operatorname{conv}S-\operatorname{area}\operatorname{conv}(S\setminus p)\bigr)$,
which is $\ge0$ by Lemma~P3, and $\kappa(p)=\mu_\tau(S\setminus p)-N_\tau(T-p)$. Then, with $b,d$ taken for $(S,T)$,
\begin{gather*}\kappa(p)=b_k-d_c+\delta_p-1=b_k(S\setminus p,T-p)-d_c,\\
[\Psi-\operatorname{area}](S,T)-[\Psi-\operatorname{area}](S\setminus p,T-p)=\mathrm{sl}_p-\kappa(p).\end{gather*}

\emph{Proof.} The first expression follows from Lemma~I, $N_\tau(T-p)=N_\tau(T)+1$ and Lemma~II(a), the second from
Lemma~II(c). The $\Psi$-step is $N_\tau(T-p)$ (Lemma~P2), the area step is $\mu_\tau(S\setminus p)-\mathrm{sl}_p$.\hfill$\square$

\textbf{Lemma IV (dominoes and cherries).} (a) Let $p$ be a leaf of type $(c,k)$ whose neighbour $x$ has
degree $2$, let $j$ be the class of the other edge at $x$ and $\{i,j,k\}=\{1,2,3\}$, and let $(S_2,T_2)$ be the pair
left after removing $p$ and $x$. Then
\[[\Psi-\operatorname{area}](S,T)-[\Psi-\operatorname{area}](S_2,T_2)=\mathrm{sl}_p+\mathrm{sl}'_x+b_i+(1-\delta'_x),\]
where $\mathrm{sl}',\delta'$ (and $\kappa'$ below) refer to $x$ as a leaf of $(S\setminus p,T-p)$.
(b) Let $x$ have degree $3$ with two leaf neighbours $p,q$ (colour $c$, classes $k,l$), let $i$ be the
class of the third edge at $x$, and let $(S_3,T_3)$ be the pair left after removing $p,q,x$. Then
\[[\Psi-\operatorname{area}](S,T)-[\Psi-\operatorname{area}](S_3,T_3)=\mathrm{sl}_p+\mathrm{sl}'_q+\mathrm{sl}''_x+d_c+(1-\delta''_x),\]
where $'$ and $''$ refer to the pairs left after removing $p$, and after removing $p$ and $q$.
All summands on the right are $\ge0$ (Lemma~P3, Lemma~II(d), $\delta\le1$); so $\Psi-\operatorname{area}$ does not
increase when a pendant domino or cherry is removed.

\emph{Proof.} By Corollary~III the left side is the sum of $\mathrm{sl}-\kappa$ over the removed cells; it remains to
show $\kappa(p)+\kappa'(x)=-b_i-1+\delta'_x$ resp.\ $\kappa(p)+\kappa'(q)+\kappa''(x)=-d_c-1+\delta''_x$. (a) $\kappa(p)=b_k-d_c+\delta_p-1$. After removing $p$, $x$ is a leaf of type $(\bar c,j)$ with
$j\ne k$. By Lemma~II(c), $b_j$ is unchanged and $d_{\bar c}$ has become $d_{\bar c}-1+\delta_p$, so
$\kappa'(x)=b_j-d_{\bar c}-\delta_p+\delta'_x$. Add, and use Lemma~II(b).
(b) Likewise $\kappa(p)=b_k-d_c+\delta_p-1$ and $\kappa'(q)=b_l-d_c+\delta'_q-1$ ($d_c$ and $b_l$ are
unchanged). Then $d_{\bar c}$ has become $d_{\bar c}-2+\delta_p+\delta'_q$ while $b_i$ is unchanged, so
$\kappa''(x)=b_i-d_{\bar c}+2-\delta_p-\delta'_q+\delta''_x-1$. The sum is
$b_1+b_2+b_3-2d_c-d_{\bar c}+\delta''_x-1=-d_c-1+\delta''_x$ by Lemma~II(b).\hfill$\square$

\textbf{Lemma V.} Every tree with at least $3$ vertices and maximum degree at most $3$ has a leaf whose
neighbour has degree $2$, or a vertex of degree $3$ with at least two leaf neighbours.

\emph{Proof.} Let $v_0v_1\dots v_m$ be a longest path; $m\ge2$. Every neighbour of $v_1$ other than $v_2$ is a
leaf, otherwise the path could be extended.\hfill$\square$

\textbf{Theorem (potential bound).} $\operatorname{area}\operatorname{conv}S\le\Psi(S,T)$ for every polyiamond $S$ and every
spanning tree $T$ of its cell graph. Hence $\operatorname{area}\operatorname{conv}S\le\frac{n^2+10n+4}{12}-\frac{\iota^2}4$
and $A_3(n)\le\lfloor\frac{n^2+10n+4}{12}\rfloor$.

\emph{Proof.} Induction on $n$; for $n=1$ both sides are $1$, for $n=2$ both are $2$. For $n\ge3$, Lemma~V
provides a pendant domino $\{p,x\}$ or cherry $\{p,q,x\}$; removed in the order $p,x$ resp.\ $p,q,x$, each cell is a
leaf of the current tree. What remains is a polyiamond with the rest of $T$ as spanning tree, so it satisfies the
induction hypothesis, and by Lemma~IV $\Psi-\operatorname{area}$ is at least as large for $(S,T)$. The rest is
Proposition~P1 and the integrality of the area.\hfill$\square$

\emph{Remarks.} (i) By Corollary~III the bound of Lemma~P3 for a single leaf of type $(c,k)$ is at most its $\Psi$-step,
i.e.\ $\kappa(p)\le0$, if and only if $b_k+\delta_p\le d_c+1$. Single leaves do not suffice: there are $1,0,3,1,13,6,53$ pairs (up to symmetry, $n=9,\dots,15$) in which no leaf $p$ satisfies $\operatorname{area}\operatorname{conv}S-\operatorname{area}\operatorname{conv}(S\setminus p)\le\Psi(S,T)-\Psi(S\setminus p,T-p)$ (with the actual areas; for the inequality of Lemma~P3 the corresponding numbers are larger); the smallest is a V-shaped path of $9$ cells with counts $(2,2,4)$ and area
$13=\Psi$, where each end leaf gives an area step $2>1$ while each domino gives $4=4$.
(ii) Dominoes alone do not suffice either: for $n=16$ there is a tree (up cells $(x,y)\in\{(0,-1),(0,0),(0,1),(1,0),(2,-1)\}$,
down cells with base points $(-1,-1),(-1,0),(-1,1),(0,-2),(0,-1),(0,0),(0,1),(1,-1),(1,0),(2,-2),(2,-1)$, where the down cell
$(x,y)$ has vertices $(x+1,y),(x+1,y+1),(x,y+1)$) with counts $a=(5,5,5)$, area $24$, $\Psi=26$, whose $8$ leaves are
all down leaves with $\kappa=1$ and none of which has a neighbour of degree~$2$. Here $\kappa=1$ means that the inequalities of the proof do not allow the removal of a single leaf or a domino. Cherries are needed. Thus the
statement ``single leaves or dominoes suffice'' is false from $n=16$, although it holds for all $n\le15$.
The computer checks of the lemmas and of these examples are listed in Section~\ref{sec:evidence}.

\medskip\noindent\textbf{Cases of equality.} With $F(n)$ as in Proposition~P1, call $S$ \emph{extremal} if
$\operatorname{area}\operatorname{conv}S=F(n)$, and $(S,T)$ a \emph{pair of equality} if
$\operatorname{area}\operatorname{conv}S=\Psi(S,T)$.

\textbf{Proposition E1.} For a polyiamond $S$ the following are equivalent: (i) $S$ is extremal; (ii) $\operatorname{area}\operatorname{conv}S=\Psi(S,T)=F(n)$ for some spanning tree $T$; (iii) the same for every spanning tree $T$. In particular, \emph{every spanning tree of an extremal figure has balanced class numbers and minimal $|\iota|$} ($|\iota|=n\bmod2$).
\emph{Proof.} (i)$\Rightarrow$(iii): $F\le\operatorname{area}\le\Psi\le F$ by the Theorem and Proposition~P1. The other implications are trivial, and the last statement is the case of equality in Proposition~P1.\hfill$\square$

\sloppy
\textbf{Lemma E2 (extra neighbours).} Let $p$ be a leaf of $T$ of type $\tau=(c,k)$ with $T$-neighbour $x$, and suppose $p$ has a further neighbour $r$ in $S$. Then $\Psi(S,T)-\operatorname{area}\operatorname{conv}S\ge1$.
\emph{Proof.} Both endpoints of the common edge of $p$ and $x$ lie in $x$, and the apex of $p$ lies on the common edge of $p$ and $r$. So all vertices of $p$ lie in $S\setminus p$ and $\operatorname{conv}S=\operatorname{conv}(S\setminus p)$. By Lemma~P2, $\Psi(S,T)-\Psi(S\setminus p,T-p)=N_\tau(T-p)$, the number of cells of colour $\bar c$ in $S\setminus p$ without an edge of class $k$ in $T-p$. The cell $x$ has colour $\bar c$, and its only edge of class $k$ was the one to $p$, since every cell has at most one edge of each class; so $x$ counts and $N\ge1$. Finally $\Psi(S\setminus p,T-p)\ge\operatorname{area}\operatorname{conv}(S\setminus p)$ by the Theorem.\hfill$\square$

\textbf{Proposition E3 (equality forces a tree).} If $\operatorname{area}\operatorname{conv}S=\Psi(S,T)$, the cell graph of $S$ equals $T$; in particular it is a tree. Consequently the cell graph of every extremal polyiamond is a tree (for every $n$, including $n\equiv0\pmod3$), with balanced class numbers and minimal $|\iota|$, and a pair of equality is determined by $S$.
\emph{Proof.} Induction on $n$, the cases $n\le2$ being clear. For $n\ge3$ Lemma~V gives a pendant domino $\{p,x\}$ or cherry $\{p,q,x\}$; by Lemma~IV and the Theorem the remaining pair is again a pair of equality, so by induction its cell graph is its tree. An edge of the cell graph of $S$ outside $T$ would have an endpoint in the removed piece. It cannot join two removed cells (the domino has only the edge $p$--$x$, and in a cherry $p,q$ have the same colour). It cannot end at a leaf $p$ or $q$ by Lemma~E2. It cannot end at the centre of a cherry, which has degree $3$ in $T$ with all three edges used. At the inner cell $x$ of a domino with a further neighbour $r$ the apex of $x$ as a leaf of $T-p$ lies on the edge $x$--$r$, hence in $S\setminus\{p,x\}$; so $\delta'_x=0$, and the right side of Lemma~IV(a) is positive, a contradiction.\hfill$\square$

\textbf{Corollary (recursive generation).} For $n\ge3$, $(S,T)$ is a pair of equality if and only if, for any pendant
domino or cherry, all summands on the right of Lemma~IV vanish and the remaining pair is a pair of equality. So
equality is hereditary under removal of pendant dominoes and cherries, and every pair of equality with $n\ge3$ arises
from one with $n-2$ resp.\ $n-3$ cells by attaching a domino or a cherry. This gives a complete recursive generation
of all pairs of equality, hence by Proposition~E1 of all extremal polyiamonds. \emph{Proof.} Lemma~IV, Lemma~V, and
$\Psi-\operatorname{area}\ge0$ for the smaller pair (Theorem).\hfill$\square$

\begin{figure}[htbp]\centering
\includegraphics[width=.85\textwidth]{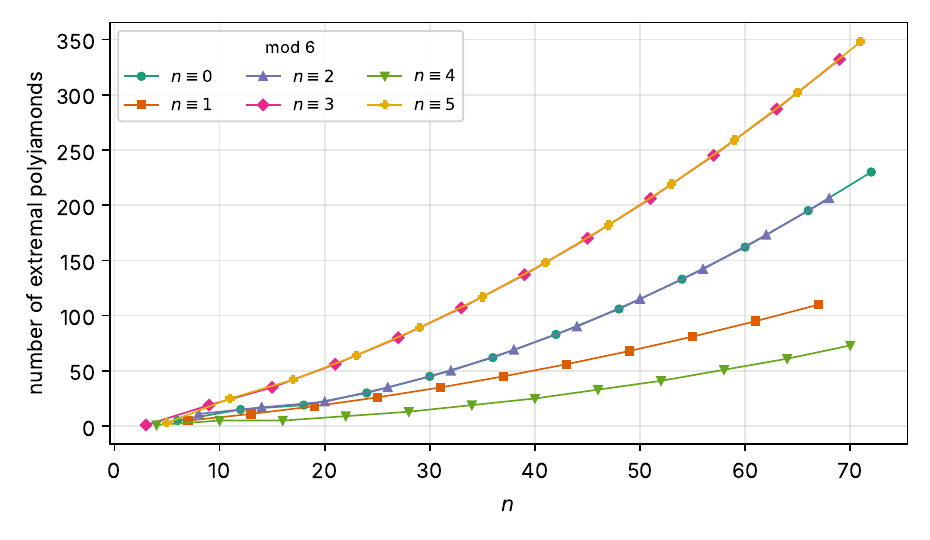}
\caption{The number of extremal polyiamonds (up to translations and lattice symmetries) for $3\le n\le72$, by residue of $n$ modulo $6$. Lines only join points of the same class. Each class follows the quadratic expression of the table above.}\label{fig:counts}
\end{figure}

\textbf{Numerical data} (full enumeration up to symmetry for $n\le15$, extremal figures also for $16\le n\le21$; no violation of area${}\le\Psi$). Number of pairs of equality $(S,T)$ / number of extremal figures:
\begin{center}\small\begin{tabular}{c|ccccccccccccc}
$n$&4&5&6&7&8&9&10&11&12&13&14&15&16\\\hline
pairs&3&4&10&17&35&54&95&134&207&278&395&500&680\\
extremal&1&3&5&5&11&19&5&25&15&11&17&35&5
\end{tabular}\end{center}
The recursion above reproduces these numbers and extends them to $n=72$ (e.g.\ $n=22$: $2352/9$; $n=50$: $48\,623/115$; $n=72$: $183\,332/230$). Counts are up to translations and the $12$ lattice symmetries. For $n=6k+r$ these numbers are given by the following expressions (Figure~\ref{fig:counts}). For the figures of the explicit family below they are proved (Consequence after Corollary~\ref{cor:UABcounts}); that the family contains all extremal figures is Claim~C, computer-checked for $n\le72$ (Section~\ref{sec:evidence}), and in this range the thresholds in the last column are sharp:
\begin{center}\small\renewcommand{\arraystretch}{1.2}\begin{tabular}{c|cc}
$r$&number of extremal figures&valid for\\\hline
$1$&$k(k+9)/2$&$n\ge7$\\
$3$&$(3k^2+27k+4)/2$&$n\ge15$\\
$5$&$(3k^2+29k+14)/2$&$n\ge17$\\
$4$&$\lfloor(k^2+2k+3)/2\rfloor$&$n=4$ and $n\ge16$\\
$0$&$\lfloor(3k^2+2k+5)/2\rfloor$&$n=6$ and $n\ge18$\\
$2$&$\lfloor(3k^2+4k+6)/2\rfloor$&$n\ge20$
\end{tabular}\end{center}
Pairs of equality have at most $6$ leaves and extremal figures at most $4$ leaves (Corollary~L6 and Theorem~L10 below).

\medskip\noindent\textbf{Leaves of a pair of equality.} For a pair $(S,T)$ and a type $\tau=(c,k)$ let
$\nu_\tau=\nu_{c,k}$ be the number of leaves of $T$ of type $\tau$, $\nu_c=\nu_{c,1}+\nu_{c,2}+\nu_{c,3}$ and
$\nu=\nu_U+\nu_D$. Unless stated otherwise $b_k,d_c,\delta_p$ refer to $(S,T)$, and $n\ge3$, so that no
neighbour of a leaf is a leaf.

\emph{Aim.} Lemmas~L1--L9 serve one purpose, Theorem~L10: an extremal figure has at most four leaves, which yields the skeleton (Lemma~G1). Single leaves are controlled by (III$'$) (Lemmas~L1, L3), repeated types by successive removal (Lemma~L2), and three leaves of one type are excluded by comparison with the classical chain (Proposition~L5, Corollary~L6).

\emph{Consequences for a pair of equality.} Since $[\Psi-\operatorname{area}](S\setminus p,T-p)\ge0$, Corollary~III gives $\kappa(p)\ge\mathrm{sl}_p$ for every leaf $p$ of type $(c,k)$, i.e.
\[b_k\ \ge\ d_c+1-\delta_p+\mathrm{sl}_p ,\tag{III$'$}\]
and the area step of every leaf is at least its $\Psi$-step $N_\tau(T-p)\ge1$; in particular the apex of every leaf lies outside the hull of the other cells (this generalizes Lemma~E2).

\textbf{Lemma L1 (two leaves of different colour and class).}\nlabel{lem:L1}{L1} Let $(S,T)$ be a pair of
equality with leaves $p,q$ of types $(c,k)$ and $(\bar c,k')$, $k\ne k'$, and let $k''$ be the third
class. Then $b_{k''}=0$, $\delta_p=\delta_q=1$, $\mathrm{sl}_p=\mathrm{sl}_q=0$, $b_k=d_c$ and $b_{k'}=d_{\bar c}$.

\emph{Proof.} By (III$'$), $b_k\ge d_c+1-\delta_p+\mathrm{sl}_p$ and $b_{k'}\ge d_{\bar c}+1-\delta_q+\mathrm{sl}_q$.
Adding and using Lemma~II(b), $b_1+b_2+b_3-b_{k''}=b_k+b_{k'}\ge b_1+b_2+b_3+(1-\delta_p)+(1-\delta_q)+\mathrm{sl}_p+\mathrm{sl}_q$,
so $b_{k''}+(1-\delta_p)+(1-\delta_q)+\mathrm{sl}_p+\mathrm{sl}_q\le0$. All five terms are $\ge0$
(Lemma~II(d), $\delta\le1$, Lemma~P3), so all vanish, and then both inequalities of (III$'$) are equalities.\hfill$\square$

\textbf{Lemma L2 (several leaves of one type; every pair).} For every pair $(S,T)$,
\[\sum_{k=1}^3(\nu_{c,k}-1)^+\le d_{\bar c}\quad(c=U,D),\qquad (\nu_{U,k}-1)^++(\nu_{D,k}-1)^+\le b_k\quad(k=1,2,3).\]
In particular $\nu_c\le3+d_{\bar c}$, $\nu\le6+b_1+b_2+b_3$, and a pair with $b_1=b_2=b_3=0$ has at most one leaf of each type, hence at most $6$ leaves.

\emph{Proof.} For every type $\tau$ with $\nu_\tau\ge2$ order its leaves by increasing $\varphi_\tau$ of the apex and remove all of them except the last one, type after type. Each removed cell is a leaf of the current tree, since its neighbour is not a leaf of $T$ and is never removed. When a leaf $p$ of type $\tau$ is removed, the last leaf of that type is still present and its apex has $\varphi_\tau\ge\varphi_\tau(\text{apex of }p)$, so $M_{\varphi_\tau}$ does not drop: $\delta=0$ for the current pair. By Lemma~II(c) each removal lowers $b_k$ and $d_{\bar c}$ by exactly $1$ and changes no other of the five numbers, and by Lemma~II(d) the final values are $\ge0$.\hfill$\square$

\textbf{Lemma L3 (two leaves of one type in a pair of equality).} Let $(S,T)$ be a pair of equality and $\nu_{c,k}\ge2$. Then
(a) $b_k\ge d_c+\lceil\nu_{c,k}/2\rceil$;
(b) every leaf of colour $\bar c$ has class $k$.

\emph{Proof.} (a) Put $m=\nu_{c,k}$ and remove the $m-1$ lower leaves of type $(c,k)$ as in the proof of Lemma~L2. Every step has $\delta=0$, so before the $j$-th step $b_k$ has the value $b_k-j+1$ and after it $b_k-j$, while $d_c$ is not changed by the removal of cells of colour $c$. Summing Corollary~III over the steps,
$0=[\Psi-\operatorname{area}](S',T')+\sum\mathrm{sl}+\sum_{j=1}^{m-1}\bigl(d_c-b_k+j\bigr)$, and the first two terms are $\ge0$; hence $(m-1)(b_k-d_c)\ge\frac{m(m-1)}2$.
(b) For a leaf of colour $\bar c$ and class $\ne k$, Lemma~L1 together with a leaf of type $(c,k)$ would give $b_k=d_c$, contradicting (a).\hfill$\square$

\textbf{Proposition L4 (five or more leaves).} Let $(S,T)$ be a pair of equality with $\nu_\tau\le2$ for all types
$\tau$ and $\nu\ge5$, and let $\{k,k',k''\}=\{1,2,3\}$. Then one of the following holds.
\begin{enumerate}[label=(\alph*)]
\item All leaves have one colour $c$, and $(\nu_{c,1},\nu_{c,2},\nu_{c,3})$ is a permutation of $(2,2,1)$ or
$(2,2,2)$; then $d_{\bar c}\ge2d_c+2$ resp.\ $d_{\bar c}\ge2d_c+3$.
\item $(\nu_{c,k},\nu_{c,k'},\nu_{c,k''};\nu_{\bar c,k})=(2,1,1;1)$ and all other $\nu_{\bar c,\cdot}=0$; then
$d_c=b_{k'}=b_{k''}=0$, $b_k=d_{\bar c}\ge1$, and $\delta=1$, $\mathrm{sl}=0$ for the three single leaves.
\item Both colours occur and $\nu_\tau\le1$ for all $\tau$; then $b_1=b_2=b_3=d_U=d_D=0$ and $\delta_p=1$ for every
leaf.
\end{enumerate}
In particular $\nu\le6$.

\emph{Proof.} If only one colour $c$ occurs, $\nu\ge5$ gives (a); Lemma~L3(a) for the doubled classes and (III$'$)
for the single leaf give $b_1+b_2+b_3\ge3d_c+2$ resp.\ $3d_c+3$, and Lemma~II(b) gives the bound for $d_{\bar c}$. Let
both colours occur and $\nu_{c,k}=2$. By Lemma~L3(b) every leaf of colour $\bar c$ has class $k$; if
$\nu_{\bar c,k}=2$, then likewise every leaf has class $k$ and $\nu=4$. So $\nu_{\bar c}=\nu_{\bar c,k}=1$, a second
doubled class of colour $c$ would have to contain this leaf too, and $\nu\ge5$ forces (b). Its values follow from
Lemma~L1 for the pairs $(q',r)$ and $(q'',r)$, where $q',q'',r$ are the leaves of types $(c,k'),(c,k''),(\bar c,k)$,
and from $b_k\ge d_c+1$ (Lemma~L3(a)). If no type is doubled and both colours occur, at most one of the six types is
missing. So every leaf has a partner of the other colour in another class, and for every class $i$ there are
leaves of different colours in the two other classes $j,j'$ (one of the pairs of types
$\{(U,j),(D,j')\}$, $\{(D,j),(U,j')\}$ is complete). Lemma~L1 gives $\delta_p=1$ for every leaf and $b_i=0$ for every
$i$, and Lemma~II(b),(d) gives $d_U=d_D=0$.\hfill$\square$

\emph{Remark.} Case (c) does not occur at all (Lemma~L8 below). Cases (a) and (b) do occur in pairs of equality
(the patterns $(2,2,1)$, $(2,2,2)$ from $n=9$ resp.\ $n=10$, the case $(2,1,1;1)$ from $n=8$), but the proof of
Theorem~L10 shows that they force $|\iota|\ge2$.

\textbf{Proposition L5 (the classical chain in terms of $\Psi$).} Let $T$ be a spanning tree of the cell graph of $S$,
$n\ge2$, and $c$ a colour. Let $s_i$ be the number of cells of colour $c$ and degree~$2$ (in $T$) without an edge of
class $i$, $s=s_1+s_2+s_3$, $t$ the number of cells of colour $c$ and degree $3$, $L_i=s_i+\frac t2$,
$c_i=\min(\nu_{c,i},2)$, $C=c_1+c_2+c_3$, $k_2=\#\{i:\nu_{c,i}\ge2\}$, and
\[\chi_c(T)=Q(L)+\varepsilon(t)+\textstyle\sum_is_i(2+c_i)+t(2+C)+1+C-k_2 .\]
Then $\operatorname{area}\operatorname{conv}S\le\chi_c(T)$ and
\[\Psi(S,T)-\chi_c(T)=\sum_{i=1}^3(\nu_{c,i}-2)^+\Bigl(N_{c,i}(T)+\frac{\nu_{c,i}-1}2\Bigr)\ \ge\ \sum_{i=1}^3\binom{\nu_{c,i}-1}{2},\]
where $N_{c,i}(T)=n_{\bar c}-a_i\ge0$ is the number of Lemma~II(a) and $\binom{m-1}2=0$ for $m\le2$.
In particular $\Psi(S,T)-\operatorname{area}\operatorname{conv}S\ge\max_\tau\nu_\tau-2$ for every pair $(S,T)$, and
$\operatorname{area}\operatorname{conv}S\le\chi_c(T)\le\Psi(S,T)$ is a second proof of the Theorem (potential bound),
by the classical chain.

\emph{Proof.} \emph{Counting.} Every edge of $T$ has exactly one end of colour $c$, so $n-1=\nu_c+2s+3t$ and
$n_c=\nu_c+s+t$, hence $n_{\bar c}=1+s+2t$ and $n_{\bar c}-n_c=1+t-\nu_c$. The cells of colour $c$ with an edge of
class $i$ are the $s_j$ ($j\ne i$), the $t$ cells of degree $3$ and the $\nu_{c,i}$ leaves of class $i$, so
$a_i=t+s-s_i+\nu_{c,i}$ and
\[N_{c,i}(T)=n_{\bar c}-a_i=1+s_i+t-\nu_{c,i}.\tag{L5.1}\]
\emph{The chain.} Take $\bar c$ as the colour of the up cells of ``The upper bound''. A cell of colour $c$ with only
one neighbour in $S$ is a leaf of $T$, and a leaf of $T$ of colour $c$ with a further neighbour in $S$ has its apex
on the common edge with that neighbour, hence in an up cell. So $\operatorname{conv}S$ is the convex hull of $K'$ and
the apexes of the leaves of $T$ of colour $c$ (Lemma~8.3), and the proof of Lemma~8.5 applies verbatim to these leaves, with
$\ell_i=\nu_{c,i}$ (it uses only that $\operatorname{conv}S$ is the hull of $K'$ and the apexes, that each apex lies at $b+(1,1),b+(1,-1),b+(-1,1)$ for its up neighbour $b$, and that the common edge lies in $b+\triangle$). Replace every cell of colour $c$ of degree $2$ resp.\ $3$ in $T$ by the segment resp.\ up
triangle on the base points of its neighbours in $T$; a cell without an edge of class $i$ gives a segment parallel
to $u_i$. The incidence graph of these pieces is $T$ minus its leaves of colour $c$, a tree, so they form a system
with $s_i$ segments parallel to $u_i$ and $t$ triangles, whose hull is $\operatorname{conv}U$ (a point if
$n_{\bar c}=1$). Lemmas~8.5, 8.6 and~8.8 give $\operatorname{area}\operatorname{conv}S\le\chi_c(T)$, as in the proof of
the Theorem (maximum area).
\emph{The identity.} By the counting, $n$, $a$ and $\iota^2=(1+t-\nu_c)^2$, hence $\Psi$, are polynomials in
$s_1,s_2,s_3,t,\nu_{c,1},\nu_{c,2},\nu_{c,3}$. If all $\nu_{c,i}\le2$, then $c_i=\nu_{c,i}$ and
$k_2=\sum_i\binom{\nu_{c,i}}2$, and expanding gives $\Psi=\chi_c$ (a polynomial identity). Explicitly, with $\lambda=s+\frac32t$ one has $n-1=2\lambda+C$, so the computation in the proof of the Theorem (maximum area) becomes an identity, $\chi_c=B(n)-\frac14(t-\nu_c+1)^2-\frac12\sum_i\bigl(L_i-c_i-\frac{\lambda-C}3\bigr)^2$, and $(t-\nu_c+1)^2=\iota^2$ and $\frac12\sum_i(\dots)^2=\frac16\sum_{i<j}(a_i-a_j)^2$, since the differences of the $L_i-c_i$ are those of the $-a_i$. Raising one
$\nu_{c,i}\ge2$ by one leaves $\chi_c$ unchanged and, by the computation in Lemma~P2 ($n$, $a_i$ and $n_c$ grow by
$1$), raises $\Psi$ by $n_{\bar c}-a_i=1+s_i+t-\nu_{c,i}$, taken before the step. Summing these increments from $2$ to
$\nu_{c,i}$ and using (L5.1) gives the identity. Finally $N_{c,i}(T)\ge0$, $(m-2)\frac{m-1}2=\binom{m-1}2$, and
$\binom{m-1}2\ge m-2$ for $m\ge2$.\hfill$\square$

\emph{Sharpness.} The bound of Proposition~L5 is attained: the comb of $8$ cells (a row of five cells, starting and ending with a down cell, with a cell of colour $U$ attached to each of its three down cells across the side opposite the row; $\nu_{U,k}=3$, $\Psi-\operatorname{area}=1$),
and, among all tree polyiamonds with $n\le15$, the smallest values of $\Psi-\operatorname{area}$ for
$\max_{c,i}\nu_{c,i}=3,4,5$ are $1,3,6=\binom22,\binom32,\binom42$ (computer checks: Section~\ref{sec:evidence}).

\textbf{Corollary L6.} In a pair of equality every type carries at most two leaves. Consequently Proposition~L4
applies to every pair of equality with $\nu\ge5$, and every pair of equality has at most $6$ leaves.

\emph{Proof.} Apply Proposition~L5 to a pair of equality, with $c$ the colour of a type $\tau$ with $\nu_\tau\ge3$:
the right side is $\ge1$.
The rest is Proposition~L4.\hfill$\square$

\medskip\noindent\textbf{Extremal figures have at most four leaves.} We use two further facts about leaves.

\textbf{Lemma L7 (a cherry excludes a type).} Let $(S,T)$ be a pair, let $x$ be a cell of colour $\bar c$ with two
leaf neighbours $p,q$ of types $(c,k)$, $(c,l)$, let $i$ be the third class, and suppose $\delta_p=\delta_q=1$.
Then every leaf $r$ of $T$ of type $(\bar c,i)$ has $\delta_r=0$.

\emph{Proof.} Put $\psi=\varphi_{c,k}$, $\psi'=\varphi_{c,l}$. Since $\varphi_{U,1}+\varphi_{U,2}+\varphi_{U,3}=y+x-\sigma=0$
and $\varphi_{D,j}=-\varphi_{U,j}$, we have $\psi+\psi'=\varphi_{\bar c,i}$. Let $v$ be the common vertex of the
edges $x\cap p$ and $x\cap q$. By the proof of Lemma~I the apex of $p$ exceeds both ends of the edge $x\cap p$ by
exactly $1$ in $\psi$, and $\delta_p=1$ means that $\psi$ is smaller than at this apex, hence $\le\psi(v)$, on all of
$S\setminus p$. Likewise $\psi'\le\psi'(v)$ on $S\setminus q$. The leaf $r$ has colour $\bar c$, so $r\ne p,q$, and
$r\ne x$ because $x$ has degree $\ge2$. Hence the apex $q_r$ of $r$ lies in $S\setminus\{p,q\}$ and
$\varphi_{\bar c,i}(q_r)=\psi(q_r)+\psi'(q_r)\le\varphi_{\bar c,i}(v)$ with $v\in x\subset S\setminus r$. So
$M_{\varphi_{\bar c,i}}(S\setminus r)\ge\varphi_{\bar c,i}(q_r)$, i.e.\ $\delta_r=0$.\hfill$\square$

\textbf{Lemma L8 (pairs with $b=0$).} Let $(S,T)$ be a pair with $b_1=b_2=b_3=0$. Then $d_U=d_D=0$, every leaf
has $\delta_p=1$, the leaves have pairwise different types, and $T$ has at most $4$ leaves.

\emph{Proof.} $d_U=d_D=0$ by Lemma~II(b),(d). If $p$ is a leaf of type $(c,k)$, then by Lemma~II(c),(d)
$0\le b_k(S\setminus p,T-p)=b_k-1+\delta_p=\delta_p-1$, so $\delta_p=1$, and then no $b_j$ changes: $(S\setminus p,T-p)$
again has $b=0$. Two leaves $p,p'$ of the same type cannot both have $\delta=1$ (the one whose apex has the smaller
or equal value of $\varphi_\tau$ has $\delta=0$). Now suppose that $T$ has $\nu\ge5$ leaves and $n$ is minimal.
If some leaf has a neighbour of degree $2$, removing it gives a pair with $b=0$, $n-1$ cells and again $\nu$ leaves,
contrary to minimality. So every leaf has a neighbour of degree $3$. Let $v_0v_1\dots v_m$ be a longest path of $T$; as
$T$ is not a star (a star has at most $3$ leaves), $m\ge3$ and $v_1\ne v_{m-1}$. As in Lemma~V, $v_1$ has degree $3$ and
two leaf neighbours, of one colour $c$ and classes $k\ne l$, and $v_{m-1}$ has degree $3$ and two leaf neighbours of one
colour $c'$ and classes $k'\ne l'$. These four leaves have four different types, so $c'=\bar c$ (two disjoint pairs
$\{k,l\},\{k',l'\}$ do not fit into $\{1,2,3\}$). Let $i$, $i'$ be the third classes at $v_1$, $v_{m-1}$. By
Lemma~L7 (all $\delta=1$) there is no leaf of type $(\bar c,i)$ and none of type $(c,i')$. So the pairwise different
types of the leaves lie in a set of $4$ types, and $\nu\le4$, a contradiction.\hfill$\square$

\textbf{Lemma L9 (colour count).} Let $T$ be a tree with $n\ge2$ (maximum degree $\le3$), and let $t_c$ be the
number of cells of colour $c$ of degree $3$. Then $n_c-n_{\bar c}=\nu_c-t_c-1$ and $\nu=2+t_U+t_D$.

\emph{Proof.} The first identity is $n_{\bar c}=1+s+2t$ from the proof of Proposition~L5. The second is the
handshake lemma for a tree with degrees $\le3$.\hfill$\square$

\textbf{Theorem L10 (leaf bound for extremal figures).} Every extremal polyiamond with $n\ge3$ cells has at most $4$
leaves.

\emph{Proof.} Let $S$ be extremal, so $(S,T)$ is a pair of equality for its cell graph $T$,
with balanced class numbers and $|\iota|=n\bmod 2\le1$ (Proposition~E3). If $\nu\ge5$, then by Corollary~L6 one of
the cases of Proposition~L4 holds.

(a) \emph{One colour $c$, $(\nu_{c,1},\nu_{c,2},\nu_{c,3})$ a permutation of $(2,2,1)$ or $(2,2,2)$.} By Lemma~L3(a),
$b_k\ge d_c+1\ge1$ for every doubled class $k$. Let $q$ be the leaf of the single class (for $(2,2,2)$ any leaf), of
class $k_0$, and $x$ its neighbour. If $x$ had degree $2$, the right side of Lemma~IV(a) for the pendant domino $\{q,x\}$ would
contain $b_i$ for the third class $i\ne k_0$, which is a doubled class; so $b_i\ge1$ and $\Psi>\operatorname{area}$.
Hence $x$, a cell of colour $\bar c$, has degree $3$, $t_{\bar c}\ge1$, and since $\nu_{\bar c}=0$, Lemma~L9 gives
$n_{\bar c}-n_c=-1-t_{\bar c}\le-2$, so $|\iota|\ge2$.

(b) \emph{$(\nu_{c,k},\nu_{c,k'},\nu_{c,k''};\nu_{\bar c,k})=(2,1,1;1)$, all other $\nu_{\bar c,\cdot}=0$.} Let $q',q''$ be the
leaves of types $(c,k')$, $(c,k'')$ and $r$ the leaf of type $(\bar c,k)$. By Proposition~L4(b),
$b_k\ge1$ and $\delta_{q'}=\delta_{q''}=\delta_r=1$.
\emph{The neighbour $x$ of $q'$ has degree $3$.} Otherwise $\{q',x\}$ is a pendant domino, and the right side of Lemma~IV(a) contains
$b_i+(1-\delta'_x)$, $i$ the third class. If the second edge of $x$ is not of class $k$, then $i=k$ and $b_k\ge1$.
If it is of class $k$, then $x$ is a leaf of type $(\bar c,k)$ of $T-q'$ and $\delta'_x=1$ would mean
$\varphi_{\bar c,k}(\text{apex of }x)>\varphi_{\bar c,k}(\text{apex of }r)$ ($r\ne x$ lies in $S\setminus\{q',x\}$),
whereas $\delta_r=1$ gives the opposite strict inequality. Either way $\Psi>\operatorname{area}$. The same holds for $q''$.
\emph{The neighbours of $q'$ and $q''$ are different.} Otherwise $q',q''$ would form a cherry at a cell of colour
$\bar c$ with third class $k$, and Lemma~L7 would give $\delta_r=0$.
So $t_{\bar c}\ge2$, and Lemma~L9 gives $n_{\bar c}-n_c=\nu_{\bar c}-t_{\bar c}-1=-t_{\bar c}\le-2$.

(c) \emph{At least five types with one leaf each, both colours present.} Then $b_1=b_2=b_3=0$ by
Proposition~L4(c), and Lemma~L8 gives $\nu\le4$.

In (a) and (b), $|\iota|\ge2$ contradicts the minimality of $|\iota|$; (c) is impossible. Hence $\nu\le4$.\hfill$\square$

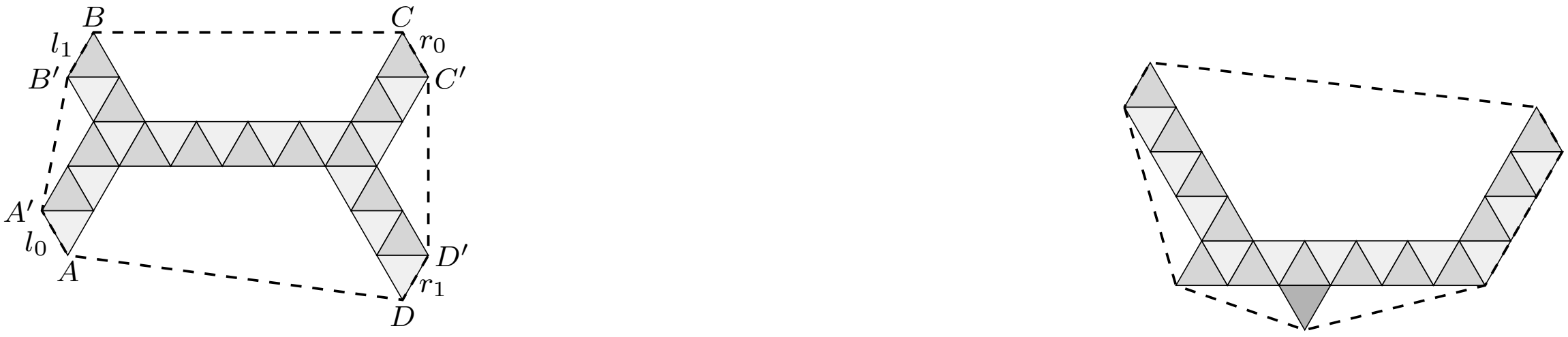
\begin{figure}[htbp]\centering
\begin{tikzpicture}[scale=0.5]
\path[fill=gray!32,draw=black,line width=0.3pt] (0.000,0.000) -- (1.000,0.000) -- (0.500,0.866) -- cycle;
\path[fill=gray!12,draw=black,line width=0.3pt] (1.000,0.000) -- (1.500,0.866) -- (0.500,0.866) -- cycle;
\path[fill=gray!32,draw=black,line width=0.3pt] (1.000,0.000) -- (2.000,0.000) -- (1.500,0.866) -- cycle;
\path[fill=gray!12,draw=black,line width=0.3pt] (2.000,0.000) -- (2.500,0.866) -- (1.500,0.866) -- cycle;
\path[fill=gray!32,draw=black,line width=0.3pt] (2.000,0.000) -- (3.000,0.000) -- (2.500,0.866) -- cycle;
\path[fill=gray!12,draw=black,line width=0.3pt] (3.000,0.000) -- (3.500,0.866) -- (2.500,0.866) -- cycle;
\path[fill=gray!32,draw=black,line width=0.3pt] (3.000,0.000) -- (4.000,0.000) -- (3.500,0.866) -- cycle;
\path[fill=gray!12,draw=black,line width=0.3pt] (4.000,0.000) -- (4.500,0.866) -- (3.500,0.866) -- cycle;
\path[fill=gray!32,draw=black,line width=0.3pt] (4.000,0.000) -- (5.000,0.000) -- (4.500,0.866) -- cycle;
\path[fill=gray!12,draw=black,line width=0.3pt] (5.000,0.000) -- (5.500,0.866) -- (4.500,0.866) -- cycle;
\path[fill=gray!32,draw=black,line width=0.3pt] (5.000,0.000) -- (6.000,0.000) -- (5.500,0.866) -- cycle;
\path[fill=gray!12,draw=black,line width=0.3pt] (6.000,0.000) -- (6.500,0.866) -- (5.500,0.866) -- cycle;
\path[fill=gray!12,draw=black,line width=0.3pt] (0.500,-0.866) -- (1.000,0.000) -- (0.000,0.000) -- cycle;
\path[fill=gray!32,draw=black,line width=0.3pt] (-0.500,-0.866) -- (0.500,-0.866) -- (0.000,0.000) -- cycle;
\path[fill=gray!12,draw=black,line width=0.3pt] (0.000,-1.732) -- (0.500,-0.866) -- (-0.500,-0.866) -- cycle;
\path[fill=gray!32,draw=black,line width=0.3pt] (5.500,0.866) -- (6.500,0.866) -- (6.000,1.732) -- cycle;
\path[fill=gray!12,draw=black,line width=0.3pt] (6.500,0.866) -- (7.000,1.732) -- (6.000,1.732) -- cycle;
\path[fill=gray!32,draw=black,line width=0.3pt] (6.000,1.732) -- (7.000,1.732) -- (6.500,2.598) -- cycle;
\path[fill=gray!32,draw=black,line width=0.3pt] (0.500,0.866) -- (1.500,0.866) -- (1.000,1.732) -- cycle;
\path[fill=gray!12,draw=black,line width=0.3pt] (0.500,0.866) -- (1.000,1.732) -- (0.000,1.732) -- cycle;
\path[fill=gray!32,draw=black,line width=0.3pt] (0.000,1.732) -- (1.000,1.732) -- (0.500,2.598) -- cycle;
\path[fill=gray!12,draw=black,line width=0.3pt] (5.500,-0.866) -- (6.000,0.000) -- (5.000,0.000) -- cycle;
\path[fill=gray!32,draw=black,line width=0.3pt] (5.500,-0.866) -- (6.500,-0.866) -- (6.000,0.000) -- cycle;
\path[fill=gray!12,draw=black,line width=0.3pt] (6.000,-1.732) -- (6.500,-0.866) -- (5.500,-0.866) -- cycle;
\path[fill=gray!32,draw=black,line width=0.3pt] (6.000,-1.732) -- (7.000,-1.732) -- (6.500,-0.866) -- cycle;
\path[fill=gray!12,draw=black,line width=0.3pt] (6.500,-2.598) -- (7.000,-1.732) -- (6.000,-1.732) -- cycle;
\path[draw=black,dashed,line width=0.7pt] (0.000,1.732) -- (-0.500,-0.866) -- (0.000,-1.732) -- (6.500,-2.598) -- (7.000,-1.732) -- (7.000,1.732) -- (6.500,2.598) -- (0.500,2.598) -- cycle;
\node[font=\scriptsize,inner sep=1pt] at (-0.600,-1.500) {$l_0$};
\node[font=\scriptsize,inner sep=1pt] at (-0.100,2.365) {$l_1$};
\node[font=\scriptsize,inner sep=1pt] at (7.100,2.365) {$r_0$};
\node[font=\scriptsize,inner sep=1pt] at (7.100,-2.365) {$r_1$};
\node[font=\scriptsize,inner sep=1.5pt,left] at (0.000,1.732) {$B'$};
\node[font=\scriptsize,inner sep=1.5pt,left] at (-0.500,-0.866) {$A'$};
\node[font=\scriptsize,inner sep=1.5pt,below] at (0.000,-1.732) {$A$};
\node[font=\scriptsize,inner sep=1.5pt,below] at (6.500,-2.598) {$D$};
\node[font=\scriptsize,inner sep=1.5pt,right] at (7.000,-1.732) {$D'$};
\node[font=\scriptsize,inner sep=1.5pt,right] at (7.000,1.732) {$C'$};
\node[font=\scriptsize,inner sep=1.5pt,above] at (6.500,2.598) {$C$};
\node[font=\scriptsize,inner sep=1.5pt,above] at (0.500,2.598) {$B$};
\end{tikzpicture}\hfill
\begin{tikzpicture}[scale=0.5]
\path[fill=gray!32,draw=black,line width=0.3pt] (0.000,0.000) -- (1.000,0.000) -- (0.500,0.866) -- cycle;
\path[fill=gray!12,draw=black,line width=0.3pt] (1.000,0.000) -- (1.500,0.866) -- (0.500,0.866) -- cycle;
\path[fill=gray!32,draw=black,line width=0.3pt] (1.000,0.000) -- (2.000,0.000) -- (1.500,0.866) -- cycle;
\path[fill=gray!12,draw=black,line width=0.3pt] (2.000,0.000) -- (2.500,0.866) -- (1.500,0.866) -- cycle;
\path[fill=gray!32,draw=black,line width=0.3pt] (2.000,0.000) -- (3.000,0.000) -- (2.500,0.866) -- cycle;
\path[fill=gray!12,draw=black,line width=0.3pt] (3.000,0.000) -- (3.500,0.866) -- (2.500,0.866) -- cycle;
\path[fill=gray!32,draw=black,line width=0.3pt] (3.000,0.000) -- (4.000,0.000) -- (3.500,0.866) -- cycle;
\path[fill=gray!12,draw=black,line width=0.3pt] (4.000,0.000) -- (4.500,0.866) -- (3.500,0.866) -- cycle;
\path[fill=gray!32,draw=black,line width=0.3pt] (4.000,0.000) -- (5.000,0.000) -- (4.500,0.866) -- cycle;
\path[fill=gray!12,draw=black,line width=0.3pt] (5.000,0.000) -- (5.500,0.866) -- (4.500,0.866) -- cycle;
\path[fill=gray!32,draw=black,line width=0.3pt] (5.000,0.000) -- (6.000,0.000) -- (5.500,0.866) -- cycle;
\path[fill=gray!12,draw=black,line width=0.3pt] (6.000,0.000) -- (6.500,0.866) -- (5.500,0.866) -- cycle;
\path[fill=gray!32,draw=black,line width=0.3pt] (5.500,0.866) -- (6.500,0.866) -- (6.000,1.732) -- cycle;
\path[fill=gray!12,draw=black,line width=0.3pt] (6.500,0.866) -- (7.000,1.732) -- (6.000,1.732) -- cycle;
\path[fill=gray!32,draw=black,line width=0.3pt] (6.000,1.732) -- (7.000,1.732) -- (6.500,2.598) -- cycle;
\path[fill=gray!12,draw=black,line width=0.3pt] (7.000,1.732) -- (7.500,2.598) -- (6.500,2.598) -- cycle;
\path[fill=gray!32,draw=black,line width=0.3pt] (6.500,2.598) -- (7.500,2.598) -- (7.000,3.464) -- cycle;
\path[fill=gray!32,draw=black,line width=0.3pt] (0.500,0.866) -- (1.500,0.866) -- (1.000,1.732) -- cycle;
\path[fill=gray!12,draw=black,line width=0.3pt] (0.500,0.866) -- (1.000,1.732) -- (0.000,1.732) -- cycle;
\path[fill=gray!32,draw=black,line width=0.3pt] (0.000,1.732) -- (1.000,1.732) -- (0.500,2.598) -- cycle;
\path[fill=gray!12,draw=black,line width=0.3pt] (0.000,1.732) -- (0.500,2.598) -- (-0.500,2.598) -- cycle;
\path[fill=gray!32,draw=black,line width=0.3pt] (-0.500,2.598) -- (0.500,2.598) -- (0.000,3.464) -- cycle;
\path[fill=gray!12,draw=black,line width=0.3pt] (-0.500,2.598) -- (0.000,3.464) -- (-1.000,3.464) -- cycle;
\path[fill=gray!32,draw=black,line width=0.3pt] (-1.000,3.464) -- (0.000,3.464) -- (-0.500,4.330) -- cycle;
\path[fill=gray!60,draw=black,line width=0.3pt] (2.500,-0.866) -- (3.000,0.000) -- (2.000,0.000) -- cycle;
\path[draw=black,dashed,line width=0.7pt] (-1.000,3.464) -- (0.000,0.000) -- (2.500,-0.866) -- (6.000,0.000) -- (7.500,2.598) -- (7.000,3.464) -- (-0.500,4.330) -- cycle;
\end{tikzpicture}

\caption{Left: $H(12;3,3,3,5)$ with $n=26$ cells, a straight row $M_0,\dots,M_{11}$ with the arms $l_0,l_1$ at the left and $r_0,r_1$ at the right end; its convex hull (dashed) has area $78=A_3(26)$, with the far points as in Lemma~\ref{lem:Hall}. Right: $H(12;0,7,5,0)$ plus one cell (dark) below $M_4$, $n=25$, hull area $73=A_3(25)$.}\label{fig:Hfamily}
\end{figure}

\textbf{An explicit family.} Conjecturally (Claim~C below; for its status see ``Status of the classification''), every extremal figure with $n\ge6$ is a straight middle row of $m$ cells with up to four straight arms at its two ends (two at each end, pointing outwards at $120^\circ$ to the row and to each other), or such a figure with $n-1$ cells plus one extra cell (for even $n$ always a bump on an inner cell of the middle row; for odd $n$ such a bump or a cell attached to the outer side of an end arm at its $2j$-th cell, for any $j$, e.g.\ $H(11;5,0,7,1)$ plus a cell at the 2nd, 4th or 6th cell of the arm $r_0$). Call the first kind $H(m;l_0,l_1,r_0,r_1)$ with arm lengths $l_0,l_1,r_0,r_1$ (Figure~\ref{fig:Hfamily}). Precisely: the row consists of the cells $M_0,\dots,M_{m-1}$; the arms $l_0,r_0$ start at the end cells $M_0,M_{m-1}$ and the arms $l_1,r_1$ at their neighbours $M_1,M_{m-2}$; each arm leaves its cell across the edge parallel to the row and continues as a straight strip leaning outwards, so the two arms at an end lie on opposite sides of the row ($m\ge4$ for a tree; for $n=4,5$ also $m=3$ with $l_1r_1=0$ is needed). Thus $n=m+l_0+l_1+r_0+r_1$. The continuous skeleton is a double tripod: two points at distance $m$ joined by a segment in one lattice direction, with arms of lengths $l_0,l_1$ at one end and $r_0,r_1$ at the other; its convex hull has area exactly $L_1L_2+L_1L_3+L_2L_3$ with $L_1=m$ and $L_2,L_3$ the sums of the two pairs of parallel arms ($L_2=l_0+r_0$, $L_3=l_1+r_1$ for even $m$; $l_0+r_1$ and $l_1+r_0$ for odd $m$) (shoelace formula; equality case of the bound by $Q(L)$ used above), which does not depend on how $L_2,L_3$ are distributed over the two ends.

\medskip\noindent\emph{Outline.} The hull area of every $H(t)$ is computed in Lemma~\ref{lem:Hall}. Lemma~\ref{lem:Hslack} rewrites it as $\operatorname{area}=\Psi(H,T(H))-\varsigma$ with an explicit slack $\varsigma\ge0$, and Lemma~\ref{lem:Htriple} makes this explicit:
\[\operatorname{area}\operatorname{conv}H-n=\tfrac14e_2(x,y,z)+\tfrac14(1-\iota^2)-\varsigma,\qquad(x,y,z)=(n-1-2a_k)_{k=1,2,3},\]
where $(x,y,z)$ is affine in $m$ and the arms and $x+y+z=n-1$. For four odd arms, $(x,y,z)=(m-5,L_2+3,L_3+1)$ with $L_2=l_0+r_0$, $L_3=l_1+r_1$, $\varsigma=\iota=0$ ($m$ even), and $(x,y,z)=(m-5,P'+2,Q'+2)$ with $P'=l_0+r_1$, $Q'=l_1+r_0$, $\varsigma=0$, $\iota=1$ ($m$ odd). Since $e_2=\frac12\bigl((n-1)^2-x^2-y^2-z^2\bigr)$, $H$ is extremal if and only if $\varsigma=0$, $|\iota|$ is minimal and $(x,y,z)$ is a permutation of the balanced triple (Proposition~\ref{prop:Hextremal})
\begin{equation}\label{eq:balanced}
\begin{array}{c|c}r&\text{balanced triple for }n=6k+r\\\hline 1&(2k,2k,2k)\\3&(2k+2,2k,2k)\\5&(2k,2k+2,2k+2)\\4&(2k+1,2k+1,2k+1)\\0&(2k+1,2k-1,2k-1)\\2&(2k-1,2k+1,2k+1)\end{array}
\end{equation}
Lemma~\ref{lem:extra} and Corollary~\ref{cor:Hplus} do the same for the three families U, A, B of ``$H$ plus one cell''. Lemmas~\ref{lem:H25} and~\ref{lem:Htripod}, Proposition~\ref{prop:Hlists} and Corollaries~\ref{cor:Hcounts} and~\ref{cor:UABcounts} list all extremal members and count them up to congruence (congruence lemma). That these are \emph{all} extremal figures is Claim~C below, which is computer-checked for $6\le n\le72$.

\textbf{Lemma (area of $H$).}\nlabel{lem:Hall}{(area of $H$)} Use lattice coordinates $(x,y)=xu_1+yu_2$ with $|u_1|=|u_2|=1$ at $60^\circ$, so that the up cell $(x,y,0)$ is $\operatorname{conv}\{(x,y),(x+1,y),(x,y+1)\}$ and the down cell $(x,y,1)$ is $\operatorname{conv}\{(x+1,y),(x+1,y+1),(x,y+1)\}$, and measure areas in cells (the shoelace sum without the factor $\frac12$). Let the row be $M_j=(\lfloor j/2\rfloor,0,j\bmod2)$, $0\le j<m$, so that $M_0$ is an up cell (the reflection $(x,y)\mapsto(x+y,1-y)$ in the midline of the row exchanges up and down cells and maps the figure with $M_0$ down onto the one with $M_0$ up). Let $m\ge4$, $p=\lfloor m/2\rfloor$, and let $l_0,l_1,r_0,r_1\ge0$ be arbitrary. Number the arms $0,1,2,3$ in the order $l_0,l_1,r_0,r_1$, and for an arm of length $l$ put $h=\lceil l/2\rceil$, $g=\lfloor l/2\rfloor$ and $e=h-g\in\{0,1\}$; so $h_i,g_i,e_i$ refer to the $i$-th arm. For $i\ne j$ let
\[\delta_{ij}=(1-e_j)\,(h_i-h_j)^++(1-e_i)\,(h_j-h_i)^+,\]
that is, $\delta_{ij}=0$ if both arms are odd, $\delta_{ij}=(h_i-h_j)^+$ if the $i$-th arm is odd and the $j$-th even, and $\delta_{ij}=|h_i-h_j|$ if both are even (length $0$ counts as even). Then $\operatorname{area}\operatorname{conv}H(m;l_0,l_1,r_0,r_1)$ equals
\begin{align*}
&h_0h_3+h_1h_2+g_0g_1+g_2g_3+p\,(h_0+h_1+h_2+h_3+2)\\&\qquad+g_1+g_3-(e_0+e_1+e_2+e_3)+\delta_{03}+\delta_{12}&&(m\text{ even}),\\
&h_0h_2+h_1h_3+g_0g_1+g_2g_3+p\,(h_0+h_1+h_2+h_3+2)\\&\qquad+g_0+g_1+g_2+g_3+1-e_1-e_3+\delta_{02}+\delta_{13}&&(m\text{ odd}).
\end{align*}
In each parity class (parity of $m$, and each arm $0$, odd or even $\ge2$) the area is therefore $\frac14e_2(m,L_2,L_3)$ plus an affine function of $m$ and the arms plus the two terms $\delta$; these are $\frac12|l_i-l_j|$ for two even arms and $\frac12(l_i-l_j+1)^+$ for an odd arm $i$ and an even arm $j$, and they couple $l_0,r_1$ and $l_1,r_0$ for even $m$, and $l_0,r_0$ and $l_1,r_1$ for odd $m$.

\emph{Proof.} \emph{Far points.} An arm of length $l$ is a run of $l$ consecutive cells in a strip between two adjacent parallel lattice lines. Its union is the convex trapezoid (a triangle if $l=1$; for $l=0$ we take the base edge itself) spanned by the endpoints of its base edge and two far points, which lie at depths $h$ and $g$ on the two lines bounding the strip. These are
$A=(1,-h_0)$, $A'=(0,-g_0)$ for $l_0$ and $B=(1-h_1,1+h_1)$, $B'=(-g_1,1+g_1)$ for $l_1$; for even $m$, $C=(p-1,1+h_2)$, $C'=(p,1+g_2)$ for $r_0$ and $D=(p-1+h_3,-h_3)$, $D'=(p+g_3,-g_3)$ for $r_1$; for odd $m$, $C=(p+h_2,-h_2)$, $C'=(p+1+g_2,-g_2)$ and $D=(p-1,1+h_3)$, $D'=(p,1+g_3)$. We call $A,B,C,D$ the tips. The base edges lie in the row, and the row is the convex hull of its corners $R$. Hence $\operatorname{conv}H=\operatorname{conv}(R\cup F)$, where $F$ is the set of the eight far points. The corners $(0,0),(0,1)$ lie on the line $x=0$ between $A'$ (where $y=-g_0\le0$) and the point where the segment $B'C'$ ($m$ even) resp.\ $B'D'$ ($m$ odd) crosses this line, which has $y\ge1$ because both endpoints have $y\ge1$ and $x$-coordinates $-g_1\le0<p$. The map $z\mapsto(p,1)-z$ for even $m$, and $(x,y)\mapsto(p+1-x-y,y)$ for odd $m$, maps $H(m;l_0,l_1,r_0,r_1)$ onto $H(m;r_0,r_1,l_0,l_1)$ and $A,A',B,B'$ onto $C,C',D,D'$. This symmetry gives the other two corners, so $\operatorname{conv}H=\operatorname{conv}F$.

\emph{The octagon.} Let $V=(A,D,D',C',C,B,B',A')$ for even $m$ and $V=(A,C,C',D',D,B,B',A')$ for odd $m$, and let $\tau(V_i)=\det(V_i-V_{i-1},V_{i+1}-V_i)$ be the turn at $V_i$. At the primed points
\[\tau(A')=g_0+1+(1-e_0)g_1,\quad \tau(B')=g_1+(1-e_1)(g_0+1),\]
\[\tau(C')=g_2+1+(1-e_2)g_3,\quad \tau(D')=g_3+(1-e_3)(g_2+1)\]
for both parities, and at the tips
\[\begin{array}{ll}m\text{ even:}&\tau(A)=e_0(p-2+h_3)+h_0-h_3,\ \ \tau(D)=e_3(p-2+h_0)+h_3-h_0,\\&\tau(C)=e_2(p-2+h_1)+h_2-h_1,\ \ \tau(B)=e_1(p-2+h_2)+h_1-h_2;\\
m\text{ odd:}&\tau(A)=e_0(p-1+h_2)+h_0-h_2,\ \ \tau(C)=e_2(p-1+h_0)+h_2-h_0,\\&\tau(D)=e_3(p-2+h_1)+h_3-h_1,\ \ \tau(B)=e_1(p-2+h_3)+h_1-h_3.\end{array}\]
Call two tips \emph{partners} if they are adjacent in $V$: $\{A,D\},\{C,B\}$ for even $m$, $\{A,C\},\{D,B\}$ for odd $m$. The turns at the primed points are $\ge0$. At the tip $X$ of an odd arm with partner $Y$ the turn is $p-2+h_X$ or $p-1+h_X$, which is positive. At the tip $Y$ of an even arm it is $h_Y-h_X$. So the negative turns are exactly at the tips $Y$ of even arms whose partner satisfies $h_X>h_Y$, and there is at most one in each pair. Let $V'$ be $V$ with these tips deleted.

\emph{$V'$ bounds $\operatorname{conv}F$.} By the end-exchanging symmetry it suffices to consider the deletion of $D$ or $A$ for even $m$ and of $C$ or $B$ for odd $m$. The turns of $V'$ at the two neighbours of the deleted tip are
\[\begin{array}{lll}m\text{ even, }D\text{ deleted:}&\tau(A)+e_0\text{ at }A,&(p-1+h_3)(1+g_2+h_3)+h_3(h_0-h_3)\text{ at }D';\\
m\text{ even, }A\text{ deleted:}&\tau(D)+e_3\text{ at }D,&g_1(p-1+h_0)+(h_0+1)(p-1+h_3)\text{ at }A';\\
m\text{ odd, }C\text{ deleted:}&\tau(A)+e_0\text{ at }A,&(p+h_2)(1+g_3+h_2)+(1+h_2)(h_0-h_2)\text{ at }C';\\
m\text{ odd, }B\text{ deleted:}&\tau(D)+e_3\text{ at }D,&(p-1+h_1)(1+g_0+h_1)+h_1(h_3-h_1)\text{ at }B',\end{array}\]
all positive since the partner of the deleted tip lies deeper. The neighbourhoods of the two pairs are disjoint, so all turns of $V'$ are $\ge0$. A zero turn occurs only at a primed point of an arm of length $1$ and at an even tip whose partner has the same $h$, and in both cases the two edges point in the same direction. Two vertices of $V'$ coincide only if $m\in\{4,5\}$ and both partners have length $0$; the common point then lies on a side of the row between its two neighbours, and we drop one copy. Ignoring edges with $y$-increment $0$, the $y$-increments of the edges of $V'$ change sign exactly twice: the edge $D'C'$ (resp.\ $C'D'$) has $y$-increment $1+g_2+g_3>0$, the edge $B'A'$ has $y$-increment $-g_0-g_1-1<0$, all edges outside the chain from the upper tip-to-tip edge via $B'$ and $A'$ to the lower tip-to-tip edge have $y$-increment $\ge0$, and all edges of that chain except its first and last have $y$-increment $\le0$; the same holds after a deletion. Since all turns are $\ge0$ and consecutive edges are never opposite, $V'$ runs once around the boundary of a convex polygon. A deleted tip $Y$ of an even arm is an endpoint of the outer edge of the last cell, which is parallel to the row, so $Y'=Y\pm(1,0)$. Moreover the horizontal line through $Y$ meets $\operatorname{conv}V'$ in a segment that reaches beyond $Y$. For instance, if $D$ is deleted for even $m$, the segment from $A$ (with $y=-h_0<-h_3$) to $(0,0)\in\operatorname{conv}V'$ crosses $y=-h_3$ at some $x\le1\le p-1+h_3$, while $D'=D+(1,0)$. The other cases are the same, with the segment from $D$ to $(p,0)$ (deleting $A$), from $A$ to $(0,0)$ (deleting $C$, $m$ odd), and from $D$ to $(p,1)$ (deleting $B$, $m$ odd). The row corners lie in $\operatorname{conv}V'$ by the first step, since no primed point is deleted. Hence $\operatorname{conv}F=\operatorname{conv}V'$.

\emph{Area.} Deleting a vertex $Y$ between $X$ and $Y'$ lowers the shoelace sum by $\det(Y-X,Y'-Y)=\tau(Y)=h_Y-h_X$. So $\operatorname{area}\operatorname{conv}H=\sum_i\det(V_i,V_{i+1})+\delta_{\mathrm{low}}+\delta_{\mathrm{up}}$, where for each pair of partners the correction is $h_X-h_Y$ if the tip $Y$ is deleted and $0$ otherwise; in both cases it equals $\delta$ of that pair. Expanding the shoelace sum of $V$ gives the polynomial part of the formula.\hfill$\square$

\textbf{Lemma (exact slack of $H$).}\nlabel{lem:Hslack}{(exact slack of $H$)} Let $m\ge4$, $l_0,l_1,r_0,r_1\ge0$, and use the notation $p,h_i,g_i,e_i$ of Lemma~\ref{lem:Hall}. Call $\{0,3\},\{1,2\}$ ($m$ even), resp.\ $\{0,2\},\{1,3\}$ ($m$ odd) the \emph{partner pairs}; these are the pairs coupled by the terms $\delta_{ij}$. Put $a_1=h_0+h_1+h_2+h_3$ and
\[(a_2,a_3,\iota)=\begin{cases}(p-1+g_1+g_3,\ p+g_0+g_2,\ -e_0+e_1+e_2-e_3),& m\text{ even},\\ (p+g_1+g_2,\ p+g_0+g_3,\ 1-e_0+e_1-e_2+e_3),& m\text{ odd}.\end{cases}\]
Then $a_1+a_2+a_3=n-1$, $\iota\equiv n\pmod 2$, and
\[\operatorname{area}\operatorname{conv}H(m;l_0,l_1,r_0,r_1)=\Psi-\varsigma,\qquad \varsigma=\sum_{\{i,j\}}(2-e_i-e_j)\min(h_i,h_j),\]
where the sum runs over the two partner pairs and
$\Psi=n+a_1a_2+a_1a_3+a_2a_3-\frac14\bigl((n-1)^2-1+\iota^2\bigr)$.

Here $a_k$ is the number of edges of class $k$ of the cell graph of $H$ (a tree) and $\iota=n_U-n_D$; so $\Psi=\Psi(H,T(H))$ is the potential of this subsection. Indeed, by the colour words in the proof of the congruence lemma below, an arm of length $l$ has $\lceil l/2\rceil$ edges of class $1$ and $\lfloor l/2\rfloor$ of one other class ($3$ for $l_0$, $2$ for $l_1$; $3,2$ for $r_0,r_1$ if $m$ is even and $2,3$ if $m$ is odd), the row has $\lceil\frac{m-1}2\rceil$ edges of class $3$ and $\lfloor\frac{m-1}2\rfloor$ of class $2$, and an arm of odd length starting at an up (down) cell contributes $-1$ ($+1$) to $\iota$. The proof below uses only the formulas.

\emph{Proof.} We have $a_1+a_2+a_3=m-1+\sum_i(h_i+g_i)=m-1+\sum_il_i=n-1$, and $\iota\equiv m+\sum_ie_i\equiv n\pmod2$. Write $s=n-1$ and $Q=a_1a_2+a_1a_3+a_2a_3$. The identity $4Q-s^2=e_2(s-2a_1,s-2a_2,s-2a_3)$ ($e_2$ the second elementary symmetric function) gives
\[\Psi=n+\tfrac14e_2(s-2a_1,s-2a_2,s-2a_3)+\tfrac14(1-\iota^2).\]
\emph{$m$ even.} Put $S=h_0+h_2$, $T=h_1+h_3$, $u=e_0+e_2$, $v=e_1+e_3$; then $n=2p+2S+2T-u-v$ and
$(s-2a_1,s-2a_2,s-2a_3)=(2p-1-u-v,\ 2S+1-u+v,\ 2T-1+u-v)$. Writing these as $(2p-\alpha,2S-\beta,2T-\gamma)$ we have $\beta+\gamma=0$, $\alpha+\gamma=2+2v$, $\alpha+\beta=2u$, so
\[\Psi=n+pS+pT+ST-(1+v)S-uT+\tfrac14\bigl(1-\iota^2-(u-v-1)^2\bigr),\]
and the last term equals $e_0e_1+e_2e_3-v$ (check the $16$ parity vectors, or expand with $e_i^2=e_i$). On the other hand, substituting $g_i=h_i-e_i$ into Lemma~\ref{lem:Hall} gives
\[\operatorname{area}\operatorname{conv}H=n+pS+pT+ST-2S-T-(e_0h_1+e_1h_0+e_2h_3+e_3h_2)+e_0e_1+e_2e_3-v+\delta_{03}+\delta_{12}.\]
Subtracting, and using $S+T-uT-vS+e_0h_1+e_1h_0+e_2h_3+e_3h_2=(1-e_3)h_0+(1-e_0)h_3+(1-e_2)h_1+(1-e_1)h_2$,
\[\Psi-\operatorname{area}\operatorname{conv}H=\sum_{\{i,j\}}\bigl((1-e_j)h_i+(1-e_i)h_j-\delta_{ij}\bigr).\]
\emph{$m$ odd.} Put $S=h_0+h_3$, $T=h_1+h_2$, $u=e_0+e_3$, $v=e_1+e_2$; then $n=2p+1+2S+2T-u-v$, $(s-2a_1,s-2a_2,s-2a_3)=(2p-u-v,\ 2S-u+v,\ 2T+u-v)$, and in the same way
\begin{gather*}\Psi=n+pS+pT+ST-vS-uT+\tfrac14\bigl(1-\iota^2-(u-v)^2\bigr),\\ \tfrac14\bigl(1-\iota^2-(u-v)^2\bigr)=e_0e_1+e_2e_3-e_1-e_3,\end{gather*}
\begin{multline*}\operatorname{area}\operatorname{conv}H=n+pS+pT+ST-S-T-(e_0h_1+e_1h_0+e_2h_3+e_3h_2)\\+e_0e_1+e_2e_3-e_1-e_3+\delta_{02}+\delta_{13},\end{multline*}
and again $\Psi-\operatorname{area}=\sum_{\{i,j\}}\bigl((1-e_j)h_i+(1-e_i)h_j-\delta_{ij}\bigr)$, now with the partner pairs $\{0,2\},\{1,3\}$.
Finally, by the definition of $\delta_{ij}$ in Lemma~\ref{lem:Hall},
$(1-e_j)h_i+(1-e_i)h_j-\delta_{ij}=(1-e_j)\bigl(h_i-(h_i-h_j)^+\bigr)+(1-e_i)\bigl(h_j-(h_j-h_i)^+\bigr)=(2-e_i-e_j)\min(h_i,h_j)$.\hfill$\square$

\emph{Remark.} The triple of the Overview is $(x,y,z)=(s-2a_1,s-2a_2,s-2a_3)$ (up to order), so the lemma reads
$\operatorname{area}-n=\frac14e_2(x,y,z)+\frac14(1-\iota^2)-\varsigma$ for \emph{all} tuples; for four odd arms $\varsigma=\iota=0$ ($m$ even), resp.\ $\varsigma=0$, $\iota=1$ ($m$ odd), and $(x,y,z)=(m-5,L_2+3,L_3+1)$, resp.\ $(m-5,P'+2,Q'+2)$, as before.

\textbf{Proposition (extremal members of the family).}\nlabel{prop:Hextremal}{(extremal members of the family)} Let $m\ge4$ and $n=m+l_0+l_1+r_0+r_1$. Then $H(m;l_0,l_1,r_0,r_1)$ is extremal if and only if
\begin{enumerate}[label=(\roman*)]
\item in each partner pair either both arms are odd or one arm has length $0$ (i.e.\ $\varsigma=0$);
\item $(a_1,a_2,a_3)$ is a permutation of $(\lfloor\frac s3\rfloor,\lfloor\frac{s+1}3\rfloor,\lfloor\frac{s+2}3\rfloor)$, $s=n-1$ (equivalently, $(x,y,z)$ is one of the balanced triples of \eqref{eq:balanced});
\item $\iota=0$ if $n$ is even and $|\iota|=1$ if $n$ is odd.
\end{enumerate}
In particular, \emph{no extremal $H$ has a partner pair consisting of an arm of even length $\ge2$ and an arm of positive length}; equivalently, the parity classes in which a term $\delta_{ij}$ is a genuine absolute value (or positive part) contain no extremal figure. In an extremal $H$ every $\delta_{ij}$ is either $0$ (both arms odd, or both of length $0$) or equal to $h$ of the non-zero arm (its partner has length $0$), which is linear; this case does occur, e.g.\ $H(12;3,0,3,7)$, $n=25$, has $\delta_{12}=2$ and area $73=A_3(25)$.

\emph{Proof.} Let $F=A_3(n)$. Proposition~P1 uses only $a_1+a_2+a_3=n-1$ and $\iota\equiv n\pmod2$, which hold by Lemma~\ref{lem:Hslack}; so $\Psi$ is an integer, $\Psi\le F$, and $\Psi=F$ if and only if (ii) and (iii) hold. If $H$ is extremal, then by Lemma~\ref{lem:Hslack} $F=\operatorname{area}=\Psi-\varsigma\le\Psi\le F$, so $\Psi=F$ and $\varsigma=0$. Conversely $\varsigma=0$ and $\Psi=F$ give $\operatorname{area}=F$. Since $\min(h_i,h_j)=0$ exactly when one of the two arms has length $0$, $\varsigma=0$ is (i), and (i) excludes exactly the pairs \{even $\ge2$, positive\}.\hfill$\square$

(The potential bound $\operatorname{area}\le\Psi$ for general polyiamonds is not used: for $H$ it is the identity of Lemma~\ref{lem:Hslack}.)

\textbf{Lemma (far points, $b$ and $d$ of $H$).}\nlabel{lem:Hbd}{(far points, $b$ and $d$ of $H$)} Let $m\ge4$, $H=H(m;l_0,l_1,r_0,r_1)$, let $a_k,\iota,\varsigma$ be the numbers of Lemma~\ref{lem:Hslack}, and $b_k,d_U,d_D,\mu_\tau$, $N_{\gamma,k}=n_{\bar\gamma}-a_k$ those of the potential subsection for $(H,T(H))$. Put $\hat p=\lceil\frac m2\rceil$ (so $\hat p=p$ for even and $\hat p=p+1$ for odd $m$), let $\lambda$ be the partner of $l_0$ ($r_1$ for even, $r_0$ for odd $m$) and $\upsilon$ the partner of $l_1$ ($r_0$ resp.\ $r_1$), with $h_\lambda,g_\lambda,e_\lambda$ and $h_\upsilon,g_\upsilon,e_\upsilon$ as in Lemma~\ref{lem:Hall}, and call $l_0,\lambda$ the \emph{lower} and $l_1,\upsilon$ the \emph{upper} arms. Then the far points of Lemma~\ref{lem:Hall} are $A=(1,-h_0)$, $A'=(0,-g_0)$, $B=(1-h_1,1+h_1)$, $B'=(-g_1,1+g_1)$,
\[L=(\hat p-1+h_\lambda,-h_\lambda),\quad L'=(\hat p+g_\lambda,-g_\lambda),\quad U=(p-1,1+h_\upsilon),\quad U'=(p,1+g_\upsilon),\]
and $K=\operatorname{conv}H$ is bounded by the polygon $V'$ obtained from $(A,L,L',U',U,B,B',A')$ (counterclockwise) by deleting the tip of an even arm whose partner tip is deeper (consecutive points of $V'$ may be collinear, and we call the segments between them edges). Moreover
\begin{gather*}
a_1=h_0+h_1+h_\lambda+h_\upsilon,\qquad a_2=\hat p-1+g_1+g_\lambda,\qquad a_3=p+g_0+g_\upsilon,\\
\iota=\hat p-p-e_0-e_\lambda+e_1+e_\upsilon,\qquad n_U=\hat p+{\textstyle\sum}h-e_0-e_\lambda,\qquad n_D=p+{\textstyle\sum}h-e_1-e_\upsilon,\\
\varsigma=(2-e_0-e_\lambda)\min(h_0,h_\lambda)+(2-e_1-e_\upsilon)\min(h_1,h_\upsilon),\\
b_2=b_3=0,\qquad d_U=\min(h_0,h_\lambda),\qquad d_D=\min(h_1,h_\upsilon),\qquad b_1=d_U+d_D,
\end{gather*}
and hence, with $h_i-g_i=e_i$,
\begin{equation}\tag{$*$}\begin{gathered}N_{D,1}=\hat p-e_0-e_\lambda,\qquad N_{D,2}=1+g_0+e_1+h_\upsilon,\qquad N_{D,3}=\hat p-p+h_1+e_\upsilon+g_\lambda,\\ N_{U,1}=p-e_1-e_\upsilon,\qquad N_{U,2}=p-\hat p+1+h_0+g_\upsilon+e_\lambda,\qquad N_{U,3}=e_0+g_1+h_\lambda.\end{gathered}\end{equation}

\emph{Proof.} The far points and $V$ are those of Lemma~\ref{lem:Hall} ($L,L',U,U'$ are $D,D',C,C'$ for even and $C,C',D,D'$ for odd $m$), and $a_k,\iota,\varsigma$ are those of Lemma~\ref{lem:Hslack}; $n_U,n_D=\frac{n\pm\iota}2$ with $n=m+\sum_i(2h_i-e_i)$ and $m+\hat p-p=2\hat p$. By the first step of the proof of Lemma~\ref{lem:Hall}, $\operatorname{conv}H=\operatorname{conv}F$, so every $M_\varphi$ is a maximum over the eight far points; using $h\le g+1$ and $\hat p\le p+1$ one finds $M_x=\hat p+g_\lambda$, $M_{-x}=g_1$, $M_y=1+\max(h_1,h_\upsilon)$, $M_{-y}=\max(h_0,h_\lambda)$, $M_\sigma=p+1+g_\upsilon$, $M_{-\sigma}=g_0$ (attained at $L',B',U',A'$ for $x,-x,\sigma,-\sigma$). So $w_2=a_2+1$, $w_3=a_3+1$ and $w_1=1+\max(h_0,h_\lambda)+\max(h_1,h_\upsilon)$, which gives $b_1,b_2,b_3$; and $d_U=n_D+1-(M_\sigma+M_{-x}+M_{-y})=h_0+h_\lambda-\max(h_0,h_\lambda)$, using $h_i-e_i-g_i=0$. Finally $d_D=b_1-d_U$ by Lemma~II(b), and $(*)$ follows by subtraction.\hfill$\square$

\textbf{Lemma (the extra cell).}\nlabel{lem:extra}{(the extra cell)} Let $c\notin H$ be a cell sharing an edge with $H=H(m;l_0,l_1,r_0,r_1)$, let $q$ be its apex, and let $\Delta$ be the increase of the hull area when $c$ is added.
\begin{enumerate}[label=(\alph*)]
\item (U) If $m$ is odd, $l_1=r_1=0$, and $c$ lies above $M_j$ with $j$ odd, $1\le j\le m-2$, then $\Delta=\frac{m-1}2$, for arbitrary $l_0,r_0$.
\item (B) If $m$ is even, $l_0=r_1=0$, and $c$ lies below $M_j$ with $j$ even, $0\le j\le m-2$, then $\Delta=\frac m2$, for arbitrary $l_1,r_0$.
\item (A) If $m$ is odd, $l_1=0$, $r_1=1$, $r_0\ge3$ is odd, and $c$ is attached to the outer side of the $2j$-th cell of the arm $r_0$, $1\le j\le\frac{r_0-1}2$, then $\Delta=\frac{r_0+3}2$, for arbitrary $l_0$.
\end{enumerate}
(For $j\in\{1,m-2\}$ in (U) and $j\in\{0,m-2\}$ in (B) the figure is an $H$ with an arm of length $1$; the families U and B of Corollary~\ref{cor:UABcounts} use $3\le j\le m-4$ resp.\ $2\le j\le m-4$.) In each case $c$ lies on a hull edge of lattice length $\Delta$, $q$ lies at lattice distance $1$ beyond it, and $\Delta=N_{\gamma,k}$ for the type $(\gamma,k)$ of $c$, which is $(U,1)$, $(D,1)$, $(D,3)$ in (U), (B), (A).

\emph{Proof.} Let $K=\operatorname{conv}H$; we use the notation of Lemma~\ref{lem:Hbd}. \emph{Upper bound.} By Lemma~P3 and Lemma~II(a), $\Delta\le\mu_{\gamma,k}(H)=N_{\gamma,k}+b_k-d_\gamma$, and $b_k-d_\gamma=0$ by Lemma~\ref{lem:Hbd}: in (U) $b_1-d_U=d_D=\min(h_1,h_\upsilon)=0$ ($l_1=r_1=0$), in (B) $b_1-d_D=d_U=\min(h_0,h_\lambda)=0$ ($l_0=r_1=0$), and in (A) $b_3=0=d_D$ ($l_1=0$). By $(*)$, $N_{U,1}=p=\frac{m-1}2$ in (U), $N_{D,1}=\hat p=\frac m2$ in (B), and $N_{D,3}=1+h_1+e_\upsilon+g_\lambda=2+\frac{r_0-1}2=\frac{r_0+3}2$ in (A) ($\upsilon=r_1=1$, $\lambda=r_0$). \emph{Lower bound.} If $e\subset K$ is a segment on a line that supports $K$ and the apex $q$ of $c$ lies at lattice distance $1$ beyond this line, then the triangle $\operatorname{conv}(e\cup\{q\})$ lies in $\operatorname{conv}(H\cup c)$, its interior is disjoint from $K$, and its area is the lattice length of $e$; so $\Delta$ is at least this length. (U) $K\subset\{y\le1\}$ ($M_y=1$), $e=[B',U']=[(0,1),(p,1)]$, $q=(\frac{j-1}2,2)$. (B) $K\subset\{y\ge0\}$ ($M_{-y}=0$), $e=[A',L']=[(0,0),(p,0)]$, $q=(\frac j2+1,-1)$. (A) $K\subset\{x+y\le p+1\}$ ($M_\sigma=p+1+g_\upsilon=p+1$), $e=[U,L']$ with $U=(p-1,2)$ and $L'=(p+h_\lambda,1-h_\lambda)$, of lattice length $h_\lambda+1=\frac{r_0+3}2$; the $2j$-th cell of $r_0$ is the mirror image of the cell $(0,-j,0)$ of an arm of type $l_0$, and the cell on its outer side has the apex $q=(p+1+j,1-j)$. So $\Delta=N_{\gamma,k}$ is the area of the triangle over $e$; hence $\operatorname{conv}(H\cup c)=K\cup\operatorname{conv}(e\cup\{q\})$, $e$ is a whole edge of $K$ (the triangle over a longer segment would be larger), and $q$ is beyond no other edge.\hfill$\square$

\textbf{Corollary ($H$ plus one cell).}\nlabel{cor:Hplus}{($H$ plus one cell)} Let $H'=H\cup c$ be a figure of one of the families of Lemma~\ref{lem:extra}, with the parameter ranges stated there (arbitrary parities where the lemma allows them). Let $a_k,\iota,\varsigma$ be the numbers of Lemma~\ref{lem:Hslack} for $H$, and put $a'=a+\mathbf 1_k$ and $\iota'=\iota+\varepsilon$ with $(k,\varepsilon)=(1,+1)$ in (U), $(1,-1)$ in (B) and $(3,-1)$ in (A) (the class of the new edge and the colour of $c$). Then $\operatorname{area}\operatorname{conv}H'=\Psi'-\varsigma$, where $\Psi'$ is $\Psi$ formed with $n+1,a',\iota'$. Hence $H'$ is extremal if and only if $\varsigma=0$, $a'$ is balanced and $\iota'$ is minimal for $n+1$ cells. In particular the base $H$ of an extremal $H'$ has no partner pair \{even $\ge2$, positive\}.

\emph{Proof.} Let $\gamma$ be the colour of $c$ and $d$ its neighbour across its side of class $k$. Then $T'=T(H)+cd$ is a spanning tree of $H'$ with class numbers $a'$ and $\iota(T')=\iota'$, so $\Psi'=\Psi(H',T')$, and by Lemma~P2 and Lemma~\ref{lem:extra}, $\Psi'-\Psi=N_{\gamma,k}=\Delta$. Hence $\operatorname{area}H'=\operatorname{area}H+\Delta=\Psi-\varsigma+\Delta=\Psi'-\varsigma$ by Lemma~\ref{lem:Hslack}. Now argue as in the proof of Proposition~\ref{prop:Hextremal}.\hfill$\square$

\textbf{Lemma (one cell added to $H$).}\nlabel{lem:Hplusone}{(one cell added to $H$)} Let $m\ge4$, $H=H(m;l_0,l_1,r_0,r_1)$ with $n$ cells, let $c\notin H$ be a cell sharing an edge with $H$, $H'=H\cup c$, $N=n+1$ and $\Delta=\operatorname{area}\operatorname{conv}H'-\operatorname{area}\operatorname{conv}H$. We use the notation of Lemmas~\ref{lem:Hslack} and~\ref{lem:Hbd} for $H$. Suppose that $H'$ is extremal. Then:
\begin{enumerate}[label=(\alph*)]
\item $c$ has exactly one neighbour $d\in H$. If $k$ is the class of the edge $cd$ and $\gamma$ the colour of $c$, then $a+\mathbf 1_k$ is balanced, $\iota+\varepsilon$ ($\varepsilon=\pm1$ for $\gamma=U,D$) has minimal modulus for $N$ cells, and $\Delta=N_{\gamma,k}+\varsigma$ with $N_{\gamma,k}=n_{\bar\gamma}(H)-a_k(H)$.
\item If $k\in\{2,3\}$, then $\varsigma=0$, $d_\gamma=0$ and $\Delta=\mu_{\gamma,k}(H)$.
\item If $k=1$ and $N\ge13$, then either $H'$ is itself a member $H(t')$ of the family ($c$ prolongs an arm of even length $\ge2$, or $c$ lies on the free side of class $1$ of an end cell $M_0,M_1,M_{m-2},M_{m-1}$ whose arm has length $0$), or $(H,c)$ is, up to the end swap, of type (U) with $3\le j\le m-4$ or of type (B) with $2\le j\le m-4$ (Lemma~\ref{lem:extra}); in the latter case $\varsigma=0$, $a+\mathbf 1_1$ is balanced and $\iota\pm1$ is minimal (Corollary~\ref{cor:Hplus}).
\end{enumerate}

\emph{Proof.} (a) The cell graph of $H$ is a tree; a second neighbour of $c$ would close a cycle, contradicting Proposition~E3. So $T'=T(H)+cd$ is the cell graph of $H'$, and by Proposition~E1 $\operatorname{area}H'=\Psi(H',T')=A_3(N)$, which forces balanced class numbers and minimal $|\iota|$ for $T'$. By Lemma~P2, $\Psi(H',T')-\Psi(H,T(H))=1+n_{\bar\gamma}(H')-a_k(T')=n_{\bar\gamma}(H)-a_k(H)$, and $\operatorname{area}H=\Psi-\varsigma$ by Lemma~\ref{lem:Hslack}; subtract.

(b) By Lemma~P3 and Lemma~II(a), $\Delta\le\mu_{\gamma,k}(H)=N_{\gamma,k}+b_k-d_\gamma$. With (a) this gives $\varsigma+d_\gamma\le b_k$. For $k\in\{2,3\}$ we have $b_k=0$, so $\varsigma=d_\gamma=0$, and then $\Delta=N_{\gamma,k}=\mu_{\gamma,k}(H)$. (For $k=1$ the same inequality reads $\varsigma\le d_{\bar\gamma}$.)

(c) Every cell has exactly one side of class $1$. In $T(H)$ the class-$1$ edges join a row cell to the first cell of its arm, and the cells $2i,2i+1$ of an arm ($i\ge1$, cells numbered from the row). So the free class-$1$ sides are those of row cells without an arm and those of tips of arms of even length. In the latter case $c$ is the next cell of the strip, and $H'$ is $H$ with that arm prolonged. At an end cell whose arm has length $0$, $H'$ is $H$ with that arm of length $1$. There remain the \emph{bumps} on inner row cells: below $M_j$ ($M_j$ an up cell, $c$ down) and above $M_j$ ($M_j$ down, $c$ up). Let $K=\operatorname{conv}H$ and let $q$ be the apex of $c$. By the proof of Lemma~8.4, $\operatorname{conv}(K\cup\{q\})$ is $K$ together with the triangles $\operatorname{conv}([a,b]\cup\{q\})$ over the edges $[a,b]$ of $K$ (counterclockwise) with $q$ strictly beyond their line, so $\Delta=\sum(-\det(b-a,q-a))$ over these edges. They form a connected chain: if $\langle u,q\rangle>h_K(u)$ and $\langle v,q\rangle>h_K(v)$ for two outer normals $u,v$, then $\langle u+v,q\rangle>h_K(u)+h_K(v)\ge h_K(u+v)$, so the outer normals of these edges lie in an open convex cone, and the edges are consecutive. So if $q$ is strictly beyond an edge $e$ but not beyond its two neighbours, $\Delta$ is the area of $\operatorname{conv}(e\cup\{q\})$.

\emph{Bumps below $M_j$} ($j$ even, $2\le j\le2\hat p-4$, so $\hat p\ge3$). Here $q=(\frac j2+1,-1)$, $2\le x_q\le\hat p-1$, and $N_{D,1}=\hat p-e_0-e_\lambda\ge1$. If $h_0,h_\lambda\ge1$, the point of $[A,L]$ with $x=x_q$ has $y\le-1$ and $(x_q,0)\in K$, so $q\in K$ and $\Delta=0$, a contradiction. If $h_\lambda=0<h_0$, then $L'=(\hat p,0)$, $K\subset\{x\le\hat p\}$, and the line through $A=(1,-h_0)$ and $L'$ supports $K$: $\det((\hat p-1,h_0),z-A)\ge0$ for all $z$ with $y\ge0$, $x\le\hat p$, and for $A'$. The neighbouring edges are $[A',A]$ and $[L',v]$ with $y_v\ge1$, $x_v\le\hat p$, and $q$ is not beyond them. Hence $\Delta=\max\bigl(0,h_0(x_q-1)-(\hat p-1)(h_0-1)\bigr)\le\max(0,\hat p-1-h_0)<\hat p-e_0=N_{D,1}$. If $h_0=0<h_\lambda$, the edge is $[A',L]$ with $A'=(0,0)$. Its neighbour at $A'$ is $[B',A']$, not visible since $\det(A'-B',q-B')=x_q(1+g_1)-g_1>0$, and its neighbour at $L$ is $[L,L']$, which lies on $y=-h_\lambda\le-1$ ($\lambda$ even) or on $x=\hat p-1+h_\lambda>x_q$ ($\lambda$ odd), so it is not visible either. So $\Delta=\max(0,\hat p-1+h_\lambda-h_\lambda x_q)\le\max(0,\hat p-1-h_\lambda)<\hat p-e_\lambda=N_{D,1}$. If $h_0=h_\lambda=0$, the edge is $[A',L']=[(0,0),(\hat p,0)]$, its neighbours are not visible as in the two previous cases, and $\Delta=\hat p=N_{D,1}$, so $\varsigma=0$ by (a). For even $m$ this is (B), and bumps above $M_j$ go over into bumps below by the end swap $z\mapsto(p,1)-z$. For odd $m$, $\varsigma=0$ means that $l_1,\upsilon$ are both odd or one of them is $0$. Now $a+\mathbf 1_1=(h_1+h_\upsilon+1,\,p+g_1,\,p+g_\upsilon)$ and $\iota-1=e_1+e_\upsilon$. Both odd gives $\iota-1=2$, not minimal. If, say, $\upsilon=0$, then $a+\mathbf 1_1=(h_1+1,\,p+g_1,\,p)$; balance forces $g_1\le1$ (so $h_1\le2$) and $p+g_1\le h_1+2$, hence $p\le3$ (if $h_1=2$ then $g_1=1$), and $N-1=h_1+g_1+2p+1\le10$. If $l_1=\upsilon=0$, then $(1,p,p)$ forces $p\le2$ and $N\le6$. So $N\le11$, contrary to $N\ge13$.

\emph{Bumps above $M_j$, $m$ odd} ($j$ odd, $3\le j\le m-4$). Here $q=(\frac{j-1}2,2)$, $1\le x_q\le p-2$, and $N_{U,1}=p-e_1-e_\upsilon$. If $h_1,h_\upsilon\ge1$, then $q$ lies between $[B,U]$ (at height $\ge2$) and $(x_q,1)$, so $q\in K$. The end swap $(x,y)\mapsto(p+1-x-y,y)$ preserves this situation, so in the case of one vanishing upper arm we may assume $h_\upsilon=0<h_1$. Then $[(p,1),B]$ is an edge: $\det(B-(p,1),z-(p,1))\ge0$ for $y\le1,x\le p$, and for $B',L,L'$ by direct computation. Its neighbours lie on $x+y=p+1$ and on the line $BB'$. So $\Delta=\max\bigl(0,p-1+h_1-h_1(p-x_q)\bigr)\le\max(0,p-1-h_1)<p-e_1$. If $h_1=h_\upsilon=0$, Lemma~\ref{lem:extra}(U) gives $\Delta=p=N_{U,1}$, so $\varsigma=0$: this is (U).\hfill$\square$

\textbf{Lemma (one cell added to $H$: the edge classes $2$ and $3$).}\nlabel{lem:Hplusone23}{(edge classes $2$ and $3$)}
Let $H=H(m;l_0,l_1,r_0,r_1)$, $c$, $H'=H\cup c$, $N=n+1$ and $k$ be as in Lemma~\ref{lem:Hplusone}, let $H'$ be extremal, $k\in\{2,3\}$ and $N\ge14$. Then, up to the end swap, one of the following holds.
\begin{enumerate}[label=(\roman*)]
\item $c$ prolongs an arm of odd length; $H'$ is $H$ with this arm one cell longer.
\item $c$ is the cell beyond $M_0$ in the direction of the row and $l_1=0$; then $H'\cong H(m+1;0,l_0,r_0,r_1)$.
\item $r_0=r_1=0$, and $c$ lies on the side of the strip of an arm of length $\ge2$ in one of the following positions: at the tip of $l_1$ ($m$ even; $l_1$ odd, or $l_0,l_1$ even), $H'\cong H(l_1+2;1,0,m-3,l_0+1)$; at the last but one cell of $l_1$ ($m$ even, $l_1$ even), $H'\cong H(l_1+2;0,1,m-3,l_0+1)$; at the tip of $l_0$ ($l_1\ge2$ even, and $l_0$ even or $m,l_0$ odd), $H'\cong H(l_0+3;1,0,l_1-1,m-2)$; at the last but one cell of $l_0$ ($l_0$ odd, $l_1\ge2$ even), $H'\cong H(l_0+3;0,1,l_1-1,m-2)$.
\item $m$ is odd, $l_1=1$, $r_1=0$, $l_0$ is odd, and $c$ is attached to the outer side of the $2j$-th cell of $l_0$ ($1\le j\le\frac{l_0-1}2$) or, for $j=0$, $c$ is the cell beyond $M_0$ in the direction of the row. This is the end swap of type~(A) of Lemma~\ref{lem:extra}, with $j=0$ admitted (for $j=0$ the figure is the B-figure $H(m+1;0,l_0,r_0,0)$ with a cell below $M_2$, up to the end swap).
\item $N\in\{15,17\}$: $m$ even, $H=H(m;0,l_1,0,1)$ with $(m,l_1)\in\{(6,7),(8,5),(8,7)\}$, and $c$ lies on the inner side of the tip of $l_1$. Here $H'$ is congruent to the A-figure $H(l_1+2;1,0,m-3,1)$ with $j=\frac{m-4}2$.
\end{enumerate}
In particular, for $N\ge18$ every extremal $H\cup c$ with $k\in\{2,3\}$ is a member $H(t')$ or, up to the end swap, of type~(A) with $j\ge0$; and for $N\ge14$ it is a member or congruent to an A-figure ($j\ge0$).

\emph{Proof.} The proof has three steps: list the possible positions of $c$ (cases (R), (L0e), (L0o), (L1o), (L1e) below); compute $\Delta$ for each and compare it with $N_{\gamma,k}$, which leaves only the configurations with equality; then test balance of $a'$ and minimality of $|\iota'|$, which leaves (i)--(v).

We use the notation of Lemma~\ref{lem:Hbd}, including $(*)$. By Lemma~\ref{lem:Hplusone}(a),(b), $c$ has exactly one neighbour $d\in H$, $\varsigma=0$, $d_\gamma=0$ and $\Delta=N_{\gamma,k}$, where $\gamma$ is the colour of $c$; moreover $a':=a+\mathbf 1_k$ is balanced, i.e.\ $\max a'-\min a'\le1$, and $\iota':=\iota+\varepsilon$ ($\varepsilon=\pm1$ for $\gamma=U,D$) satisfies $|\iota'|\le1$.

\emph{Positions.} Every cell has one side of each class. In $T(H)$ the inner row cells use their sides of class $2$ and $3$ (the row edges alternate between the classes $3$ and $2$), $M_0$ uses its side of class $3$, and the edges of $T(H)$ at an arm cell have class $1$ or the class $X$ in which the arm advances ($X=3$ for $l_0$, $X=2$ for $l_1$; cells $2i-1,2i$ are joined across class $X$). A free class-$X$ side therefore occurs only at the tip of an odd arm, and there $c$ prolongs the arm, which is (i). The third side of an arm cell is a side of the strip of the arm (class $2$ for $l_0$, class $3$ for $l_1$), and it is always free. So, apart from (i), $c$ is attached to a free row end or to a side of the strip of an arm. The end swap maps $H(m;l_0,l_1,r_0,r_1)$ onto $H(m;r_0,r_1,l_0,l_1)$, it exchanges the classes $2$ and $3$ if $m$ is odd, and Lemma~\ref{lem:Hplusone} applies equally to the swapped pair. So we may assume that $c$ lies at the left end or at $l_0,l_1$. Positions in which $c\in H$ or $c$ has two neighbours in $H$ (possible for $m\in\{4,5\}$) are excluded by Lemma~\ref{lem:Hplusone}(a). With the coordinates of Lemma~\ref{lem:Hall} the remaining positions are (base edge, apex $q$, type $(\gamma,k)$):
\begin{itemize}
\item[(R)] $c=(-1,0,1)$ beyond $M_0$: base $(0,0),(0,1)$, $q=(-1,1)$, type $(D,2)$;
\item[(L0e)] outer side of the cell $2t$ of $l_0$, $1\le t\le g_0$: $c=(-1,-t,1)$, base on $x=0$, $q=(-1,1-t)$, type $(D,2)$; (R) is the case $t=0$;
\item[(L0o)] inner side of the cell $2t-1$ of $l_0$, $1\le t\le h_0$: $c=(1,-t,0)$, base on $x=1$, $q=(2,-t)$, type $(U,2)$;
\item[(L1o)] inner side of the cell $2t-1$ of $l_1$, $1\le t\le h_1$: $c=(1-t,t,1)$, base on $x+y=2$, $q=(2-t,t+1)$, type $(D,3)$;
\item[(L1e)] outer side of the cell $2t$ of $l_1$, $1\le t\le g_1$: $c=(-t,t,0)$, base on $x+y=1$, $q=(-t,t)$, type $(U,3)$.
\end{itemize}

\emph{Gains.} By the proof of Lemma~\ref{lem:Hplusone}(c), $\Delta=\sum(-\det(b-a,q-a))$ over the connected chain of edges $[a,b]$ of $K$ with $q$ strictly beyond their line. So if $q$ is strictly beyond the edges of a chain $\mathcal C$ and not strictly beyond the two edges adjacent to $\mathcal C$, the sum runs exactly over $\mathcal C$. In each case below one edge $e^\ast$ of $K$ is determined; if $q$ is not strictly beyond $e^\ast$, we exhibit a triangle in $K$ containing $q$, so that $\Delta=0$, which is impossible because $\Delta=N_{\gamma,k}$ and $A_3(N)>A_3(n)$.

\emph{Case 1: (R) and (L0e), $q=(-1,1-t)$, $0\le t\le g_0$.} Here $d_D=\min(h_1,h_\upsilon)=0$ and $N_{D,2}=1+g_0+e_1+h_\upsilon$.

(1a) $h_\upsilon=0$. Then $U$ is deleted if $h_1\ge1$, and $B$ is never deleted. The chain is $[B',A']$, together with $[B,B']$ if $l_1=1$. Indeed $-\det(A'-B',q-B')=(g_0+1)-g_1(g_0-t)$. If $l_1=1$, then $B=(0,2)$, $B'=(0,1)$ and $[B,B']$ lies on $x=0$ and contributes $1$. The neighbouring edges are not visible: at $A'$ the edge is $[A',A]$ with $\det(A-A',q-A')=1-t+g_0-e_0\ge0$, or, if $A$ is deleted ($l_0$ even, $h_0<h_\lambda$), it is $[A',L]$ with $\det(L-A',q-A')=(\hat p-1+h_\lambda)(1-t+g_0)-(h_\lambda-g_0)\ge\hat p-1+g_0>0$. At the upper end the edge is $[B,B']$ for $l_1\ne1$. It lies on the line $y=1+g_1\ge1\ge y_q$ if $l_1$ is even ($B=B'+(1,0)$), and on $x=-g_1\le-1=x_q$ if $l_1\ge3$ is odd. For $l_1=1$ the edge is $[U',B]$, with $\det(B-U',q-U')=(h_1+p-1)t+h_1(p+1)>0$ (if $l_1=0$, then $U,B,B'$ lie on $y=1$). If $(g_0+1)-g_1(g_0-t)\le0$, then $g_1\ge1$ and $q$ lies in the triangle $B'A'(0,1)\subset K$: it is on the side of $K$ of the line $B'A'$, has $x_q<0$ and $x_q+y_q=-t<1$. Therefore
\[\Delta=\max\bigl(0,(g_0+1)-g_1(g_0-t)\bigr)+[l_1=1]\le g_0+1+e_1=N_{D,2},\]
with equality if and only if $g_1(g_0-t)=0$ and $e_1=[l_1=1]$. That is, ($\alpha$) $l_1=0$, ($\beta$) $l_1=1$, or ($\gamma$) $l_1\ge2$ even and $t=g_0$.

(1b) $h_1=0<h_\upsilon$, i.e.\ $l_1=0$. Now $B=(1,1)$ is deleted and $U$ is not. The edge $[B',A']$ lies on $x=0$, has lattice length $g_0+1$, and $q$ is at distance $1$ beyond it. For $[U,B']$ we get $-\det(B'-U,q-U)=h_\upsilon-(p-1)t$. The neighbours $[U',U]$ and $[A',A]$ (resp.\ $[A',L]$) are not visible, since $\det(U-U',q-U')=t+g_\upsilon+e_\upsilon(p+1)>0$ (as $h_\upsilon\ge1$), and as in (1a). So $\Delta=g_0+1+\max(0,h_\upsilon-(p-1)t)$. This equals $N_{D,2}=1+g_0+h_\upsilon$ only for $t=0$, i.e.\ (R) with $l_1=0$, which is (ii).

It remains to treat (1a), so $\upsilon=0$. Then $\iota'=\iota-1=\hat p-p-e_0-e_\lambda+e_1-1$ and $a'=(h_0+h_1+h_\lambda,\ \hat p+g_1+g_\lambda,\ p+g_0)$, and $\varsigma=0$ means that $\lambda=0$, or $l_0=0$, or $l_0$ and $\lambda$ are both odd.
\begin{itemize}
\item ($\alpha$), position (R): this is (ii). ($\alpha$), position (L0e) ($t\ge1$, so $l_0\ge2$, and both upper arms are $0$): if $l_0,\lambda$ are both odd, then $\iota'\le\hat p-p-3\le-2$. Otherwise $\lambda=0$ and $a'=(h_0,\hat p,p+g_0)$, and balance gives $p-e_0=p+g_0-h_0\le1$. So $p=2$, and $|h_0-\hat p|\le1$ gives $l_0\le7$, so $N\le13$.
\item ($\beta$): $l_1=1$, $\iota'=\hat p-p-e_0-e_\lambda$, $a'=(h_0+1+h_\lambda,\ \hat p+g_\lambda,\ p+g_0)$. If $m$ is odd and $l_0$ is odd, this is (iv): with $1\le t\le g_0$ in (L0e) (so $l_0\ge3$), with $j=0$ in (R). If $m$ is odd and $l_0\ge2$ is even, then $\lambda=0$ by $\varsigma=0$ and $a'=(g_0+1,p+1,p+g_0)$, so $p=2$, $g_0\le3$ and $N\le13$. If $m$ is odd and $l_0=0$ (only (R)), then $a'=(1+h_\lambda,p+1+g_\lambda,p)$ forces $g_\lambda=0$ and $p\le1+h_\lambda\le2$, so $N\le8$. If $m$ is even, then $l_0,\lambda$ are not both odd ($\iota'=-2$), so $\lambda=0$ or $l_0=0$. If $\lambda=0$, $a'=(h_0+1,p,p+g_0)$ forces $g_0\le1$ and $p\le h_0+2\le4$, so $N\le13$. If $l_0=0$, $a'=(1+h_\lambda,p+g_\lambda,p)$ forces $g_\lambda\le1$ and $p\le h_\lambda+2\le4$, so $N\le13$.
\item ($\gamma$): $l_1=2g_1\ge2$, $e_1=0$, $t=g_0$. In (R) ($g_0=0$, $l_0\le1$), $a'_2-a'_3=\hat p-p+g_1+g_\lambda\le1$ forces $g_1=1$, $\hat p=p$ and $g_\lambda=0$. Then $a'=(h_0+1+h_\lambda,p+1,p)$ gives $p\le h_0+h_\lambda+1\le3$, so $N\le11$. In (L0e), $l_0\ge2$. If $\lambda\ge1$, then $\varsigma=0$ forces $l_0,\lambda$ odd and $\iota'=\hat p-p-3\le-2$. So $\lambda=0$: $H$ is one-sided ($r_0=r_1=0$), $l_1\ge2$, and $c$ is at the cell $2g_0$ of $l_0$, i.e.\ at its tip ($l_0$ even) or at its last but one cell ($l_0$ odd). This is (iii).
\end{itemize}

\emph{Case 2: (L0o), $q=(2,-t)$, $1\le t\le h_0$.} Here $d_U=\min(h_0,h_\lambda)=0$ forces $\lambda=0$, and $N_{U,2}=p-\hat p+1+h_0+g_\upsilon$. The tip $L=(\hat p-1,0)$ is deleted and $A$ is not, so $[A,L']$ with $L'=(\hat p,0)$ is an edge, and $-\det(L'-A,q-A)=h_0-(\hat p-1)(h_0-t)$. The neighbours are not visible: $\det(A-A',q-A')=h_0+e_0-t\ge0$ and $\det(U'-L',q-L')=(\hat p-p)t+(1+g_\upsilon)(\hat p-2)\ge0$. If the value is $\le0$, then $q$ lies in the triangle $A\,L'\,(1,0)\subset K$ ($x_q>1$, $y_q<0$). Hence $\Delta=\max(0,h_0-(\hat p-1)(h_0-t))$. For $t<h_0$ this is $\le h_0-1<h_0\le N_{U,2}$. For $t=h_0$, $\Delta=h_0=N_{U,2}$ forces $g_\upsilon=\hat p-p-1$, i.e.\ $m$ odd and $g_\upsilon=0$. Then $\iota'=\iota+1=2-e_0+e_1+e_\upsilon$, and $|\iota'|\le1$ forces $e_0=1$, $e_1=e_\upsilon=0$, hence $\upsilon=0$. So $H$ is one-sided, $m$ is odd, $l_0$ is odd, $l_1$ is even, and $c$ is at the tip of $l_0$. If $l_0=1$, then $a'=(1+g_1,\,p+1+g_1,\,p)$ is not balanced ($p\ge2$). If $l_1=0$, then $a'=(h_0,\,p+1,\,p+g_0)$, and balance gives $p=2$ and $h_0\le4$, so $N\le13$. So $l_0\ge3$ and $l_1\ge2$, which is (iii).

\emph{Case 3: (L1o), $q=(2-t,t+1)$, $1\le t\le h_1$.} Here $d_D=\min(h_1,h_\upsilon)=0$ forces $\upsilon=0$, and $N_{D,3}=\hat p-p+h_1+g_\lambda$. The tip $U=(p-1,1)$ is deleted and $B$ is not, so $[U',B]$ with $U'=(p,1)$ is an edge, and $-\det(B-U',q-U')=h_1-(p-1)(h_1-t)$. The neighbours are not visible. The edge $[B,B']$ lies on $x=1-h_1<x_q$ ($l_1$ odd) or on $y=1+h_1\ge y_q$ ($l_1$ even). For $[L',U']$, $\det(U'-L',q-L')$ equals $t+(1+g_\lambda)(p-2)>0$ for even and $(1+g_\lambda)(p-2)\ge0$ for odd $m$. If the value is $\le0$, then $q$ lies in the triangle $U'\,B\,(1,1)\subset K$ ($y_q>1$, $x_q+y_q=3>2$). Hence $\Delta=\max(0,h_1-(p-1)(h_1-t))\le h_1\le N_{D,3}$, with equality if and only if $t=h_1$, $\hat p=p$ ($m$ even) and $g_\lambda=0$. Then $\iota'=\iota-1=e_1-e_0-e_\lambda-1$.
\begin{itemize}
\item $\lambda=0$: $H$ is one-sided, $m$ is even, and $c$ is at the cell $2h_1-1$, the tip ($l_1$ odd) or the last but one cell ($l_1$ even). If $l_1=1$, then $a'=(h_0+1,\,p-1,\,p+g_0+1)$ is not balanced. So $l_1\ge2$, which is (iii).
\item $\lambda=1$: $\varsigma=0$ forces $l_0$ odd or $l_0=0$, and $|\iota'|=|e_1-e_0-2|\le1$ forces $e_1=1$, $e_0=0$, so $l_0=0$ and $l_1$ is odd. Then $a'=(h_1+1,\,p+h_1-2,\,p+1)$, and balance gives $|h_1-3|\le1$, $|p-3|\le1$ and $|h_1-p|\le1$, so $N=2p+2h_1+1\le17$. For $N\ge14$ only $(p,h_1)\in\{(3,4),(4,3),(4,4)\}$ remain, i.e.\ $N=15,15,17$. This is (v). (The congruence in (v) is part of the computational evidence, Section~\ref{sec:evidence}.)
\end{itemize}

\emph{Case 4: (L1e), $q=(-t,t)$, $1\le t\le g_1$.} Here $d_U=\min(h_0,h_\lambda)=0$ and $N_{U,3}=e_0+g_1+h_\lambda$. The edge $[B',A']$ gives $-\det(A'-B',q-B')=g_1-(g_0+1)(g_1-t)$. At $A'$ the neighbour is $[A',A]$, with $\det(A-A',q-A')=t+g_0-te_0\ge0$, or, if $A$ is deleted (then $l_0=0$, $A'=(0,0)$), it is $[A',L]$, with $\det(L-A',q-A')=(\hat p-1)t>0$. At $B'$ the neighbour is $[B,B']$, on $y=1+g_1>y_q$ or on $x=-g_1\le x_q$. If $B$ is deleted, it is $[U,B']$, and $\det(B'-U,q-U)\ge t+p-1>0$ (use $t\le g_1$). If the value is $\le0$, then $q$ lies in the triangle $B'A'(0,1)\subset K$. Hence $\Delta=\max(0,g_1-(g_0+1)(g_1-t))\le g_1\le N_{U,3}$, with equality if and only if $t=g_1$, $e_0=0$ and $h_\lambda=0$. Then $\iota'=\iota+1=\hat p-p+e_1+e_\upsilon+1\ge1$, so $\iota'=1$ forces $m$ even and $e_1=e_\upsilon=0$. Since $l_1\ge2$, $\varsigma=0$ forces $\upsilon=0$. So $H$ is one-sided, $m$ is even, $l_0$ and $l_1\ge2$ are even, and $c$ is at the tip of $l_1$. This is (iii).

\emph{The readings in (ii) and (iii).} In (ii), $c,M_0,\dots,M_{m-1}$ is a straight row of $m+1$ cells whose first cell is a down cell. The arm $l_0$ now starts at the second cell, which carries no other arm (as $l_1=0$), and the right end is unchanged. After the reflection $(x,y)\mapsto(x+y,1-y)$ of Lemma~\ref{lem:Hall} this is $H(m+1;0,l_0,r_0,r_1)$.

In (iii), let $H=H(m;l_0,l_1,0,0)$. The strip between the lines $x+y=1$ and $x+y=2$ meets $H$ in the cells of $l_1$ and $M_1,M_2$. This is a straight row $R'$ of $l_1+2$ cells, with end cell $M_2$ and next cell $M_1$. At $M_2$ the cells $M_3,\dots,M_{m-1}$ form a straight strip of $m-3$ cells, and at $M_1$ the cells $M_0$ and $l_0$ form one of $l_0+1$ cells. Both leave $R'$ across a side parallel to $R'$ (class $3$), lie on opposite sides of $R'$ and lean away from its other end. A cell $c$ attached to the tip of $l_1$ or to the cell before it, across a side of class $3$, is an arm of length $1$ at the other end of $R'$. Likewise the strip $0\le x\le1$ meets $H$ in $l_0$, $M_0$, $M_1$ and (if $l_1\ge1$) the first cell of $l_1$. This is a row of $l_0+3$ (resp.\ $l_0+2$) cells, with arms of lengths $m-2$ (the cells $M_2,\dots,M_{m-1}$) and $l_1-1$. So in all cases of (iii) $H'$ is a member of the family, and the parameters are those stated (the exact parameters, and the identification of the B-figure in (iv) for $j=0$, are only computer-checked, Section~\ref{sec:evidence}).\hfill$\square$

\emph{Remarks.} (1) A cell on the outer side of $l_1$, or of $l_0$ with $l_1\ge2$, gives an extremal figure only in case (iii); for example $H(6;4,8,0,0)$ plus a cell at the tip of $l_1$ ($N=19$). (2) The end swap of case (v) with $(m,l_1)=(6,7)$ is $H(6;0,1,0,7)$ plus a cell on the \emph{inner} side of the tip of $r_1$ ($N=15$); it is congruent to $H(9;1,0,3,1)$ plus the A-cell with $j=1$. (3) For $N=13$ the analogue of (v) is $H(6;0,5,0,1)$, which is congruent to the A-figure $H(7;1,0,3,1)$, $j=1$. In the proof the remaining exclusions give only $N\le13$; for the sharper bound $N\le11$ see Section~\ref{sec:evidence}.

\textbf{Lemma (congruences in the family).} For a set $S$ of cells with connected cell graph $T(S)$ colour each edge of $T(S)$ by the direction $1,2,3$ of the common side (parallel to $u_1$, $u_2$, $u_2-u_1$).
\begin{enumerate}[label=(\alph*)]
\item $S$ and $S'$ are congruent (by a translation and one of the $12$ lattice symmetries) if and only if there are a graph isomorphism $\varphi\colon T(S)\to T(S')$ and a permutation $\sigma$ of $\{1,2,3\}$ such that $\varphi$ maps every edge of colour $i$ to an edge of colour $\sigma(i)$.
\item Let $m,m'\ge4$ and all arms $\ge0$, and put $t^*=(m;r_0,r_1,l_0,l_1)$ for $t=(m;l_0,l_1,r_0,r_1)$. Call $t$ \emph{one-sided} if $l_0=l_1=0$ or $r_0=r_1=0$. If $t$ is not one-sided, then $H(t)\cong H(t')$ if and only if $t'\in\{t,t^*\}$.
\item If $l_1\ge1$, then $H(m;l_0,l_1,0,0)\cong H(m';l_0',l_1',0,0)$ with $l_1'\ge1$ if and only if $(m'-2,l_0'+1,l_1')$ is a cyclic rotation of $(m-2,l_0+1,l_1)$, and $H(m;l_0,l_1,0,0)$ is congruent to no other figure $H(t')$ apart from these and their end swaps.
\item Let U, A, B denote the figures ``$H$ plus one cell'' of the three families above, with the parameter ranges stated there ($m\ge5$ in A) and with odd arms as in the extremal figures ($l_0,r_0$ odd in U and in A, $l_1,r_0$ odd in B); for arms of length $0$ the statement fails (e.g.\ B with $(m;l_1,r_0;j)=(6;1,0;2)$ is $H(4;0,1,0,3)$). None of them is congruent to a figure $H(t)$; two U-figures are congruent only if their parameters $(m;l_0,r_0;j)$ agree or are exchanged by $(m;l_0,r_0;j)\mapsto(m;r_0,l_0;m-1-j)$; and an A- or B-figure is congruent only to the figure with the same family and parameters.
\end{enumerate}
Consequently the orbit counts above (Burnside for the generic figures, the tub and U; plain counts of tuples and positions for the other families; cyclic classes for tripods) are exact counts of congruence classes.

\emph{Proof.} (a) Every cell has exactly one side of each direction; let $N_i(c)$ be the neighbour of $c$ across its side of direction $i$. A lattice congruence $g$ permutes the three directions by some $\psi(g)$, and $g(N_i(c))=N_{\psi(g)(i)}(g(c))$. Translations are transitive on cells, and the symmetries of one cell (rotations by $120^\circ$ about its centre and reflections in its altitudes, all of them lattice symmetries) induce every permutation of its sides. Given $\varphi,\sigma$, choose a cell $c_0\in S$ and the congruence $g$ with $g(c_0)=\varphi(c_0)$ and $\psi(g)=\sigma$. If $g(c)=\varphi(c)$ and $d=N_i(c)\in S$, then $\varphi(d)=N_{\sigma(i)}(\varphi(c))=g(d)$; since $T(S)$ is connected, $g=\varphi$ on $S$, so $g(S)=S'$. The converse is clear.

Consequently a congruence preserves the following notions. The colour word $w_1w_2\dots$ of a path in $T(S)$ has $w_{i+1}\ne w_i$; the path is \emph{straight} if $w_{i+2}=w_i$ for all $i$ (its cells lie in one strip), and has a \emph{turn} at $i$ if $w_{i+2}\ne w_i$. The \emph{spin} of a straight path with at least two edges is $w_2-w_1\in\{\pm1\}\pmod 3$; replacing $w$ by $\sigma(w)$ keeps all spins if $\sigma$ is even and reverses all spins if $\sigma$ is odd. A \emph{centre} is a vertex of degree $3$; a \emph{leg} at a centre $v$ is a component of $T(S)-v$ that is a path, read from $v$; a leg is \emph{bent} if it is not straight, and then $s$ denotes the number of edges of its longest straight initial part and $t$ the number of the remaining edges.

\emph{Structure of $H(t)$.} In the coordinates of Lemma~\ref{lem:Hall} (with $p=\lfloor m/2\rfloor\ge2$) the row lies in the strip $0\le y\le1$, the arms $l_0$ and $l_1$ lie in $\{0\le x\le1,\ y\le0\}$ and $\{1\le x+y\le2,\ y\ge1\}$, and the arms $r_0,r_1$ lie in $\{p-1\le x\le p,\ y\ge1\}$ and $\{p-1\le x+y\le p,\ y\le0\}$ for even $m$, in $\{p\le x+y\le p+1,\ y\le0\}$ and $\{p-1\le x\le p,\ y\ge1\}$ for odd $m$. Two arms on the same side of the row meet at most in one point (for instance $x\le1\le p-1\le x$ above the row), and each arm has exactly one side on the boundary of the strip of the row, the side by which it is attached. Hence $T(H)$ is the path $M_0\dots M_{m-1}$ with four pendant paths. Writing $a_i,b_i,c_i,d_i$ for the $i$-th cell of $l_0,l_1,r_0,r_1$, the colour words are: $M_0M_1\dots M_{m-1}$: $3232\dots$; $M_1M_0a_1a_2\dots$: $3131\dots$; $M_1b_1b_2\dots$: $1212\dots$; and at the other end $M_{m-2}M_{m-3}\dots$, $M_{m-2}M_{m-1}c_1\dots$, $M_{m-2}d_1\dots$: $2323\dots$, $3131\dots$, $1212\dots$ for even $m$ and $3232\dots$, $2121\dots$, $1313\dots$ for odd $m$. So the centres are $u=M_1$ (if $l_1\ge1$) and $w=M_{m-2}$ (if $r_1\ge1$); the three paths just listed at $u$ (resp.\ $w$) are straight, with spin $+1$ at $u$ and spin $(-1)^m$ at $w$; the row is straight; and a path from $M_2$ through $M_1,M_0$ to $a_1$, or from $M_{m-3}$ through $M_{m-2},M_{m-1}$ to $c_1$, makes a turn. By (a) with $\sigma=\mathrm{id}$ ($m$ even) or $\sigma=(2\,3)$ ($m$ odd) and $\varphi(M_j)=M_{m-1-j}$, $H(t)\cong H(t^*)$.

(b) The number $c(t)=[l_1\ge1]+[r_1\ge1]$ of centres is invariant. Let $\varphi,\sigma$ be as in (a) for $H(t)\cong H(t')$.

\emph{$c=2$.} Then $c(t')=2$ and $\varphi$ maps the path from $u$ to $w$ (of length $m-3$) onto that from $u'$ to $w'$; so $m=m'$, and after replacing $t'$ by $t'^*$ we may assume $\varphi(u)=u'$, $\varphi(w)=w'$. Both paths start with colour $2$, so $\sigma(2)=2$. If $l_0\ge1$, $l_1\ge2$ or $m\ge5$, there is a straight path of two edges at $u$ whose middle vertex has degree $2$, with spin $+1$; its image is such a path at $u'$, which also has spin $+1$; so $\sigma$ is even, hence $\sigma=\mathrm{id}$. The same holds at $w$ if $r_0\ge1$ or $r_1\ge2$ (spin $(-1)^m$ at $w$ and $w'$); the only remaining tuple is $t=(4;0,1,0,1)$, for which $t'=t$ follows from the lengths below. With $\sigma=\mathrm{id}$, $\varphi$ maps the branch at $u$ starting with colour $3$ ($M_0$ and $l_0$, $l_0+1$ cells) and colour $1$ (the arm $l_1$) onto the corresponding branches at $u'$, and likewise at $w$; hence $t'=t$.

\emph{$c=1$.} By symmetry $l_1\ge1$, $r_1=0$, and since $t$ is not one-sided, $r_0\ge1$. The three branches at $u$ are legs: $M_0a_1\dots$ and $b_1\dots$ are straight, while $M_2\dots M_{m-1}c_1\dots c_{r_0}$ is bent with $s=m-2$, $t=r_0$. Also $c(t')=1$, so we may assume $l_1'\ge1$, $r_1'=0$; if $r_0'=0$, all legs of $H(t')$ are straight, which is impossible. So $\varphi$ maps the bent leg onto the bent leg. Both begin with the colours $2,3$, so $\sigma=\mathrm{id}$, and comparing the legs by their first colours and the bent leg by $s,t$ gives $t'=t$.

\emph{$c=0$.} Then $l_0,r_0\ge1$, and $T(H)$ is a path whose colour word has exactly two turns, at the positions $l_0$ and $l_0+m-2$ among $n-1$ edges; a one-sided figure without centre has at most one turn. An isomorphism of paths preserves or reverses the order, so $t'=t$ or $t'=t^*$.

(c) Now $u=M_1$ is the only centre, and its three legs are straight, with lengths $m-2$, $l_0+1$, $l_1$ and first colours $2,3,1$ respectively. By (b), $t'$ must be one-sided. A one-sided $H(t')$ congruent to it has one centre with three straight legs, so (up to $t'\mapsto t'^*$) $t'=(m';l_0',l_1',0,0)$ with $l_1'\ge1$, and $\varphi(u)=u'$. The leg $M_2\dots M_{m-1}$ has at least two edges and spin $+1$, as have all legs of length $\ge2$ at $u'$; so $\sigma$ is even, i.e.\ $\sigma(i)=i+e$ for some $e$, and the leg with first colour $i$ is mapped to the leg with first colour $i+e$. This rotates the triple of lengths. Conversely, every cyclic rotation is realised in this way by (a).

(d) In each family the extra cell $e$ is adjacent only to its base cell. (U: all cells of a tub with odd $m$ lie in $y\le1$, and the two other neighbours of $e$ have interior points with $y>1$. B: for even $m$ the arms $l_1,r_0$ lie above the row and $l_0=r_1=0$, so all cells lie in $y\ge0$, and the two other neighbours of $e$ have interior points with $y<0$. A: with $p=\frac{m-1}2$ we have $c_{2i}=(p+i,-i,0)$ and $e=(p+i,-i,1)$; the two other neighbours of $e$ have interior points with $y<1$ and $x+y>p+1$, whereas every cell of $H(m;l_0,0,r_0,1)$ lies in $y\ge1$ or in $x+y\le p+1$.) So $T(S)$ is $T(H)$ with one pendant edge, and:

U: $M_j$ is the only centre. Its legs are $e$ and two bent legs, $M_{j-1}\dots M_0a_1\dots a_{l_0}$ with $(s,t)=(j,l_0)$ and $M_{j+1}\dots M_{m-1}c_1\dots c_{r_0}$ with $(s,t)=(m-1-j,r_0)$ (here $j\ge3$ and $m-1-j\ge3$ make the turns visible).

A: The centres are $P=M_{m-2}$ and $Q=c_{2i}$, joined by the straight path $M_{m-2}M_{m-1}c_1\dots c_{2i}$ of length $2i+1\ge3$. The legs at $P$ are $d_1$ and the bent leg $M_{m-3}\dots M_0a_1\dots a_{l_0}$ with $(s,t)=(m-2,l_0)$; the legs at $Q$ are $e$ and the straight leg $c_{2i+1}\dots c_{r_0}$ of length $r_0-2i$. At $P$ the path to $Q$ has the word $21\dots$ and the bent leg $32\dots$: equal spins.

B: The centres are $P=M_j$ and $Q=M_1$, joined by a part of the row of length $j-1$. The legs at $P$ are $e$ and the bent leg $M_{j+1}\dots M_{m-1}c_1\dots c_{r_0}$ with $(s,t)=(m-1-j,r_0)$; the legs at $Q$ are $M_0$ and the straight arm $l_1$. If $j\ge4$, at $P$ the path to $Q$ has the word $23\dots$ and the bent leg $32\dots$: opposite spins.

By contrast, a centre of a figure $H(t)$ has at most one bent leg, and none if $c(t)=2$ (proof of (b)). So U-figures (one centre with two bent legs), and A- and B-figures (two centres, exactly one of which, $P$, has a bent leg), are congruent to no $H(t)$, and U is distinguished from A and B. For U the unordered pair $\{(j,l_0),(m-1-j,r_0)\}$ is invariant, which gives the parameters up to the stated exchange; this exchange is realised by (a) with $\sigma=(2\,3)$ and $\varphi(M_j)=M_{m-1-j}$. For A and B the invariants are the data $(s,t)$ of the bent leg, the distance $\delta$ of $P$ and $Q$, the length $q$ of the longer leg at $Q$ and, if $\delta\ge2$, the relative spin at $P$ of the path to $Q$ and of the bent leg. A-figures have $\delta\ge3$ and equal spins, B-figures $\delta=1$ or opposite spins, and $(s,t,\delta,q)$ equals $(m-2,l_0,2i+1,r_0-2i)$ for A and $(m-1-j,r_0,j-1,l_1)$ for B. Both determine the parameters.\hfill$\square$

\emph{Remark.} For one-sided figures without centre one finds $H(m;l_0,0,0,0)\cong H(l_0+2;m-2,0,0,0)$ (if $l_0\ge2$); these figures are not extremal for $n\ge13$.

\medskip\noindent\textbf{Solving the criterion.} Proposition~\ref{prop:Hextremal} and Corollary~\ref{cor:Hplus} reduce extremality to linear conditions. We now solve them explicitly. Throughout, $s=n-1$, $\mathcal B(n)$ denotes the set of \emph{ordered} triples that are permutations of the balanced triple of $n$ in \eqref{eq:balanced} ($3$ triples for $r\in\{0,2,3,5\}$, one for $r\in\{1,4\}$), and in a parity class an arm called \emph{odd} has length $\ge1$, an arm called \emph{even} has length $\ge2$.

\textbf{Lemma (the triple in closed form).}\nlabel{lem:Htriple}{(the triple in closed form)} Let $m\ge4$, $l_0,l_1,r_0,r_1\ge0$, let $e_i,a_k,\iota$ be as in Lemma~\ref{lem:Hslack}, and let $\nu_{\mathrm{odd}}=e_0+e_1+e_2+e_3$ be the number of odd arms. Then $(x,y,z):=(s-2a_1,\,s-2a_2,\,s-2a_3)$ is
\[(x,y,z)=\begin{cases}\bigl(m-1-\nu_{\mathrm{odd}},\ \ l_0+r_0+1+e_1+e_3,\ \ l_1+r_1-1+e_0+e_2\bigr),& m\text{ even},\\[2pt] \bigl(m-1-\nu_{\mathrm{odd}},\ \ l_0+r_1+e_1+e_2,\ \ l_1+r_0+e_0+e_3\bigr),& m\text{ odd}.\end{cases}\]
Consequently $H(m;l_0,l_1,r_0,r_1)$ is extremal if and only if conditions (i) and (iii) of Proposition~\ref{prop:Hextremal} hold and $(x,y,z)\in\mathcal B(n)$.

\emph{Proof.} We have $x=a_2+a_3-a_1$, $y=a_1+a_3-a_2$, $z=a_1+a_2-a_3$, and $h_i+g_i=l_i$, $h_i-g_i=e_i$. For even $m=2p$ Lemma~\ref{lem:Hslack} gives $x=2p-1+\sum_i(g_i-h_i)=m-1-\nu_{\mathrm{odd}}$, $y=\sum_ih_i+(g_0+g_2)-(g_1+g_3)+1=(h_0+g_0)+(h_2+g_2)+(h_1-g_1)+(h_3-g_3)+1$ and $z=\sum_ih_i+(g_1+g_3)-(g_0+g_2)-1=(h_1+g_1)+(h_3+g_3)+(h_0-g_0)+(h_2-g_2)-1$. For odd $m=2p+1$ it gives $x=2p+\sum_i(g_i-h_i)=m-1-\nu_{\mathrm{odd}}$, $y=\sum_ih_i+(g_0+g_3)-(g_1+g_2)$ and $z=\sum_ih_i+(g_1+g_2)-(g_0+g_3)$, which are the stated values. Since $a_k=\frac12(s-x_k)$ and $x+y+z=s$, condition~(ii) is equivalent to $(x,y,z)\in\mathcal B(n)$.\hfill$\square$

For four odd arms this is $(m-5,L_2+3,L_3+1)$ resp.\ $(m-5,P'+2,Q'+2)$, and in every class it gives the triples of Lemma~\ref{lem:H25}; the formula holds for \emph{every} tuple. Call $\{l_0,r_0\},\{l_1,r_1\}$ ($m$ even), resp.\ $\{l_0,r_1\},\{l_1,r_0\}$ ($m$ odd), the \emph{parallel pairs}; their sums enter $y$ and $z$. Every arm lies in exactly one partner pair and in exactly one parallel pair, and in the cyclic sequence $l_0,r_1,l_1,r_0$ ($m$ even), resp.\ $l_0,r_0,l_1,r_1$ ($m$ odd), consecutive arms alternately form a partner pair and a parallel pair; the two remaining pairs are $\{l_0,l_1\}$ and $\{r_0,r_1\}$.

\textbf{Lemma (the surviving classes).}\nlabel{lem:H25}{(the surviving classes)} Let $n=13$ or $n\ge15$, and let $H(m;l_0,l_1,r_0,r_1)$ be extremal. Then each parallel pair contains an arm of positive length, and up to the end swap the parity class of the tuple is one of the following $14$ ($25$ if end swaps are not identified: the two generic classes and the tub are invariant under the swap, the other $11$ are not):
\begin{center}\footnotesize\renewcommand{\arraystretch}{1.15}
\begin{tabular}{l|l|c}
class (all arms not mentioned are odd)&$(x,y,z)$&$\iota$\\\hline
$m$ even, generic&$(m-5,\ l_0+r_0+3,\ l_1+r_1+1)$&$0$\\
$m$ even, $r_1=0$&$(m-4,\ l_0+r_0+2,\ l_1+1)$&$1$\\
$m$ even, $r_0=0$&$(m-4,\ l_0+3,\ l_1+r_1)$&$-1$\\
$m$ even, tripods $r_0=r_1=0$&$(m-1-e_0-e_1,\ l_0+1+e_1,\ l_1-1+e_0)$&$e_1-e_0$\\\hline
$m$ odd, generic&$(m-5,\ l_0+r_1+2,\ l_1+r_0+2)$&$1$\\
$m$ odd, tub $l_1=r_1=0$&$(m-3,\ l_0+1,\ r_0+1)$&$-1$\\
$m$ odd, $r_1=0$, $l_1$ even&$(m-3,\ l_0+1,\ l_1+r_0+1)$&$-1$\\
$m$ odd, $l_1=0$&$(m-4,\ l_0+r_1+1,\ r_0+2)$&$0$\\
$m$ odd, tripods $r_0=r_1=0$&$(m-1-e_0-e_1,\ l_0+e_1,\ l_1+e_0)$&$1-e_0+e_1$
\end{tabular}\end{center}
(In the tripod classes $l_0,l_1$ are odd or even, except that $l_0$ even, $l_1$ odd is excluded for odd $m$; so there are $4+3$ tripod classes. Here $l_0,l_1\ge1$, since the set of arms of length $0$ is exactly $\{r_0,r_1\}$; tripods with $l_0=l_1=0$ are their end swaps.)

\emph{Proof.} The smallest coordinate of the balanced triple is $2k-1,2k,2k-1,2k,2k+1,2k$ for $r=0,\dots,5$, so it is $\ge4$ exactly for $n=13$ and $n\ge15$ (it is $3$ for $n=12,14$). If both arms of the parallel pair entering $y$ have length $0$, Lemma~\ref{lem:Htriple} gives $y=1+e_1+e_3\le3$ ($m$ even) resp.\ $y=e_1+e_2\le2$ ($m$ odd); for the pair entering $z$ it gives $z=-1+e_0+e_2\le1$ resp.\ $z=e_0+e_3\le2$. In both cases $(x,y,z)\notin\mathcal B(n)$, contrary to Lemma~\ref{lem:Htriple}.

Let $Z$ be the set of arms of length $0$; it contains no parallel pair, so (by the cyclic structure above) $Z$ is empty, a single arm, a partner pair, or $\{l_0,l_1\}$ or $\{r_0,r_1\}$. By (i) each partner pair consists of two odd arms or contains an arm of length $0$. Let $l,u\in\{0,1,2\}$ be the numbers of odd arms in the lower partner pair ($\{l_0,r_1\}$ for even $m$, $\{l_0,r_0\}$ for odd $m$) and in the upper one. By Lemma~\ref{lem:Hslack}, $\iota=u-l$ for even $m$ and $\iota=1+u-l$ for odd $m$. Since $\iota\equiv n\pmod2$, (iii) means $|\iota|\le1$, i.e.
\[|u-l|\le1\ (m\text{ even}),\qquad l\ge u\ (m\text{ odd}).\]
For even $m$: $Z=\emptyset$ gives $l=u=2$ (generic); a single zero arm forces its partner to be odd (classes $r_1=0$, $r_0=0$ and their end swaps); a zero partner pair gives $\{l,u\}=\{0,2\}$, excluded; tripods give $l,u\le1$, always admitted. For odd $m$: $Z=\emptyset$ gives the generic class; $Z=\{l_1\}$ gives $l=2\ge u$ for both parities of $r_1$ (the classes $l_1=0$ and the end swap of $r_1=0$, $l_1$ even); $Z=\{l_1,r_1\}$ is the tub; $Z=\{l_0\}$ and $Z=\{l_0,r_0\}$ give $l<2=u$, excluded; for the tripods $Z=\{r_0,r_1\}$ we have $l=e_0$, $u=e_1$, which excludes exactly $l_0$ even, $l_1$ odd. The remaining cases are end swaps.

The triples and $\iota$ in the table are Lemma~\ref{lem:Htriple} and the formula for $\iota$, specialised.\hfill$\square$

\emph{Remark.} Of the $162$ parity classes, $55$ satisfy (i) and (iii); the $30$ removed in the first step of the proof have a constant coordinate $\le3$. For $n=14$ also the class $m$ even, $l_0=r_0=0$, $l_1,r_1$ odd (triple $(m-3,3,l_1+r_1-1)$) contains extremal figures: $H(8;0,1,0,5)$, $H(8;0,3,0,3)$, $H(8;0,5,0,1)$.

\textbf{Lemma (extremal tripods).}\nlabel{lem:Htripod}{(extremal tripods)} Let $H=H(m;l_0,l_1,0,0)$ with $l_1\ge1$, let $(A,B,C)=(m-2,\,l_0+1,\,l_1)$ be its legs in the order of part (c) of the congruence lemma, and let $\alpha,\beta,\gamma\in\{0,1\}$ be their parities. Then $n=A+B+C+1$, $\varsigma=0$, $\iota=\alpha+\beta+\gamma-1$ and
\[(x,y,z)=(A+\beta-\gamma,\ \ B+\gamma-\alpha,\ \ C+\alpha-\beta).\]
Hence $H$ is extremal if and only if $(A+\beta-\gamma,B+\gamma-\alpha,C+\alpha-\beta)\in\mathcal B(n)$ and, if $n$ is even, exactly one of $A,B,C$ is odd. For $n=13$ and $n\ge15$ the extremal tripods are, as cyclically ordered leg triples $(A,B,C)$ (each standing for its three cyclic rotations):
\begin{center}\footnotesize\renewcommand{\arraystretch}{1.15}
\begin{tabular}{c|l|c}
$r$&extremal tripods&number\\\hline
$0$&$(2k-2,2k-1,2k+2)$, $(2k-2,2k+1,2k)$, $(2k-1,2k,2k)$&$3$\\
$1$&$(2k-1,2k+1,2k)$, $(2k,2k,2k)$&$2$\\
$2$&$(2k-2,2k+1,2k+2)$, $(2k-1,2k+2,2k)$, $(2k,2k,2k+1)$&$3$\\
$3$&$(2k-1,2k+1,2k+2)$, $(2k-1,2k+3,2k)$, $(2k,2k,2k+2)$, $(2k,2k+1,2k+1)$&$4$\\
$4$&$(2k,2k+1,2k+2)$&$1$\\
$5$&$(2k-1,2k+3,2k+2)$, $(2k,2k+1,2k+3)$, $(2k,2k+2,2k+2)$, $(2k+1,2k+1,2k+2)$&$4$
\end{tabular}\end{center}
All their legs have length $\ge3$, and up to congruence these are all extremal tripods.

\emph{Proof.} Here $\alpha\equiv m$, $e_0=1-\beta$, $e_1=\gamma$, and both partner pairs contain an arm of length $0$, so $\varsigma=0$. Lemma~\ref{lem:Htriple} gives for even $m$ ($\alpha=0$): $x=A+1-\nu_{\mathrm{odd}}=A+\beta-\gamma$, $y=l_0+1+e_1=B+\gamma$, $z=l_1-1+e_0=C-\beta$; for odd $m$ ($\alpha=1$): $x=A+\beta-\gamma$, $y=l_0+e_1=B-1+\gamma$, $z=l_1+e_0=C+1-\beta$. The formula for $\iota$ gives $\iota=-e_0+e_1=\beta+\gamma-1$ resp.\ $1-e_0+e_1=\beta+\gamma$, i.e.\ $\iota=\alpha+\beta+\gamma-1$ in both cases. Since $A+B+C=n-1$, $\alpha+\beta+\gamma\equiv n-1$; for odd $n$ this sum is $0$ or $2$ and $|\iota|=1$ automatically, for even $n$ it is $1$ or $3$ and (iii) requires $1$. This proves the criterion.

Conversely, let $(y_1,y_2,y_3)\in\mathcal B(n)$ and $(\alpha,\beta,\gamma)\in\{0,1\}^3$ with $\alpha+\beta+\gamma\equiv n-1\pmod2$, and $=1$ if $n$ is even. Put $A=y_1-\beta+\gamma$, $B=y_2-\gamma+\alpha$, $C=y_3-\alpha+\beta$. Since all $y_i\equiv n-1\equiv\alpha+\beta+\gamma$, $A$ has parity $\alpha$, and similarly for $B,C$; and $A,B,C\ge y_i-1\ge3$ by the proof of Lemma~\ref{lem:H25}. So $(A+2;B-1,C,0,0)$ is an extremal tripod, and this is inverse to the map above. Hence the extremal readings correspond bijectively to the pairs $(y,(\alpha,\beta,\gamma))$; there are $|\mathcal B(n)|\cdot3$ of them for even $n$ and $|\mathcal B(n)|\cdot4$ for odd $n$, i.e.\ $9,4,9,12,3,12$ for $r=0,\dots,5$, and evaluating the formulas gives the table. A cyclic rotation of $(A,B,C)$ rotates $y$ and $(\alpha,\beta,\gamma)$ in the same way. It fixes a reading only if $A=B=C$, hence $y_1=y_2=y_3$ (so $r\in\{1,4\}$) and $\alpha=\beta=\gamma$ (impossible for even $n$); so the only fixed reading is $(2k,2k,2k)$ for $r=1$. By part (c) of the congruence lemma (all rotations are readings, since all legs are $\ge3$), the congruence classes are the rotation orbits: $9/3,\ 1+3/3,\ 9/3,\ 12/3,\ 3/3,\ 12/3$.\hfill$\square$

\textbf{Proposition (the extremal tuples).}\nlabel{prop:Hlists}{(the extremal tuples)} Let $n=6k+r$ with $n=13$ or $n\ge15$, that is $n\ge18,13,20,15,16,17$ for $r=0,\dots,5$. Then $H(t)$, $t=(m;l_0,l_1,r_0,r_1)$, is extremal if and only if $t$ or its end swap $t^*$ is one of the following tuples.
\begin{enumerate}[label=(\alph*)]
\item A tripod $(A+2;\,B-1,\,C,\,0,\,0)$ with $(A,B,C)$ a cyclic rotation of a triple in Lemma~\ref{lem:Htripod}.
\item A tuple of one of the seven classes of Lemma~\ref{lem:H25} that are not tripods (none of them is one-sided), whose \emph{characteristic sums} $(m;S,S')$ are a row of the following table. Here $(S,S')$ are the sums of the parallel pairs: $(l_0+r_0,\,l_1+r_1)$ (generic, $m$ even), $(l_0+r_1,\,l_1+r_0)$ (generic, $m$ odd), $(l_0,\,r_0)$ (tub), $(l_0,\,l_1+r_0)$ ($r_1=0$, $l_1$ even), $(l_0+r_0,\,l_1)$ ($m$ even, $r_1=0$), $(l_0,\,l_1+r_1)$ ($m$ even, $r_0=0$), $(l_0+r_1,\,r_0)$ ($l_1=0$); the arms are all splittings of $S$ and $S'$ into arms of the types prescribed by the class. The column ``tuples'' gives their number (the number of splittings is $S/2$ for two odd arms, $(S-1)/2$ for an odd and an even arm, and $1$ if one arm is $0$), the column ``classes'' the number of congruence classes (Corollary~\ref{cor:Hcounts}).
\end{enumerate}
\begin{center}\footnotesize\renewcommand{\arraystretch}{1.15}
\begin{tabular}{c|l|p{5.6cm}|c|c}
$r$&class&rows $(m;\,S,\,S')$&tuples&classes\\\hline
0&generic&\mbox{$(2k+4;2k-4,2k)$}, \mbox{$(2k+4;2k-2,2k-2)$}, \mbox{$(2k+6;2k-4,2k-2)$}&$3k^2-7k+3$&$\frac{(k-1)(3k-4)}2$\\
&$l_1=0$&\mbox{$(2k+3;2k-2,2k-1)$}, \mbox{$(2k+3;2k,2k-3)$}, \mbox{$(2k+5;2k-2,2k-3)$}&$3k-2$&$3k-2$\\\hline
1&generic&\mbox{$(2k+5;2k-2,2k-2)$}&$(k-1)^2$&$\frac{k(k-1)}2$\\
&tub&\mbox{$(2k+3;2k-1,2k-1)$}&$1$&$1$\\
&$r_1=0$, $l_1$ even&\mbox{$(2k+3;2k-1,2k-1)$}&$k-1$&$k-1$\\
&$m$ even, $r_1=0$&\mbox{$(2k+4;2k-2,2k-1)$}&$k-1$&$k-1$\\
&$m$ even, $r_0=0$&\mbox{$(2k+4;2k-3,2k)$}&$k$&$k$\\\hline
2&generic&\mbox{$(2k+4;2k-2,2k)$}, \mbox{$(2k+6;2k-4,2k)$}, \mbox{$(2k+6;2k-2,2k-2)$}&$3k^2-5k+1$&$\frac{(k-1)(3k-2)}2$\\
&$l_1=0$&\mbox{$(2k+3;2k,2k-1)$}, \mbox{$(2k+5;2k-2,2k-1)$}, \mbox{$(2k+5;2k,2k-3)$}&$3k-1$&$3k-1$\\\hline
3&generic&\mbox{$(2k+5;2k-2,2k)$}, \mbox{$(2k+5;2k,2k-2)$}, \mbox{$(2k+7;2k-2,2k-2)$}&$3k^2-4k+1$&$\frac{3k(k-1)}2$\\
&tub&\mbox{$(2k+3;2k-1,2k+1)$}, \mbox{$(2k+3;2k+1,2k-1)$}, \mbox{$(2k+5;2k-1,2k-1)$}&$3$&$2$\\
&$r_1=0$, $l_1$ even&\mbox{$(2k+3;2k-1,2k+1)$}, \mbox{$(2k+3;2k+1,2k-1)$}, \mbox{$(2k+5;2k-1,2k-1)$}&$3k-2$&$3k-2$\\
&$m$ even, $r_1=0$&\mbox{$(2k+4;2k-2,2k+1)$}, \mbox{$(2k+4;2k,2k-1)$}, \mbox{$(2k+6;2k-2,2k-1)$}&$3k-2$&$3k-2$\\
&$m$ even, $r_0=0$&\mbox{$(2k+4;2k-3,2k+2)$}, \mbox{$(2k+4;2k-1,2k)$}, \mbox{$(2k+6;2k-3,2k)$}&$3k+1$&$3k+1$\\\hline
4&generic&\mbox{$(2k+6;2k-2,2k)$}&$k(k-1)$&$\frac{k(k-1)}2$\\
&$l_1=0$&\mbox{$(2k+5;2k,2k-1)$}&$k$&$k$\\\hline
5&generic&\mbox{$(2k+5;2k,2k)$}, \mbox{$(2k+7;2k-2,2k)$}, \mbox{$(2k+7;2k,2k-2)$}&$3k^2-2k$&$\frac{k(3k-1)}2$\\
&tub&\mbox{$(2k+3;2k+1,2k+1)$}, \mbox{$(2k+5;2k-1,2k+1)$}, \mbox{$(2k+5;2k+1,2k-1)$}&$3$&$2$\\
&$r_1=0$, $l_1$ even&\mbox{$(2k+3;2k+1,2k+1)$}, \mbox{$(2k+5;2k-1,2k+1)$}, \mbox{$(2k+5;2k+1,2k-1)$}&$3k-1$&$3k-1$\\
&$m$ even, $r_1=0$&\mbox{$(2k+4;2k,2k+1)$}, \mbox{$(2k+6;2k-2,2k+1)$}, \mbox{$(2k+6;2k,2k-1)$}&$3k-1$&$3k-1$\\
&$m$ even, $r_0=0$&\mbox{$(2k+4;2k-1,2k+2)$}, \mbox{$(2k+6;2k-3,2k+2)$}, \mbox{$(2k+6;2k-1,2k)$}&$3k+2$&$3k+2$
\end{tabular}\end{center}
For instance, for $r=1$ the class ``$r_1=0$, $l_1$ even'' consists of the $k-1$ tuples $H(2k+3;\,2k-1,\,l_1,\,2k-1-l_1,\,0)$, $l_1=2,4,\dots,2k-2$, and the generic class for $r=0$ of $H(2k+4;\,l_0,l_1,\,2k-4-l_0,\,2k-l_1)$, $H(2k+4;\,l_0,l_1,\,2k-2-l_0,\,2k-2-l_1)$ and $H(2k+6;\,l_0,l_1,\,2k-4-l_0,\,2k-2-l_1)$ with all arms odd (and positive).

\emph{Proof.} By Lemma~\ref{lem:H25} every extremal tuple lies, up to the end swap, in one of the listed classes, and conversely every tuple of these classes satisfies (i) and (iii). By Lemma~\ref{lem:Htriple} it is therefore extremal iff $(x,y,z)\in\mathcal B(n)$. Tripods are Lemma~\ref{lem:Htripod}. In each of the seven other classes the table of Lemma~\ref{lem:H25} has the form $(x,y,z)=(m-c_1,\,S+c_2,\,S'+c_3)$ with constants $(c_1,c_2,c_3)=(5,3,1)$, $(5,2,2)$, $(3,1,1)$, $(3,1,1)$, $(4,2,1)$, $(4,3,0)$, $(4,1,2)$ in the order of the list in (b). So the extremal tuples of the class are those with $(m;S,S')=(x+c_1;\,y-c_2;\,z-c_3)$ for some $(x,y,z)\in\mathcal B(n)$, and the rows of the table are obtained by inserting the elements of $\mathcal B(n)$. No further condition arises. By (iii) a class occurs only for $n\equiv m+\nu_{\mathrm{odd}}\pmod2$, so the classes ``generic, $m$ even'' and ``$l_1=0$'' occur only for even $n$ and the other five only for odd $n$. In every class $c_1=1+\nu_{\mathrm{odd}}$, hence $m=x+1+\nu_{\mathrm{odd}}\equiv n+\nu_{\mathrm{odd}}$ has the parity of the class, and $m\ge x+3\ge7$; and similarly $S,S'$ have the parity forced by the types of their arms. For $k\ge2$ all entries $S,S'$ in the table are $\ge0$ and at least the minimal value of a splitting ($S\ge1$ if one arm is $0$, $S\ge2$ for two odd arms, $S\ge3$ for odd plus even), except $S=2k-4=0$ in the generic class for $k=2$, where the number of splittings is $0=\frac S2$ as well. So the numbers of tuples are as stated.\hfill$\square$

\textbf{Corollary (the numbers of extremal $H$).}\nlabel{cor:Hcounts}{(the numbers of extremal $H$)} For $n$ as in Proposition~\ref{prop:Hlists}, the numbers of congruence classes of extremal figures $H(t)$ are those in the column ``classes'' of the table of Proposition~\ref{prop:Hlists} and, for tripods, $3,2,3,4,1,4$. In particular the numbers of generic and of non-generic extremal $H$ (tripods included) are $\frac{(k-1)(3k-4)}2,\frac{k(k-1)}2,\frac{(k-1)(3k-2)}2,\frac{3k(k-1)}2,\frac{k(k-1)}2,\frac{k(3k-1)}2$ and $3k+1,\ 3k+1,\ 3k+2,\ 9k+3,\ k+1,\ 9k+6$ for $r=0,\dots,5$.

\emph{Proof.} No tuple in (b) is one-sided, and no extremal tuple is a one-sided path ($l_1=r_1=0$ with $l_0=0$ or $r_0=0$), by Lemma~\ref{lem:H25}. By part (b) of the congruence lemma, two tuples in (b) give congruent figures iff they are equal or end swaps of each other, and they are never congruent to a tripod (part (c)). The end swap maps each class of Lemma~\ref{lem:H25} onto its swapped class; for the four classes of (b) that are not invariant (eight of the $25$ classes if end swaps are not identified) it has no fixed tuple, so the number of congruence classes is the number of tuples in the listed representative class. For the three invariant classes we use Burnside's lemma with the fixed tuples ($l_0=r_0$, $l_1=r_1$). Generic, $m$ even ($r$ even): a tuple is fixed iff $l_0=r_0=\frac S2$ and $l_1=r_1=\frac{S'}2$ are odd; for $r=0$ the pairs $(\frac S2,\frac{S'}2)$ are $(k-2,k),(k-1,k-1),(k-2,k-1)$, for $r=2$ they are $(k-1,k),(k-2,k),(k-1,k-1)$, and in both cases exactly one row has both entries odd; for $r=4$ the pair $(k-1,k)$ never is. So there are $1,1,0$ fixed tuples and $\frac12(3k^2-7k+3+1)$, $\frac12(3k^2-5k+1+1)$, $\frac12k(k-1)$ classes. Generic, $m$ odd ($r$ odd): a fixed tuple has $S=l_0+l_1=S'$, and the rows with $S=S'$ contain $\frac S2$ fixed tuples ($l_0$ odd, $l_1=S-l_0$): $k-1,\,k-1,\,k$ for $r=1,3,5$, giving $\frac12((k-1)^2+k-1)$, $\frac12(2k(k-1)+(k-1)^2+k-1)$, $\frac12(3k^2-2k+k)$ classes. Tub ($S=l_0$, $S'=r_0$): exactly the rows with $S=S'$ are fixed, one for each of $r=1,3,5$, giving $1,2,2$ classes. Tripods are Lemma~\ref{lem:Htripod}. Adding the non-generic classes and tripods: $(3k-2)+3$, $1+(k-1)+(k-1)+k+2$, $(3k-1)+3$, $2+(3k-2)+(3k-2)+(3k+1)+4$, $k+1$, $2+(3k-1)+(3k-1)+(3k+2)+4$.\hfill$\square$

\textbf{Corollary (extremal figures U, A, B).}\nlabel{cor:UABcounts}{(extremal figures U, A, B)} Let $N=n+1$ be the number of cells of $H\cup c$ and let $N=6k+r$ with $N=13$ or $N\ge15$. Among the figures of the families of Lemma~\ref{lem:extra} (U with $3\le j\le m-4$, A, B with $2\le j\le m-4$; arbitrary parities of the free arms), exactly the following are extremal:
(U) $N$ even, $l_0,r_0$ odd and $(m-4,\,l_0+2,\,r_0+2)\in\mathcal B(N)$, any $j$;
(A) $N$ odd, $l_0$ odd and $(m-3,\,l_0+3,\,r_0+1)\in\mathcal B(N)$, any $j$;
(B) $N$ odd, $l_1,r_0$ odd and $(m-4,\,r_0+3,\,l_1+1)\in\mathcal B(N)$, any $j$.
Their numbers up to congruence are $\lfloor\frac{3k-1}2\rfloor,\lfloor\frac{3k}2\rfloor,\lfloor\frac{k+1}2\rfloor$ (U, $r=0,2,4$), $k-1,\,3k-2,\,3k-1$ (A, $r=1,3,5$) and $k,\,3k+1,\,3k+2$ (B, $r=1,3,5$).

\emph{Proof.} Write $x'=s'-2a'$ with $s'=N-1$; since $a'=a+\mathbf 1_\kappa$ ($\kappa$ the class of the new edge), $x'=(x,y,z)+(1,1,1)-2\cdot\mathbf 1_\kappa$. By Corollary~\ref{cor:Hplus}, the figure is extremal iff $\varsigma=0$, $x'\in\mathcal B(N)$ and $\iota'$ is minimal for $N$. (U): $m$ odd, $l_1=r_1=0$, $\kappa=1$, $\iota'=\iota+1=2-e_0-e_2$, and by Lemma~\ref{lem:Htriple} $x'=(m-2-\nu_{\mathrm{odd}},\ l_0+e_2+1,\ r_0+e_0+1)$. If $N$ is even, $\iota'=0$ forces $l_0,r_0$ odd and $x'=(m-4,l_0+2,r_0+2)$. If $N$ is odd, $|\iota'|=1$ forces exactly one of $l_0,r_0$ to be odd, and $\varsigma=0$ (partner pair $\{l_0,r_0\}$) forces the other one to be $0$; then a coordinate of $x'$ equals $2$, which is impossible. (A): $m$ odd, $l_1=0$, $r_1=1$, $r_0$ odd, $\kappa=3$, $\iota'=\iota-1=-e_0$, $x'=(m-2-e_0,\ l_0+3,\ r_0+e_0)$; $\varsigma=0$ forces $l_0$ odd or $l_0=0$, and $l_0=0$ gives the coordinate $3$. (B): $m$ even, $l_0=r_1=0$, $\kappa=1$, $\iota'=e_1+e_2-1$, $x'=(m-2-\nu_{\mathrm{odd}},\ r_0+2+e_1,\ l_1+e_2)$; $\varsigma=0$ forces $l_1,r_0$ both odd or one of them $0$, and $r_0=0$ resp.\ $l_1=0$ gives a coordinate $\le3$. In the remaining cases $\iota'$ is as required ($0$ for U, $-1$ for A, $1$ for B, with $N$ of the stated parity). As in the proof of Lemma~\ref{lem:H25}, every coordinate of the balanced triple of $N$ is $\ge4$.

Counting: inserting $(y_1,y_2,y_3)\in\mathcal B(N)$ gives (U) $(m,l_0,r_0)=(y_1+4,y_2-2,y_3-2)$ with $\frac{m-5}2=\frac{y_1-1}2$ positions $j$; (A) $(m,l_0,r_0)=(y_1+3,y_2-3,y_3-1)$ with $\frac{r_0-1}2=\frac{y_3-2}2$ positions; (B) $(m,r_0,l_1)=(y_1+4,y_2-3,y_3-1)$ with $\frac{m-4}2=\frac{y_1}2$ positions (all arms are $\ge1$, $r_0\ge3$ in A, $m\ge7$, since $y_i\ge4$). For A and B, part (d) of the congruence lemma shows that the counts are the numbers of positions: A gives $k-1$; $2(k-1)+k$; $2k+(k-1)$, and B gives $k$; $(k+1)+2k$; $k+2(k+1)$ for $r=1,3,5$. For U the classes are the orbits of $(m;l_0,r_0;j)\mapsto(m;r_0,l_0;m-1-j)$; a position is fixed iff $l_0=r_0$ and $j=\frac{m-1}2$, which must be odd. For $r=0$ the positions number $k+2(k-1)=3k-2$ and one is fixed iff $k$ is odd ($y=(2k+1,2k-1,2k-1)$, $j=k+2$); for $r=2$ they number $(k-1)+2k$ with one fixed iff $k$ is even ($y=(2k-1,2k+1,2k+1)$, $j=k+1$); for $r=4$ they number $k$ with one fixed iff $k$ is odd ($j=k+2$). Burnside gives $\lfloor\frac{3k-1}2\rfloor,\lfloor\frac{3k}2\rfloor,\lfloor\frac{k+1}2\rfloor$.\hfill$\square$

\emph{Consequence.} For $n=6k+r\ge18,13,20,15,16,17$ ($r=0,\dots,5$) the number of congruence classes of extremal figures in the family ($H$, U, A, B) is the sum of Corollaries~\ref{cor:Hcounts} and~\ref{cor:UABcounts}:
\[\tfrac{3k^2+2k+5}{2}\text{ or }\tfrac{3k^2+2k+4}2,\quad \tfrac{k(k+9)}2,\quad \bigl\lfloor\tfrac{3k^2+4k+6}2\bigr\rfloor,\quad \tfrac{3k^2+27k+4}2,\quad \bigl\lfloor\tfrac{k^2+2k+3}2\bigr\rfloor,\quad \tfrac{3k^2+29k+14}2\]
(for $r=0$: $k$ odd resp.\ even, i.e.\ $\lfloor\frac{3k^2+2k+5}2\rfloor$). These are exactly the expressions of the table of the numbers of extremal figures above (before ``An explicit family'', Figure~\ref{fig:counts}). So that table is \emph{proved} for the figures of the family, for $n\ge18,13,20,15,16,17$; that it counts \emph{all} extremal polyiamonds depends only on Claim~C (checked for $n\le72$); the possible positions of an extra cell are settled for $N\ge18$ by Lemmas~\ref{lem:Hplusone} and~\ref{lem:Hplusone23}. The proofs use only Lemmas~\ref{lem:Hall}, \ref{lem:Hslack}, \ref{lem:Hbd}, \ref{lem:extra}, Proposition~\ref{prop:Hextremal}, Corollary~\ref{cor:Hplus}, the congruence lemma and Lemmas~P2, P3 and~II(a),(b).

\medskip\noindent\textbf{Claim C.} For $n\ge6$ every extremal polyiamond is congruent to some $H(m;l_0,l_1,r_0,r_1)$ with $m\ge4$, or to such a figure with $n-1$ cells plus one cell.

\medskip\noindent\textbf{Towards Claim C: the skeleton of an extremal figure.}
Throughout, $S$ is a polyiamond whose cell graph is a tree $T$ (for pairs of equality this is
Proposition~E3), $n\ge3$. A \emph{branch cell} is a cell of degree~$3$; a \emph{segment} is a
path of $T$ between two cells of degree $\ne2$ all of whose inner cells have degree~$2$; a
\emph{leg} is a segment ending in a leaf. Words, straight paths, turns and spins are as in the
proof of the congruence lemma.

\textbf{Lemma G1 (skeleton).}\nlabel{lem:G1}{G1} Let $S$ be extremal, $n\ge3$, and let $t_c$ be the
number of branch cells of colour $c$, $t=t_U+t_D$, $\nu$ the number of leaves.
\begin{enumerate}[label=(\alph*)]
\item $t=\nu-2\le2$. Hence $T$ is a path ($t=0$), a tripod (one branch cell with three legs), or
an \emph{H-skeleton}: two branch cells $u\ne w$ joined by a segment, and two legs at each of them.
\item If all leaves have the same colour $c$, then all branch cells have colour $c$, $n$ is odd and
$n_c-n_{\bar c}=1$. If $n$ is even, both colours occur among the leaves.
\end{enumerate}
\emph{Proof.} (a) By Theorem~L10, $\nu\le4$, and $\nu=2+t$ by Lemma~L9. If $t=2$, the path
between the two branch cells has only cells of degree $2$ inside (there is no third branch cell),
and each of the two remaining components at $u$ and at $w$ contains no branch cell, hence is a
path ending in a leaf. (b) By Lemma~L9, $n_c-n_{\bar c}=\nu_c-t_c-1=(t+2)-t_c-1=t_{\bar c}+1\ge1$;
minimality of $|\iota|$ (Proposition~E3) gives $t_{\bar c}=0$ and $|\iota|=1$, so $n$ is odd.
\hfill$\square$

\textbf{Lemma G2 (counting lines).}\nlabel{lem:G2}{G2} Let $\varphi=y,x,x+y$ for $k=1,2,3$, so that
the sides of class $k$ lie on the lines $\varphi=j$, $j\in\mathbb Z$, and every cell lies in one
\emph{strip} $j\le\varphi\le j+1$. Call a line $\varphi=j$ \emph{interior} if
$\min_S\varphi<j<\max_S\varphi$, and let $e_j\ge0$ be the number of edges of $T$ on it.
\begin{enumerate}[label=(\alph*)]
\item There are exactly $w_k-1$ interior lines, every edge of class $k$ lies on one of them, every
interior line carries at least one edge of $T$, and
\[b_k=\sum_{j\text{ interior}}(e_j-1).\]
\item $b_k=0$ if and only if for every strip the cells of $S$ in it form a single straight run
(a set of consecutive cells of the strip, connected by edges of the two classes $\ne k$).
\item If $b_k=0$, every path of $T$ from a cell $A$ to a cell $B$ crosses exactly the class-$k$
lines strictly between $A$ and $B$, each exactly once; in particular every path of $T$ is monotone
with respect to $\varphi$ in the sense that the class-$k$ lines are crossed in increasing (or in
decreasing) order.
\end{enumerate}
\emph{Proof.} (a) $w_k=M_\varphi+M_{-\varphi}=\max_S\varphi-\min_S\varphi$ (the maxima are taken over the vertices),
so the strips containing cells of $S$ are exactly the $w_k$ strips between $\min_S\varphi$ and $\max_S\varphi$ (adjacent cells lie in the same or in adjacent strips, and $T$ is connected), and there are $w_k-1$ interior lines. Two cells sharing a side of class $k$
lie in the two strips adjacent to the line of this side, so this line is interior. If $j$ is interior,
$S$ has cells on both sides of the line $\varphi=j$; a path of $T$ joining them contains two consecutive
cells on different sides, and these share a side on this line. Hence $e_j\ge1$, $a_k=\sum_je_j$, and
$b_k=a_k+1-w_k=\sum_j(e_j-1)$.
(b) The cells of one strip, in their natural order, form a path graph in which consecutive cells share a side of a class $\ne k$; so a
subset is connected by such edges iff it is a set of consecutive cells, and such a set is a straight path.
Let $b_k=0$, so $e_j=1$ for all interior $j$. Deleting the unique edge on the line $\varphi=j$ splits the
tree $T$ into two subtrees, which must be the sets $\{\varphi\le j\}$ and $\{\varphi\ge j\}$ of cells (every
path between these sets crosses the line). Let $L_j$ be the set of cells below the line $\varphi=j$.
Then $L_{j+1}$ and $L_j$ are subtrees, and $L_{j+1}\setminus L_j$, the set of cells of the strip
$j\le\varphi\le j+1$, is what remains of the tree $L_{j+1}$ after deleting the single edge between $L_j$ and
the strip; hence it is connected (for the lowest strip take $L_j=\emptyset$). Conversely, if the cells of every strip are connected
inside their strip and some interior line carries two edges $e,e'$, then $e$, $e'$, a path inside the strip below
and a path inside the strip above form a cycle in $T$, which is impossible.
(c) A path crosses a line only along an edge on this line and uses every edge at most once; so with
$e_j=1$ it crosses each line at most once. A line strictly between $A$ and $B$ is crossed an odd number of
times, a line not between them an even number of times.\hfill$\square$

\emph{Remark.} Thus $b_k$ measures how often $T$ ``doubles back'' across lines of class $k$. For $H(t)$,
$b_2=b_3=0$ (Lemma~\ref{lem:Hbd}): the row and the arms never cross a line of class $2$ or $3$
twice, while the two lower (two upper) arms cross the same class-$1$ lines, which gives $b_1=d_U+d_D$.

\textbf{Proposition G3 (classes that cannot double back).}\nlabel{prop:G3}{G3} Let $(S,T)$ be a pair of
equality and let $Z\subseteq\{1,2,3\}$ consist of
(i) the third class $i$ of every pendant domino $\{p,x\}$ (the class different from those of the two
edges at $x$), and (ii) the third class of every pair of leaves of different colours and different classes.
Then $b_i=0$ for every $i\in Z$, and for these classes $T$ has the monotonicity of Lemma~\ref{lem:G2}(b),(c).
In particular, if $|Z|\ge2$, two of $b_1,b_2,b_3$ vanish.

\emph{Proof.} (i) is Lemma~IV(a) (all its summands vanish in a pair of
equality), (ii) is Lemma~L1; the rest is Lemma~\ref{lem:G2}.\hfill$\square$

\textbf{Lemma G4 (runs of a bimonotone tree).}\nlabel{lem:G4}{G4} Let $\{k,k',k''\}=\{1,2,3\}$ and
suppose $b_k=b_{k'}=0$. Call the components of $T$ minus its edges of class $k''$ the \emph{runs}.
\begin{enumerate}[label=(\alph*)]
\item Every run is a straight run in one strip of class $k''$ (between two adjacent lines of class $k''$),
and all edges of classes $k,k'$ lie in runs.
\item For two different runs the sets of class-$k$ lines crossed inside them are disjoint, and together
they are all interior class-$k$ lines; the same holds for $k'$. Hence two runs meet at most one common
strip of class $k$ and at most one common strip of class $k'$.
\item The runs, joined by the edges of class $k''$, form a tree; so $a_{k''}=\#\text{runs}-1$, while
$a_k=w_k-1$ and $a_{k'}=w_{k'}-1$.
\item Every cell has exactly one side of class $k''$. Hence the leaves of $T$ are the runs of length $1$ and
the end cells of longer runs that carry no edge of class $k''$, and the branch cells of $T$ are the inner
cells of runs that carry an edge of class $k''$.
\item A run of $L$ cells meets exactly $L+1$ strips of the classes $k$ and $k'$ together.
\end{enumerate}
\emph{Proof.} Two cells sharing a side of class $k$ form a rhombus whose sides have the classes $k'$ and
$k''$; its two sides of class $k''$ lie on adjacent lines, so both cells lie in one strip of class $k''$. The
same holds for class $k'$. A component of $T$ without edges of class $k''$ therefore lies in one such strip and
is connected by edges of the two other classes, so it is a straight run (proof of Lemma~\ref{lem:G2}(b)); this
is (a). By (a) every edge of class $k$ lies in a run, and by Lemma~\ref{lem:G2} each interior class-$k$ line
carries exactly one edge; this gives (b) (two runs meeting two common consecutive class-$k$ strips would both
cross the line between them). (c) Contracting the runs of a tree gives a tree. (d) is clear, since inside a
run every cell has at most two neighbours and these are across its sides of classes $k,k'$. (e) Along a run the
consecutive cells alternately share a side of class $k$ and of class $k'$; each such step enters a new strip
of exactly one of the two classes (a cell has one side of each class, and in a strip the up and down cells have their sides of class $k$ on opposite boundary lines, so the run never recrosses a line), so $L-1$ steps add $L-1$ strips to the $2$ strips of the first cell.\hfill$\square$

\textbf{Lemma G5 (leaves of $H$ and of $H$ plus one cell).}\nlabel{lem:G5}{G5} Let $m\ge4$ and $H=H(m;l_0,l_1,r_0,r_1)$.
\begin{enumerate}[label=(\alph*)]
\item $H$ has $2+[l_1\ge1]+[r_1\ge1]$ leaves and $[l_1\ge1]+[r_1\ge1]$ branch cells.
\item Let $c\notin H$ share an edge with exactly one cell $d\in H$. If $d$ is a leaf of $H$, then $H\cup c$
has as many leaves as $H$; otherwise it has one more. Consequently, if $H\cup c$ is extremal and $d$ is
not a leaf of $H$, then $l_1r_1=0$; if moreover $l_1=r_1=0$, then $H\cup c$ has $3$ leaves, otherwise $4$.
\item The figures U ($3\le j\le m-4$), A, and B ($2\le j\le m-4$, $l_1\ge1$) of Lemma~\ref{lem:extra} have $3$, $4$, $4$ leaves and $1$, $2$, $2$ branch cells. (For B with $l_1=0$ or $j=0$ the count is smaller: then the base has two leaves, resp.\ $d=M_0$ is a leaf.) In accordance with Theorem~L10, no extremal figure of the form ``$H$ plus one cell'' has $5$ leaves.
\end{enumerate}
\emph{Proof.} (a) By the structure of $T(H)$ (proof of the congruence lemma) the inner row cells
$M_2,\dots,M_{m-3}$ have degree $2$, $M_1$ has degree $2+[l_1\ge1]$, $M_0$ has degree $1+[l_0\ge1]$, and every
arm is a pendant path. So the end of the branch $M_0,a_1,\dots,a_{l_0}$ is exactly one leaf (the tip of $l_0$,
or $M_0$ if $l_0=0$), the arm $l_1$ gives a leaf iff $l_1\ge1$, and symmetrically at the right end.
(b) The first statement is clear. If $d$ is not a leaf, $H\cup c$ has $\nu(H)+1=3+[l_1\ge1]+[r_1\ge1]$ leaves;
Theorem~L10 gives $\nu\le4$, so $l_1r_1=0$. (c) U: $l_1=r_1=0$ and $d=M_j$ is an inner row cell; A: $l_1=0$,
$r_1=1$ and $d$ is an inner cell of $r_0$; B: $l_0=r_1=0$, $l_1\ge1$ (odd in the extremal figures), and $d=M_j$, $2\le j\le m-4$,
is an inner row cell of degree $2$. Apply (a), (b).\hfill$\square$

\medskip\noindent\textbf{The skeleton of extremal figures.} The extremal figures with $13\le n\le72$ share further features of their skeleton: the type of the junctions at the branch cells, the number of turns of each segment, and two vanishing $b_k$; they are listed as (S1)--(S3) in Section~\ref{sec:evidence}. The first two fail for general pairs of equality with at most four leaves, so they depend on the balance of the class numbers.
Pairs of equality with at most four leaves form a class that is closed under the removal of pendant dominoes
and cherries, but it contains many figures outside the family (Section~\ref{sec:evidence}).

\textbf{Conjecture C$'$ (bimonotone pairs).} Let $(S,T)$ be a pair of equality with at most four leaves and with
$b_k=b_{k'}=0$ for two classes, and let $n\ge13$. If $S$ is congruent neither to some $H(t)$ with $m\ge4$ nor to such a figure plus one cell, then
$F(n)-\Psi(S,T)\ge2$. (Computer checks: Section~\ref{sec:evidence}.)

\emph{Reduction.} For $n\ge13$ (for $6\le n\le12$ see the status of Claim~C below; for $n=4,5$ it needs $m=3$), Claim C follows from Conjecture~C$'$ together with
\textbf{Conjecture A}: \emph{every extremal figure with $n\ge13$ has two vanishing $b_k$.}
Indeed, an extremal figure is a pair of equality with $\Psi=F(n)$ (Proposition~E1) and at most four leaves
(Theorem~L10); by Conjecture~A it is bimonotone, and by Conjecture~C$'$ it is $H(t)$ or $H(t)$ plus one
cell; Lemmas~\ref{lem:Hplusone} and \ref{lem:Hplusone23} then give the families U, A, B for $N\ge18$.
Proposition~\ref{prop:G3} proves Conjecture~A whenever the leaves yield two different classes in $Z$, which
covers all extremal figures with $13\le n\le72$ except $71$.

\medskip\noindent\textbf{Status of the classification.}
\begin{itemize}
\item \emph{Proved:} the upper bound; Propositions~P1, E1, E3 and Lemma~E2 (tree, balanced class numbers, minimal $|\iota|$) and the recursive generation of all pairs of equality; the leaf bounds (Corollary~L6, Theorem~L10); for the family: the hull area (Lemma~\ref{lem:Hall}), the exact slack $\Psi-\operatorname{area}=\varsigma$ (Lemma~\ref{lem:Hslack}), the extremality criterion for $H$ and for U, A, B (Proposition~\ref{prop:Hextremal}, Corollary~\ref{cor:Hplus}), the congruence lemma, the lists and counts of the extremal members (Proposition~\ref{prop:Hlists}, Corollaries~\ref{cor:Hcounts}, \ref{cor:UABcounts}) for $n=13$ and $n\ge15$ above the thresholds, and that for $N\ge18$ no other position of an extra cell gives an extremal figure (Lemmas~\ref{lem:Hplusone}, \ref{lem:Hplusone23}); Lemmas~G1, G2, G4, G5 and Proposition~G3.
\item \emph{Supported by computation (Section~\ref{sec:evidence}), not proved:} the threshold $N\ge12$ instead of $N\ge14$ in Lemma~\ref{lem:Hplusone23} and the exact parameters of the readings in case~(iii), the congruence in case~(v) (see also Remark~(3) there for the additional figure at $N=13$); Claim~C for $6\le n\le72$.
\item \emph{Open:} Claim~C (reduced to Conjectures~A and C$'$ above); the apex-sharpness of ``lonely'' leaves (hanging at a cell of degree~$3$ whose other two neighbours are not leaves); $\Psi-\operatorname{area}\ge\nu-6$ for all trees.
\end{itemize}

\medskip\noindent\textbf{Why completeness is hard.} Several natural routes fail: neither a leaf-removal analysis with the exact slack nor a stability analysis of the classical chain of inequalities gives a proof.
\begin{enumerate}[label=(\alph*)]
\item There is no induction inside the class of extremal figures (Figure~\ref{fig:noinduction}): removing a pendant piece usually leaves only an equality pair with unbalanced $a$ (for $n=9,12,15,18$ there are $1,2,3,5$ extremal figures from which no leaf, pendant domino or pendant cherry leaves an extremal figure). The classification therefore has to run through all pairs of equality, of which there are of order $n^3$; Steffanov\'a's description ``a star plus a tub'' is far too small.
\item The classical chain of inequalities (Lemmas~8.5, 8.6 and 8.8) is an equality for every extremal figure, in both colourings and for every spanning tree; but for every spanning tree with at most two leaves of each type its bound coincides with $\Psi$ (Proposition~L5), so it carries no information beyond the potential.
\item Equality in Lemma~8.2 is not confined to double tripods (Figure~\ref{fig:equality}): the half-hexagon path $u_1^ku_2^ku_3^k$, the cross $\pm k\,u_1,\pm k\,u_2$ and the U-shape also attain it ($k\le6$). Hence no stability estimate ``area $\le Q(L)-c\cdot\mathrm{dist}$ from a double tripod'' can hold.
\item For $n=14$ there are $22\,166$ trees, of which $395$ have all three steps tight in both colourings, among them figures that are not of type $H$; only the balance of $a$ singles out the $17$ extremal ones.
\item The naive inequality $\Psi-\operatorname{area}\ge\mathrm{sl}_p$ for every pair and leaf is false (smallest counterexample $n=8$: cells $(0,0,1),(0,1,0),(0,1,1),(0,2,0),(0,2,1),(1,0,0),(1,1,0),(1,2,0)$, leaf $(1,1,0)$, slack $1$, $\mathrm{sl}_p=2$). The leaf bound ``at most $6$ leaves in an equality pair'' does not follow from pendant pieces alone (smallest case $n=16$).
\item Bends between two cells of degree~$2$ occur in about $41\%$ of the equality pairs with $n\le30$, so the straightness of the strips cannot be shown locally.
\end{enumerate}
\begin{figure}[t]\centering
\begin{minipage}[b]{0.31\textwidth}\centering \begin{tikzpicture}[scale=0.42]
\path[fill=gray!12,draw=black,line width=0.3pt] (1.000,0.000) -- (1.500,0.866) -- (0.500,0.866) -- cycle;
\path[fill=gray!32,draw=black,line width=0.3pt] (1.000,0.000) -- (2.000,0.000) -- (1.500,0.866) -- cycle;
\path[fill=gray!12,draw=black,line width=0.3pt] (2.000,0.000) -- (2.500,0.866) -- (1.500,0.866) -- cycle;
\path[fill=gray!32,draw=black,line width=0.3pt] (2.000,0.000) -- (3.000,0.000) -- (2.500,0.866) -- cycle;
\path[fill=gray!12,draw=black,line width=0.3pt] (3.000,0.000) -- (3.500,0.866) -- (2.500,0.866) -- cycle;
\path[fill=gray!32,draw=black,line width=0.3pt] (3.000,0.000) -- (4.000,0.000) -- (3.500,0.866) -- cycle;
\path[fill=gray!12,draw=black,line width=0.3pt] (4.000,0.000) -- (4.500,0.866) -- (3.500,0.866) -- cycle;
\path[fill=gray!32,draw=black,line width=0.3pt] (0.500,0.866) -- (1.500,0.866) -- (1.000,1.732) -- cycle;
\path[fill=gray!32,draw=black,line width=0.3pt] (3.500,0.866) -- (4.500,0.866) -- (4.000,1.732) -- cycle;
\path[draw=black,dashed,line width=0.7pt] (0.500,0.866) -- (1.000,0.000) -- (4.000,0.000) -- (4.500,0.866) -- (4.000,1.732) -- (1.000,1.732) -- cycle;
\end{tikzpicture}\\[1pt]{\scriptsize $n=9$}\end{minipage}\hfill
\begin{minipage}[b]{0.31\textwidth}\centering \begin{tikzpicture}[scale=0.42]
\path[fill=gray!12,draw=black,line width=0.3pt] (1.000,0.000) -- (1.500,0.866) -- (0.500,0.866) -- cycle;
\path[fill=gray!32,draw=black,line width=0.3pt] (1.000,0.000) -- (2.000,0.000) -- (1.500,0.866) -- cycle;
\path[fill=gray!12,draw=black,line width=0.3pt] (2.000,0.000) -- (2.500,0.866) -- (1.500,0.866) -- cycle;
\path[fill=gray!32,draw=black,line width=0.3pt] (1.500,0.866) -- (2.500,0.866) -- (2.000,1.732) -- cycle;
\path[fill=gray!12,draw=black,line width=0.3pt] (2.500,0.866) -- (3.000,1.732) -- (2.000,1.732) -- cycle;
\path[fill=gray!32,draw=black,line width=0.3pt] (2.500,0.866) -- (3.500,0.866) -- (3.000,1.732) -- cycle;
\path[fill=gray!32,draw=black,line width=0.3pt] (2.000,1.732) -- (3.000,1.732) -- (2.500,2.598) -- cycle;
\path[fill=gray!12,draw=black,line width=0.3pt] (3.000,1.732) -- (3.500,2.598) -- (2.500,2.598) -- cycle;
\path[fill=gray!32,draw=black,line width=0.3pt] (2.500,2.598) -- (3.500,2.598) -- (3.000,3.464) -- cycle;
\path[fill=gray!12,draw=black,line width=0.3pt] (3.500,2.598) -- (4.000,3.464) -- (3.000,3.464) -- cycle;
\path[fill=gray!12,draw=black,line width=0.3pt] (3.000,3.464) -- (3.500,4.330) -- (2.500,4.330) -- cycle;
\path[fill=gray!32,draw=black,line width=0.3pt] (3.000,3.464) -- (4.000,3.464) -- (3.500,4.330) -- cycle;
\path[draw=black,dashed,line width=0.7pt] (0.500,0.866) -- (1.000,0.000) -- (2.000,0.000) -- (3.500,0.866) -- (4.000,3.464) -- (3.500,4.330) -- (2.500,4.330) -- cycle;
\end{tikzpicture}\\[1pt]{\scriptsize $n=12$}\end{minipage}\hfill
\begin{minipage}[b]{0.31\textwidth}\centering \begin{tikzpicture}[scale=0.42]
\path[fill=gray!12,draw=black,line width=0.3pt] (1.000,0.000) -- (1.500,0.866) -- (0.500,0.866) -- cycle;
\path[fill=gray!32,draw=black,line width=0.3pt] (1.000,0.000) -- (2.000,0.000) -- (1.500,0.866) -- cycle;
\path[fill=gray!12,draw=black,line width=0.3pt] (2.000,0.000) -- (2.500,0.866) -- (1.500,0.866) -- cycle;
\path[fill=gray!32,draw=black,line width=0.3pt] (2.000,0.000) -- (3.000,0.000) -- (2.500,0.866) -- cycle;
\path[fill=gray!32,draw=black,line width=0.3pt] (1.500,0.866) -- (2.500,0.866) -- (2.000,1.732) -- cycle;
\path[fill=gray!12,draw=black,line width=0.3pt] (2.500,0.866) -- (3.000,1.732) -- (2.000,1.732) -- cycle;
\path[fill=gray!32,draw=black,line width=0.3pt] (2.000,1.732) -- (3.000,1.732) -- (2.500,2.598) -- cycle;
\path[fill=gray!12,draw=black,line width=0.3pt] (3.000,1.732) -- (3.500,2.598) -- (2.500,2.598) -- cycle;
\path[fill=gray!32,draw=black,line width=0.3pt] (2.500,2.598) -- (3.500,2.598) -- (3.000,3.464) -- cycle;
\path[fill=gray!12,draw=black,line width=0.3pt] (3.500,2.598) -- (4.000,3.464) -- (3.000,3.464) -- cycle;
\path[fill=gray!12,draw=black,line width=0.3pt] (3.000,3.464) -- (3.500,4.330) -- (2.500,4.330) -- cycle;
\path[fill=gray!32,draw=black,line width=0.3pt] (3.000,3.464) -- (4.000,3.464) -- (3.500,4.330) -- cycle;
\path[draw=black,dashed,line width=0.7pt] (0.500,0.866) -- (1.000,0.000) -- (3.000,0.000) -- (4.000,3.464) -- (3.500,4.330) -- (2.500,4.330) -- cycle;
\end{tikzpicture}\\[1pt]{\scriptsize $n=12$}\end{minipage}\hfill
\\[6pt]
\begin{minipage}[b]{0.31\textwidth}\centering \begin{tikzpicture}[scale=0.42]
\path[fill=gray!12,draw=black,line width=0.3pt] (1.000,0.000) -- (1.500,0.866) -- (0.500,0.866) -- cycle;
\path[fill=gray!32,draw=black,line width=0.3pt] (1.000,0.000) -- (2.000,0.000) -- (1.500,0.866) -- cycle;
\path[fill=gray!12,draw=black,line width=0.3pt] (2.000,0.000) -- (2.500,0.866) -- (1.500,0.866) -- cycle;
\path[fill=gray!32,draw=black,line width=0.3pt] (2.000,0.000) -- (3.000,0.000) -- (2.500,0.866) -- cycle;
\path[fill=gray!32,draw=black,line width=0.3pt] (1.500,0.866) -- (2.500,0.866) -- (2.000,1.732) -- cycle;
\path[fill=gray!12,draw=black,line width=0.3pt] (2.500,0.866) -- (3.000,1.732) -- (2.000,1.732) -- cycle;
\path[fill=gray!32,draw=black,line width=0.3pt] (2.000,1.732) -- (3.000,1.732) -- (2.500,2.598) -- cycle;
\path[fill=gray!12,draw=black,line width=0.3pt] (3.000,1.732) -- (3.500,2.598) -- (2.500,2.598) -- cycle;
\path[fill=gray!32,draw=black,line width=0.3pt] (2.500,2.598) -- (3.500,2.598) -- (3.000,3.464) -- cycle;
\path[fill=gray!12,draw=black,line width=0.3pt] (3.500,2.598) -- (4.000,3.464) -- (3.000,3.464) -- cycle;
\path[fill=gray!32,draw=black,line width=0.3pt] (3.000,3.464) -- (4.000,3.464) -- (3.500,4.330) -- cycle;
\path[fill=gray!12,draw=black,line width=0.3pt] (4.000,3.464) -- (4.500,4.330) -- (3.500,4.330) -- cycle;
\path[fill=gray!32,draw=black,line width=0.3pt] (4.000,3.464) -- (5.000,3.464) -- (4.500,4.330) -- cycle;
\path[fill=gray!12,draw=black,line width=0.3pt] (3.500,4.330) -- (4.000,5.196) -- (3.000,5.196) -- cycle;
\path[fill=gray!32,draw=black,line width=0.3pt] (3.500,4.330) -- (4.500,4.330) -- (4.000,5.196) -- cycle;
\path[draw=black,dashed,line width=0.7pt] (0.500,0.866) -- (1.000,0.000) -- (3.000,0.000) -- (5.000,3.464) -- (4.000,5.196) -- (3.000,5.196) -- cycle;
\end{tikzpicture}\\[1pt]{\scriptsize $n=15$}\end{minipage}\hfill
\begin{minipage}[b]{0.31\textwidth}\centering \begin{tikzpicture}[scale=0.42]
\path[fill=gray!12,draw=black,line width=0.3pt] (1.000,0.000) -- (1.500,0.866) -- (0.500,0.866) -- cycle;
\path[fill=gray!32,draw=black,line width=0.3pt] (1.000,0.000) -- (2.000,0.000) -- (1.500,0.866) -- cycle;
\path[fill=gray!12,draw=black,line width=0.3pt] (2.000,0.000) -- (2.500,0.866) -- (1.500,0.866) -- cycle;
\path[fill=gray!32,draw=black,line width=0.3pt] (2.000,0.000) -- (3.000,0.000) -- (2.500,0.866) -- cycle;
\path[fill=gray!12,draw=black,line width=0.3pt] (3.000,0.000) -- (3.500,0.866) -- (2.500,0.866) -- cycle;
\path[fill=gray!32,draw=black,line width=0.3pt] (2.500,0.866) -- (3.500,0.866) -- (3.000,1.732) -- cycle;
\path[fill=gray!12,draw=black,line width=0.3pt] (3.500,0.866) -- (4.000,1.732) -- (3.000,1.732) -- cycle;
\path[fill=gray!32,draw=black,line width=0.3pt] (3.000,1.732) -- (4.000,1.732) -- (3.500,2.598) -- cycle;
\path[fill=gray!12,draw=black,line width=0.3pt] (4.000,1.732) -- (4.500,2.598) -- (3.500,2.598) -- cycle;
\path[fill=gray!32,draw=black,line width=0.3pt] (3.500,2.598) -- (4.500,2.598) -- (4.000,3.464) -- cycle;
\path[fill=gray!12,draw=black,line width=0.3pt] (4.500,2.598) -- (5.000,3.464) -- (4.000,3.464) -- cycle;
\path[fill=gray!12,draw=black,line width=0.3pt] (4.000,3.464) -- (4.500,4.330) -- (3.500,4.330) -- cycle;
\path[fill=gray!32,draw=black,line width=0.3pt] (4.000,3.464) -- (5.000,3.464) -- (4.500,4.330) -- cycle;
\path[fill=gray!12,draw=black,line width=0.3pt] (3.500,4.330) -- (4.000,5.196) -- (3.000,5.196) -- cycle;
\path[fill=gray!32,draw=black,line width=0.3pt] (3.500,4.330) -- (4.500,4.330) -- (4.000,5.196) -- cycle;
\path[draw=black,dashed,line width=0.7pt] (0.500,0.866) -- (1.000,0.000) -- (3.000,0.000) -- (5.000,3.464) -- (4.000,5.196) -- (3.000,5.196) -- cycle;
\end{tikzpicture}\\[1pt]{\scriptsize $n=15$}\end{minipage}\hfill
\begin{minipage}[b]{0.31\textwidth}\centering \begin{tikzpicture}[scale=0.42]
\path[fill=gray!12,draw=black,line width=0.3pt] (2.000,0.000) -- (2.500,0.866) -- (1.500,0.866) -- cycle;
\path[fill=gray!32,draw=black,line width=0.3pt] (2.000,0.000) -- (3.000,0.000) -- (2.500,0.866) -- cycle;
\path[fill=gray!12,draw=black,line width=0.3pt] (3.000,0.000) -- (3.500,0.866) -- (2.500,0.866) -- cycle;
\path[fill=gray!32,draw=black,line width=0.3pt] (2.500,0.866) -- (3.500,0.866) -- (3.000,1.732) -- cycle;
\path[fill=gray!12,draw=black,line width=0.3pt] (3.500,0.866) -- (4.000,1.732) -- (3.000,1.732) -- cycle;
\path[fill=gray!32,draw=black,line width=0.3pt] (3.000,1.732) -- (4.000,1.732) -- (3.500,2.598) -- cycle;
\path[fill=gray!12,draw=black,line width=0.3pt] (4.000,1.732) -- (4.500,2.598) -- (3.500,2.598) -- cycle;
\path[fill=gray!32,draw=black,line width=0.3pt] (3.500,2.598) -- (4.500,2.598) -- (4.000,3.464) -- cycle;
\path[fill=gray!12,draw=black,line width=0.3pt] (4.500,2.598) -- (5.000,3.464) -- (4.000,3.464) -- cycle;
\path[fill=gray!12,draw=black,line width=0.3pt] (4.000,3.464) -- (4.500,4.330) -- (3.500,4.330) -- cycle;
\path[fill=gray!32,draw=black,line width=0.3pt] (4.000,3.464) -- (5.000,3.464) -- (4.500,4.330) -- cycle;
\path[fill=gray!12,draw=black,line width=0.3pt] (5.000,3.464) -- (5.500,4.330) -- (4.500,4.330) -- cycle;
\path[fill=gray!32,draw=black,line width=0.3pt] (5.000,3.464) -- (6.000,3.464) -- (5.500,4.330) -- cycle;
\path[fill=gray!12,draw=black,line width=0.3pt] (3.500,4.330) -- (4.000,5.196) -- (3.000,5.196) -- cycle;
\path[fill=gray!32,draw=black,line width=0.3pt] (3.500,4.330) -- (4.500,4.330) -- (4.000,5.196) -- cycle;
\path[draw=black,dashed,line width=0.7pt] (3.000,5.196) -- (1.500,0.866) -- (2.000,0.000) -- (3.000,0.000) -- (6.000,3.464) -- (5.500,4.330) -- (4.000,5.196) -- cycle;
\end{tikzpicture}\\[1pt]{\scriptsize $n=15$}\end{minipage}\hfill

\caption{All extremal polyiamonds with $n=9$, $12$ and $15$ cells (hull dashed) from which no leaf, no pendant domino and no pendant cherry can be removed so as to leave an extremal figure: $1$, $2$ and $3$ figures. There is no induction inside the class of extremal figures (item~(a)).}\label{fig:noinduction}
\bigskip
\begin{minipage}[b]{0.31\textwidth}\centering \begin{tikzpicture}[scale=0.5]
\path[fill=gray!10,draw=black,dashed,line width=0.6pt] (-1.000,1.732) -- (-1.000,-1.732) -- (5.000,-1.732) -- (5.000,1.732) -- cycle;
\draw[line width=1.1pt] (0.000,0.000) -- (4.000,0.000);
\draw[line width=1.1pt] (0.000,0.000) -- (-1.000,-1.732);
\draw[line width=1.1pt] (0.000,0.000) -- (-1.000,1.732);
\draw[line width=1.1pt] (4.000,0.000) -- (5.000,1.732);
\draw[line width=1.1pt] (4.000,0.000) -- (5.000,-1.732);
\end{tikzpicture}\\[1pt]{\scriptsize double tripod, area $48$}\end{minipage}\hfill
\begin{minipage}[b]{0.31\textwidth}\centering \begin{tikzpicture}[scale=0.5]
\path[fill=gray!10,draw=black,dashed,line width=0.6pt] (0.000,0.000) -- (3.000,0.000) -- (4.500,2.598) -- (3.000,5.196) -- cycle;
\draw[line width=1.1pt] (0.000,0.000) -- (3.000,0.000);
\draw[line width=1.1pt] (3.000,0.000) -- (4.500,2.598);
\draw[line width=1.1pt] (4.500,2.598) -- (3.000,5.196);
\end{tikzpicture}\\[1pt]{\scriptsize half-hexagon path, area $27$}\end{minipage}\hfill
\begin{minipage}[b]{0.31\textwidth}\centering \begin{tikzpicture}[scale=0.5]
\path[fill=gray!10,draw=black,dashed,line width=0.6pt] (-3.000,0.000) -- (-1.500,-2.598) -- (3.000,0.000) -- (1.500,2.598) -- cycle;
\draw[line width=1.1pt] (-3.000,0.000) -- (3.000,0.000);
\draw[line width=1.1pt] (-1.500,-2.598) -- (1.500,2.598);
\end{tikzpicture}\\[1pt]{\scriptsize cross, area $36$}\end{minipage}\hfill

\caption{Connected systems of segments (hull dashed) whose hull area equals $Q(L)$, with the areas in cell units: a double tripod with $L=(4,4,4)$; the half-hexagon path $u_1^3u_2^3u_3^3$ with $L=(3,3,3)$; the cross $\pm3u_1,\pm3u_2$ with $L=(6,6,0)$. Equality in Lemma~8.2 is therefore not confined to double tripods (item~(c)).}\label{fig:equality}
\end{figure}

\emph{Computer verification:} see Section~\ref{sec:evidence}.

\section{Other cells: regular polygons}\label{sec:kgons}
Throughout, a \emph{$k$-polyomino} is a connected, edge-to-edge union of $n$ regular
$k$-gons of side~$1$ with pairwise disjoint interiors. Let $M_k(n)$ denote the maximum area
of its convex hull, measured in units of the area $A_k=\frac k4\cot\frac\pi k$ of one cell.
Put $\rho=\frac12\cot\frac\pi k$ (apothem), $R=\frac1{2\sin(\pi/k)}$ (circumradius) and $s=n-1$.
The cases $k=4$ (Bezdek--Bra\ss--Harborth, Section~\ref{sec:segments}) and $k=6$
(Gaur, Section~\ref{sec:hex}) are solved exactly; $k=3$ is discussed in
Section~\ref{sec:iamond}.

\emph{Literature.} $k$-polyominoes were introduced and counted in M.~Koch and S.~Kurz \cite{KK06} (a version with H.~Harborth
as coauthor exists as a manuscript). Their Lemma~1 says: two $k$-gons attached to two
edges of a third one overlap unless the two edges are at least $\lceil k/6\rceil$ steps
apart (counted as the discrete angle between the centres); the counts $a_k(n)$ are tabulated
for $k\le 50$ and small~$n$. Their final section states that apart from $k=4$ (and $k=6$ in the
manuscript version) the maximum area of the convex hull is open. The only further paper on
convex hulls of such arrangements we know of treats the \emph{minimum} (\cite{HJ91}, Section~\ref{sec:min}). We are not aware of any results on $M_k(n)$ for $k\ne3,4,6$.

The last chapter of the thesis conjectures that for $k\ge6$ the extremal arrangements
look like the boundary of a semicircle. The results below show that this is right only in a
limiting sense: for fixed even~$k$ and $n\to\infty$ there are asymptotically optimal arrangements
whose centres run along \emph{half of a regular $k$-gon} (part~(b) of the Theorem below; whether all asymptotically optimal
arrangements do so is open). For odd $k$ the analogue is conjecturally a zigzag following half of a
regular $2k$-gon. For $k=6$ this is the
``path with three straight runs'' of Gaur. Semicircles appear as $k\to\infty$, and for
$n=\frac k2+1$ ($k=8,10,12$; see ``Small cases'' below), where the optimum is the arc of cells turning by $2\pi/k$ at every cell (for smaller $n$ and larger $k$ the optimal arcs turn by more).

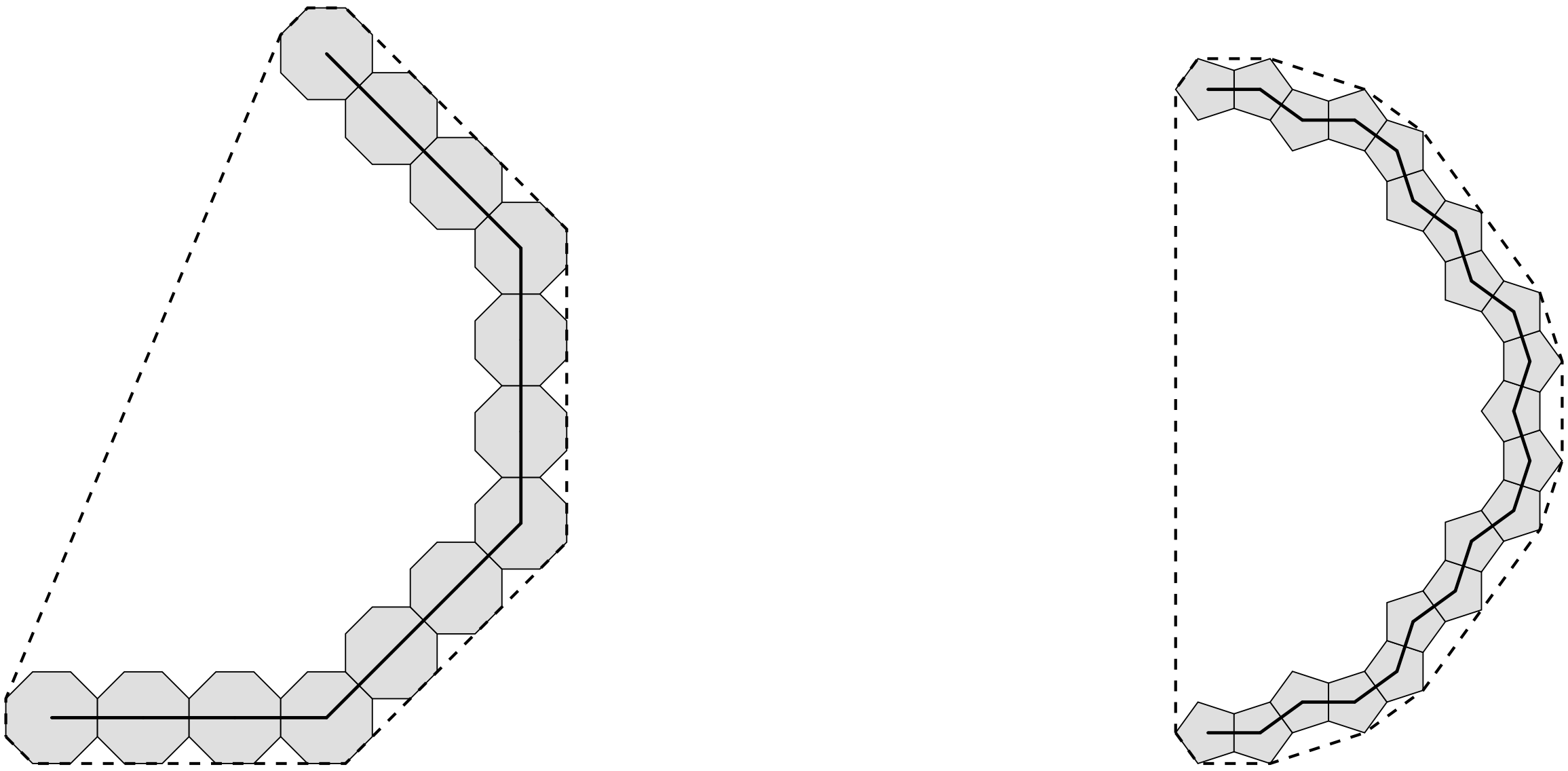
\begin{figure}[htbp]\centering
\begin{tikzpicture}[scale=0.37]
\path[fill=gray!25,draw=black,line width=0.35pt] (1.2071,0.5000) -- (0.5000,1.2071) -- (-0.5000,1.2071) -- (-1.2071,0.5000) -- (-1.2071,-0.5000) -- (-0.5000,-1.2071) -- (0.5000,-1.2071) -- (1.2071,-0.5000) -- cycle;
\path[fill=gray!25,draw=black,line width=0.35pt] (3.6213,0.5000) -- (2.9142,1.2071) -- (1.9142,1.2071) -- (1.2071,0.5000) -- (1.2071,-0.5000) -- (1.9142,-1.2071) -- (2.9142,-1.2071) -- (3.6213,-0.5000) -- cycle;
\path[fill=gray!25,draw=black,line width=0.35pt] (6.0355,0.5000) -- (5.3284,1.2071) -- (4.3284,1.2071) -- (3.6213,0.5000) -- (3.6213,-0.5000) -- (4.3284,-1.2071) -- (5.3284,-1.2071) -- (6.0355,-0.5000) -- cycle;
\path[fill=gray!25,draw=black,line width=0.35pt] (8.4497,0.5000) -- (7.7426,1.2071) -- (6.7426,1.2071) -- (6.0355,0.5000) -- (6.0355,-0.5000) -- (6.7426,-1.2071) -- (7.7426,-1.2071) -- (8.4497,-0.5000) -- cycle;
\path[fill=gray!25,draw=black,line width=0.35pt] (10.1569,2.2071) -- (9.4497,2.9142) -- (8.4497,2.9142) -- (7.7426,2.2071) -- (7.7426,1.2071) -- (8.4497,0.5000) -- (9.4497,0.5000) -- (10.1569,1.2071) -- cycle;
\path[fill=gray!25,draw=black,line width=0.35pt] (11.8640,3.9142) -- (11.1569,4.6213) -- (10.1569,4.6213) -- (9.4497,3.9142) -- (9.4497,2.9142) -- (10.1569,2.2071) -- (11.1569,2.2071) -- (11.8640,2.9142) -- cycle;
\path[fill=gray!25,draw=black,line width=0.35pt] (13.5711,5.6213) -- (12.8640,6.3284) -- (11.8640,6.3284) -- (11.1569,5.6213) -- (11.1569,4.6213) -- (11.8640,3.9142) -- (12.8640,3.9142) -- (13.5711,4.6213) -- cycle;
\path[fill=gray!25,draw=black,line width=0.35pt] (13.5711,8.0355) -- (12.8640,8.7426) -- (11.8640,8.7426) -- (11.1569,8.0355) -- (11.1569,7.0355) -- (11.8640,6.3284) -- (12.8640,6.3284) -- (13.5711,7.0355) -- cycle;
\path[fill=gray!25,draw=black,line width=0.35pt] (13.5711,10.4497) -- (12.8640,11.1569) -- (11.8640,11.1569) -- (11.1569,10.4497) -- (11.1569,9.4497) -- (11.8640,8.7426) -- (12.8640,8.7426) -- (13.5711,9.4497) -- cycle;
\path[fill=gray!25,draw=black,line width=0.35pt] (13.5711,12.8640) -- (12.8640,13.5711) -- (11.8640,13.5711) -- (11.1569,12.8640) -- (11.1569,11.8640) -- (11.8640,11.1569) -- (12.8640,11.1569) -- (13.5711,11.8640) -- cycle;
\path[fill=gray!25,draw=black,line width=0.35pt] (11.8640,14.5711) -- (11.1569,15.2782) -- (10.1569,15.2782) -- (9.4497,14.5711) -- (9.4497,13.5711) -- (10.1569,12.8640) -- (11.1569,12.8640) -- (11.8640,13.5711) -- cycle;
\path[fill=gray!25,draw=black,line width=0.35pt] (10.1569,16.2782) -- (9.4497,16.9853) -- (8.4497,16.9853) -- (7.7426,16.2782) -- (7.7426,15.2782) -- (8.4497,14.5711) -- (9.4497,14.5711) -- (10.1569,15.2782) -- cycle;
\path[fill=gray!25,draw=black,line width=0.35pt] (8.4497,17.9853) -- (7.7426,18.6924) -- (6.7426,18.6924) -- (6.0355,17.9853) -- (6.0355,16.9853) -- (6.7426,16.2782) -- (7.7426,16.2782) -- (8.4497,16.9853) -- cycle;
\draw[line width=0.9pt] (0.0000,0.0000) -- (2.4142,0.0000) -- (4.8284,0.0000) -- (7.2426,0.0000) -- (8.9497,1.7071) -- (10.6569,3.4142) -- (12.3640,5.1213) -- (12.3640,7.5355) -- (12.3640,9.9497) -- (12.3640,12.3640) -- (10.6569,14.0711) -- (8.9497,15.7782) -- (7.2426,17.4853);
\fill (0.0000,0.0000) circle (1.1pt);
\fill (2.4142,0.0000) circle (1.1pt);
\fill (4.8284,0.0000) circle (1.1pt);
\fill (7.2426,0.0000) circle (1.1pt);
\fill (8.9497,1.7071) circle (1.1pt);
\fill (10.6569,3.4142) circle (1.1pt);
\fill (12.3640,5.1213) circle (1.1pt);
\fill (12.3640,7.5355) circle (1.1pt);
\fill (12.3640,9.9497) circle (1.1pt);
\fill (12.3640,12.3640) circle (1.1pt);
\fill (10.6569,14.0711) circle (1.1pt);
\fill (8.9497,15.7782) circle (1.1pt);
\fill (7.2426,17.4853) circle (1.1pt);
\path[draw=black,dashed,line width=0.8pt] (-1.2071,-0.5000) -- (-0.5000,-1.2071) -- (7.7426,-1.2071) -- (13.5711,4.6213) -- (13.5711,12.8640) -- (7.7426,18.6924) -- (6.7426,18.6924) -- (6.0355,17.9853) -- (-1.2071,0.5000) -- cycle;
\end{tikzpicture}\hfill
\begin{tikzpicture}[scale=0.37]
\path[fill=gray!25,draw=black,line width=0.35pt] (0.6882,0.5000) -- (-0.2629,0.8090) -- (-0.8507,0.0000) -- (-0.2629,-0.8090) -- (0.6882,-0.5000) -- cycle;
\path[fill=gray!25,draw=black,line width=0.35pt] (0.6882,-0.5000) -- (1.6392,-0.8090) -- (2.2270,-0.0000) -- (1.6392,0.8090) -- (0.6882,0.5000) -- cycle;
\path[fill=gray!25,draw=black,line width=0.35pt] (3.1781,1.3090) -- (2.2270,1.6180) -- (1.6392,0.8090) -- (2.2270,0.0000) -- (3.1781,0.3090) -- cycle;
\path[fill=gray!25,draw=black,line width=0.35pt] (3.1781,0.3090) -- (4.1291,0.0000) -- (4.7169,0.8090) -- (4.1291,1.6180) -- (3.1781,1.3090) -- cycle;
\path[fill=gray!25,draw=black,line width=0.35pt] (5.6680,2.1180) -- (4.7169,2.4271) -- (4.1291,1.6180) -- (4.7169,0.8090) -- (5.6680,1.1180) -- cycle;
\path[fill=gray!25,draw=black,line width=0.35pt] (4.7169,2.4271) -- (5.6680,2.1180) -- (6.2558,2.9271) -- (5.6680,3.7361) -- (4.7169,3.4271) -- cycle;
\path[fill=gray!25,draw=black,line width=0.35pt] (7.2068,4.2361) -- (6.2558,4.5451) -- (5.6680,3.7361) -- (6.2558,2.9271) -- (7.2068,3.2361) -- cycle;
\path[fill=gray!25,draw=black,line width=0.35pt] (6.2558,4.5451) -- (7.2068,4.2361) -- (7.7946,5.0451) -- (7.2068,5.8541) -- (6.2558,5.5451) -- cycle;
\path[fill=gray!25,draw=black,line width=0.35pt] (8.7457,6.3541) -- (7.7946,6.6631) -- (7.2068,5.8541) -- (7.7946,5.0451) -- (8.7457,5.3541) -- cycle;
\path[fill=gray!25,draw=black,line width=0.35pt] (7.7946,6.6631) -- (8.7457,6.3541) -- (9.3335,7.1631) -- (8.7457,7.9721) -- (7.7946,7.6631) -- cycle;
\path[fill=gray!25,draw=black,line width=0.35pt] (8.7457,8.9721) -- (7.7946,9.2812) -- (7.2068,8.4721) -- (7.7946,7.6631) -- (8.7457,7.9721) -- cycle;
\path[fill=gray!25,draw=black,line width=0.35pt] (7.7946,9.2812) -- (8.7457,8.9721) -- (9.3335,9.7812) -- (8.7457,10.5902) -- (7.7946,10.2812) -- cycle;
\path[fill=gray!25,draw=black,line width=0.35pt] (8.7457,11.5902) -- (7.7946,11.8992) -- (7.2068,11.0902) -- (7.7946,10.2812) -- (8.7457,10.5902) -- cycle;
\path[fill=gray!25,draw=black,line width=0.35pt] (6.2558,11.3992) -- (7.2068,11.0902) -- (7.7946,11.8992) -- (7.2068,12.7082) -- (6.2558,12.3992) -- cycle;
\path[fill=gray!25,draw=black,line width=0.35pt] (7.2068,13.7082) -- (6.2558,14.0172) -- (5.6680,13.2082) -- (6.2558,12.3992) -- (7.2068,12.7082) -- cycle;
\path[fill=gray!25,draw=black,line width=0.35pt] (4.7169,13.5172) -- (5.6680,13.2082) -- (6.2558,14.0172) -- (5.6680,14.8262) -- (4.7169,14.5172) -- cycle;
\path[fill=gray!25,draw=black,line width=0.35pt] (5.6680,15.8262) -- (4.7169,16.1353) -- (4.1291,15.3262) -- (4.7169,14.5172) -- (5.6680,14.8262) -- cycle;
\path[fill=gray!25,draw=black,line width=0.35pt] (3.1781,15.6353) -- (4.1291,15.3262) -- (4.7169,16.1353) -- (4.1291,16.9443) -- (3.1781,16.6353) -- cycle;
\path[fill=gray!25,draw=black,line width=0.35pt] (3.1781,16.6353) -- (2.2270,16.9443) -- (1.6392,16.1353) -- (2.2270,15.3262) -- (3.1781,15.6353) -- cycle;
\path[fill=gray!25,draw=black,line width=0.35pt] (0.6882,16.4443) -- (1.6392,16.1353) -- (2.2270,16.9443) -- (1.6392,17.7533) -- (0.6882,17.4443) -- cycle;
\path[fill=gray!25,draw=black,line width=0.35pt] (0.6882,17.4443) -- (-0.2629,17.7533) -- (-0.8507,16.9443) -- (-0.2629,16.1353) -- (0.6882,16.4443) -- cycle;
\draw[line width=0.9pt] (0.0000,0.0000) -- (1.3764,0.0000) -- (2.4899,0.8090) -- (3.8663,0.8090) -- (4.9798,1.6180) -- (5.4051,2.9271) -- (6.5186,3.7361) -- (6.9440,5.0451) -- (8.0575,5.8541) -- (8.4828,7.1631) -- (8.0575,8.4721) -- (8.4828,9.7812) -- (8.0575,11.0902) -- (6.9440,11.8992) -- (6.5186,13.2082) -- (5.4051,14.0172) -- (4.9798,15.3262) -- (3.8663,16.1353) -- (2.4899,16.1353) -- (1.3764,16.9443) -- (0.0000,16.9443);
\fill (0.0000,0.0000) circle (1.1pt);
\fill (1.3764,0.0000) circle (1.1pt);
\fill (2.4899,0.8090) circle (1.1pt);
\fill (3.8663,0.8090) circle (1.1pt);
\fill (4.9798,1.6180) circle (1.1pt);
\fill (5.4051,2.9271) circle (1.1pt);
\fill (6.5186,3.7361) circle (1.1pt);
\fill (6.9440,5.0451) circle (1.1pt);
\fill (8.0575,5.8541) circle (1.1pt);
\fill (8.4828,7.1631) circle (1.1pt);
\fill (8.0575,8.4721) circle (1.1pt);
\fill (8.4828,9.7812) circle (1.1pt);
\fill (8.0575,11.0902) circle (1.1pt);
\fill (6.9440,11.8992) circle (1.1pt);
\fill (6.5186,13.2082) circle (1.1pt);
\fill (5.4051,14.0172) circle (1.1pt);
\fill (4.9798,15.3262) circle (1.1pt);
\fill (3.8663,16.1353) circle (1.1pt);
\fill (2.4899,16.1353) circle (1.1pt);
\fill (1.3764,16.9443) circle (1.1pt);
\fill (0.0000,16.9443) circle (1.1pt);
\path[draw=black,dashed,line width=0.8pt] (-0.8507,0.0000) -- (-0.2629,-0.8090) -- (1.6392,-0.8090) -- (4.1291,0.0000) -- (5.6680,1.1180) -- (8.7457,5.3541) -- (9.3335,7.1631) -- (9.3335,9.7812) -- (8.7457,11.5902) -- (5.6680,15.8262) -- (4.1291,16.9443) -- (1.6392,17.7533) -- (-0.2629,17.7533) -- (-0.8507,16.9443) -- cycle;
\end{tikzpicture}

\caption{The constructions for the lower bounds. Left: $k=8$, four straight runs of $3$ steps
following half of a regular octagon ($13$ cells). Right: $k=5$, five zigzag sides of $4$ steps
following half of a regular decagon ($21$ cells). Solid: the path of the cell centres; dashed:
the convex hull.}\label{fig:kgons}
\end{figure}

\textbf{Theorem.} Let
\[\gamma_k=\frac{2\cot^2(\pi/k)}{k^2}\ (k\text{ even}),\qquad
\gamma_k=\frac{\cot(\pi/k)\cot(\pi/2k)}{k^2}\ (k\text{ odd}).\]
(a) For all $k\ge3$ and $n\ge1$:\quad $M_k(n)\le\gamma_k\,s^2+\frac{4}{k\sin(\pi/k)}\,s
+\frac{\pi}{k\sin(\pi/k)\cos(\pi/k)}$.\\
(b) For even $k\ge4$ and $n\ge\frac k2$:\quad $M_k(n)\ge\gamma_k\,(n-\tfrac k2)^2$. Hence
$M_k(n)=\gamma_k n^2+O(n)$.\\
(c) For odd $k\ge5$ and $n\ge 2k$:\quad $M_k(n)\ge\cos^2(\tfrac{\pi}{2k})\,\gamma_k\,(n-2k)^2$.

For $k=4$ and $k=6$ the constant $\gamma_k$ is $\frac18$ and $\frac16$, in accordance
with the exact results. Numerically, $\gamma_8=0.18214$, $\gamma_{10}=0.18944$,
$\gamma_{12}=0.19345$, and for odd $k$ the bounds in (c) and (a) are $0.15326/0.16944$
($k=5$), $0.17648/0.18567$ ($k=7$), $0.18657/0.19237$ ($k=9$). Both bounds tend to
$2/\pi^2\approx0.20264$ as $k\to\infty$, which is the value for a semicircular arc of
length $2\rho\,s$ (Tilli's bound $L^2/(2\pi)$, Section~\ref{sec:segments}).

\emph{Proof of (a).} Let $C$ be the set of centres and fix a spanning tree of the adjacency
graph; its $s$ edges are vectors of length $2\rho$ along the outer normals of the cells.
\begin{enumerate}[label=(\roman*)]
\item \emph{Tree lemma.} If $x_0,\dots,x_s$ are the vertices of a tree with edge vectors
$e_1,\dots,e_s$, then $\operatorname{area}\operatorname{conv}\{x_i\}\le\frac12\sum_{i<j}
|\det(e_i,e_j)|$. This is Theorem~1.4 of Gori \cite{Gori07} for $d=2$ and Lemma~7 of Gaur's preprint \cite{Gaur26}, whose proof (with Lemma~6 there)
uses nothing about the hexagonal lattice and carries over verbatim.
In short: order the vertices so that each $x_j$ has its parent $x_{p(j)}$ earlier; the values
of $\det(e_j,\cdot)$ on $x_0,\dots,x_{j-1}$ lie in an interval of length
$\le\sum_{i<j}|\det(e_j,e_i)|$, and adding the point $x_{p(j)}+e_j$ to a convex set
containing $x_{p(j)}$ increases its area by at most half the width of the set in the
direction $\det(e_j,\cdot)$.
\item \emph{Directions.} Each tree edge is parallel to one of $\mu$ lines with angles
$\pi p/\mu$, $p=0,\dots,\mu-1$, where $\mu=k/2$ for even~$k$ and $\mu=k$ for odd~$k$ (for odd $k$
the two orientations of cells have outer normals at the even resp.\ odd multiples of
$\pi/k$). If $N_p$ edges are parallel to line~$p$, (i) gives
$\operatorname{area}\operatorname{conv}C\le 2\rho^2\sum_{p<q}N_pN_q\,|\sin\frac{\pi(p-q)}\mu|
=\rho^2N^{\top}SN$ with the circulant matrix $S_{pq}=|\sin\frac{\pi(p-q)}\mu|$.
\item \emph{Maximum of the quadratic form.} The eigenvalues of $S$ are
$\lambda_r=\sum_{d=0}^{\mu-1}\sin\frac{\pi d}\mu\cos\frac{2\pi rd}\mu$. Using
$\sum_{d=0}^{\mu-1}\sin(d\theta)=\cot\frac\theta2$ for $\theta=\frac{(2j+1)\pi}\mu$, $j\in\mathbb Z$ one gets
$\lambda_r=\frac12\bigl(\cot\frac{(2r+1)\pi}{2\mu}-\cot\frac{(2r-1)\pi}{2\mu}\bigr)$, so
$\lambda_0=\cot\frac\pi{2\mu}$ (eigenvector $(1,\dots,1)$) and $\lambda_r<0$ for
$1\le r\le \mu-1$, as $\cot$ is decreasing on $(0,\pi)$. Writing $N=\frac s\mu\mathbf 1+\xi$ with
$\sum \xi_p=0$ gives $N^{\top}SN=\frac{s^2}{\mu}\cot\frac\pi{2\mu}+\xi^{\top}S\xi\le\frac{s^2}\mu\cot\frac\pi{2\mu}$.
\item \emph{Perimeter.} By Cauchy's formula the perimeter of $\operatorname{conv}C$ is
$\int_0^\pi w(\theta)\,d\theta$, and each width $w(\theta)$ is at most the sum of the
lengths of the projections of the tree edges; hence the perimeter is at most
$2\cdot 2\rho s$.
\item The union of the cells lies in $\operatorname{conv}C+B(0,R)$, whose area is
$\operatorname{area}\operatorname{conv}C+R\cdot\mathrm{per}+\pi R^2$ (Steiner). Inserting
(ii)--(iv) and dividing by $A_k$ gives (a). \hfill$\square$
\end{enumerate}

\emph{Proof of (b).} (Figure~\ref{fig:kgons} shows the constructions of (b) and (c).) Let $k$ be even. Then all cells are translates of one $k$-gon $P_0$
(the reflection of $P_0$ in an edge is a translate), and two translates $c+P_0$, $c'+P_0$ have
disjoint interiors if and only if $|\langle c'-c,u\rangle|\ge2\rho$ for some unit outer normal
$u$ of $P_0$. Measure angles in units of $2\pi/k$, so that the step directions (outer
normals) are the integers. Consider a path of cells whose steps have non-decreasing
directions $\theta_1\le\dots\le\theta_s$, consecutive ones differing by $0$ or $1$, with
$\theta_s-\theta_1\le\frac k2-1$. Take cells $i<j$, let $\alpha\le\beta$ be the extreme
directions among the steps $i+1,\dots,j$; every integer in $[\alpha,\beta]$ occurs among
them. If $\beta-\alpha\le k/4$ put $\eta=\alpha$; otherwise choose an integer
$\eta\in[\beta-\frac k4,\alpha+\frac k4]$, an interval of length $\ge1$ inside
$[\alpha,\beta]$. All steps between the two cells make an angle $\le\pi/2$ with $u_\eta$,
and one of them equals $2\rho\,u_\eta$, so $\langle c_j-c_i,u_\eta\rangle\ge2\rho$: the
path is a $k$-polyomino. Taking $\frac k2$ runs of $\ell$ steps in the directions
$0,1,\dots,\frac k2-1$, the centres span half of a regular $k$-gon of side $2\rho\ell$, whose
area is $\frac{k}{8}(2\rho\ell)^2\cot\frac\pi k$; with $s=\frac k2\ell$ this is $\gamma_kA_k\,s^2$.
For general $n\ge\frac k2$ take $\ell=\lfloor\frac{n-1}{k/2}\rfloor$, so that $\frac k2\ell\ge n-\frac k2$,
and lengthen the first run by the remaining steps; this does not shrink the hull. \hfill$\square$

\emph{Proof of (c).} Let $k\ge5$ be odd and measure directions in units of $\pi/k$.
Cells of the two orientations are $c+P_0$ and $c-P_0$; a step from a cell of the first
(second) kind has an even (odd) direction. Two cells of different kinds, $c+P_0$ and
$c'-P_0$, have disjoint interiors iff $\langle c'-c,u\rangle\ge2\rho$ for an outer normal $u$ of
$P_0$; two cells of the same kind iff $|\langle c'-c,w\rangle|\ge \rho+R$ for some direction
$w\in\frac\pi k\mathbb Z$. Use the \emph{zigzag chain}: $k$ sides, side $t$ consisting
of $2\ell$ steps alternating between the directions $t$ and $t+1$ (starting with $t+1$ for odd
$t$), so consecutive directions always differ by~$1$. The pairs of steps of side $t$ add up
to vectors of length $4\rho\cos\frac\pi{2k}$ in direction $t+\frac12$, so the centres at the
ends of the pairs span half of a regular $2k$-gon of side $4\rho\ell\cos\frac\pi{2k}$;
with $s=2k\ell$ its area is $\cos^2(\frac\pi{2k})\gamma_kA_k s^2$. Disjointness: for cells $i<j$,
$j\ge i+2$, let $\alpha\le\beta$ be the extreme directions of the steps between them; again
every integer of $[\alpha,\beta]$ occurs. If $\beta-\alpha\le k/2$ take $\eta$ = the
direction of step $i+1$ (different kinds) or $\eta=\alpha$ (same kind); otherwise, if
$\beta-\alpha\le k-2$, take $\eta$ in $[\beta-\frac k2,\alpha+\frac k2]$ (length $\ge2$, so
an integer of each parity is available). All steps then have non-negative projection on
$u_\eta$, step $\eta$ contributes $2\rho$; for different kinds $\eta$ is chosen with the
parity of cell~$i$, and for the same kind a neighbouring step (direction $\eta\pm1$) adds
$2\rho\cos\frac\pi k$, and $2\rho(1+\cos\frac\pi k)\ge \rho+R$. Finally let $\beta-\alpha\ge k-1$. Side $t$ uses only the directions $t,t+1$, and all
directions lie in $\{0,\dots,k\}$. Hence the sides $\alpha+1,\dots,\beta-2$, at least
$\beta-\alpha-2\ge k-3\ge2$ of them, lie completely between the two cells. Every step between the two cells has an angle of at most $\frac\pi2$
with the direction $\frac{\alpha+\beta}2$, and the steps of two central ones among these sides, at least $4$ steps,
have an angle of at most $\frac{3\pi}{2k}$ with it. Therefore
$|c_j-c_i|\ge8\rho\cos\frac{3\pi}{2k}>2R$, and the cells are disjoint.
For general $n\ge2k$ take $\ell=\lfloor\frac{n-1}{2k}\rfloor$, so that $2k\ell\ge n-2k$, and extend the
first side backwards by the remaining alternating steps. (For $n=2k$ the claim is trivial.)
\hfill$\square$

\textbf{Conjecture.} For odd $k\ge5$, $M_k(n)=\cos^2(\frac\pi{2k})\gamma_k n^2+O(n)$, i.e.\
the zigzag is asymptotically optimal and the bound (a) is not sharp. (For $k=3$ the
same formula gives $\frac1{12}$.)

\emph{Small cases.} Table~\ref{tab:kgons} gives $M_k(n)$ for small $k$ and $n$ (computational values, Section~\ref{sec:evidence}). In every
case of the table an extremal arrangement is a path of cells (for $k=8$, $n=4$ there is also a cell with
three neighbours). For $n\le\frac k2+1$ ($k$ even) and $n\le k+1$ ($k$ odd) it is a
\emph{convex arc}: all turns have the same sign. The arc with all turns minimal
($\frac{2\pi}k$ resp.\ $\frac\pi k$) is the unique optimum for $n=\frac k2+1$ ($k=8,10,12$)
resp.\ $n=k+1$ ($k=5,7$); for small $n$ and larger $k$ the optimal arcs turn by more.
Beyond this range straight runs ($k$
even) resp.\ zigzags ($k$ odd) appear, as in the constructions above.

\begin{table}[htbp]\centering\small\setlength{\tabcolsep}{4pt}
\caption{The maximum hull area $M_k(n)$ of a $k$-polyomino with $n$ cells, in units of the cell area ($^*$: two extremal arrangements; otherwise the extremal arrangement is unique).}\label{tab:kgons}
\begin{tabular}{c|cccccccc}
$k\backslash n$&3&4&5&6&7&8&9&10\\\hline
5&3.9597&5.8541&7.9193&10.7082&13.3262&16.5623&20.0748&23.8636\\
7&3.8764&5.6878$^*$&8.1286&10.9187&13.9027&17.4298&20.8014&\\
8&3.8410&5.7249$^*$&8.0355&10.6997&13.7907&17.1317&20.8995&\\
9&3.8731&5.8543&8.2846&10.9166&14.1050&17.8284&&\\
10&3.9271&5.9451&8.3249&11.0666&14.2554&17.7825&&\\
11&3.9158&5.9368&8.3230&11.0177&14.2582&&&\\
12&3.8600&5.8704&8.2751&11.0741&14.1842&&&\\
13&3.9204&5.9578&8.3516&11.1128$^*$&14.3608&&&\\
14&3.9302&5.9574&8.3885&11.1943&14.4498&&&\\
16&3.9029&5.9195&8.3534&11.1567&&&&\\
\end{tabular}
\end{table}

\section{Minimum convex hulls}\label{sec:min}
\emph{Squares and triangles.} For polyominoes and polyiamonds the minimum area of the
convex hull is $n$, attained exactly by the convex animals (rectangles, resp.\ convex
polyiamonds, which are hexagons with sides along the lattice, possibly degenerate). In the notation of F\"ulep and Sieben \cite{FS10} these are the polyiamonds $T^d_{a,b,c}$ with $d^2-a^2-b^2-c^2$ cells and perimeter $3d-a-b-c$; they are exactly the polyiamonds to which no cell can be added without increasing the site perimeter (their Proposition~2.3).
Counting them is elementary for squares (Lemma~4.1 of Part~I) and is discussed for triangles by
V.~Steffanov\'a \cite{Steff14}, Section~3.1. For $k\ne3,4,6$ the question is open; Koch and Kurz \cite{KK06} state that, apart from
Harborth and J\"ager \cite{HJ91}, no results on the minimum are known. (We know \cite{HJ91} only through its zbMATH review and the citations in Harborth--Koch--Kurz and Koch--Kurz.)

\emph{Hexagons.} For polyhexes Steffanov\'a (Theorem~21, Section~3.1.3 of the thesis) states the upper bound $n+\frac n6$, justified by the remark that in a line of hexagons each added cell contributes at most $\frac16$. That justification is not correct (the straight chain has area $n+\frac{n-1}3$), but the bound itself holds: the strip of two adjacent rows of hexagons is a lattice hexagon with $L=n$ and has area exactly $n+\frac n6$ for $n\ge2$ (Lemma~10.4 below). For $2\le n\le6$ this equals the minimum; for $n\ge7$ it is not sharp. She leaves the polyhex case open; it is solved here, and the answer
depends on an arithmetic condition.

Theorem~A below shows $6(\operatorname{area}\operatorname{conv}P-n)\ge\lambda(n):=\lceil\sqrt{12n-3}\,\rceil-3$, with equality exactly for lattice hexagons of lattice perimeter $\lambda(n)$; the Corollary states the consequence for $A(n)$. The subsection on the arithmetic of lattice hexagons decides by a ternary quadratic form when such hexagons exist; the next one proves Theorem~A and describes the polyhexes one step above the bound (Theorem~B); the third counts the minimizers (Theorem~C).

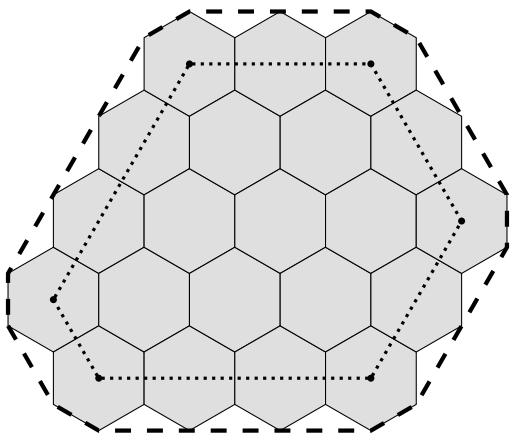
\begin{figure}[htbp]\centering
\begin{tikzpicture}[scale=0.6]
\path[fill=gray!25,draw=black,line width=0.2pt] (1.0000,1.1547) -- (0.5000,1.4434) -- (-0.0000,1.1547) -- (0.0000,0.5774) -- (0.5000,0.2887) -- (1.0000,0.5774) -- cycle;
\path[fill=gray!25,draw=black,line width=0.2pt] (1.5000,2.0207) -- (1.0000,2.3094) -- (0.5000,2.0207) -- (0.5000,1.4434) -- (1.0000,1.1547) -- (1.5000,1.4434) -- cycle;
\path[fill=gray!25,draw=black,line width=0.2pt] (2.0000,2.8868) -- (1.5000,3.1754) -- (1.0000,2.8868) -- (1.0000,2.3094) -- (1.5000,2.0207) -- (2.0000,2.3094) -- cycle;
\path[fill=gray!25,draw=black,line width=0.2pt] (2.5000,3.7528) -- (2.0000,4.0415) -- (1.5000,3.7528) -- (1.5000,3.1754) -- (2.0000,2.8868) -- (2.5000,3.1754) -- cycle;
\path[fill=gray!25,draw=black,line width=0.2pt] (1.5000,0.2887) -- (1.0000,0.5774) -- (0.5000,0.2887) -- (0.5000,-0.2887) -- (1.0000,-0.5774) -- (1.5000,-0.2887) -- cycle;
\path[fill=gray!25,draw=black,line width=0.2pt] (2.0000,1.1547) -- (1.5000,1.4434) -- (1.0000,1.1547) -- (1.0000,0.5774) -- (1.5000,0.2887) -- (2.0000,0.5774) -- cycle;
\path[fill=gray!25,draw=black,line width=0.2pt] (2.5000,2.0207) -- (2.0000,2.3094) -- (1.5000,2.0207) -- (1.5000,1.4434) -- (2.0000,1.1547) -- (2.5000,1.4434) -- cycle;
\path[fill=gray!25,draw=black,line width=0.2pt] (3.0000,2.8868) -- (2.5000,3.1754) -- (2.0000,2.8868) -- (2.0000,2.3094) -- (2.5000,2.0207) -- (3.0000,2.3094) -- cycle;
\path[fill=gray!25,draw=black,line width=0.2pt] (3.5000,3.7528) -- (3.0000,4.0415) -- (2.5000,3.7528) -- (2.5000,3.1754) -- (3.0000,2.8868) -- (3.5000,3.1754) -- cycle;
\path[fill=gray!25,draw=black,line width=0.2pt] (2.5000,0.2887) -- (2.0000,0.5774) -- (1.5000,0.2887) -- (1.5000,-0.2887) -- (2.0000,-0.5774) -- (2.5000,-0.2887) -- cycle;
\path[fill=gray!25,draw=black,line width=0.2pt] (3.0000,1.1547) -- (2.5000,1.4434) -- (2.0000,1.1547) -- (2.0000,0.5774) -- (2.5000,0.2887) -- (3.0000,0.5774) -- cycle;
\path[fill=gray!25,draw=black,line width=0.2pt] (3.5000,2.0207) -- (3.0000,2.3094) -- (2.5000,2.0207) -- (2.5000,1.4434) -- (3.0000,1.1547) -- (3.5000,1.4434) -- cycle;
\path[fill=gray!25,draw=black,line width=0.2pt] (4.0000,2.8868) -- (3.5000,3.1754) -- (3.0000,2.8868) -- (3.0000,2.3094) -- (3.5000,2.0207) -- (4.0000,2.3094) -- cycle;
\path[fill=gray!25,draw=black,line width=0.2pt] (4.5000,3.7528) -- (4.0000,4.0415) -- (3.5000,3.7528) -- (3.5000,3.1754) -- (4.0000,2.8868) -- (4.5000,3.1754) -- cycle;
\path[fill=gray!25,draw=black,line width=0.2pt] (3.5000,0.2887) -- (3.0000,0.5774) -- (2.5000,0.2887) -- (2.5000,-0.2887) -- (3.0000,-0.5774) -- (3.5000,-0.2887) -- cycle;
\path[fill=gray!25,draw=black,line width=0.2pt] (4.0000,1.1547) -- (3.5000,1.4434) -- (3.0000,1.1547) -- (3.0000,0.5774) -- (3.5000,0.2887) -- (4.0000,0.5774) -- cycle;
\path[fill=gray!25,draw=black,line width=0.2pt] (4.5000,2.0207) -- (4.0000,2.3094) -- (3.5000,2.0207) -- (3.5000,1.4434) -- (4.0000,1.1547) -- (4.5000,1.4434) -- cycle;
\path[fill=gray!25,draw=black,line width=0.2pt] (5.0000,2.8868) -- (4.5000,3.1754) -- (4.0000,2.8868) -- (4.0000,2.3094) -- (4.5000,2.0207) -- (5.0000,2.3094) -- cycle;
\path[fill=gray!25,draw=black,line width=0.2pt] (4.5000,0.2887) -- (4.0000,0.5774) -- (3.5000,0.2887) -- (3.5000,-0.2887) -- (4.0000,-0.5774) -- (4.5000,-0.2887) -- cycle;
\path[fill=gray!25,draw=black,line width=0.2pt] (5.0000,1.1547) -- (4.5000,1.4434) -- (4.0000,1.1547) -- (4.0000,0.5774) -- (4.5000,0.2887) -- (5.0000,0.5774) -- cycle;
\path[fill=gray!25,draw=black,line width=0.2pt] (5.5000,2.0207) -- (5.0000,2.3094) -- (4.5000,2.0207) -- (4.5000,1.4434) -- (5.0000,1.1547) -- (5.5000,1.4434) -- cycle;
\path[draw=black,densely dotted,line width=0.6pt] (0.5000,0.8660) -- (1.0000,0.0000) -- (4.0000,0.0000) -- (5.0000,1.7321) -- (4.0000,3.4641) -- (2.0000,3.4641) -- cycle;
\fill (0.5000,0.8660) circle (1.1pt);
\fill (1.0000,0.0000) circle (1.1pt);
\fill (4.0000,0.0000) circle (1.1pt);
\fill (5.0000,1.7321) circle (1.1pt);
\fill (4.0000,3.4641) circle (1.1pt);
\fill (2.0000,3.4641) circle (1.1pt);
\path[draw=black,dashed,line width=0.8pt] (0.0000,0.5774) -- (0.5000,-0.2887) -- (1.0000,-0.5774) -- (4.0000,-0.5774) -- (4.5000,-0.2887) -- (5.5000,1.4434) -- (5.5000,2.0207) -- (4.5000,3.7528) -- (4.0000,4.0415) -- (2.0000,4.0415) -- (1.5000,3.7528) -- (-0.0000,1.1547) -- cycle;
\end{tikzpicture}

\caption{The lattice hexagon with $s=6$, $(x,y,z)=(1,2,2)$: $n=28-1-3-3=21$ cells. The polygon $Q$ through the cell centres (dotted) has the side lengths $x,s-x-y,y,s-y-z,z,s-z-x=1,3,2,2,2,3$, so $L=13$ and $p=2L+6=32=p_{\min}(21)$. The convex hull (dashed) has area $21+\frac{13}6$.}\label{fig:latthex}
\end{figure}

\emph{Notation.} Areas are measured in units of one cell; $p(P)$ is the number
of boundary edges of a polyhex $P$, and $p_{\min}(n)=2\lceil\sqrt{12n-3}\,\rceil$ is the
minimum perimeter of an $n$-hex, due to Harary and Harborth \cite{HH76}, cited after Koch--Kurz. A proof
with constructions is given by W.~Yang \cite{Yang02}; see also Malen, Rold\'an and
Toal\'a-Enr\'iquez \cite{MRT23}, whose Corollary~1.9 gives
$P_{6,3}(n)=2\lceil\sqrt{12n-3}\,\rceil$ for the minimum perimeter in the hexagonal case, by a
proof of its own for all $\{p,q\}$ with $(p-2)(q-2)\ge4$ (Euclidean formulas of Harary
and Harborth as a corollary). The bound $p(P)\ge p_{\min}(n)$ holds also for polyhexes with holes (hole edges counted), and polyhexes of minimum perimeter have no holes (\cite{MRT23}, Theorem~1.8 and Corollary~5.6). Let $\Lambda$ be the triangular lattice of
cell centres (nearest distance $1$). A \emph{lattice hexagon} is a polyhex whose set of
centres is $\Lambda\cap Q$ for a convex lattice polygon $Q$ all of whose edges are parallel to
the three nearest-neighbour directions (equivalently: a triangle of side $s$ with corner
triangles of sides $x,y,z$ cut off, $x+y,y+z,z+x\le s$; the straight chain is the degenerate
case). For such a polyhex let $L=3s-x-y-z$ be the lattice perimeter of $Q$ (a degenerate
$Q$ counted twice); then
\[ n=\tbinom{s+2}{2}-\tbinom{x+1}{2}-\tbinom{y+1}{2}-\tbinom{z+1}{2},\qquad p=2L+6. \]
Figure~\ref{fig:latthex} shows the lattice hexagon with $s=6$ and $(x,y,z)=(1,2,2)$.

\emph{A perimeter bound.} Every polyhex $P$ with $n$ cells satisfies $\operatorname{area}\operatorname{conv}P\ge n+\frac{p(P)-6}{12}$, with equality if and only if $P$ is a lattice hexagon; the proof, by an argument at the reflex boundary vertices, is in Section~\ref{sec:perimeter}. The results below use instead the exact identity of Theorem~A.

Let $p_T(n)$ be the least perimeter of a lattice hexagon with $n$ cells, so
$p_T(n)\ge p_{\min}(n)$.

\textbf{Corollary} (of Theorem~A below)\textbf{.} Let $A(n)$ be the minimum area of the convex hull of an $n$-hex.
\begin{itemize}
\item[(a)] If $p_T(n)=p_{\min}(n)$, then $A(n)=n+\frac{p_{\min}(n)-6}{12}$, and the polyhexes
attaining it are exactly the lattice hexagons with perimeter $p_{\min}(n)$. In particular
they have minimum perimeter.
\item[(b)] If $p_T(n)=p_{\min}(n)+2$, then $A(n)=n+\frac{p_{\min}(n)-4}{12}$, attained by the
lattice hexagons with perimeter $p_{\min}(n)+2$, which do \emph{not} have minimum perimeter.
\end{itemize}
\emph{Proof.} By Theorem~A below (which does not use the Corollary), $6(\operatorname{area}\operatorname{conv}P-n)$ is an integer $\ge\lambda(n)=\frac{p_{\min}(n)-6}2$ for every $n$-hex $P$, with equality if and only if $P$ is a lattice hexagon with $L=\lambda(n)$, i.e.\ with $p=p_{\min}(n)$; and every lattice hexagon has $6(\operatorname{area}-n)=L=\frac{p-6}2$. This gives (a). In (b) equality is impossible, so $6(A(n)-n)\ge\lambda(n)+1=\frac{p_{\min}(n)-4}2$, which the lattice hexagons with
$p=p_{\min}(n)+2$ attain.\hfill$\square$

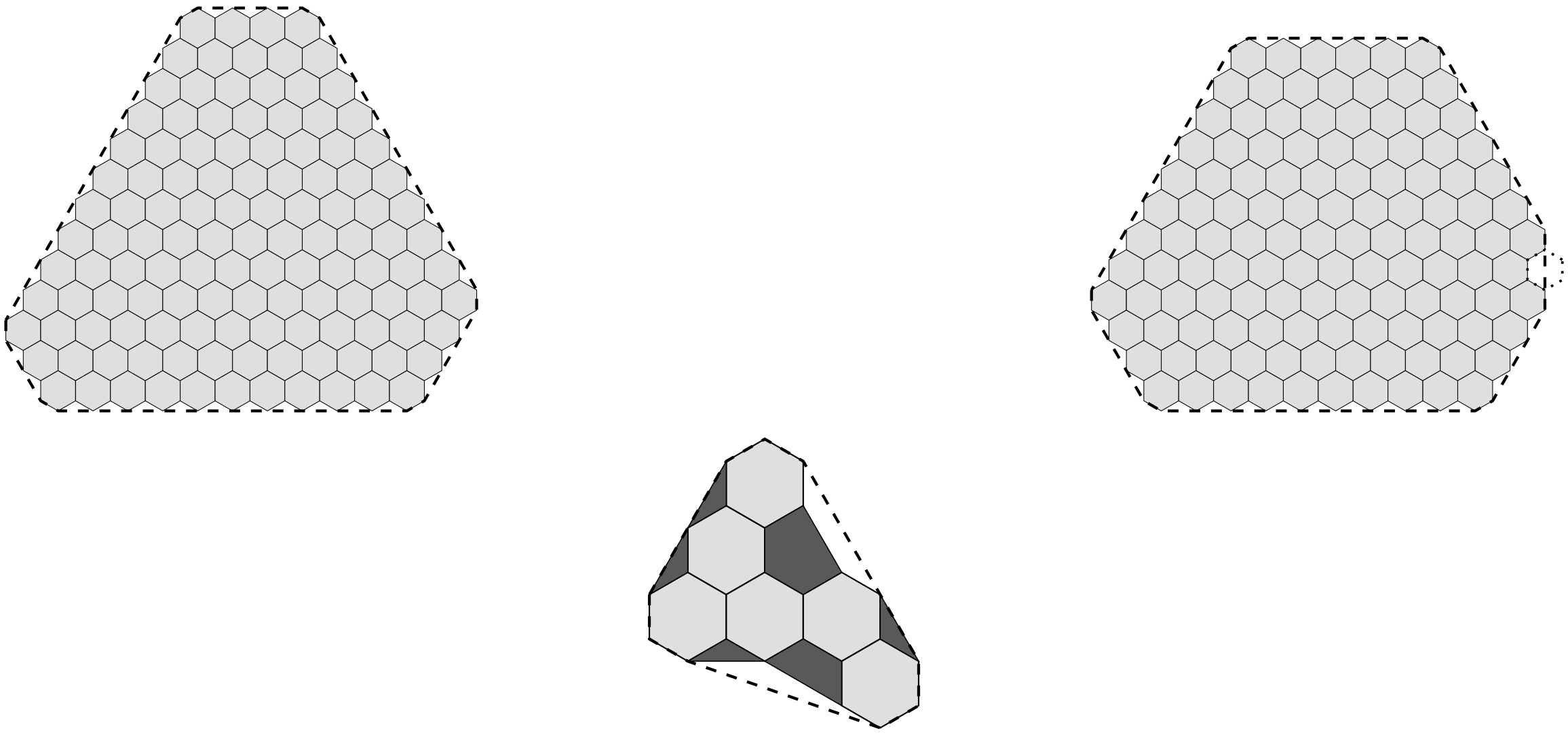
\begin{figure}[htbp]\centering
\begin{tikzpicture}[scale=0.34]
\path[fill=gray!25,draw=black,line width=0.2pt] (1.5000,2.0207) -- (1.0000,2.3094) -- (0.5000,2.0207) -- (0.5000,1.4434) -- (1.0000,1.1547) -- (1.5000,1.4434) -- cycle;
\path[fill=gray!25,draw=black,line width=0.2pt] (2.0000,2.8868) -- (1.5000,3.1754) -- (1.0000,2.8868) -- (1.0000,2.3094) -- (1.5000,2.0207) -- (2.0000,2.3094) -- cycle;
\path[fill=gray!25,draw=black,line width=0.2pt] (2.5000,3.7528) -- (2.0000,4.0415) -- (1.5000,3.7528) -- (1.5000,3.1754) -- (2.0000,2.8868) -- (2.5000,3.1754) -- cycle;
\path[fill=gray!25,draw=black,line width=0.2pt] (3.0000,4.6188) -- (2.5000,4.9075) -- (2.0000,4.6188) -- (2.0000,4.0415) -- (2.5000,3.7528) -- (3.0000,4.0415) -- cycle;
\path[fill=gray!25,draw=black,line width=0.2pt] (3.5000,5.4848) -- (3.0000,5.7735) -- (2.5000,5.4848) -- (2.5000,4.9075) -- (3.0000,4.6188) -- (3.5000,4.9075) -- cycle;
\path[fill=gray!25,draw=black,line width=0.2pt] (4.0000,6.3509) -- (3.5000,6.6395) -- (3.0000,6.3509) -- (3.0000,5.7735) -- (3.5000,5.4848) -- (4.0000,5.7735) -- cycle;
\path[fill=gray!25,draw=black,line width=0.2pt] (4.5000,7.2169) -- (4.0000,7.5056) -- (3.5000,7.2169) -- (3.5000,6.6395) -- (4.0000,6.3509) -- (4.5000,6.6395) -- cycle;
\path[fill=gray!25,draw=black,line width=0.2pt] (5.0000,8.0829) -- (4.5000,8.3716) -- (4.0000,8.0829) -- (4.0000,7.5056) -- (4.5000,7.2169) -- (5.0000,7.5056) -- cycle;
\path[fill=gray!25,draw=black,line width=0.2pt] (5.5000,8.9489) -- (5.0000,9.2376) -- (4.5000,8.9489) -- (4.5000,8.3716) -- (5.0000,8.0829) -- (5.5000,8.3716) -- cycle;
\path[fill=gray!25,draw=black,line width=0.2pt] (6.0000,9.8150) -- (5.5000,10.1036) -- (5.0000,9.8150) -- (5.0000,9.2376) -- (5.5000,8.9489) -- (6.0000,9.2376) -- cycle;
\path[fill=gray!25,draw=black,line width=0.2pt] (6.5000,10.6810) -- (6.0000,10.9697) -- (5.5000,10.6810) -- (5.5000,10.1036) -- (6.0000,9.8150) -- (6.5000,10.1036) -- cycle;
\path[fill=gray!25,draw=black,line width=0.2pt] (2.0000,1.1547) -- (1.5000,1.4434) -- (1.0000,1.1547) -- (1.0000,0.5774) -- (1.5000,0.2887) -- (2.0000,0.5774) -- cycle;
\path[fill=gray!25,draw=black,line width=0.2pt] (2.5000,2.0207) -- (2.0000,2.3094) -- (1.5000,2.0207) -- (1.5000,1.4434) -- (2.0000,1.1547) -- (2.5000,1.4434) -- cycle;
\path[fill=gray!25,draw=black,line width=0.2pt] (3.0000,2.8868) -- (2.5000,3.1754) -- (2.0000,2.8868) -- (2.0000,2.3094) -- (2.5000,2.0207) -- (3.0000,2.3094) -- cycle;
\path[fill=gray!25,draw=black,line width=0.2pt] (3.5000,3.7528) -- (3.0000,4.0415) -- (2.5000,3.7528) -- (2.5000,3.1754) -- (3.0000,2.8868) -- (3.5000,3.1754) -- cycle;
\path[fill=gray!25,draw=black,line width=0.2pt] (4.0000,4.6188) -- (3.5000,4.9075) -- (3.0000,4.6188) -- (3.0000,4.0415) -- (3.5000,3.7528) -- (4.0000,4.0415) -- cycle;
\path[fill=gray!25,draw=black,line width=0.2pt] (4.5000,5.4848) -- (4.0000,5.7735) -- (3.5000,5.4848) -- (3.5000,4.9075) -- (4.0000,4.6188) -- (4.5000,4.9075) -- cycle;
\path[fill=gray!25,draw=black,line width=0.2pt] (5.0000,6.3509) -- (4.5000,6.6395) -- (4.0000,6.3509) -- (4.0000,5.7735) -- (4.5000,5.4848) -- (5.0000,5.7735) -- cycle;
\path[fill=gray!25,draw=black,line width=0.2pt] (5.5000,7.2169) -- (5.0000,7.5056) -- (4.5000,7.2169) -- (4.5000,6.6395) -- (5.0000,6.3509) -- (5.5000,6.6395) -- cycle;
\path[fill=gray!25,draw=black,line width=0.2pt] (6.0000,8.0829) -- (5.5000,8.3716) -- (5.0000,8.0829) -- (5.0000,7.5056) -- (5.5000,7.2169) -- (6.0000,7.5056) -- cycle;
\path[fill=gray!25,draw=black,line width=0.2pt] (6.5000,8.9489) -- (6.0000,9.2376) -- (5.5000,8.9489) -- (5.5000,8.3716) -- (6.0000,8.0829) -- (6.5000,8.3716) -- cycle;
\path[fill=gray!25,draw=black,line width=0.2pt] (7.0000,9.8150) -- (6.5000,10.1036) -- (6.0000,9.8150) -- (6.0000,9.2376) -- (6.5000,8.9489) -- (7.0000,9.2376) -- cycle;
\path[fill=gray!25,draw=black,line width=0.2pt] (7.5000,10.6810) -- (7.0000,10.9697) -- (6.5000,10.6810) -- (6.5000,10.1036) -- (7.0000,9.8150) -- (7.5000,10.1036) -- cycle;
\path[fill=gray!25,draw=black,line width=0.2pt] (2.5000,0.2887) -- (2.0000,0.5774) -- (1.5000,0.2887) -- (1.5000,-0.2887) -- (2.0000,-0.5774) -- (2.5000,-0.2887) -- cycle;
\path[fill=gray!25,draw=black,line width=0.2pt] (3.0000,1.1547) -- (2.5000,1.4434) -- (2.0000,1.1547) -- (2.0000,0.5774) -- (2.5000,0.2887) -- (3.0000,0.5774) -- cycle;
\path[fill=gray!25,draw=black,line width=0.2pt] (3.5000,2.0207) -- (3.0000,2.3094) -- (2.5000,2.0207) -- (2.5000,1.4434) -- (3.0000,1.1547) -- (3.5000,1.4434) -- cycle;
\path[fill=gray!25,draw=black,line width=0.2pt] (4.0000,2.8868) -- (3.5000,3.1754) -- (3.0000,2.8868) -- (3.0000,2.3094) -- (3.5000,2.0207) -- (4.0000,2.3094) -- cycle;
\path[fill=gray!25,draw=black,line width=0.2pt] (4.5000,3.7528) -- (4.0000,4.0415) -- (3.5000,3.7528) -- (3.5000,3.1754) -- (4.0000,2.8868) -- (4.5000,3.1754) -- cycle;
\path[fill=gray!25,draw=black,line width=0.2pt] (5.0000,4.6188) -- (4.5000,4.9075) -- (4.0000,4.6188) -- (4.0000,4.0415) -- (4.5000,3.7528) -- (5.0000,4.0415) -- cycle;
\path[fill=gray!25,draw=black,line width=0.2pt] (5.5000,5.4848) -- (5.0000,5.7735) -- (4.5000,5.4848) -- (4.5000,4.9075) -- (5.0000,4.6188) -- (5.5000,4.9075) -- cycle;
\path[fill=gray!25,draw=black,line width=0.2pt] (6.0000,6.3509) -- (5.5000,6.6395) -- (5.0000,6.3509) -- (5.0000,5.7735) -- (5.5000,5.4848) -- (6.0000,5.7735) -- cycle;
\path[fill=gray!25,draw=black,line width=0.2pt] (6.5000,7.2169) -- (6.0000,7.5056) -- (5.5000,7.2169) -- (5.5000,6.6395) -- (6.0000,6.3509) -- (6.5000,6.6395) -- cycle;
\path[fill=gray!25,draw=black,line width=0.2pt] (7.0000,8.0829) -- (6.5000,8.3716) -- (6.0000,8.0829) -- (6.0000,7.5056) -- (6.5000,7.2169) -- (7.0000,7.5056) -- cycle;
\path[fill=gray!25,draw=black,line width=0.2pt] (7.5000,8.9489) -- (7.0000,9.2376) -- (6.5000,8.9489) -- (6.5000,8.3716) -- (7.0000,8.0829) -- (7.5000,8.3716) -- cycle;
\path[fill=gray!25,draw=black,line width=0.2pt] (8.0000,9.8150) -- (7.5000,10.1036) -- (7.0000,9.8150) -- (7.0000,9.2376) -- (7.5000,8.9489) -- (8.0000,9.2376) -- cycle;
\path[fill=gray!25,draw=black,line width=0.2pt] (8.5000,10.6810) -- (8.0000,10.9697) -- (7.5000,10.6810) -- (7.5000,10.1036) -- (8.0000,9.8150) -- (8.5000,10.1036) -- cycle;
\path[fill=gray!25,draw=black,line width=0.2pt] (3.5000,0.2887) -- (3.0000,0.5774) -- (2.5000,0.2887) -- (2.5000,-0.2887) -- (3.0000,-0.5774) -- (3.5000,-0.2887) -- cycle;
\path[fill=gray!25,draw=black,line width=0.2pt] (4.0000,1.1547) -- (3.5000,1.4434) -- (3.0000,1.1547) -- (3.0000,0.5774) -- (3.5000,0.2887) -- (4.0000,0.5774) -- cycle;
\path[fill=gray!25,draw=black,line width=0.2pt] (4.5000,2.0207) -- (4.0000,2.3094) -- (3.5000,2.0207) -- (3.5000,1.4434) -- (4.0000,1.1547) -- (4.5000,1.4434) -- cycle;
\path[fill=gray!25,draw=black,line width=0.2pt] (5.0000,2.8868) -- (4.5000,3.1754) -- (4.0000,2.8868) -- (4.0000,2.3094) -- (4.5000,2.0207) -- (5.0000,2.3094) -- cycle;
\path[fill=gray!25,draw=black,line width=0.2pt] (5.5000,3.7528) -- (5.0000,4.0415) -- (4.5000,3.7528) -- (4.5000,3.1754) -- (5.0000,2.8868) -- (5.5000,3.1754) -- cycle;
\path[fill=gray!25,draw=black,line width=0.2pt] (6.0000,4.6188) -- (5.5000,4.9075) -- (5.0000,4.6188) -- (5.0000,4.0415) -- (5.5000,3.7528) -- (6.0000,4.0415) -- cycle;
\path[fill=gray!25,draw=black,line width=0.2pt] (6.5000,5.4848) -- (6.0000,5.7735) -- (5.5000,5.4848) -- (5.5000,4.9075) -- (6.0000,4.6188) -- (6.5000,4.9075) -- cycle;
\path[fill=gray!25,draw=black,line width=0.2pt] (7.0000,6.3509) -- (6.5000,6.6395) -- (6.0000,6.3509) -- (6.0000,5.7735) -- (6.5000,5.4848) -- (7.0000,5.7735) -- cycle;
\path[fill=gray!25,draw=black,line width=0.2pt] (7.5000,7.2169) -- (7.0000,7.5056) -- (6.5000,7.2169) -- (6.5000,6.6395) -- (7.0000,6.3509) -- (7.5000,6.6395) -- cycle;
\path[fill=gray!25,draw=black,line width=0.2pt] (8.0000,8.0829) -- (7.5000,8.3716) -- (7.0000,8.0829) -- (7.0000,7.5056) -- (7.5000,7.2169) -- (8.0000,7.5056) -- cycle;
\path[fill=gray!25,draw=black,line width=0.2pt] (8.5000,8.9489) -- (8.0000,9.2376) -- (7.5000,8.9489) -- (7.5000,8.3716) -- (8.0000,8.0829) -- (8.5000,8.3716) -- cycle;
\path[fill=gray!25,draw=black,line width=0.2pt] (9.0000,9.8150) -- (8.5000,10.1036) -- (8.0000,9.8150) -- (8.0000,9.2376) -- (8.5000,8.9489) -- (9.0000,9.2376) -- cycle;
\path[fill=gray!25,draw=black,line width=0.2pt] (9.5000,10.6810) -- (9.0000,10.9697) -- (8.5000,10.6810) -- (8.5000,10.1036) -- (9.0000,9.8150) -- (9.5000,10.1036) -- cycle;
\path[fill=gray!25,draw=black,line width=0.2pt] (4.5000,0.2887) -- (4.0000,0.5774) -- (3.5000,0.2887) -- (3.5000,-0.2887) -- (4.0000,-0.5774) -- (4.5000,-0.2887) -- cycle;
\path[fill=gray!25,draw=black,line width=0.2pt] (5.0000,1.1547) -- (4.5000,1.4434) -- (4.0000,1.1547) -- (4.0000,0.5774) -- (4.5000,0.2887) -- (5.0000,0.5774) -- cycle;
\path[fill=gray!25,draw=black,line width=0.2pt] (5.5000,2.0207) -- (5.0000,2.3094) -- (4.5000,2.0207) -- (4.5000,1.4434) -- (5.0000,1.1547) -- (5.5000,1.4434) -- cycle;
\path[fill=gray!25,draw=black,line width=0.2pt] (6.0000,2.8868) -- (5.5000,3.1754) -- (5.0000,2.8868) -- (5.0000,2.3094) -- (5.5000,2.0207) -- (6.0000,2.3094) -- cycle;
\path[fill=gray!25,draw=black,line width=0.2pt] (6.5000,3.7528) -- (6.0000,4.0415) -- (5.5000,3.7528) -- (5.5000,3.1754) -- (6.0000,2.8868) -- (6.5000,3.1754) -- cycle;
\path[fill=gray!25,draw=black,line width=0.2pt] (7.0000,4.6188) -- (6.5000,4.9075) -- (6.0000,4.6188) -- (6.0000,4.0415) -- (6.5000,3.7528) -- (7.0000,4.0415) -- cycle;
\path[fill=gray!25,draw=black,line width=0.2pt] (7.5000,5.4848) -- (7.0000,5.7735) -- (6.5000,5.4848) -- (6.5000,4.9075) -- (7.0000,4.6188) -- (7.5000,4.9075) -- cycle;
\path[fill=gray!25,draw=black,line width=0.2pt] (8.0000,6.3509) -- (7.5000,6.6395) -- (7.0000,6.3509) -- (7.0000,5.7735) -- (7.5000,5.4848) -- (8.0000,5.7735) -- cycle;
\path[fill=gray!25,draw=black,line width=0.2pt] (8.5000,7.2169) -- (8.0000,7.5056) -- (7.5000,7.2169) -- (7.5000,6.6395) -- (8.0000,6.3509) -- (8.5000,6.6395) -- cycle;
\path[fill=gray!25,draw=black,line width=0.2pt] (9.0000,8.0829) -- (8.5000,8.3716) -- (8.0000,8.0829) -- (8.0000,7.5056) -- (8.5000,7.2169) -- (9.0000,7.5056) -- cycle;
\path[fill=gray!25,draw=black,line width=0.2pt] (9.5000,8.9489) -- (9.0000,9.2376) -- (8.5000,8.9489) -- (8.5000,8.3716) -- (9.0000,8.0829) -- (9.5000,8.3716) -- cycle;
\path[fill=gray!25,draw=black,line width=0.2pt] (10.0000,9.8150) -- (9.5000,10.1036) -- (9.0000,9.8150) -- (9.0000,9.2376) -- (9.5000,8.9489) -- (10.0000,9.2376) -- cycle;
\path[fill=gray!25,draw=black,line width=0.2pt] (5.5000,0.2887) -- (5.0000,0.5774) -- (4.5000,0.2887) -- (4.5000,-0.2887) -- (5.0000,-0.5774) -- (5.5000,-0.2887) -- cycle;
\path[fill=gray!25,draw=black,line width=0.2pt] (6.0000,1.1547) -- (5.5000,1.4434) -- (5.0000,1.1547) -- (5.0000,0.5774) -- (5.5000,0.2887) -- (6.0000,0.5774) -- cycle;
\path[fill=gray!25,draw=black,line width=0.2pt] (6.5000,2.0207) -- (6.0000,2.3094) -- (5.5000,2.0207) -- (5.5000,1.4434) -- (6.0000,1.1547) -- (6.5000,1.4434) -- cycle;
\path[fill=gray!25,draw=black,line width=0.2pt] (7.0000,2.8868) -- (6.5000,3.1754) -- (6.0000,2.8868) -- (6.0000,2.3094) -- (6.5000,2.0207) -- (7.0000,2.3094) -- cycle;
\path[fill=gray!25,draw=black,line width=0.2pt] (7.5000,3.7528) -- (7.0000,4.0415) -- (6.5000,3.7528) -- (6.5000,3.1754) -- (7.0000,2.8868) -- (7.5000,3.1754) -- cycle;
\path[fill=gray!25,draw=black,line width=0.2pt] (8.0000,4.6188) -- (7.5000,4.9075) -- (7.0000,4.6188) -- (7.0000,4.0415) -- (7.5000,3.7528) -- (8.0000,4.0415) -- cycle;
\path[fill=gray!25,draw=black,line width=0.2pt] (8.5000,5.4848) -- (8.0000,5.7735) -- (7.5000,5.4848) -- (7.5000,4.9075) -- (8.0000,4.6188) -- (8.5000,4.9075) -- cycle;
\path[fill=gray!25,draw=black,line width=0.2pt] (9.0000,6.3509) -- (8.5000,6.6395) -- (8.0000,6.3509) -- (8.0000,5.7735) -- (8.5000,5.4848) -- (9.0000,5.7735) -- cycle;
\path[fill=gray!25,draw=black,line width=0.2pt] (9.5000,7.2169) -- (9.0000,7.5056) -- (8.5000,7.2169) -- (8.5000,6.6395) -- (9.0000,6.3509) -- (9.5000,6.6395) -- cycle;
\path[fill=gray!25,draw=black,line width=0.2pt] (10.0000,8.0829) -- (9.5000,8.3716) -- (9.0000,8.0829) -- (9.0000,7.5056) -- (9.5000,7.2169) -- (10.0000,7.5056) -- cycle;
\path[fill=gray!25,draw=black,line width=0.2pt] (10.5000,8.9489) -- (10.0000,9.2376) -- (9.5000,8.9489) -- (9.5000,8.3716) -- (10.0000,8.0829) -- (10.5000,8.3716) -- cycle;
\path[fill=gray!25,draw=black,line width=0.2pt] (6.5000,0.2887) -- (6.0000,0.5774) -- (5.5000,0.2887) -- (5.5000,-0.2887) -- (6.0000,-0.5774) -- (6.5000,-0.2887) -- cycle;
\path[fill=gray!25,draw=black,line width=0.2pt] (7.0000,1.1547) -- (6.5000,1.4434) -- (6.0000,1.1547) -- (6.0000,0.5774) -- (6.5000,0.2887) -- (7.0000,0.5774) -- cycle;
\path[fill=gray!25,draw=black,line width=0.2pt] (7.5000,2.0207) -- (7.0000,2.3094) -- (6.5000,2.0207) -- (6.5000,1.4434) -- (7.0000,1.1547) -- (7.5000,1.4434) -- cycle;
\path[fill=gray!25,draw=black,line width=0.2pt] (8.0000,2.8868) -- (7.5000,3.1754) -- (7.0000,2.8868) -- (7.0000,2.3094) -- (7.5000,2.0207) -- (8.0000,2.3094) -- cycle;
\path[fill=gray!25,draw=black,line width=0.2pt] (8.5000,3.7528) -- (8.0000,4.0415) -- (7.5000,3.7528) -- (7.5000,3.1754) -- (8.0000,2.8868) -- (8.5000,3.1754) -- cycle;
\path[fill=gray!25,draw=black,line width=0.2pt] (9.0000,4.6188) -- (8.5000,4.9075) -- (8.0000,4.6188) -- (8.0000,4.0415) -- (8.5000,3.7528) -- (9.0000,4.0415) -- cycle;
\path[fill=gray!25,draw=black,line width=0.2pt] (9.5000,5.4848) -- (9.0000,5.7735) -- (8.5000,5.4848) -- (8.5000,4.9075) -- (9.0000,4.6188) -- (9.5000,4.9075) -- cycle;
\path[fill=gray!25,draw=black,line width=0.2pt] (10.0000,6.3509) -- (9.5000,6.6395) -- (9.0000,6.3509) -- (9.0000,5.7735) -- (9.5000,5.4848) -- (10.0000,5.7735) -- cycle;
\path[fill=gray!25,draw=black,line width=0.2pt] (10.5000,7.2169) -- (10.0000,7.5056) -- (9.5000,7.2169) -- (9.5000,6.6395) -- (10.0000,6.3509) -- (10.5000,6.6395) -- cycle;
\path[fill=gray!25,draw=black,line width=0.2pt] (11.0000,8.0829) -- (10.5000,8.3716) -- (10.0000,8.0829) -- (10.0000,7.5056) -- (10.5000,7.2169) -- (11.0000,7.5056) -- cycle;
\path[fill=gray!25,draw=black,line width=0.2pt] (7.5000,0.2887) -- (7.0000,0.5774) -- (6.5000,0.2887) -- (6.5000,-0.2887) -- (7.0000,-0.5774) -- (7.5000,-0.2887) -- cycle;
\path[fill=gray!25,draw=black,line width=0.2pt] (8.0000,1.1547) -- (7.5000,1.4434) -- (7.0000,1.1547) -- (7.0000,0.5774) -- (7.5000,0.2887) -- (8.0000,0.5774) -- cycle;
\path[fill=gray!25,draw=black,line width=0.2pt] (8.5000,2.0207) -- (8.0000,2.3094) -- (7.5000,2.0207) -- (7.5000,1.4434) -- (8.0000,1.1547) -- (8.5000,1.4434) -- cycle;
\path[fill=gray!25,draw=black,line width=0.2pt] (9.0000,2.8868) -- (8.5000,3.1754) -- (8.0000,2.8868) -- (8.0000,2.3094) -- (8.5000,2.0207) -- (9.0000,2.3094) -- cycle;
\path[fill=gray!25,draw=black,line width=0.2pt] (9.5000,3.7528) -- (9.0000,4.0415) -- (8.5000,3.7528) -- (8.5000,3.1754) -- (9.0000,2.8868) -- (9.5000,3.1754) -- cycle;
\path[fill=gray!25,draw=black,line width=0.2pt] (10.0000,4.6188) -- (9.5000,4.9075) -- (9.0000,4.6188) -- (9.0000,4.0415) -- (9.5000,3.7528) -- (10.0000,4.0415) -- cycle;
\path[fill=gray!25,draw=black,line width=0.2pt] (10.5000,5.4848) -- (10.0000,5.7735) -- (9.5000,5.4848) -- (9.5000,4.9075) -- (10.0000,4.6188) -- (10.5000,4.9075) -- cycle;
\path[fill=gray!25,draw=black,line width=0.2pt] (11.0000,6.3509) -- (10.5000,6.6395) -- (10.0000,6.3509) -- (10.0000,5.7735) -- (10.5000,5.4848) -- (11.0000,5.7735) -- cycle;
\path[fill=gray!25,draw=black,line width=0.2pt] (11.5000,7.2169) -- (11.0000,7.5056) -- (10.5000,7.2169) -- (10.5000,6.6395) -- (11.0000,6.3509) -- (11.5000,6.6395) -- cycle;
\path[fill=gray!25,draw=black,line width=0.2pt] (8.5000,0.2887) -- (8.0000,0.5774) -- (7.5000,0.2887) -- (7.5000,-0.2887) -- (8.0000,-0.5774) -- (8.5000,-0.2887) -- cycle;
\path[fill=gray!25,draw=black,line width=0.2pt] (9.0000,1.1547) -- (8.5000,1.4434) -- (8.0000,1.1547) -- (8.0000,0.5774) -- (8.5000,0.2887) -- (9.0000,0.5774) -- cycle;
\path[fill=gray!25,draw=black,line width=0.2pt] (9.5000,2.0207) -- (9.0000,2.3094) -- (8.5000,2.0207) -- (8.5000,1.4434) -- (9.0000,1.1547) -- (9.5000,1.4434) -- cycle;
\path[fill=gray!25,draw=black,line width=0.2pt] (10.0000,2.8868) -- (9.5000,3.1754) -- (9.0000,2.8868) -- (9.0000,2.3094) -- (9.5000,2.0207) -- (10.0000,2.3094) -- cycle;
\path[fill=gray!25,draw=black,line width=0.2pt] (10.5000,3.7528) -- (10.0000,4.0415) -- (9.5000,3.7528) -- (9.5000,3.1754) -- (10.0000,2.8868) -- (10.5000,3.1754) -- cycle;
\path[fill=gray!25,draw=black,line width=0.2pt] (11.0000,4.6188) -- (10.5000,4.9075) -- (10.0000,4.6188) -- (10.0000,4.0415) -- (10.5000,3.7528) -- (11.0000,4.0415) -- cycle;
\path[fill=gray!25,draw=black,line width=0.2pt] (11.5000,5.4848) -- (11.0000,5.7735) -- (10.5000,5.4848) -- (10.5000,4.9075) -- (11.0000,4.6188) -- (11.5000,4.9075) -- cycle;
\path[fill=gray!25,draw=black,line width=0.2pt] (12.0000,6.3509) -- (11.5000,6.6395) -- (11.0000,6.3509) -- (11.0000,5.7735) -- (11.5000,5.4848) -- (12.0000,5.7735) -- cycle;
\path[fill=gray!25,draw=black,line width=0.2pt] (9.5000,0.2887) -- (9.0000,0.5774) -- (8.5000,0.2887) -- (8.5000,-0.2887) -- (9.0000,-0.5774) -- (9.5000,-0.2887) -- cycle;
\path[fill=gray!25,draw=black,line width=0.2pt] (10.0000,1.1547) -- (9.5000,1.4434) -- (9.0000,1.1547) -- (9.0000,0.5774) -- (9.5000,0.2887) -- (10.0000,0.5774) -- cycle;
\path[fill=gray!25,draw=black,line width=0.2pt] (10.5000,2.0207) -- (10.0000,2.3094) -- (9.5000,2.0207) -- (9.5000,1.4434) -- (10.0000,1.1547) -- (10.5000,1.4434) -- cycle;
\path[fill=gray!25,draw=black,line width=0.2pt] (11.0000,2.8868) -- (10.5000,3.1754) -- (10.0000,2.8868) -- (10.0000,2.3094) -- (10.5000,2.0207) -- (11.0000,2.3094) -- cycle;
\path[fill=gray!25,draw=black,line width=0.2pt] (11.5000,3.7528) -- (11.0000,4.0415) -- (10.5000,3.7528) -- (10.5000,3.1754) -- (11.0000,2.8868) -- (11.5000,3.1754) -- cycle;
\path[fill=gray!25,draw=black,line width=0.2pt] (12.0000,4.6188) -- (11.5000,4.9075) -- (11.0000,4.6188) -- (11.0000,4.0415) -- (11.5000,3.7528) -- (12.0000,4.0415) -- cycle;
\path[fill=gray!25,draw=black,line width=0.2pt] (12.5000,5.4848) -- (12.0000,5.7735) -- (11.5000,5.4848) -- (11.5000,4.9075) -- (12.0000,4.6188) -- (12.5000,4.9075) -- cycle;
\path[fill=gray!25,draw=black,line width=0.2pt] (10.5000,0.2887) -- (10.0000,0.5774) -- (9.5000,0.2887) -- (9.5000,-0.2887) -- (10.0000,-0.5774) -- (10.5000,-0.2887) -- cycle;
\path[fill=gray!25,draw=black,line width=0.2pt] (11.0000,1.1547) -- (10.5000,1.4434) -- (10.0000,1.1547) -- (10.0000,0.5774) -- (10.5000,0.2887) -- (11.0000,0.5774) -- cycle;
\path[fill=gray!25,draw=black,line width=0.2pt] (11.5000,2.0207) -- (11.0000,2.3094) -- (10.5000,2.0207) -- (10.5000,1.4434) -- (11.0000,1.1547) -- (11.5000,1.4434) -- cycle;
\path[fill=gray!25,draw=black,line width=0.2pt] (12.0000,2.8868) -- (11.5000,3.1754) -- (11.0000,2.8868) -- (11.0000,2.3094) -- (11.5000,2.0207) -- (12.0000,2.3094) -- cycle;
\path[fill=gray!25,draw=black,line width=0.2pt] (12.5000,3.7528) -- (12.0000,4.0415) -- (11.5000,3.7528) -- (11.5000,3.1754) -- (12.0000,2.8868) -- (12.5000,3.1754) -- cycle;
\path[fill=gray!25,draw=black,line width=0.2pt] (13.0000,4.6188) -- (12.5000,4.9075) -- (12.0000,4.6188) -- (12.0000,4.0415) -- (12.5000,3.7528) -- (13.0000,4.0415) -- cycle;
\path[fill=gray!25,draw=black,line width=0.2pt] (11.5000,0.2887) -- (11.0000,0.5774) -- (10.5000,0.2887) -- (10.5000,-0.2887) -- (11.0000,-0.5774) -- (11.5000,-0.2887) -- cycle;
\path[fill=gray!25,draw=black,line width=0.2pt] (12.0000,1.1547) -- (11.5000,1.4434) -- (11.0000,1.1547) -- (11.0000,0.5774) -- (11.5000,0.2887) -- (12.0000,0.5774) -- cycle;
\path[fill=gray!25,draw=black,line width=0.2pt] (12.5000,2.0207) -- (12.0000,2.3094) -- (11.5000,2.0207) -- (11.5000,1.4434) -- (12.0000,1.1547) -- (12.5000,1.4434) -- cycle;
\path[fill=gray!25,draw=black,line width=0.2pt] (13.0000,2.8868) -- (12.5000,3.1754) -- (12.0000,2.8868) -- (12.0000,2.3094) -- (12.5000,2.0207) -- (13.0000,2.3094) -- cycle;
\path[fill=gray!25,draw=black,line width=0.2pt] (13.5000,3.7528) -- (13.0000,4.0415) -- (12.5000,3.7528) -- (12.5000,3.1754) -- (13.0000,2.8868) -- (13.5000,3.1754) -- cycle;
\path[fill=gray!25,draw=black,line width=0.2pt] (12.5000,0.2887) -- (12.0000,0.5774) -- (11.5000,0.2887) -- (11.5000,-0.2887) -- (12.0000,-0.5774) -- (12.5000,-0.2887) -- cycle;
\path[fill=gray!25,draw=black,line width=0.2pt] (13.0000,1.1547) -- (12.5000,1.4434) -- (12.0000,1.1547) -- (12.0000,0.5774) -- (12.5000,0.2887) -- (13.0000,0.5774) -- cycle;
\path[fill=gray!25,draw=black,line width=0.2pt] (13.5000,2.0207) -- (13.0000,2.3094) -- (12.5000,2.0207) -- (12.5000,1.4434) -- (13.0000,1.1547) -- (13.5000,1.4434) -- cycle;
\path[fill=gray!25,draw=black,line width=0.2pt] (14.0000,2.8868) -- (13.5000,3.1754) -- (13.0000,2.8868) -- (13.0000,2.3094) -- (13.5000,2.0207) -- (14.0000,2.3094) -- cycle;
\path[draw=black,dashed,line width=0.8pt] (0.5000,2.0207) -- (0.5000,1.4434) -- (1.5000,-0.2887) -- (2.0000,-0.5774) -- (12.0000,-0.5774) -- (12.5000,-0.2887) -- (14.0000,2.3094) -- (14.0000,2.8868) -- (9.5000,10.6810) -- (9.0000,10.9697) -- (6.0000,10.9697) -- (5.5000,10.6810) -- cycle;
\end{tikzpicture}\hfill
\begin{tikzpicture}[scale=0.34]
\path[fill=gray!25,draw=black,line width=0.2pt] (2.0000,2.8868) -- (1.5000,3.1754) -- (1.0000,2.8868) -- (1.0000,2.3094) -- (1.5000,2.0207) -- (2.0000,2.3094) -- cycle;
\path[fill=gray!25,draw=black,line width=0.2pt] (2.5000,3.7528) -- (2.0000,4.0415) -- (1.5000,3.7528) -- (1.5000,3.1754) -- (2.0000,2.8868) -- (2.5000,3.1754) -- cycle;
\path[fill=gray!25,draw=black,line width=0.2pt] (3.0000,4.6188) -- (2.5000,4.9075) -- (2.0000,4.6188) -- (2.0000,4.0415) -- (2.5000,3.7528) -- (3.0000,4.0415) -- cycle;
\path[fill=gray!25,draw=black,line width=0.2pt] (3.5000,5.4848) -- (3.0000,5.7735) -- (2.5000,5.4848) -- (2.5000,4.9075) -- (3.0000,4.6188) -- (3.5000,4.9075) -- cycle;
\path[fill=gray!25,draw=black,line width=0.2pt] (4.0000,6.3509) -- (3.5000,6.6395) -- (3.0000,6.3509) -- (3.0000,5.7735) -- (3.5000,5.4848) -- (4.0000,5.7735) -- cycle;
\path[fill=gray!25,draw=black,line width=0.2pt] (4.5000,7.2169) -- (4.0000,7.5056) -- (3.5000,7.2169) -- (3.5000,6.6395) -- (4.0000,6.3509) -- (4.5000,6.6395) -- cycle;
\path[fill=gray!25,draw=black,line width=0.2pt] (5.0000,8.0829) -- (4.5000,8.3716) -- (4.0000,8.0829) -- (4.0000,7.5056) -- (4.5000,7.2169) -- (5.0000,7.5056) -- cycle;
\path[fill=gray!25,draw=black,line width=0.2pt] (5.5000,8.9489) -- (5.0000,9.2376) -- (4.5000,8.9489) -- (4.5000,8.3716) -- (5.0000,8.0829) -- (5.5000,8.3716) -- cycle;
\path[fill=gray!25,draw=black,line width=0.2pt] (6.0000,9.8150) -- (5.5000,10.1036) -- (5.0000,9.8150) -- (5.0000,9.2376) -- (5.5000,8.9489) -- (6.0000,9.2376) -- cycle;
\path[fill=gray!25,draw=black,line width=0.2pt] (2.5000,2.0207) -- (2.0000,2.3094) -- (1.5000,2.0207) -- (1.5000,1.4434) -- (2.0000,1.1547) -- (2.5000,1.4434) -- cycle;
\path[fill=gray!25,draw=black,line width=0.2pt] (3.0000,2.8868) -- (2.5000,3.1754) -- (2.0000,2.8868) -- (2.0000,2.3094) -- (2.5000,2.0207) -- (3.0000,2.3094) -- cycle;
\path[fill=gray!25,draw=black,line width=0.2pt] (3.5000,3.7528) -- (3.0000,4.0415) -- (2.5000,3.7528) -- (2.5000,3.1754) -- (3.0000,2.8868) -- (3.5000,3.1754) -- cycle;
\path[fill=gray!25,draw=black,line width=0.2pt] (4.0000,4.6188) -- (3.5000,4.9075) -- (3.0000,4.6188) -- (3.0000,4.0415) -- (3.5000,3.7528) -- (4.0000,4.0415) -- cycle;
\path[fill=gray!25,draw=black,line width=0.2pt] (4.5000,5.4848) -- (4.0000,5.7735) -- (3.5000,5.4848) -- (3.5000,4.9075) -- (4.0000,4.6188) -- (4.5000,4.9075) -- cycle;
\path[fill=gray!25,draw=black,line width=0.2pt] (5.0000,6.3509) -- (4.5000,6.6395) -- (4.0000,6.3509) -- (4.0000,5.7735) -- (4.5000,5.4848) -- (5.0000,5.7735) -- cycle;
\path[fill=gray!25,draw=black,line width=0.2pt] (5.5000,7.2169) -- (5.0000,7.5056) -- (4.5000,7.2169) -- (4.5000,6.6395) -- (5.0000,6.3509) -- (5.5000,6.6395) -- cycle;
\path[fill=gray!25,draw=black,line width=0.2pt] (6.0000,8.0829) -- (5.5000,8.3716) -- (5.0000,8.0829) -- (5.0000,7.5056) -- (5.5000,7.2169) -- (6.0000,7.5056) -- cycle;
\path[fill=gray!25,draw=black,line width=0.2pt] (6.5000,8.9489) -- (6.0000,9.2376) -- (5.5000,8.9489) -- (5.5000,8.3716) -- (6.0000,8.0829) -- (6.5000,8.3716) -- cycle;
\path[fill=gray!25,draw=black,line width=0.2pt] (7.0000,9.8150) -- (6.5000,10.1036) -- (6.0000,9.8150) -- (6.0000,9.2376) -- (6.5000,8.9489) -- (7.0000,9.2376) -- cycle;
\path[fill=gray!25,draw=black,line width=0.2pt] (3.0000,1.1547) -- (2.5000,1.4434) -- (2.0000,1.1547) -- (2.0000,0.5774) -- (2.5000,0.2887) -- (3.0000,0.5774) -- cycle;
\path[fill=gray!25,draw=black,line width=0.2pt] (3.5000,2.0207) -- (3.0000,2.3094) -- (2.5000,2.0207) -- (2.5000,1.4434) -- (3.0000,1.1547) -- (3.5000,1.4434) -- cycle;
\path[fill=gray!25,draw=black,line width=0.2pt] (4.0000,2.8868) -- (3.5000,3.1754) -- (3.0000,2.8868) -- (3.0000,2.3094) -- (3.5000,2.0207) -- (4.0000,2.3094) -- cycle;
\path[fill=gray!25,draw=black,line width=0.2pt] (4.5000,3.7528) -- (4.0000,4.0415) -- (3.5000,3.7528) -- (3.5000,3.1754) -- (4.0000,2.8868) -- (4.5000,3.1754) -- cycle;
\path[fill=gray!25,draw=black,line width=0.2pt] (5.0000,4.6188) -- (4.5000,4.9075) -- (4.0000,4.6188) -- (4.0000,4.0415) -- (4.5000,3.7528) -- (5.0000,4.0415) -- cycle;
\path[fill=gray!25,draw=black,line width=0.2pt] (5.5000,5.4848) -- (5.0000,5.7735) -- (4.5000,5.4848) -- (4.5000,4.9075) -- (5.0000,4.6188) -- (5.5000,4.9075) -- cycle;
\path[fill=gray!25,draw=black,line width=0.2pt] (6.0000,6.3509) -- (5.5000,6.6395) -- (5.0000,6.3509) -- (5.0000,5.7735) -- (5.5000,5.4848) -- (6.0000,5.7735) -- cycle;
\path[fill=gray!25,draw=black,line width=0.2pt] (6.5000,7.2169) -- (6.0000,7.5056) -- (5.5000,7.2169) -- (5.5000,6.6395) -- (6.0000,6.3509) -- (6.5000,6.6395) -- cycle;
\path[fill=gray!25,draw=black,line width=0.2pt] (7.0000,8.0829) -- (6.5000,8.3716) -- (6.0000,8.0829) -- (6.0000,7.5056) -- (6.5000,7.2169) -- (7.0000,7.5056) -- cycle;
\path[fill=gray!25,draw=black,line width=0.2pt] (7.5000,8.9489) -- (7.0000,9.2376) -- (6.5000,8.9489) -- (6.5000,8.3716) -- (7.0000,8.0829) -- (7.5000,8.3716) -- cycle;
\path[fill=gray!25,draw=black,line width=0.2pt] (8.0000,9.8150) -- (7.5000,10.1036) -- (7.0000,9.8150) -- (7.0000,9.2376) -- (7.5000,8.9489) -- (8.0000,9.2376) -- cycle;
\path[fill=gray!25,draw=black,line width=0.2pt] (3.5000,0.2887) -- (3.0000,0.5774) -- (2.5000,0.2887) -- (2.5000,-0.2887) -- (3.0000,-0.5774) -- (3.5000,-0.2887) -- cycle;
\path[fill=gray!25,draw=black,line width=0.2pt] (4.0000,1.1547) -- (3.5000,1.4434) -- (3.0000,1.1547) -- (3.0000,0.5774) -- (3.5000,0.2887) -- (4.0000,0.5774) -- cycle;
\path[fill=gray!25,draw=black,line width=0.2pt] (4.5000,2.0207) -- (4.0000,2.3094) -- (3.5000,2.0207) -- (3.5000,1.4434) -- (4.0000,1.1547) -- (4.5000,1.4434) -- cycle;
\path[fill=gray!25,draw=black,line width=0.2pt] (5.0000,2.8868) -- (4.5000,3.1754) -- (4.0000,2.8868) -- (4.0000,2.3094) -- (4.5000,2.0207) -- (5.0000,2.3094) -- cycle;
\path[fill=gray!25,draw=black,line width=0.2pt] (5.5000,3.7528) -- (5.0000,4.0415) -- (4.5000,3.7528) -- (4.5000,3.1754) -- (5.0000,2.8868) -- (5.5000,3.1754) -- cycle;
\path[fill=gray!25,draw=black,line width=0.2pt] (6.0000,4.6188) -- (5.5000,4.9075) -- (5.0000,4.6188) -- (5.0000,4.0415) -- (5.5000,3.7528) -- (6.0000,4.0415) -- cycle;
\path[fill=gray!25,draw=black,line width=0.2pt] (6.5000,5.4848) -- (6.0000,5.7735) -- (5.5000,5.4848) -- (5.5000,4.9075) -- (6.0000,4.6188) -- (6.5000,4.9075) -- cycle;
\path[fill=gray!25,draw=black,line width=0.2pt] (7.0000,6.3509) -- (6.5000,6.6395) -- (6.0000,6.3509) -- (6.0000,5.7735) -- (6.5000,5.4848) -- (7.0000,5.7735) -- cycle;
\path[fill=gray!25,draw=black,line width=0.2pt] (7.5000,7.2169) -- (7.0000,7.5056) -- (6.5000,7.2169) -- (6.5000,6.6395) -- (7.0000,6.3509) -- (7.5000,6.6395) -- cycle;
\path[fill=gray!25,draw=black,line width=0.2pt] (8.0000,8.0829) -- (7.5000,8.3716) -- (7.0000,8.0829) -- (7.0000,7.5056) -- (7.5000,7.2169) -- (8.0000,7.5056) -- cycle;
\path[fill=gray!25,draw=black,line width=0.2pt] (8.5000,8.9489) -- (8.0000,9.2376) -- (7.5000,8.9489) -- (7.5000,8.3716) -- (8.0000,8.0829) -- (8.5000,8.3716) -- cycle;
\path[fill=gray!25,draw=black,line width=0.2pt] (9.0000,9.8150) -- (8.5000,10.1036) -- (8.0000,9.8150) -- (8.0000,9.2376) -- (8.5000,8.9489) -- (9.0000,9.2376) -- cycle;
\path[fill=gray!25,draw=black,line width=0.2pt] (4.5000,0.2887) -- (4.0000,0.5774) -- (3.5000,0.2887) -- (3.5000,-0.2887) -- (4.0000,-0.5774) -- (4.5000,-0.2887) -- cycle;
\path[fill=gray!25,draw=black,line width=0.2pt] (5.0000,1.1547) -- (4.5000,1.4434) -- (4.0000,1.1547) -- (4.0000,0.5774) -- (4.5000,0.2887) -- (5.0000,0.5774) -- cycle;
\path[fill=gray!25,draw=black,line width=0.2pt] (5.5000,2.0207) -- (5.0000,2.3094) -- (4.5000,2.0207) -- (4.5000,1.4434) -- (5.0000,1.1547) -- (5.5000,1.4434) -- cycle;
\path[fill=gray!25,draw=black,line width=0.2pt] (6.0000,2.8868) -- (5.5000,3.1754) -- (5.0000,2.8868) -- (5.0000,2.3094) -- (5.5000,2.0207) -- (6.0000,2.3094) -- cycle;
\path[fill=gray!25,draw=black,line width=0.2pt] (6.5000,3.7528) -- (6.0000,4.0415) -- (5.5000,3.7528) -- (5.5000,3.1754) -- (6.0000,2.8868) -- (6.5000,3.1754) -- cycle;
\path[fill=gray!25,draw=black,line width=0.2pt] (7.0000,4.6188) -- (6.5000,4.9075) -- (6.0000,4.6188) -- (6.0000,4.0415) -- (6.5000,3.7528) -- (7.0000,4.0415) -- cycle;
\path[fill=gray!25,draw=black,line width=0.2pt] (7.5000,5.4848) -- (7.0000,5.7735) -- (6.5000,5.4848) -- (6.5000,4.9075) -- (7.0000,4.6188) -- (7.5000,4.9075) -- cycle;
\path[fill=gray!25,draw=black,line width=0.2pt] (8.0000,6.3509) -- (7.5000,6.6395) -- (7.0000,6.3509) -- (7.0000,5.7735) -- (7.5000,5.4848) -- (8.0000,5.7735) -- cycle;
\path[fill=gray!25,draw=black,line width=0.2pt] (8.5000,7.2169) -- (8.0000,7.5056) -- (7.5000,7.2169) -- (7.5000,6.6395) -- (8.0000,6.3509) -- (8.5000,6.6395) -- cycle;
\path[fill=gray!25,draw=black,line width=0.2pt] (9.0000,8.0829) -- (8.5000,8.3716) -- (8.0000,8.0829) -- (8.0000,7.5056) -- (8.5000,7.2169) -- (9.0000,7.5056) -- cycle;
\path[fill=gray!25,draw=black,line width=0.2pt] (9.5000,8.9489) -- (9.0000,9.2376) -- (8.5000,8.9489) -- (8.5000,8.3716) -- (9.0000,8.0829) -- (9.5000,8.3716) -- cycle;
\path[fill=gray!25,draw=black,line width=0.2pt] (10.0000,9.8150) -- (9.5000,10.1036) -- (9.0000,9.8150) -- (9.0000,9.2376) -- (9.5000,8.9489) -- (10.0000,9.2376) -- cycle;
\path[fill=gray!25,draw=black,line width=0.2pt] (5.5000,0.2887) -- (5.0000,0.5774) -- (4.5000,0.2887) -- (4.5000,-0.2887) -- (5.0000,-0.5774) -- (5.5000,-0.2887) -- cycle;
\path[fill=gray!25,draw=black,line width=0.2pt] (6.0000,1.1547) -- (5.5000,1.4434) -- (5.0000,1.1547) -- (5.0000,0.5774) -- (5.5000,0.2887) -- (6.0000,0.5774) -- cycle;
\path[fill=gray!25,draw=black,line width=0.2pt] (6.5000,2.0207) -- (6.0000,2.3094) -- (5.5000,2.0207) -- (5.5000,1.4434) -- (6.0000,1.1547) -- (6.5000,1.4434) -- cycle;
\path[fill=gray!25,draw=black,line width=0.2pt] (7.0000,2.8868) -- (6.5000,3.1754) -- (6.0000,2.8868) -- (6.0000,2.3094) -- (6.5000,2.0207) -- (7.0000,2.3094) -- cycle;
\path[fill=gray!25,draw=black,line width=0.2pt] (7.5000,3.7528) -- (7.0000,4.0415) -- (6.5000,3.7528) -- (6.5000,3.1754) -- (7.0000,2.8868) -- (7.5000,3.1754) -- cycle;
\path[fill=gray!25,draw=black,line width=0.2pt] (8.0000,4.6188) -- (7.5000,4.9075) -- (7.0000,4.6188) -- (7.0000,4.0415) -- (7.5000,3.7528) -- (8.0000,4.0415) -- cycle;
\path[fill=gray!25,draw=black,line width=0.2pt] (8.5000,5.4848) -- (8.0000,5.7735) -- (7.5000,5.4848) -- (7.5000,4.9075) -- (8.0000,4.6188) -- (8.5000,4.9075) -- cycle;
\path[fill=gray!25,draw=black,line width=0.2pt] (9.0000,6.3509) -- (8.5000,6.6395) -- (8.0000,6.3509) -- (8.0000,5.7735) -- (8.5000,5.4848) -- (9.0000,5.7735) -- cycle;
\path[fill=gray!25,draw=black,line width=0.2pt] (9.5000,7.2169) -- (9.0000,7.5056) -- (8.5000,7.2169) -- (8.5000,6.6395) -- (9.0000,6.3509) -- (9.5000,6.6395) -- cycle;
\path[fill=gray!25,draw=black,line width=0.2pt] (10.0000,8.0829) -- (9.5000,8.3716) -- (9.0000,8.0829) -- (9.0000,7.5056) -- (9.5000,7.2169) -- (10.0000,7.5056) -- cycle;
\path[fill=gray!25,draw=black,line width=0.2pt] (10.5000,8.9489) -- (10.0000,9.2376) -- (9.5000,8.9489) -- (9.5000,8.3716) -- (10.0000,8.0829) -- (10.5000,8.3716) -- cycle;
\path[fill=gray!25,draw=black,line width=0.2pt] (11.0000,9.8150) -- (10.5000,10.1036) -- (10.0000,9.8150) -- (10.0000,9.2376) -- (10.5000,8.9489) -- (11.0000,9.2376) -- cycle;
\path[fill=gray!25,draw=black,line width=0.2pt] (6.5000,0.2887) -- (6.0000,0.5774) -- (5.5000,0.2887) -- (5.5000,-0.2887) -- (6.0000,-0.5774) -- (6.5000,-0.2887) -- cycle;
\path[fill=gray!25,draw=black,line width=0.2pt] (7.0000,1.1547) -- (6.5000,1.4434) -- (6.0000,1.1547) -- (6.0000,0.5774) -- (6.5000,0.2887) -- (7.0000,0.5774) -- cycle;
\path[fill=gray!25,draw=black,line width=0.2pt] (7.5000,2.0207) -- (7.0000,2.3094) -- (6.5000,2.0207) -- (6.5000,1.4434) -- (7.0000,1.1547) -- (7.5000,1.4434) -- cycle;
\path[fill=gray!25,draw=black,line width=0.2pt] (8.0000,2.8868) -- (7.5000,3.1754) -- (7.0000,2.8868) -- (7.0000,2.3094) -- (7.5000,2.0207) -- (8.0000,2.3094) -- cycle;
\path[fill=gray!25,draw=black,line width=0.2pt] (8.5000,3.7528) -- (8.0000,4.0415) -- (7.5000,3.7528) -- (7.5000,3.1754) -- (8.0000,2.8868) -- (8.5000,3.1754) -- cycle;
\path[fill=gray!25,draw=black,line width=0.2pt] (9.0000,4.6188) -- (8.5000,4.9075) -- (8.0000,4.6188) -- (8.0000,4.0415) -- (8.5000,3.7528) -- (9.0000,4.0415) -- cycle;
\path[fill=gray!25,draw=black,line width=0.2pt] (9.5000,5.4848) -- (9.0000,5.7735) -- (8.5000,5.4848) -- (8.5000,4.9075) -- (9.0000,4.6188) -- (9.5000,4.9075) -- cycle;
\path[fill=gray!25,draw=black,line width=0.2pt] (10.0000,6.3509) -- (9.5000,6.6395) -- (9.0000,6.3509) -- (9.0000,5.7735) -- (9.5000,5.4848) -- (10.0000,5.7735) -- cycle;
\path[fill=gray!25,draw=black,line width=0.2pt] (10.5000,7.2169) -- (10.0000,7.5056) -- (9.5000,7.2169) -- (9.5000,6.6395) -- (10.0000,6.3509) -- (10.5000,6.6395) -- cycle;
\path[fill=gray!25,draw=black,line width=0.2pt] (11.0000,8.0829) -- (10.5000,8.3716) -- (10.0000,8.0829) -- (10.0000,7.5056) -- (10.5000,7.2169) -- (11.0000,7.5056) -- cycle;
\path[fill=gray!25,draw=black,line width=0.2pt] (11.5000,8.9489) -- (11.0000,9.2376) -- (10.5000,8.9489) -- (10.5000,8.3716) -- (11.0000,8.0829) -- (11.5000,8.3716) -- cycle;
\path[fill=gray!25,draw=black,line width=0.2pt] (7.5000,0.2887) -- (7.0000,0.5774) -- (6.5000,0.2887) -- (6.5000,-0.2887) -- (7.0000,-0.5774) -- (7.5000,-0.2887) -- cycle;
\path[fill=gray!25,draw=black,line width=0.2pt] (8.0000,1.1547) -- (7.5000,1.4434) -- (7.0000,1.1547) -- (7.0000,0.5774) -- (7.5000,0.2887) -- (8.0000,0.5774) -- cycle;
\path[fill=gray!25,draw=black,line width=0.2pt] (8.5000,2.0207) -- (8.0000,2.3094) -- (7.5000,2.0207) -- (7.5000,1.4434) -- (8.0000,1.1547) -- (8.5000,1.4434) -- cycle;
\path[fill=gray!25,draw=black,line width=0.2pt] (9.0000,2.8868) -- (8.5000,3.1754) -- (8.0000,2.8868) -- (8.0000,2.3094) -- (8.5000,2.0207) -- (9.0000,2.3094) -- cycle;
\path[fill=gray!25,draw=black,line width=0.2pt] (9.5000,3.7528) -- (9.0000,4.0415) -- (8.5000,3.7528) -- (8.5000,3.1754) -- (9.0000,2.8868) -- (9.5000,3.1754) -- cycle;
\path[fill=gray!25,draw=black,line width=0.2pt] (10.0000,4.6188) -- (9.5000,4.9075) -- (9.0000,4.6188) -- (9.0000,4.0415) -- (9.5000,3.7528) -- (10.0000,4.0415) -- cycle;
\path[fill=gray!25,draw=black,line width=0.2pt] (10.5000,5.4848) -- (10.0000,5.7735) -- (9.5000,5.4848) -- (9.5000,4.9075) -- (10.0000,4.6188) -- (10.5000,4.9075) -- cycle;
\path[fill=gray!25,draw=black,line width=0.2pt] (11.0000,6.3509) -- (10.5000,6.6395) -- (10.0000,6.3509) -- (10.0000,5.7735) -- (10.5000,5.4848) -- (11.0000,5.7735) -- cycle;
\path[fill=gray!25,draw=black,line width=0.2pt] (11.5000,7.2169) -- (11.0000,7.5056) -- (10.5000,7.2169) -- (10.5000,6.6395) -- (11.0000,6.3509) -- (11.5000,6.6395) -- cycle;
\path[fill=gray!25,draw=black,line width=0.2pt] (12.0000,8.0829) -- (11.5000,8.3716) -- (11.0000,8.0829) -- (11.0000,7.5056) -- (11.5000,7.2169) -- (12.0000,7.5056) -- cycle;
\path[fill=gray!25,draw=black,line width=0.2pt] (8.5000,0.2887) -- (8.0000,0.5774) -- (7.5000,0.2887) -- (7.5000,-0.2887) -- (8.0000,-0.5774) -- (8.5000,-0.2887) -- cycle;
\path[fill=gray!25,draw=black,line width=0.2pt] (9.0000,1.1547) -- (8.5000,1.4434) -- (8.0000,1.1547) -- (8.0000,0.5774) -- (8.5000,0.2887) -- (9.0000,0.5774) -- cycle;
\path[fill=gray!25,draw=black,line width=0.2pt] (9.5000,2.0207) -- (9.0000,2.3094) -- (8.5000,2.0207) -- (8.5000,1.4434) -- (9.0000,1.1547) -- (9.5000,1.4434) -- cycle;
\path[fill=gray!25,draw=black,line width=0.2pt] (10.0000,2.8868) -- (9.5000,3.1754) -- (9.0000,2.8868) -- (9.0000,2.3094) -- (9.5000,2.0207) -- (10.0000,2.3094) -- cycle;
\path[fill=gray!25,draw=black,line width=0.2pt] (10.5000,3.7528) -- (10.0000,4.0415) -- (9.5000,3.7528) -- (9.5000,3.1754) -- (10.0000,2.8868) -- (10.5000,3.1754) -- cycle;
\path[fill=gray!25,draw=black,line width=0.2pt] (11.0000,4.6188) -- (10.5000,4.9075) -- (10.0000,4.6188) -- (10.0000,4.0415) -- (10.5000,3.7528) -- (11.0000,4.0415) -- cycle;
\path[fill=gray!25,draw=black,line width=0.2pt] (11.5000,5.4848) -- (11.0000,5.7735) -- (10.5000,5.4848) -- (10.5000,4.9075) -- (11.0000,4.6188) -- (11.5000,4.9075) -- cycle;
\path[fill=gray!25,draw=black,line width=0.2pt] (12.0000,6.3509) -- (11.5000,6.6395) -- (11.0000,6.3509) -- (11.0000,5.7735) -- (11.5000,5.4848) -- (12.0000,5.7735) -- cycle;
\path[fill=gray!25,draw=black,line width=0.2pt] (12.5000,7.2169) -- (12.0000,7.5056) -- (11.5000,7.2169) -- (11.5000,6.6395) -- (12.0000,6.3509) -- (12.5000,6.6395) -- cycle;
\path[fill=gray!25,draw=black,line width=0.2pt] (9.5000,0.2887) -- (9.0000,0.5774) -- (8.5000,0.2887) -- (8.5000,-0.2887) -- (9.0000,-0.5774) -- (9.5000,-0.2887) -- cycle;
\path[fill=gray!25,draw=black,line width=0.2pt] (10.0000,1.1547) -- (9.5000,1.4434) -- (9.0000,1.1547) -- (9.0000,0.5774) -- (9.5000,0.2887) -- (10.0000,0.5774) -- cycle;
\path[fill=gray!25,draw=black,line width=0.2pt] (10.5000,2.0207) -- (10.0000,2.3094) -- (9.5000,2.0207) -- (9.5000,1.4434) -- (10.0000,1.1547) -- (10.5000,1.4434) -- cycle;
\path[fill=gray!25,draw=black,line width=0.2pt] (11.0000,2.8868) -- (10.5000,3.1754) -- (10.0000,2.8868) -- (10.0000,2.3094) -- (10.5000,2.0207) -- (11.0000,2.3094) -- cycle;
\path[fill=gray!25,draw=black,line width=0.2pt] (11.5000,3.7528) -- (11.0000,4.0415) -- (10.5000,3.7528) -- (10.5000,3.1754) -- (11.0000,2.8868) -- (11.5000,3.1754) -- cycle;
\path[fill=gray!25,draw=black,line width=0.2pt] (12.0000,4.6188) -- (11.5000,4.9075) -- (11.0000,4.6188) -- (11.0000,4.0415) -- (11.5000,3.7528) -- (12.0000,4.0415) -- cycle;
\path[fill=gray!25,draw=black,line width=0.2pt] (12.5000,5.4848) -- (12.0000,5.7735) -- (11.5000,5.4848) -- (11.5000,4.9075) -- (12.0000,4.6188) -- (12.5000,4.9075) -- cycle;
\path[fill=gray!25,draw=black,line width=0.2pt] (13.0000,6.3509) -- (12.5000,6.6395) -- (12.0000,6.3509) -- (12.0000,5.7735) -- (12.5000,5.4848) -- (13.0000,5.7735) -- cycle;
\path[fill=gray!25,draw=black,line width=0.2pt] (10.5000,0.2887) -- (10.0000,0.5774) -- (9.5000,0.2887) -- (9.5000,-0.2887) -- (10.0000,-0.5774) -- (10.5000,-0.2887) -- cycle;
\path[fill=gray!25,draw=black,line width=0.2pt] (11.0000,1.1547) -- (10.5000,1.4434) -- (10.0000,1.1547) -- (10.0000,0.5774) -- (10.5000,0.2887) -- (11.0000,0.5774) -- cycle;
\path[fill=gray!25,draw=black,line width=0.2pt] (11.5000,2.0207) -- (11.0000,2.3094) -- (10.5000,2.0207) -- (10.5000,1.4434) -- (11.0000,1.1547) -- (11.5000,1.4434) -- cycle;
\path[fill=gray!25,draw=black,line width=0.2pt] (12.0000,2.8868) -- (11.5000,3.1754) -- (11.0000,2.8868) -- (11.0000,2.3094) -- (11.5000,2.0207) -- (12.0000,2.3094) -- cycle;
\path[fill=gray!25,draw=black,line width=0.2pt] (12.5000,3.7528) -- (12.0000,4.0415) -- (11.5000,3.7528) -- (11.5000,3.1754) -- (12.0000,2.8868) -- (12.5000,3.1754) -- cycle;
\path[fill=gray!25,draw=black,line width=0.2pt] (13.0000,4.6188) -- (12.5000,4.9075) -- (12.0000,4.6188) -- (12.0000,4.0415) -- (12.5000,3.7528) -- (13.0000,4.0415) -- cycle;
\path[fill=gray!25,draw=black,line width=0.2pt] (13.5000,5.4848) -- (13.0000,5.7735) -- (12.5000,5.4848) -- (12.5000,4.9075) -- (13.0000,4.6188) -- (13.5000,4.9075) -- cycle;
\path[fill=gray!25,draw=black,line width=0.2pt] (11.5000,0.2887) -- (11.0000,0.5774) -- (10.5000,0.2887) -- (10.5000,-0.2887) -- (11.0000,-0.5774) -- (11.5000,-0.2887) -- cycle;
\path[fill=gray!25,draw=black,line width=0.2pt] (12.0000,1.1547) -- (11.5000,1.4434) -- (11.0000,1.1547) -- (11.0000,0.5774) -- (11.5000,0.2887) -- (12.0000,0.5774) -- cycle;
\path[fill=gray!25,draw=black,line width=0.2pt] (12.5000,2.0207) -- (12.0000,2.3094) -- (11.5000,2.0207) -- (11.5000,1.4434) -- (12.0000,1.1547) -- (12.5000,1.4434) -- cycle;
\path[fill=gray!25,draw=black,line width=0.2pt] (13.0000,2.8868) -- (12.5000,3.1754) -- (12.0000,2.8868) -- (12.0000,2.3094) -- (12.5000,2.0207) -- (13.0000,2.3094) -- cycle;
\path[fill=gray!25,draw=black,line width=0.2pt] (13.5000,3.7528) -- (13.0000,4.0415) -- (12.5000,3.7528) -- (12.5000,3.1754) -- (13.0000,2.8868) -- (13.5000,3.1754) -- cycle;
\path[fill=gray!25,draw=black,line width=0.2pt] (14.0000,4.6188) -- (13.5000,4.9075) -- (13.0000,4.6188) -- (13.0000,4.0415) -- (13.5000,3.7528) -- (14.0000,4.0415) -- cycle;
\path[fill=gray!25,draw=black,line width=0.2pt] (12.5000,0.2887) -- (12.0000,0.5774) -- (11.5000,0.2887) -- (11.5000,-0.2887) -- (12.0000,-0.5774) -- (12.5000,-0.2887) -- cycle;
\path[fill=gray!25,draw=black,line width=0.2pt] (13.0000,1.1547) -- (12.5000,1.4434) -- (12.0000,1.1547) -- (12.0000,0.5774) -- (12.5000,0.2887) -- (13.0000,0.5774) -- cycle;
\path[fill=gray!25,draw=black,line width=0.2pt] (13.5000,2.0207) -- (13.0000,2.3094) -- (12.5000,2.0207) -- (12.5000,1.4434) -- (13.0000,1.1547) -- (13.5000,1.4434) -- cycle;
\path[fill=gray!25,draw=black,line width=0.2pt] (14.0000,2.8868) -- (13.5000,3.1754) -- (13.0000,2.8868) -- (13.0000,2.3094) -- (13.5000,2.0207) -- (14.0000,2.3094) -- cycle;
\path[draw=black,dotted,line width=0.7pt] (14.5000,3.7528) -- (14.0000,4.0415) -- (13.5000,3.7528) -- (13.5000,3.1754) -- (14.0000,2.8868) -- (14.5000,3.1754) -- cycle;
\path[draw=black,dashed,line width=0.8pt] (1.0000,2.8868) -- (1.0000,2.3094) -- (2.5000,-0.2887) -- (3.0000,-0.5774) -- (12.0000,-0.5774) -- (12.5000,-0.2887) -- (14.0000,2.3094) -- (14.0000,4.6188) -- (11.0000,9.8150) -- (10.5000,10.1036) -- (5.5000,10.1036) -- (5.0000,9.8150) -- cycle;
\end{tikzpicture}

\medskip
\begin{tikzpicture}[scale=0.75]
\path[fill=gray!25,draw=black,line width=0.4pt] (0.5000,0.2887) -- (0.0000,0.5774) -- (-0.5000,0.2887) -- (-0.5000,-0.2887) -- (0.0000,-0.5774) -- (0.5000,-0.2887) -- cycle;
\path[fill=gray!25,draw=black,line width=0.4pt] (1.0000,1.1547) -- (0.5000,1.4434) -- (0.0000,1.1547) -- (0.0000,0.5774) -- (0.5000,0.2887) -- (1.0000,0.5774) -- cycle;
\path[fill=gray!25,draw=black,line width=0.4pt] (1.5000,2.0207) -- (1.0000,2.3094) -- (0.5000,2.0207) -- (0.5000,1.4434) -- (1.0000,1.1547) -- (1.5000,1.4434) -- cycle;
\path[fill=gray!25,draw=black,line width=0.4pt] (1.5000,0.2887) -- (1.0000,0.5774) -- (0.5000,0.2887) -- (0.5000,-0.2887) -- (1.0000,-0.5774) -- (1.5000,-0.2887) -- cycle;
\path[fill=gray!25,draw=black,line width=0.4pt] (2.5000,0.2887) -- (2.0000,0.5774) -- (1.5000,0.2887) -- (1.5000,-0.2887) -- (2.0000,-0.5774) -- (2.5000,-0.2887) -- cycle;
\path[fill=gray!25,draw=black,line width=0.4pt] (3.0000,-0.5774) -- (2.5000,-0.2887) -- (2.0000,-0.5774) -- (2.0000,-1.1547) -- (2.5000,-1.4434) -- (3.0000,-1.1547) -- cycle;
\path[fill=black!65,draw=black,line width=0.3pt] (-0.5000,0.2887) -- (0.0000,0.5774) -- (-0.0000,1.1547) -- cycle;
\path[fill=black!65,draw=black,line width=0.3pt] (0.0000,1.1547) -- (0.5000,1.4434) -- (0.5000,2.0207) -- cycle;
\path[fill=black!65,draw=black,line width=0.3pt] (1.0000,-0.5774) -- (0.5000,-0.2887) -- (0.0000,-0.5774) -- cycle;
\path[fill=black!65,draw=black,line width=0.3pt] (1.5000,1.4434) -- (1.0000,1.1547) -- (1.0000,0.5774) -- (1.5000,0.2887) -- (2.0000,0.5774) -- cycle;
\path[fill=black!65,draw=black,line width=0.3pt] (2.0000,-1.1547) -- (2.0000,-0.5774) -- (1.5000,-0.2887) -- (1.0000,-0.5774) -- cycle;
\path[fill=black!65,draw=black,line width=0.3pt] (2.5000,0.2887) -- (2.5000,-0.2887) -- (3.0000,-0.5774) -- cycle;
\path[draw=black,dashed,line width=0.8pt] (-0.5000,0.2887) -- (-0.5000,-0.2887) -- (0.0000,-0.5774) -- (2.5000,-1.4434) -- (3.0000,-1.1547) -- (3.0000,-0.5774) -- (1.5000,2.0207) -- (1.0000,2.3094) -- (0.5000,2.0207) -- cycle;
\end{tikzpicture}

\caption{Top left: the lattice hexagon with $121$ cells and perimeter $80$. Top right: a polyhex with
$121$ cells and perimeter $78$ (a lattice hexagon with $122$ cells minus the dotted cell). Both
convex hulls (dashed) have the minimum area $121+\frac{37}6$. Bottom: illustration of the proof of
the perimeter bound (Section~\ref{sec:perimeter}): at the reflex boundary vertices, pieces of outside cells (black) lie in the
convex hull.}\label{fig:minhex}
\end{figure}

\emph{The proposal of the thesis.} Chapter~5 proposes that every polyhex with minimum area of the convex hull has minimum perimeter. This fails first for $n=121$, the smallest $n$ in case (b): $p_{\min}(121)=78$, but $D_0=h_0^2-12n+3=72=9\cdot8$ ($h_0=\lceil\sqrt{12n-3}\,\rceil=39$), so by the Theorem in the next subsection every lattice hexagon with $121$ cells has perimeter at least $80$. Hence $A(121)=121+\frac{37}6$; it is attained by the lattice hexagon $s=15$, $(x,y,z)=(2,3,3)$ (side lengths $10,3,9,3,10,2$, perimeter $80$), and also by the polyhexes of family $(\beta)$ of Theorem~B, which have perimeter $78$ (Figure~\ref{fig:minhex}, top). So for $n=121$ the polyhexes with minimum area of the convex hull have perimeter $78$ or $80$. The proposal holds in case (a), in particular for all $n\le120$.

\subsection*{The arithmetic of lattice hexagons}
For a lattice hexagon with parameters
$s,x,y,z$ put
\[ h=L+3=3s-x-y-z+3,\qquad t=s-x-y-z,\qquad a=x-y,\qquad b=y-z, \]
so $h=p/2$ is half the perimeter $p=2L+6$ of the polyhex, and the conditions $x+y,y+z,z+x\le s$ read $t+z,t+x,t+y\ge0$ ($t$ may be negative).
Every convex lattice polygon $Q$ with edges in the three directions has a unique circumscribed
lattice triangle of a fixed orientation, so $(s,x,y,z)\mapsto Q$ is a bijection onto the lattice
hexagons up to translation.

\textbf{Lemma 10.1.} $h^2-12n+3=3t^2+4(a^2+ab+b^2)$. Conversely, let $n\ge1$ and let $h,t,a,b$ be
integers with $h^2-12n+3=3t^2+4(a^2+ab+b^2)$, $h\equiv t+1\pmod 2$ and $\sigma\equiv a+2b\pmod3$,
where $\sigma=\frac{h-3-3t}{2}$. Put $z=\frac{\sigma-a-2b}3$, $y=z+b$, $x=y+a$, $s=t+\sigma$. If
$x,y,z\ge0$ and $t+\min(x,y,z)\ge0$, then $(s,x,y,z)$ is a lattice hexagon with $n$ cells and
perimeter $2h$.

\emph{Proof.} With $\sigma=x+y+z$ we have $s=t+\sigma$, $h=3t+2\sigma+3$ and
$12n=6(s+1)(s+2)-6\sum x(x+1)$; expanding,
$h^2-12n+3=3t^2+6\sum x^2-2\sigma^2=3t^2+2\bigl((x-y)^2+(y-z)^2+(z-x)^2\bigr)=3t^2+4(a^2+ab+b^2)$.
The converse just inverts the substitution; the congruences make $\sigma,x,y,z$ integers, and $n$
is recovered from the identity.\hfill$\square$

\emph{Remark.} The identity is equivalent to Lemma~3.3 of F\"ulep and Sieben \cite{FS10}, $p^2-6s=3(d-a-b-c)^2+2\bigl((a-b)^2+(a-c)^2+(b-c)^2\bigr)$ for the hexagonal polyiamond $T^d_{a,b,c}$, applied to the outer dual polyiamond of the lattice hexagon ($d=s+3$, $(a,b,c)=(x+1,y+1,z+1)$, with $s(T)=2n+L+4$ by their Proposition~5.8). Their Proposition~3.4 solves the dual problem (the largest $n$ for given $h$, i.e.\ the smallest $D$, which is $0,7,4,3,4,7$ according to $h+3\bmod6$); the question for fixed $n$ treated here is not considered there.

\textbf{Lemma 10.2} (Dickson). An integer $D\ge0$ is of the form $u^2+3v^2+3w^2$ if and only if it is
not of the form $9^k(3m+2)$ with $k,m\ge0$.

\emph{On the proof.} Necessity is elementary: $u^2+3v^2+3w^2\equiv u^2\not\equiv2\pmod 3$, and if
$9\mid u^2+3v^2+3w^2$ then $3\mid u$, then $3\mid v^2+w^2$, so $3\mid v,w$, and one divides by $9$.
Sufficiency is the statement that this form is regular; it is in Dickson's list of the regular
diagonal ternary forms (Dickson \cite{Dickson39}, pp.~112--113; and \cite{Dickson27}, where our form is the one of
Theorem~IV, p.~65: $x^2+3y^2+3z^2$ represents exactly the positive integers not of the form
$9^k(3m+2)$). It is stated in this form, with these references, as equation~(4.4) of \cite{Sun15}.\hfill$\square$

\textbf{Lemma 10.3.} Let $n,h\ge1$ and $D=h^2-12n+3\ge0$.
(i) If $D=u^2+3v^2+3w^2$, then there are $t,a,b$ satisfying the identity and both congruences of
Lemma~10.1.
(ii) If moreover $h\ge3$ and $(h-3)^2\ge7D$, then every such $(t,a,b)$ yields a lattice hexagon
with $n$ cells and perimeter $2h$.

\emph{Proof.} (i) As $12n-3\equiv1\pmod4$, $D\equiv0\pmod 4$ for odd $h$ and $D\equiv3\pmod4$ for
even $h$. Reducing $u^2+3v^2+3w^2$ modulo $4$: if $D\equiv3$, then $u$ is even and exactly one of
$v,w$ is odd, or $u,v,w$ are all odd; if $D\equiv0$, then $u,v,w$ are all even, or $u$ and exactly
one of $v,w$ are odd. Swapping $v,w$ if necessary we get $u\equiv v\pmod 2$ and $w\equiv h+1\pmod2$.
Put $t=w$, $b=v$, $a=\frac{u-v}2$; then $u^2+3v^2=(2a+b)^2+3b^2=4(a^2+ab+b^2)$. Modulo $3$:
$h^2\equiv D\equiv a^2+ab+b^2\equiv(a-b)^2$ and $\sigma\equiv 2h\equiv-h$, so replacing $(a,b)$ by
$(-a,-b)$ if necessary gives $\sigma\equiv a-b\equiv a+2b$.
(ii) Put $u=2a+b$, $v=b$, so that $u^2+3v^2=D-3t^2$. Then $3x-\sigma=u$,
$3y-\sigma=\frac{3v-u}2$, $3z-\sigma=-\frac{u+3v}2$, and by Cauchy--Schwarz each of these is at
least $-\sqrt{D-3t^2}$. Hence each of $3x,3y,3z,3(x+t),3(y+t),3(z+t)$ is at least
$\frac{h-3}2-\frac32|t|-\sqrt{D-3t^2}\ \ge\ \frac{h-3}2-\frac{\sqrt7}{2}\sqrt D\ \ge0$,
again by Cauchy--Schwarz.\hfill$\square$

\textbf{Theorem.} Let $h_0=\lceil\sqrt{12n-3}\,\rceil$ (so $p_{\min}(n)=2h_0$) and
$D_0=h_0^2-12n+3$. Then $p_T(n)\le p_{\min}(n)+2$ for all $n$, and $p_T(n)=p_{\min}(n)+2$ (case
(b) of the Corollary) if and only if
\[ D_0=9^k(3m+2)\quad\text{for some integers }k,m\ge0 .\]
In case (b) necessarily $k\ge1$, $3\mid h_0$ and $n\equiv1\pmod3$. The number of $n\le N$ in case
(b) is $\frac N{24}+O(\sqrt N\log N)$; for instance, all $n=\frac{3c^2-23}4$ with odd $c\ge13$
($n=121,163,211,\dots$, $D_0=72$) are in case (b).

\emph{Proof.} By Lemma~10.1, a lattice hexagon with $n$ cells and perimeter $2h$ gives a
representation $D=h^2-12n+3=u^2+3v^2+3t^2$ ($u=2a+b$, $v=b$). Hence $D\ge0$, i.e.\ $h\ge h_0$
(which reproves $p_T\ge p_{\min}$), and by Lemma~10.2 $h=h_0$ is impossible if $D_0$ is of the form
$9^k(3m+2)$. Since $12n-3>(h_0-1)^2$, we have $D_0\le 2h_0-2$ and
$D_1:=(h_0+1)^2-12n+3=D_0+2h_0+1\le4h_0-1$. If $h_0\ge32$, i.e.\ $n\ge81$, then
$(h_0-3)^2\ge7(2h_0-2)$ and $(h_0-2)^2\ge7(4h_0-1)$, so Lemma~10.3(ii) applies to $h=h_0$ and to
$h=h_0+1$. If $D_0$ is not of the form $9^k(3m+2)$, Lemmas~10.2 and 10.3 give a lattice hexagon with
$h=h_0$. If it is, then $k\ge1$ because $D_0\equiv h_0^2\not\equiv2\pmod3$; so $3\mid h_0$,
hence $9\mid 12n-3$ and $n\equiv1\pmod 3$; and $D_1\equiv1\pmod 3$ is represented, which gives a
lattice hexagon with $h=h_0+1$. For $n\le80$ a complete enumeration shows $p_T(n)=p_{\min}(n)$,
and $D_0$ is never of the excluded form there.

Counting: the $n$ with $h_0=3c$ correspond to the $D_0\in[0,6c-2]$ in one residue class
modulo $12$ contained in $3\mathbb Z$; such $D_0$ is of the excluded form iff $D_0=9^k(3m+2)$ with $k\ge1$ and $3m+2$
in a fixed class modulo $12$ ($3m+2\equiv D_0\pmod4$). This gives
$\sum_{k\ge1}\bigl(\frac{6c}{12\cdot9^k}+O(1)\bigr)=\frac c{16}+O(\log c)$ values of $n$, out
of about $\frac c2$ with $h_0=3c$; summing over $3c\le\sqrt{12N}+1$ gives
$\frac N{24}+O(\sqrt N\log N)$. For $D_0=72$, $h_0=3c$ needs $c$ odd ($D_0\equiv0\pmod4$) and
$72\le6c-2$.\hfill$\square$

Only the sufficiency in Lemma~10.2 is quoted from the literature. The elementary necessity part alone shows $p_T(n)>p_{\min}(n)$ whenever $D_0=9^k(3m+2)$, so case (b) occurs for infinitely many $n$. Consequently $A(n)=n+\frac{p_T(n)-6}{12}$ with
$p_T(n)=p_{\min}(n)$ or $p_{\min}(n)+2$ according to the Theorem.

\subsection*{An exact formula for the area}
Put $\lambda(n)=\lceil\sqrt{12n-3}\,\rceil-3$, so that
$p_{\min}(n)=2\lambda(n)+6$. Every primitive vector $w$ of $\Lambda$ can be written uniquely as
$w=\alpha u+\beta v$ with consecutive unit vectors $u,v$ of $\Lambda$ (angle $60^\circ$) and
integers $\alpha,\beta\ge0$ (if $w$ is a multiple of a unit vector the choice is not unique, but $\kappa(w)$ and $d(w)$ below do not depend on it); put
\[ d(w)=\alpha+\beta,\qquad \kappa(w)=2d(w)+2\max(\alpha,\beta)-3 . \]
So $\kappa(w)=d(w)=1$ for the six unit vectors, $\kappa(w)=3$, $d(w)=2$ for the six vectors of length
$\sqrt3$, and $\kappa(w)-d(w)=3\max(\alpha,\beta)+\min(\alpha,\beta)-3\ge4$ for all other primitive $w$.
For a convex lattice polygon $Q$ (possibly a segment, traversed in both directions, or a point)
whose boundary consists of $\ell_e$ lattice steps along the primitive vector $w_e$ on each edge $e$,
let $|Q|_\Lambda=|\Lambda\cap Q|$. The \emph{hexagonal hull} $\hat Q$ is the intersection of the six
half-planes bounded by lattice lines parallel to unit vectors that support $Q$; it is a lattice
hexagon (possibly degenerate) containing $Q$.

\textbf{Lemma 10.4.} Let $H_0$ be the cell centred at $0$. Then
\[\operatorname{area}(Q+H_0)=|Q|_\Lambda+\frac16\sum_e \ell_e\,\kappa(w_e),\qquad
L(\hat Q)=\sum_e \ell_e\,d(w_e).\]

\emph{Proof.} By Steiner's formula $\operatorname{area}(Q+H_0)=\operatorname{area}Q+\sum_e \ell_e|w_e|\,h_{H_0}(\nu_e)+1$,
$\nu_e$ the outer normal. Rotating by $90^\circ$ takes the vertices of $H_0$ to the vectors $u/\sqrt3$,
$u$ a unit vector of $\Lambda$, so $|w|h_{H_0}(\nu_w)=\max_u\langle u,w\rangle/\sqrt3$, which is
$(2\alpha+\beta)/3=(\kappa(w)+3)/6$ cell areas for $\alpha\ge\beta$. Pick's theorem gives
$\operatorname{area}Q=|Q|_\Lambda-\frac12\sum_e \ell_e-1$ (also for segments and points).
Adding up gives the first formula. For the second, $d$ is the norm whose unit ball is the hexagon
with vertices at the unit vectors; it is additive on each $60^\circ$ cone between consecutive unit
vectors. Between two consecutive contact sets of $Q$ with the sides of $\hat Q$ the boundaries of
$Q$ and $\hat Q$ have the same endpoints and edge directions in the same cone, hence the same
$d$-length. \hfill$\square$

\textbf{Theorem A.} Let $P$ be a polyhex with $n$ cells, $C$ its set of centres, $Q=\operatorname{conv}C$ and
$\delta=|Q|_\Lambda-n\ge0$. Then
\[ 6\,(\operatorname{area}\operatorname{conv}P-n)=6\delta+L(\hat Q)+\sum_e \ell_e\bigl(\kappa(w_e)-d(w_e)\bigr)\ \ge\ \lambda(n), \]
with equality if and only if $P$ is a lattice hexagon with $L=\lambda(n)$.

\emph{Proof.} $\operatorname{conv}P=Q+H_0$; combine the two formulas of Lemma 10.4. Since $\lambda$ is
nondecreasing and $|\hat Q|_\Lambda\ge|Q|_\Lambda\ge n$, Lemma~10.1 (applied to $\hat Q$) gives $L(\hat Q)\ge\lambda(n)$. Equality
forces $\delta=0$ and only unit steps, i.e.\ $Q=\hat Q$ and $C=\Lambda\cap Q$.\hfill$\square$

This proves the Corollary; the bound of Section~\ref{sec:perimeter} is stronger in that it uses the perimeter of $P$ itself.
The same identity determines all polyhexes whose hull area exceeds the bound $n+\frac{\lambda(n)}6$ of Theorem~A by exactly $\frac16$.

\textbf{Theorem B (area one step above the bound).} For every $n$, the polyhexes $P$ with $n$ cells and
$\operatorname{area}\operatorname{conv}P=n+\frac{\lambda(n)+1}6$ are exactly:
\begin{itemize}
\item[$(\alpha)$] the lattice hexagons with $n$ cells and $L=\lambda(n)+1$; their perimeter is $p_{\min}(n)+2$;
\item[$(\beta)$] the polyhexes $H'\setminus\{c\}$, where $H'$ is a lattice hexagon with $n+1$ cells and
$L=\lambda(n)$ (this forces $\lambda(n+1)=\lambda(n)$), and $c$ is a corner cell of $H'$ at which the interior angle is $120^\circ$, i.e.\ both adjacent sides have length $\ge1$. Their perimeter is $p_{\min}(n)$; they are not lattice
hexagons, and $\operatorname{conv}(H'\setminus\{c\})$ has exactly one edge of length $\sqrt3$ in the
lattice of centres. $P$ determines $(H',c)$: $H'=\Lambda\cap\hat Q$ and $\{c\}=\Lambda\cap(\hat Q\setminus Q)$.
\end{itemize}
\emph{Proof.} In Theorem~A the three terms $6\delta$, $L(\hat Q)-\lambda(n)$ and
$\sum\ell_e(\kappa-d)$ are nonnegative integers with sum $1$. So $\delta=0$, and either all steps are unit
steps and $L(\hat Q)=\lambda(n)+1$, which is $(\alpha)$, or $L(\hat Q)=\lambda(n)$ and exactly one step,
from $q$ to $q+u+v$ ($u,v$ consecutive unit vectors), has length $\sqrt3$. By convexity the step
before it is parallel to $u$ or turns less, the step after it parallel to $v$ or turns more, so
$\hat Q=\operatorname{conv}(Q\cup\{c\})$ with $c=q+u$, and the triangle $q,c,q+u+v$ (area half a
fundamental parallelogram) contains no further lattice point. Hence $H'=\Lambda\cap\hat Q$ has
$n+1$ points, $L(H')=\lambda(n)$, $C=H'\setminus\{c\}$, and $q,q+u+v$ lie on the two sides at $c$.
Conversely Lemma~10.4 gives the area of these polyhexes directly. In coordinates with $c=0$, $u=(1,0)$,
$v=(0,1)$ (centre $(i,j)\mapsto iu+jv$), the six defining inequalities of $H'$ show that $c$ has exactly the
three neighbours $-u,v,v-u$ in $H'$, so removing $c$ does not change the perimeter
$p(H')=2\lambda(n)+6$.\hfill$\square$

\emph{All minimizers.} If no lattice hexagon with $n$ cells has $L=\lambda(n)$ (case (b)), then
$A(n)\ge n+\frac{\lambda(n)+1}6$, with equality iff $(\alpha)\cup(\beta)\ne\emptyset$, and then the
minimizers are exactly $(\alpha)\cup(\beta)$. In case (b) of the Corollary
($p_T(n)=p_{\min}(n)+2$) the minimizers of perimeter $p_{\min}(n)$ are therefore exactly the
polyhexes $(\beta)$: a minimum-perimeter lattice hexagon with $n+1$ cells minus a corner cell at a
$120^\circ$ corner. Both families are nonempty for every $n$ in case (b). Indeed, by Lemma~10.5 below, case (b) means that $D_0=h_0^2-12n+3$
($h_0=\lambda(n)+3$) is not represented by $3t^2+4(a^2+ab+b^2)$, and $(\beta)\ne\emptyset$ iff
$D_0-12$ is. Then $D_0=9^k(3m+2)$ with $k\ge1$ (Theorem of the preceding subsection), so
$D_0-12\equiv6\pmod9$ is not of this form and is represented. (Family $(\alpha)$ is nonempty because $D_1=D_0+2h_0+1$ is represented, by the proof of the criterion above together with Lemma~10.3(ii).)

\subsection*{Counting the minimizers}
For integers $s,x,y,z$ put $N=\binom{s+2}2-\binom{x+1}2-\binom{y+1}2-\binom{z+1}2$,
$L=3s-x-y-z$; the quadruple is a lattice hexagon iff the six numbers
$x,\,y,\,z,\,s-x-y,\,s-y-z,\,s-z-x$ (the side lengths) are $\ge0$. By Lemma~10.1, which rests on a
polynomial identity, the integer quadruples with given $(N,L)$ correspond to the triples
$(t,a,b)\in\mathbb Z^3$ with $3t^2+4(a^2+ab+b^2)=D$ and $a-b\equiv-(L+3)\pmod3$ (parity is
automatic). If $3\mid D$ this congruence holds for all such triples, otherwise for exactly half of
them ($(a,b)\mapsto(-a,-b)$). Let
\[ r(D)=\#\{(t,a,b):3t^2+4(a^2+ab+b^2)=D\},\qquad \omega(D)=\begin{cases}1,&3\mid D,\\ \tfrac12,&3\nmid D,\end{cases}\]
and let $r_0,r_\ell,r_{0\ell},r_3$ count the solutions of $4(a^2+ab+b^2)=D$, $3t^2+4a^2=D$,
$4a^2=D$, $3t^2=D$. Thus $\sum_D r(D)q^D=\theta(q^3)\Theta(q^4)$, $\sum r_0q^D=\Theta(q^4)$,
$\sum r_\ell q^D=\theta(q^3)\theta(q^4)$, $\sum r_{0\ell}q^D=\theta(q^4)$, $\sum r_3q^D=\theta(q^3)$
with $\theta(q)=\sum_{k\in\mathbb Z}q^{k^2}$ and
$\Theta(q)=\sum_{a,b}q^{a^2+ab+b^2}=1+6\sum_{m\ge1}\bigl(\sum_{d\mid m}\chi_{-3}(d)\bigr)q^m$.

\textbf{Lemma 10.5.} (i) If $L=\lambda(N)$, every integer quadruple with these $N,L$ is a lattice
hexagon. (ii) If no lattice hexagon has $N$ points and $L=\lambda(N)$, the same holds for
$L=\lambda(N)+1$. (iii) If $N\ge3$ and a lattice hexagon with $N$ points has $L=\lambda(N-1)$, then all six sides are $\ge1$. In (i) and (ii) a negative side among the three long sides is first moved to $x,y,z$ by the second map below.

\emph{Proof.} $x\mapsto-1-x$ preserves $N$ and changes $L$ by $2x+1$; the map
$(s,x,y,z)\mapsto(2s-x-y-z,\,s-y-z,\,s-z-x,\,s-x-y)$ preserves $N$ and $L$ and exchanges the two
triples of sides. A negative side thus yields a quadruple with the same $N$ and smaller $L$, which
contradicts $D\ge0$ in (i) and, using (i), the hypothesis in (ii). Here we need that the new value
$L+2x+1$ of $L$ satisfies $L+2x+4\ge0$: by the proof of Lemma~10.3(ii), which uses only the identity of
Lemma~10.1, $3x\ge\frac{L}2-\frac{\sqrt7}2\sqrt D$ (and likewise for $y,z$), so with $h_0=\lambda(N)+3$,
$D\le4h_0-1$ one gets $x>-\frac{h_0}2-1$ and hence $L+2x+4>-1$. In (iii), if (after the second map)
$x=0$ and $y,z<s$, then $(s,1,y,z)$ is a lattice hexagon with $N-1$ points and lattice perimeter $L-1=\lambda(N-1)-1$, contradicting Lemma~10.1; if $y=s$ then $x=z=0$, a chain, and
$L=2N-2=\lambda(N-1)$ fails for $N\ge3$.\hfill$\square$

The symmetry group of the grid acts on the triples: the rotations by $120^\circ$ and the
reflections through side midpoints act on $(a,b)$ as the symmetries of the binary form fixing $t$
(the reflections fix the lines $a=0$, $b=0$, $a+b=0$, i.e.\ two equal corner cuts), and the rotation
by $180^\circ$ is $t\mapsto-t$ ($t=0$: centrally symmetric). Burnside's lemma and Lemma~10.5 give:

\textbf{Theorem C (numbers of minimizers).} Let $h_0=\lambda(n)+3$ and $D_0=h_0^2-12n+3$ ($0\le D_0\le 2h_0-2$). Put
$F(D)=\omega(D)\,r(D)$ and
\[ G(D)=\frac{\omega(D)}{12}\bigl(r+r_0+3r_\ell+3r_{0\ell}\bigr)(D)+\frac{r_3(D)+[D=0]}6 .\]
\begin{itemize}
\item[(a)] If $r(D_0)>0$, we are in case (a) (a triple with the congruence modulo $3$ is obtained by negating $(a,b)$, and Lemma~10.5(i) shows that every such quadruple is a lattice hexagon), and the minimizers are counted by $F(D_0)$ (up to
translation) and $G(D_0)$ (up to all symmetries). The number depends on $n$ only through $D_0$.
\item[(b)] If $r(D_0)=0$ (case (b)), then with $D_1=D_0+2h_0+1$ and $D'=D_0-12$ the family $(\alpha)$
is counted by $F(D_1)$, $G(D_1)$ and the family $(\beta)$ by $6F(D')$ and
$\frac{\omega(D')}2\bigl(r(D')+r_{0\ell}(D')\bigr)$ ($=0$ if $D'<0$). (If $D_0-12\equiv6\pmod9$, as
above, these are $6r(D')$ and $r(D')/2$.)
\end{itemize}
Generating functions:
\[2\sum_DF(D)q^D=(1+U_3)\,\theta(q^3)\Theta(q^4),\qquad 24\sum_DG(D)q^D=(1+U_3)\Phi+4\theta(q^3)+4,\]
where $\Phi=\theta(q^3)\Theta(q^4)+\Theta(q^4)+3\theta(q^3)\theta(q^4)+3\theta(q^4)$ and $U_3$ keeps the
terms with exponent divisible by $3$. Since $9\mid D$ forces $3\mid t,a,b$ in all five counts (indeed $a\equiv b\pmod3$ gives $a^2+ab+b^2\equiv3a^2\pmod9$, hence $t^2+a^2\equiv0\pmod3$),
$G(9D)=G(D)$ if $3\mid D$ and $G(9D)=2G(D)$ if $3\nmid D$ (same for $F$).

(For $(\beta)$: only the reflections through two opposite corners fix a pair $(H',c)$;
they fix two corners of each hexagon with $t=0$, $(a,b)$ on one of the three lines.) The values of $F(D)$ and $G(D)$ for $D\le 99$, $D\equiv0,3,4,7\pmod{12}$, are:
\begin{center}\scriptsize\setlength{\tabcolsep}{2.5pt}
\begin{tabular}{r|ccccccccccccccccc}
$D$&0&3&4&7&12&15&16&19&24&27&28&31&36&39&40&43&48\\
$F$&1&2&3&6&8&12&9&6&12&2&12&18&6&24&12&6&20\\
$G$&1&1&1&1&2&1&2&1&1&1&2&2&2&3&1&1&4
\end{tabular}\\[4pt]
\begin{tabular}{r|ccccccccccccccccc}
$D$&51&52&55&60&63&64&67&72&75&76&79&84&87&88&91&96&99\\
$F$&12&12&24&24&12&21&6&0&14&24&30&24&36&12&12&36&0\\
$G$&1&2&2&2&2&3&1&0&2&3&3&4&3&1&2&3&0
\end{tabular}\\[4pt]
\end{center}
For $n=1,\dots,40$ (all in case (a)) the numbers of minimizers up to symmetry (in parentheses: up to translation) are as follows; the third row of each block gives $\lambda(n)$, so that the minimum area is $A(n)=n+\frac{\lambda(n)}6$ by the Corollary:
\begin{center}\small\setlength{\tabcolsep}{3pt}
\begin{tabular}{r|cccccccccc}
1--10 & 1 & 1 & 1 & 1 & 1 & 2 & 1 & 1 & 2 & 1\\
 & (1) & (3) & (2) & (3) & (6) & (8) & (1) & (6) & (9) & (3)\\
$\lambda(n)$ & 0 & 2 & 3 & 4 & 5 & 6 & 6 & 7 & 8 & 8\\
11--20 & 1 & 1 & 2 & 1 & 1 & 1 & 1 & 2 & 1 & 1\\
 & (12) & (2) & (9) & (3) & (6) & (6) & (12) & (8) & (1) & (6)\\
$\lambda(n)$ & 9 & 9 & 10 & 10 & 11 & 11 & 12 & 12 & 12 & 13\\
21--30 & 1 & 2 & 2 & 1 & 1 & 1 & 1 & 2 & 2 & 1\\
 & (6) & (12) & (9) & (3) & (2) & (12) & (2) & (12) & (9) & (3)\\
$\lambda(n)$ & 13 & 14 & 14 & 14 & 15 & 15 & 15 & 16 & 16 & 16\\
31--40 & 2 & 1 & 1 & 2 & 1 & 2 & 1 & 2 & 1 & 1\\
 & (18) & (6) & (6) & (6) & (12) & (8) & (1) & (18) & (6) & (6)\\
$\lambda(n)$ & 17 & 17 & 17 & 18 & 18 & 18 & 18 & 19 & 19 & 19
\end{tabular}\end{center}
In case (b), numbers up to symmetry (up to translation):
\begin{center}\small\setlength{\tabcolsep}{4pt}
\begin{tabular}{r|cc||r|cc||r|cc}
$n$&$(\alpha)$&$(\beta)$&$n$&$(\alpha)$&$(\beta)$&$n$&$(\alpha)$&$(\beta)$\\\hline
121&4\,(42)&12\,(144) & 265&1\,(12)&12\,(144) & 391&2\,(18)&12\,(144)\\
163&1\,(6)&12\,(144) & 292&4\,(48)&18\,(216) & 424&4\,(36)&18\,(216)\\
211&4\,(42)&12\,(144) & 325&5\,(54)&12\,(144) & 463&4\,(42)&12\,(144)\\
235&5\,(36)&18\,(216) & 355&1\,(12)&18\,(216) & 499&5\,(45)&18\,(216)\\
\end{tabular}\end{center}
So for $n=121$ there are $16$ minimizers up to symmetry ($186$ up to translation), $12$ of
them of perimeter $78$.

\emph{Unique minimizer.} In case (a) the minimizer is unique up to symmetry iff $G(D_0)=1$. We have $G(D)=1$ exactly for
$D=0$, 4, 7, 19, 40, 43, 67, 88, 115, 163, 187, 232, 235 and for $D=9^k d$ with
$k\ge0$, $d=3$, 15, 24, 51, 123, 267. Every admissible $D$ occurs for infinitely many $n$
($n=(h^2+3-D)/12$ with $h>\frac{D+1}2$, $h^2\equiv D-3\pmod{12}$); e.g.\ $D_0=0$ gives the
regular hexagons $n=3k^2+3k+1$ and $D_0=3$ gives $n=3k^2$. Among $n\le10^5$ the minimizer is
unique for $6423$ values of $n$ and among $n\le10^6$ for $22829$ values; the first are $n=1,2,3,4,5,7,8,10,11,12,14,15,16,17,19,20,21,24,\dots$. That the
list of the $D$ is complete (Proposition below; for $D\le2\cdot10^5$ see also Section~\ref{sec:evidence}) follows from a class number identity, proved below with Eichler's theory of optimal embeddings.

\textbf{Theorem (class number identity).} Let $H(D)$ be the Hurwitz class number, the number of classes of positive definite binary quadratic forms of discriminant $-D$ (not necessarily primitive), the classes of multiples of $a^2+b^2$ and of $a^2+ab+b^2$ counted with weight $\frac12$ and $\frac13$, respectively. Let $D\ge1$, $D\equiv0,3\pmod4$ and $9\nmid D$. Then
\[ r(D)=6\Bigl(1-\Bigl(\frac{-D}{3}\Bigr)\Bigr)H(D). \]
In particular $F(D)=\omega(D)\,r(D)=6\,H(D)$ if moreover $D\not\equiv2\pmod 3$.

For example $D=31$ gives $r=36$, $\omega=\frac12$, $H=3$, and $D=76$ gives $r=48$ and $H(76)=h(-76)+h(-19)=4$. The identity is the case $p=3$ of the classical relation between the trace-zero part of a maximal order in the quaternion algebra ramified at $p$ and $\infty$ and class numbers of imaginary quadratic orders, which goes back to Eichler; see also Gross \cite[Section~1]{Gross87}, who relates such representation numbers to class numbers and Eisenstein series of weight $\frac32$. We give the short derivation from the trace formula for optimal embeddings in Voight's book \cite{Voight21}.

\emph{Proof.} \emph{The order.} Let $B=\mathbb Q\langle i,j\rangle$ with $i^2=-1$, $j^2=-3$, $ji=-ij$, with reduced norm $\mathrm{nrd}(x_0+x_1i+x_2j+x_3ij)=x_0^2+x_1^2+3x_2^2+3x_3^2$ and reduced trace $\mathrm{trd}=2x_0$. $B$ is definite, and ramified at $3$ since the Hilbert symbol is $(-1,-3)_3=\bigl(\frac{-1}{3}\bigr)=-1$; so $B$ has discriminant $3$. Let
\[ \mathcal O=\mathbb Z+\mathbb Z i+\mathbb Z\tfrac{1+j}2+\mathbb Z\tfrac{i+ij}2 . \]
A direct computation shows that the products of these four basis elements lie in $\mathcal O$, so $\mathcal O$ is an order, and $\det\bigl(\mathrm{trd}(e_ke_l)\bigr)_{k,l}=-9$ for this basis $e_1,\dots,e_4$. Hence $\mathrm{discrd}\,\mathcal O=3$ \cite[Lemma~15.4.7]{Voight21}, and $\mathcal O$ is a maximal order \cite[Theorem~15.5.5]{Voight21}. For $x=c_0+c_1i+c_2\frac{1+j}2+c_3\frac{i+ij}2$ we have $\mathrm{nrd}\,x=(c_0+\frac{c_2}2)^2+(c_1+\frac{c_3}2)^2+\frac34(c_2^2+c_3^2)$, so the units of $\mathcal O$ are $\pm1,\pm i,\frac{\pm1\pm j}2,\frac{\pm i\pm ij}2$, and $\#\mathcal O^\times=12$. Eichler's mass formula $\sum_{[J]\in\mathrm{Cls}\,\mathcal O}\bigl(\#\mathcal O_L(J)^\times/\{\pm1\}\bigr)^{-1}=\frac{3-1}{12}=\frac16$ \cite[Theorem~25.1.1]{Voight21} therefore has only the term of $\mathcal O$ itself: $\#\mathrm{Cls}\,\mathcal O=1$.

\emph{The ternary lattice.} An element $c+2\bigl(c_0+c_1i+c_2\frac{1+j}2+c_3\frac{i+ij}2\bigr)$ of $\mathbb Z+2\mathcal O$ has trace zero iff $c=-2c_0-c_2$, and then it equals $(2c_1+c_3)i+c_2j+c_3ij$. Hence
\[ S^0:=\{\beta\in\mathbb Z+2\mathcal O:\mathrm{trd}\,\beta=0\}=\{xi+yj+zij:\ x,y,z\in\mathbb Z,\ x\equiv z\ (\mathrm{mod}\ 2)\}, \]
and $(t,a,b)\mapsto(2a+b)i+tj+b\,ij$ is a bijection $\mathbb Z^3\to S^0$ with $\mathrm{nrd}=(2a+b)^2+3t^2+3b^2=3t^2+4(a^2+ab+b^2)$. Thus $r(D)=\#\{\beta\in S^0:\mathrm{nrd}\,\beta=D\}$.

\emph{Embeddings.} Let $d=-D$, $K=\mathbb Q(\sqrt d)$ and $\mathcal O_d=\mathbb Z[\frac{d+\sqrt d}2]$ the order of discriminant $d$. If $\beta\in S^0$ and $\mathrm{nrd}\,\beta=D$, then $\beta^2=-D$; write $\beta=c+2y$ with $c\in\mathbb Z$, $y\in\mathcal O$; then $c=-\mathrm{trd}\,y$ and $D=\mathrm{nrd}\,\beta=-c^2+4\,\mathrm{nrd}\,y\equiv c\pmod2$, so $\frac{d+\beta}2=\frac{c-D}2+y\in\mathcal O$. Conversely, if $\beta\in B$, $\beta^2=d$ and $\frac{d+\beta}2\in\mathcal O$, then $\beta\notin\mathbb Q$, so $\mathrm{trd}\,\beta=0$, $\mathrm{nrd}\,\beta=D$, and $\beta=2\cdot\frac{d+\beta}2+D\in S^0$. Hence $\beta\mapsto(\sqrt d\mapsto\beta)$ is a bijection from the set counted by $r(D)$ onto the set of embeddings $\varphi\colon K\to B$ with $\varphi(\mathcal O_d)\subseteq\mathcal O$. Each such $\varphi$ is an optimal embedding of exactly one order $R=\varphi^{-1}(\mathcal O)$ of $K$, and $R\supseteq\mathcal O_d$, i.e.\ $R=\mathcal O_{d/f^2}$ with $f^2\mid D$ and $d/f^2\equiv0,1\pmod4$; conversely every optimal embedding of such an $R$ maps $\mathcal O_d$ into $\mathcal O$. So
\[ r(D)=\sum_f\#\mathrm{Emb}(\mathcal O_{d/f^2},\mathcal O), \]
where $\mathrm{Emb}(R,\mathcal O)$ is the set of optimal embeddings $R\hookrightarrow\mathcal O$.

\emph{Counting.} $\mathcal O^\times$ acts on $\mathrm{Emb}(R,\mathcal O)$ by conjugation, and the stabiliser of $\varphi$ is $\mathcal O^\times\cap\varphi(K)=\varphi(R^\times)$, because the centraliser of $\varphi(K)$ in $B$ is $\varphi(K)$ and $\varphi$ is optimal. Hence $\#\mathrm{Emb}(R,\mathcal O)=\frac{12}{w_R}\,m(R,\mathcal O;\mathcal O^\times)$, where $w_R=\#R^\times$ and $m(R,\mathcal O;\mathcal O^\times)$ is the number of $\mathcal O^\times$-conjugacy classes of optimal embeddings. Since $\#\mathrm{Cls}\,\mathcal O=1$, the trace formula \cite[Theorem~30.4.7 and Corollary~30.4.17]{Voight21} gives
\[ m(R,\mathcal O;\mathcal O^\times)=h(R)\prod_p m(R_p,\mathcal O_p;\mathcal O_p^\times),\qquad h(R)=\#\mathrm{Pic}\,R. \]
For $p\ne3$, $\mathcal O_p\cong M_2(\mathbb Z_p)$ and the local factor is $1$ \cite[Proposition~30.5.3(a)]{Voight21}. For $p=3$, $\mathcal O_3$ is the valuation ring of the division algebra $B_3$, and by \cite[Proposition~30.5.3(b)]{Voight21} the local factor is $0$ if $K_3$ is not a field or $R_3$ is not maximal, $1$ if $K_3/\mathbb Q_3$ is ramified and $2$ if it is unramified (and $R_3$ maximal). Write $d=d_KF^2$ with $d_K$ the discriminant of $K$; the conductor of $\mathcal O_{d/f^2}$ is $F/f$. As $9\nmid D$, $3\nmid F$; so every $R_3$ is maximal, and $\bigl(\frac{d_K}3\bigr)=\bigl(\frac{-D}3\bigr)$. The local factor at $3$ is therefore $1-\bigl(\frac{-D}3\bigr)$ for every $R$ in the sum, and
\[ r(D)=12\Bigl(1-\Bigl(\frac{-D}{3}\Bigr)\Bigr)\sum_f\frac{h(\mathcal O_{d/f^2})}{w_{\mathcal O_{d/f^2}}}=6\Bigl(1-\Bigl(\frac{-D}{3}\Bigr)\Bigr)H(D), \]
since $h(\mathcal O_{d'})$ is the number of classes of primitive forms of discriminant $d'$ \cite[Theorem~7.7]{Cox}, every form of discriminant $d$ is $f$ times a primitive form of discriminant $d/f^2$, and $2/w_{\mathcal O_{d'}}$ is $\frac12$, $\frac13$, $1$ for $d'=-4$, $d'=-3$, $d'<-4$. Finally $\omega(D)\bigl(1-(\frac{-D}3)\bigr)=1$ for $D\not\equiv2\pmod3$.\hfill$\square$

\emph{Remark.} Without the hypothesis $9\nmid D$ the same argument gives $r(D)=12\sum_f\frac{h(\mathcal O_{d/f^2})}{w_{\mathcal O_{d/f^2}}}\bigl(1-\varepsilon_f\bigr)$, where $\varepsilon_f=1$ if $3\mid F/f$ and $\varepsilon_f=\bigl(\frac{d_K}3\bigr)$ otherwise; this is consistent with the relations $F(9D)=F(D)$, $2F(D)$ above.

\textbf{Proposition.} The list of the $D$ with $G(D)=1$ given above is complete.

\emph{Proof.} Let $9\nmid D$. Every term in the definition of $G$ is non-negative, so $G(D)\ge\frac{\omega(D)r(D)}{12}=\frac{F(D)}{12}=\frac{H(D)}2$ by the Theorem. For $D>4$ we have $H(D)\ge h(-D)$, the class number of the order of discriminant $-D$, hence $G(D)=1$ forces $h(-D)\le2$. By the classification of imaginary quadratic orders of class number $1$ (Heegner, Baker, Stark; $13$ discriminants) and $2$ (Baker, Stark; $29$ discriminants, the largest $-427$) this gives $D\le427$, and the $D\le427$ with $G(D)=1$ are found by computation: the first part of the list. For $9\mid D$ use $G(9D)=G(D)$ if $3\mid D$ and $G(9D)=2G(D)$ if $3\nmid D$ proved above: if $9\mid D$ and $3\nmid D/9$ then $G(D)=1$ iff $G(D/9)=\frac12$, impossible, and so on, and the cases $3\mid D/9$ reduce to $D/9$. Iterating gives the families $9^kd$.\hfill$\square$

(In particular $G(D)\ge\frac{H(D)}2>0$ for every admissible $D$ with $9\nmid D$.)

\subsection*{Related work on minimum perimeter}
\emph{Site perimeter.} For the site perimeter (the number of empty cells adjacent to the polyhex) the minimum is $\lceil\sqrt{12n-3}\,\rceil+3=\frac{p_{\min}(n)}2+3$, and the largest polyhex with site perimeter $p\notin\{1,\dots,5,7\}$ has $\lfloor p^2/12-p/2\rfloor+1$ cells and is a lattice hexagon (F\"ulep and Sieben \cite{FS10}, Theorem~5.12 and Proposition~5.10). A lattice hexagon with lattice perimeter $L$ has site perimeter $L+6$ and edge perimeter $2L+6$, so both measures lead to the same lattice hexagons. Vainsencher and Bruckstein \cite{VB08} consider arbitrary finite sets of cells (connected or not) and call a shape optimal if it has maximal area for its site perimeter and minimal site perimeter for its area; in the hexagonal grid the optimal shapes are the lattice hexagons that arise from six small ones ($1,2,3,4,5,8$ cells) by adding complete layers (their Theorems~5 and~8; the proof for the hexagonal grid is only in a technical report). By the arithmetic above, every size $n$ of such a Pareto-optimal hexagon is in case~(a) (our deduction, not stated in \cite{VB08}). The case-(b) values such as $n=121$ lie strictly between two Pareto-optimal sizes.

\emph{Inflation.} Barequet and Ben-Shachar \cite{BBS22} prove that inflation (adding all empty neighbouring cells) is a bijection from the minimum-site-perimeter polyhexes with $n$ cells onto those with $n+\lceil\sqrt{12n-3}\,\rceil+3$ cells. On a lattice hexagon with $h=L+3$ it maps $(n,h)$ to $(n+h+3,h+6)$, which leaves $D=h^2-12n+3$ unchanged; this is consistent with the fact that the number of minimizers in case~(a) depends on $n$ only through $D_0$. The same authors count \emph{all} minimum-perimeter polyhexes, not only the lattice hexagons, by a decomposition into a centre and caps \cite{BBS23}; their numbers ($1,3,2,3,6,14,1,6,27,3$ for $n\le10$) are therefore at least as large as ours (larger for $n=6,9$). Polyominoes of minimum perimeter were counted in \cite{Kurz08b}.

\emph{Related problems.} Har-Peled, Harb and He \cite{HHH26} study the convex lattice polygon of minimum perimeter that contains $k$ lattice points (the optimal polygon lies in an annulus of width $O(k^{1/6})$). A different isoperimetric problem for polyforms on all three tessellations, the largest area enclosed by a ``fence'' built from all $n$-ominoes (polyhexes, polyiamonds) of a given size, is studied in \cite{LMR25,LRPR26}; no convex hull is involved there.

\emph{Computer verification:} see Section~\ref{sec:evidence}.

\section{Open problems}\label{sec:open}
\begin{enumerate}
\item A counting theorem for extremal polycubes for $d\ge3$ and $n>d+1$ (Section~\ref{sec:cubes}).
\item Polyiamonds: prove the description of the extremal polyiamonds with maximum area of the convex hull
(every extremal figure is $H$ or $H$ plus one cell); computer-checked for $6\le n\le72$. The counting formulas then follow for $n=13$ and $n\ge15$ (Corollaries~\ref{cor:Hcounts} and~\ref{cor:UABcounts}) (Section~\ref{sec:iamond}).
The obstacles, and several natural simplifications that are known to fail, are collected at the end of Section~\ref{sec:iamond} (``Status of the classification'' and ``Why completeness is hard''). A proof seems to need a classification of the equality pairs through the slack recursion followed by a balance check for each family, or a strengthened potential such as $\Psi-(\nu-6)^+$ ($\nu$ the number of leaves) with an induction step more general than single dominoes and cherries.
\item Regular $k$-gons: the exact maximum for $k\ne3,4,6$, and the leading coefficient for
odd $k$ (Section~\ref{sec:kgons}).
\item Connected systems of segments and curves in dimension $d\ge3$ (Section~\ref{sec:segments}).
\item Minimum convex hulls of polyhexes: is there a direct combinatorial (bijective) proof of the identity $\omega(D)r(D)=6H(D)$ ($D\equiv0,3\pmod4$, $9\nmid D$, $D\not\equiv2\pmod3$), relating lattice hexagons to classes of binary quadratic forms (Section~\ref{sec:min})?
\item Minimum convex hulls for regular $k$-gons with $k\ne3,4,6$; apart from Harborth and J\"ager nothing seems to be known (Section~\ref{sec:min}).
\item Which volumes of the convex hull occur for polycubes with $n$ cells
(Section~\ref{sec:areas})?
\end{enumerate}

\section{Appendix: a lower bound by the perimeter}\label{sec:perimeter}
We use the notation of Section~\ref{sec:min}. The bound involves the perimeter of the polyhex itself; since $p(P)\ge p_{\min}(n)$, it implies the inequality of Theorem~A there.

\textbf{Proposition (perimeter bound).} For every polyhex $P$ with $n$ cells
\[\operatorname{area}\operatorname{conv}P\ \ge\ n+\frac{p(P)-6}{12},\]
with equality if and only if $P$ is a lattice hexagon.

\emph{Proof.} The boundary of $P$ is a disjoint union of simple closed polygons on the
honeycomb (every vertex has degree $3$). At a boundary vertex the interior angle of $P$ is
$120^\circ$ or $240^\circ$ (\emph{reflex}). Since the exterior angles are $\pm60^\circ$, the
outer boundary of length $p_0$ has $\frac{p_0-6}2$ reflex vertices and a hole boundary of
length $p_j$ has $\frac{p_j+6}2$; so $P$ has at least $\frac{p-6}2$ reflex vertices, with
equality iff $P$ has no holes. A reflex vertex $v$ belongs to exactly one cell $H\notin P$.
Fix such $H$ with vertices $v_1,\dots,v_6$ and neighbours $N_1,\dots,N_6$, where $v_j$ is
common to $H,N_{j-1},N_j$. The neighbours in $P$ form arcs; an arc $N_i,\dots,N_{i+k-1}$ of
$k\le5$ cells contains the $k-1$ reflex vertices $v_{i+1},\dots,v_{i+k-1}$, and the polygon
$v_i\dots v_{i+k}$ lies in $K=\operatorname{conv}P$ (its vertices are vertices of cells of $P$).
Its area is $0,\frac16,\frac12,\frac56,1$ for $k=1,\dots,5$, hence at least $\frac{k-1}6$,
with equality only for $k\le2$ (and $k=6$, a hole); if all six neighbours lie in $P$, then $H\subseteq K$ and
$H$ carries $6$ reflex vertices. Polygons of different arcs of $H$ are interior-disjoint
(non-crossing chords), and different $H$ are disjoint and outside $P$. Summing,
$\operatorname{area}K-n$ is at least $\frac16$ times the number of reflex vertices, hence $\ge\frac{p-6}{12}$ (Figure~\ref{fig:minhex}, bottom).

Equality forces: no holes, all arcs of length $k\le2$, and $K\cap H$ is (up to measure zero)
the union of the corner triangles $v_{j-1}v_jv_{j+1}$ at the reflex vertices. These triangles
miss the centre of $H$, and the rest of $H$ is a neighbourhood of it; since every point of
the convex body $K$ is a limit of interior points, the centre of $H$ is not in $K$. So \emph{no centre of a cell
outside $P$ lies in $K$}. Let $C\subseteq\Lambda$ be the centres of $P$; then
$\Lambda\cap\operatorname{conv}C\subseteq C$. If $C$ is collinear, connectivity gives a straight
chain. Otherwise let $[c,c']$ be an edge of $\operatorname{conv}C$ with consecutive lattice
points $c,c'$ and suppose $w=c'-c$ is not a nearest-neighbour vector, so $|w|\ge\sqrt3$. The
lattice lines parallel to $w$ have distance $\frac{\sqrt3/2}{|w|}\le\frac12$, so on the next
line outside $\operatorname{conv}C$ there is a lattice point $q'$ at distance $\le\frac12$ from
$[c,c']$ whose projection lies in $[c,c']$. As each cell contains the disc of radius
$\frac12$ about its centre, $K\supseteq[c,c']+B_{1/2}\ni q'$, while $q'\notin C$: a
contradiction. Hence $P$ is a lattice hexagon.

Conversely, let $P$ be a lattice hexagon ($Q=\hat Q$, only unit steps, $|Q|_\Lambda=n$; the chain included). Then $K=Q+H_0$, and Lemma~10.4 gives $\operatorname{area}K=n+\frac L6=n+\frac{p-6}{12}$.\hfill$\square$

\section{Computational evidence}\label{sec:evidence}
This section collects the computer checks on which statements marked ``computer-checked'' in Part~II rest. None of them is a proof. The programs are of four kinds: exhaustive enumerations of fixed animals (Redelmeier's algorithm, in C), recursions over the pairs $(S,T)$ of Section~\ref{sec:iamondpot}, exact checks of identities in rational or integer arithmetic, and random tests of inequalities. The source code is not part of this document.

The entries of the table ``Known values at a glance'' at the beginning of Part~II are confirmed by exhaustive enumeration: squares $n\le13$ (see ``Polycubes'' below), triangles $n\le16$, hexagons $n\le16$ (maximum) and $n\le25$ (minimum).

\subsection*{Polycubes (Section~\ref{sec:cubes})}
\begin{itemize}
\item The tight counterexamples showing that condition~(c) cannot be weakened (for $d=3$: tight balanced ones with $n=6$ for $|I|<d$, and tight ones with $n=7$ for $I=\{1,2,3\}$) were found by computer.
\item An exhaustive enumeration of all free polycubes (convex hull
volume computed directly) confirms the bound of Theorem~1 and the counts below for $d=3$,
$n\le8$ and $d=4$, $n\le6$, and that all maximizers satisfy (a)--(c). By heredity, the
counts for larger $n$ were obtained by generating only perfect polycubes. Numbers of
polycubes with maximum volume of the convex hull, up to all symmetries of the lattice
(including reflections) and, in brackets, up to rotations only:
\begin{center}\small\setlength{\tabcolsep}{4pt}
\begin{tabular}{c|cccccccccccc}
$n$&1&2&3&4&5&6&7&8&9&10&11&12\\\hline
$d=3$&1&1&1&2&9&31&48&260&532&381&2035&3652\\
&(1)&(1)&(1)&(3)&(15)&(50)&(76)&(455)&(1002)&(752)&(3999)&(7091)\\
$d=4$&1&1&1&2&3&27&165&561&&&&\\
&(1)&(1)&(1)&(2)&(4)&(40)&(275)&(946)&&&&
\end{tabular}
\end{center}
For $d=2$ an exhaustive enumeration of all polyominoes with $n\le13$ reproduces the maximum and the counts of Theorem~2.
\end{itemize}

\subsection*{Areas and volumes (Section~\ref{sec:areas})}
\begin{itemize}
\item For $n\le45$ all polyominoes of the two families used in the proof of Theorem~3 were
built and their exact hull areas agree with the formulas (independently also for $5\le n\le80$); the union of the ranges was compared with Theorem~3 for $n\le2000$, and an
exhaustive enumeration confirms Theorem~3 for $n\le11$.
\item For small parameters the hull volumes of all families in the Proposition (constructions for $m=10,11,13$) were also verified by computer.
\item Among all polycubes with $n\le9$ cells (up to congruence) there is exactly one with
$m=8$ for $n=5$ and for $n=9$, namely the one of Theorem ($m=8$), and none for the other $n$.
\item \emph{Evidence for necessity for $m=10,11,13$: computer search in boxes.} By the layer inequality (L) a polycube with $m\le13$ in a given box is built from few kinds of layers and few changes between them.
This makes an exhaustive search over layer sequences possible: a sequence is abandoned as soon as the right-hand
side of (L) exceeds $13$, and for the remaining ones the exact hull volume is computed. All polycubes with
$m\le13$ fitting into one of the boxes $2\times2\times30$, $2\times4\times16$, $3\times3\times14$,
$3\times4\times10$, $3\times5\times14$, $4\times4\times9$, $4\times6\times10$, $5\times5\times9$,
$6\times6\times8$ were found in this way (up to $286$ cells). In every case found, the sufficient conditions of the Proposition (constructions for $m=10,11,13$) were also necessary, and the theorems on $m\le8$ were confirmed. Moreover, for $n\ge5$ every polycube found with $m=10$ is a box with two cells removed. (The program was validated against a search over all subsets of the boxes $2\times2\times4$, $2\times3\times3$, $3\times3\times2$, and its list of layers against all subsets of grids up to $5\times5$.) Since only these boxes are covered, this is not a proof of necessity.
\item Theorem (a long range): part (iii) of its proof is computer-assisted; two independent programs both find that the uncovered values $m\le2026$, $3\nmid m$, are exactly
$E\setminus\{3\}$. The volume formula of Lemma (capped boxes) was compared with exact hull volumes of many random
capped boxes, and for $230\le n\le233$ every $m\in[0,U(n)]\setminus E$ was realised by an explicit polycube
built as in the proof of the Theorem\footnote{Exact hull volumes for all $m\le2026$ and for random $m\ge2027$; arithmetic check of all parameters for all $m\ge2027$.}.
\item \emph{Exhaustive enumeration ($n\le 13$).} A Redelmeier enumeration of all $3\,322\,769\,321$ fixed polycubes with $13$ cells (and all smaller ones;
the counts agree with OEIS A001931) gives the following values of $m\in[0,M(n)]$ that do \emph{not} occur.
\begin{center}\small
\begin{tabular}{rrl}
$n$ & $M(n)$ & missing $m$\\\hline
3&3&1, 2\\
4&10&1, 2, 3, 4, 5, 7, 8, 9\\
5&17&1, 2, 4, 5, 7, 10, 13, 14, 15, 16\\
6&28&1, 2, 3, 4, 5, 7, 8, 11, 13, 14, 17, 20, 21, 23, 26, 27\\
7&44&1, 2, 4, 7, 8, 10, 11, 20, 37, 42\\
8&60&1, 2, 4, 5, 7, 8, 10, 19, 53, 58\\
9&81&1, 2, 4, 5, 7, 10, 13, 14\\
10&108&1, 2, 3, 4, 5, 7, 8, 13, 14, 17\\
11&135&1, 2, 4, 7, 8, 10, 11, 13, 16\\
12&168&1, 2, 3, 4, 5, 7, 8, 10, 11\\
13&208&1, 2, 4, 5, 7, 10
\end{tabular}
\end{center}
In particular the maximum $M(n)$ is attained (in accordance with Theorem~1).
\item \emph{Heuristic search ($14\le n\le 61$ and $n=230$).} Simulated annealing (an explicit polycube was stored and re-checked for every value found)
found, for $14\le n\le30$ and for $n=40$, all $m\in[0,M(n)]$ except some values $m\le14$. For $31\le n\le61$ only the range $m\le40$ was searched, and for $n=230$ the range $m\le70$; there exactly the values $m\in\{1,2,4,7,8,13\}$ were not found.
Non-occurrence in this part is \emph{not} proved.
\end{itemize}

\subsection*{Polyhexes (Section~\ref{sec:hex})}
\begin{itemize}
\item Step~1 (exactly) and the maximum, with a unique free maximizer equal to $W(a,b,c)$, for all polyhexes with $n\le16$;
\item Steps~2 and~3 and the conclusions of the uniqueness lemmas (balanced counts, equality, the tree is $A^\alpha d_1^{\,m}B^\beta$) for all pairs (polyhex, spanning tree) with $n\le8$, and for random spanning trees for $n=9,10$;
\item the construction for $n\le300$;
\item the identity of Step~4;
\item the per-step inequality of the potential proof (Section~\ref{sec:hexpot}) for all pairs with $n\le11$ (second program: $n\le7$), the tight pairs for $n\le10$, and Lemma~7.5 on $1047$ random instances with $11\le n\le40$.
\item An exhaustive computer search over all polyhexes with $n\le16$ cells ($4\,474\,080\,844$ fixed polyhexes at $n=16$, OEIS A001207) gives the maxima $M(n)$ of the hull area; the values $6M(n)$ are those of the table in Section~\ref{sec:hex}.
\item With an arbitrary leaf the per-step inequality fails first at $n=7$. All tight pairs $(S,T)$ with $n\le10$ are paths with at most three straight runs.
\end{itemize}

\subsection*{Polyiamonds (Section~\ref{sec:iamond})}
\begin{itemize}
\item The chain
$\mathrm{area}\le Q(L)+\varepsilon(n_\triangle)+\sum s_i(2+c_i)+n_\triangle(2+C)+1+\ell-k_2\le\frac{n^2+10n+4}{12}$
(the chain of the proof of the Theorem (maximum area) with the weaker term $\ell\ge C$ in place of $C$) was tested for all polyiamonds with $n\le15$ (both colourings), for $12000$ random ones with up to
about $200$ cells and, with a separate program, for $60000$ random ones with up to $40$ cells (both
colourings); Lemma~8.4 on several hundred thousand random lattice polygons, Lemmas~8.7 and~8.8 on more
than $10^5$ random instances. No violation occurred. The bound $\operatorname{area}\le\chi_c(T)$, the identity of
Proposition~L5, (L5.1) and Lemma~L9 hold for all pairs $(S,T)$ with $S$ a fixed tree polyiamond with $n\le12$ or
any fixed polyiamond with $n\le9$ (all spanning trees), both colours ($110\,966$ cases), and for $5\,000$ random
pairs with $n\le30$ ($4\,581$ of them with cycles in the cell graph); Lemma~8.5 for the leaves of an arbitrary
spanning tree was checked on $3\,589$ pairs whose cell graph has cycles. Lemma~8.5 and the chain in their present form (with $C$)
hold for all fixed polyiamonds with $2\le n\le12$, both colourings ($122\,308$ cases), and for $6\,000$ random cases
with $13\le n\le60$.
\item For all $96\,315$ tree polyiamonds with $2\le n\le15$ (up to the $12$ lattice symmetries; the
counts per $n$ include $22\,166$ for $n=14$) and both colours $c$: the identity and the inequalities of Proposition~L5, formula (L5.1) and
Lemma~8.5 hold without exception; Lemma~L8 ($b=0\Rightarrow\nu\le4$)
holds for all of them; and in the pairs of equality with $n\le15$ all $101$ one-coloured configurations (a) have a
cell of colour $\bar c$ of degree $3$, all $37$ configurations (b) have $q',q''$ at two different cells of degree $3$,
and all have $|\iota|\ge2$.
\item The identity of Corollary~III was checked in exact arithmetic for all $49\,428$ leaves of all tree polyiamonds with $3\le n\le13$ (up to symmetry), and, together with the identities of Lemma~IV, for all fixed tree polyiamonds with $n\le12$ and all pairs with $n\le9$ ($55\,485$ pairs; $205\,548$ leaf, $117\,888$ domino and $33\,924$ cherry checks) and $1\,500$ random pairs with $n\le40$; Lemma~L2 for all $751\,670$ tree polyiamonds with $2\le n\le17$ (up to symmetry); (III$'$) without the term $\mathrm{sl}_p$, Lemma~L2, Lemma~L3(b) and the absence of a type with three leaves for all pairs of equality with $n\le52$ (Lemma~L3(a) for $n\le17$, where only $\nu_{c,k}=2$ occurs) (generated by the slack recursion; $56\,075$ pairs for $n=52$), where also $\nu\le6$ for all pairs of equality; $\nu\le4$ for all extremal figures with $n\le72$. Among all tree polyiamonds with $n\le17$ the stronger inequalities $\Psi-\operatorname{area}\ge\nu-6$ and $\Psi-\operatorname{area}\ge\max_\tau\nu_\tau-2$ hold without exception; the second is Proposition~L5, the first remains a conjecture. A brute-force search over the abstract constraints (III$'$), Lemma~L2, Lemma~II(b) shows that without the hypothesis $\nu_\tau\le2$ these constraints alone do not bound $\nu$; the geometric information needed is the bound $2\mu_i+1$ for all leaves of one type in Lemma~8.5.
\item An exhaustive enumeration of all polyiamonds with $n\le16$ reproduces the numbers of free
polyiamonds (OEIS A000577) and $A_3(n)=\lfloor\frac{n^2+10n+4}{12}\rfloor$ for $n\le16$.
\item Lemma~\ref{lem:Hall}: all steps of its proof were also certified by computer algebra. In each of the $98$ cases given by the parity of $m$, the parities of the four arms and the signs of the two partner differences, each determinant $\det(V'_{i+1}-V'_i,Q-V'_i)$ with $Q\in F\cup R$ is a polynomial with nonnegative coefficients in nonnegative integer parameters ($p-2$, the $h_i-e_i$ and the partner differences). The resulting shoelace sum agrees identically with the formula. In addition, an exact brute-force computation of the hull of all cell vertices agrees with the formula for all $104\,553\,157$ tuples with $4\le m\le40$ and all arms $\le40$ (and for $M_0$ a down cell, $m\le24$, arms $\le24$).
\item The gains of Lemma~\ref{lem:extra} were checked on $28\,314$ explicitly constructed figures ($m\le31$, arms $\le21$) and, in parts (U) and (B), certified symbolically for all parities.
\item Lemma~II, Corollary~III, the step inequalities for all leaves, dominoes and cherries, and the area bound were checked for all pairs (polyiamond, spanning tree) with $n\le15$ ($164\,928$ pairs at $n=15$); the full induction was run on $20\,000$ random pairs up to $n=150$.
\item A second program, working directly with the hulls, checked for all pairs with $n\le11$ the bound and the actual area step for every domino and every cherry (no violation).
\item A further check with separate code in exact arithmetic of Lemmas~I--V, P2, P3, the identities of Corollary~III and Lemma~IV, and Proposition~P1 for all pairs with $n\le12$ ($722\,850$ leaf, $217\,152$ domino and $63\,564$ cherry checks) and for $1500$ random pairs with $13\le n\le70$ found no violation.
\item The numbers of pairs of equality and of extremal figures were obtained by a full enumeration up to symmetry for $n\le15$ (the extremal figures also for $16\le n\le21$, by exhaustive enumeration of all fixed polyiamonds), and by the recursive generation (Corollary after Proposition~E3) up to $n=72$; two independent implementations agree up to $n=72$, an earlier, slower generator up to $n=39$.
\item Congruence lemma: the congruence classes of all $118\,755$ figures $H(t)$ with $m\ge4$ and $n\le28$ are exactly the predicted ones, and for $13\le n\le72$, $n\ne14$, the generated extremal figures (generic and non-generic $H$, tripods, U, A, B) have pairwise distinct canonical forms exactly as predicted, coincide with the extremal figures found by the exhaustive enumeration, and their numbers agree with the numbers of extremal figures.
\item Lemma~\ref{lem:extra}, Corollary~\ref{cor:Hplus} and the families U, A, B: the closed formulas were compared with all $5.4\cdot10^6$ parameter choices of the three families with $n+1\le300$, and with explicitly constructed cells for $m\le24$, arms $\le13$.
\item Cells attached to $H$ (Lemmas~\ref{lem:Hplusone} and~\ref{lem:Hplusone23}): exact hulls of all cell vertices for all $H$ with $m\ge4$, $N\le70$ ($1.2\cdot10^7$ tuples) and all cells $c$ sharing an edge of class $2$ or $3$ with $H$. Every extremal $H\cup c$ with $N\ge18$ is a member (canonical forms against all extremal members) or of type~(A) with $j\ge0$ up to the end swap; the exceptions for $N\le17$ are exactly those named above. The formulas $(*)$, $d_U,d_D$ and the four gain formulas were compared with brute force for all $H$ with $N\le34$ and all positions. The case analysis, i.e.\ the survivors of $\Delta=N_{\gamma,k}$, $\varsigma=d_\gamma=0$, balance and minimal $|\iota'|$, was compared with the predicates of the proof for $N\le110$.
\item The hull of the star $S(\alpha,\beta,\gamma)$ of the Proposition (lower bound) has area exactly $n+f_{\alpha}e_{\gamma}+f_{\gamma}e_{\beta}+f_{\beta}e_{\alpha}$ for $0\le \alpha,\beta,\gamma\le24$, and no other choice of $\alpha,\beta,\gamma$ does better than the one in its proof for $n\le400$.
\item Sharpness of Proposition~L5: among all tree polyiamonds with $n\le15$, the smallest values of $\Psi-\operatorname{area}$ for $\max_{c,i}\nu_{c,i}=3,4,5$ are $1,3,6$.
\item The skeleton of the extremal figures (Section~\ref{sec:iamond}, ``The skeleton of extremal figures''): for all $6\,284$ extremal figures
with $13\le n\le72$ (own enumeration via the slack recursion), with segments and spins read off the
coloured tree:
\begin{enumerate}[label=(S\arabic*)]
\item \emph{Junctions.} Every branch cell $b$ is either a \emph{Y-junction} (all incident segments with at least
two edges have the same spin; this is the case at $M_1,M_{m-2}$ of $H$) or a \emph{T-junction} (one incident
segment is a single leaf cell and the other two form a straight path through $b$; this is the extra cell of
U, A, B). Distribution: $3\,783$ figures YY, $761$ TY, $1\,455$ Y, $235$ T, $50$ without branch cell.
\item \emph{Segments.} A segment between two branch cells is straight. A leg is straight or has exactly one
turn, with both straight pieces of at least two edges (the turn sits at the end cell of the row whose inner
arm is missing: $M_0$ if $l_1=0$). A path has exactly two turns (the tubs and the $Z$-shaped figures
$H(m;l_0,0,r_0,0)$). Distribution of the numbers of turns per segment: path $(2)$: $50$; tripod $(0,0,0)$: $170$,
$(0,0,1)$: $1\,285$, $(0,1,1)$: $235$; H-skeleton $(0,0,0,0,0)$: $3\,644$, $(0,0,0,0,1)$: $900$.
\item \emph{Bimonotonicity.} Two of $b_1,b_2,b_3$ vanish (for $13\le n\le72$).
\end{enumerate}
None of (S1), (S2) holds for general pairs of equality with at most four leaves (for $n=24$ there are $945$
such pairs with a junction that is neither Y nor T). Among the $3\,124$ pairs of equality with four leaves for
$n=28$, $1\,545$ lie outside the family, among them ``I-beams'', all with $F(n)-\Psi\ge4$ in the examples drawn.
\item Proposition~\ref{prop:G3}: for all $6\,284$ extremal figures with $13\le n\le72$ two of the $b_k$ vanish; the set $Z$ of Proposition~\ref{prop:G3} has two elements in all but $71$ of them (in these $71$ figures one leaf type is doubled, and the second zero is not detected by (i), (ii)). Lemma~\ref{lem:G2}(a) and Lemma~L1 were also checked on all $49\,657$ pairs of equality with $n\le30$.
\item Conjecture~C$'$ was checked for all bimonotone pairs of equality with at most four leaves and $13\le n\le40$: the minimum of $F(n)-\Psi$ over the exceptions is $2$ for odd $n$ and $3,4,5,6,8,9,11,13,15,17,20,22,25,28$ for $n=14,16,\dots,40$; the conjecture also holds for $n=12$ and, since no such pair lies outside the family, for $n=6,7,8$, but fails for $n\le5$ and $n=9,10,11$.
\item Claim~C (independent implementation): a new generator of all pairs of equality
by the slack recursion (C++, attaching pendant dominoes and cherries, exact integer hulls, canonical forms
under the $12$ lattice symmetries) reproduces the numbers of pairs and of extremal figures for all
$n\le72$ (e.g.\ $183\,332/230$ for $n=72$), and a recogniser for $H(t)$ working on coloured trees (a maximal
straight path as row, four straight arms leaving its end cells across the side parallel to the row, each arm
the straight continuation of the path through its base cell) shows: every extremal figure with $6\le n\le72$ (for $n=5$ the path $H(3;1,0,1,0)$ needs $m=3$) is
congruent to some $H(t)$ with $m\ge4$ or to such a figure plus one cell.
\item Lemma~\ref{lem:Hslack}: the identity was also checked symbolically for all $32$ parity patterns, and $4\operatorname{area}=4\Psi-4\varsigma$ was checked in exact integer arithmetic for all $1.99\cdot10^{10}$ tuples with $m\ge4$ and $n\le300$; the class numbers, $\iota$ and the hull area were compared with explicitly constructed cells for all $4\le m\le24$ and arms $\le13$.
\item Lemma~\ref{lem:Hplusone23}: in case~(v) the three figures ($N=15,15,17$) are extremal, and the stated congruence was verified by computer; in case~(iii) the stated parameters were verified by comparing canonical forms for all parameters with $N\le26$, and the B-figure in (iv) for $j=0$ was verified in the same way; for the remaining exclusions in its proof (which give only $N\le13$) the computer gives $N\le11$.
\item Consequence after Corollary~\ref{cor:UABcounts}: the lists coincide with the extremal tuples found by evaluating Lemma~\ref{lem:Hall} for all $2.6\cdot10^9$ tuples with $n\le200$; the U/A/B lists with the extremal figures of the three families for $N\le300$; and the congruence counts with canonical forms of explicitly constructed cells for $13\le n\le150$, $n\ne14$.
\item Two facts established along the way (Section~\ref{sec:iamond}): at a leaf with $\delta_p=0$ the slack of the apex lemma vanishes exactly when every edge of the boundary arc of the hull of $S\setminus p$ contains an endpoint of the common edge; and in an equality pair a pendant domino with third class $i$ forces $S$ to be convex along the rows parallel to $u_i$. Both are computer-checked, not proved.
\end{itemize}

\subsection*{Regular polygons (Section~\ref{sec:kgons})}
\begin{itemize}
\item The values of Table~\ref{tab:kgons} were obtained by generating all $k$-polyominoes exhaustively, using a canonical form up to congruence and a separating-axis overlap test in double precision; no case with a gap in $(10^{-12},10^{-6})$ occurred. The counts reproduce Table~1 of Koch--Kurz for
the ranges of Table~\ref{tab:kgons}, with one exception: for $k=11$, $n=7$ we find $17507$ instead of
$17501$. Two of our arrangements contain a vertex of one cell lying exactly on an edge of
a non-adjacent cell (confirmed with 60-digit arithmetic); this does not account for the
whole difference, which remains unexplained. For $k=4,6$ ($n\le7$) the maxima agree with
the known formulas. The shapes of the extremal arrangements described under ``Small cases'' in Section~\ref{sec:kgons} come from the same enumeration.
\item The constructions
(b) and (c) were checked cell by cell for $k\le20$ and up to $361$ cells. Simulated
annealing over paths (heuristic) for $(k,n)=(5,21),(5,31),(7,15),(7,29),(9,19),(8,17)$
reproduced exactly these constructions and found nothing better.
\end{itemize}

\subsection*{Minimum convex hulls (Section~\ref{sec:min})}
\begin{itemize}
\item The perimeter bound of Section~\ref{sec:perimeter} (including the equality case) and Theorems~A and~B were confirmed by an exhaustive enumeration of all polyhexes with $n\le16$.
\item Lemma~10.2 was verified for all $D\le10^7$; since only $D\le4h_0-1$ is needed, the Theorem of ``The arithmetic of lattice hexagons'' therefore holds without quoting the literature for every $n$ with $4h_0-1\le10^7$, i.e.\ for $n\le5\cdot10^{11}$ or so.
\item All lattice hexagons with $n\le10^6$ and $h\le h_0+1$ were enumerated. The $n$ with $p_T(n)=p_{\min}(n)+2$ are exactly those given by the Theorem: $26$, $340$, $3912$, $40551$ values for $n\le10^3,10^4,10^5,10^6$; the first are $121,163,211,235,265,292,325,355,\dots$.
\item The numbers of Theorem~C agree with direct enumerations for $n\le10^6$ (both cases) and, with a separate program, for $n\le6000$.
\item An exhaustive enumeration of all fixed polyhexes with a cutoff by the hull area (no theorem of this section is used) gives the minimum hull area and the number of minimizers for all $n\le25$; both agree with the Theorem and the table above, in particular $6(A(n)-n)=\lambda(n)$ for $n\le25$. For $n=121$ the smallest lattice perimeter of a hexagon is $37$ and not $\lambda(121)=36$, as stated.
\item $G(D)$ was computed for all admissible $D\le2\cdot10^5$; $G(D)=1$ holds there exactly for the $D$ listed under ``Unique minimizer'' in Section~\ref{sec:min}.
\item The class number identity (proved in Section~\ref{sec:min}) was also verified for all admissible $D\le2\cdot10^5$ (independently, from the formula of the remark after its proof, for $D\le2\cdot10^4$), together with $G(D)\ge\frac{H(D)}2$, the relations for $F(9D)$ and the list of orders of class number at most $2$ ($\max=427$).
\end{itemize}

\renewcommand{\bibname}{References of Part~II}
\begingroup\small\sloppy

\endgroup

\end{document}